\documentclass[11pt,reqno]{amsart}
\usepackage[T1]{fontenc}

\rmfamily{\fontsize{12pt}{\baselineskip}\selectfont}
\usepackage{lmodern,amsmath,amssymb,amsthm,mathtools,mathrsfs,esint,booktabs,microtype}
\usepackage[letterpaper,textwidth=6.52in,textheight=9in,centering]{geometry}
\usepackage{tikz}
\usepackage[hidelinks,bookmarksnumbered=true,pdftitle={Natural energy growth for finite Morse index Allen--Cahn solutions},pdfauthor={Changfeng Gui, Jiaming Jin, Yong Liu, Kelei Wang, Juncheng Wei, Mingfeng Zhao}]{hyperref}
\numberwithin{equation}{section}
\numberwithin{figure}{section}
\newenvironment{namedequation}[1]
{\stepcounter{equation}\begin{equation*}\tag{#1}}
	{\end{equation*}}
\newtheorem{theorem}{Theorem}[section]
\newtheorem{lemma}{Lemma}[section]
\newtheorem{proposition}{Proposition}[section]
\newtheorem{corollary}{Corollary}[section]
\theoremstyle{definition}

\theoremstyle{remark}

\newcommand{\R}{\mathbb R}
\allowdisplaybreaks[2]
\title[Natural energy growth for finite Morse index solutions]{Finite Morse index solutions of the Allen--Cahn equation I: Natural energy growth in every dimension}

\author[C. Gui]{Changfeng Gui}
\address{Department of Mathematics, University of Macau, Taipa,
	Macau SAR 519000, China.}
\email{changfenggui@um.edu.mo}

\author[J. Jin]{Jiaming Jin}
\address{School of Mathematics and Computer Sciences,
	Nanchang University, Nanchang 330031, China.}
\email{jinjiaming@ncu.edu.cn}

\author[Y. Liu]{Yong Liu}
\address{School of Mathematics and Statistics, Beijing Technology and Business University, Beijing,
	China.}
\email{yliumath@btbu.edu.cn}

\author[K. Wang]{Kelei Wang}
\address{School of Mathematics and Statistics, Wuhan University, Wuhan, China.}
\email{wangkelei@whu.edu.cn}

\author[J. Wei]{Juncheng Wei}
\address{Department of Mathematics, The Chinese University of Hong Kong, Shatin, New Territories,
	Hong Kong.}
\email{wei@math.cuhk.edu.hk}

\author[M. Zhao]{Mingfeng Zhao}
\address{School of Mathematics, Southwestern University of Finance
	and Economics, Chengdu 611130, China.}
\email{mingfengzhao@swufe.edu.cn}

\begin{document}
	\begin{abstract}
	We show that in any ball of radius $R$, the energy of the entire solution $u$ of the Allen-Cahn equation with finite Morse index is bounded from above by $ C R^{N-1}$. This holds in every dimension $N\ge1$. 
	\end{abstract}
	\maketitle


\section{Introduction}\label{sec:1} 
We study entire solutions of the Allen--Cahn type equation
\begin{equation}\label{eqn:1-2}
    \Delta u=W'(u),\qquad |u|\leq1 \quad\text{in }\R^N.
\end{equation}
Throughout the paper, we will assume that the double well potential $W$ satisfies the following conditions.
\begin{description}
    \item[(W1)] $W\in C^\infty([-1,1])$, $W(\pm1)=0$, and $W(s)>0$ for $-1<s<1$.
    \item[(W2)] The only zeros of $W'$ on $[-1,1]$ are $-1$, $0$, and $1$.
    They are nondegenerate, with $W''(0)<0$ and
    $\lambda_\pm:=\sqrt{W''(\pm1)}>0$.
\end{description}
For $\phi\in C_c^\infty(\R^N)$, the second variation of the energy is
\[
    Q_u(\phi)=\int_{\R^N}\bigl(|\nabla\phi|^2+W''(u)\phi^2\bigr)\,dx.
\]
The Morse index $\operatorname{ind}(u)$ is the supremum of the dimensions
of subspaces of $C_c^\infty(\R^N)$ on which $Q_u$ is negative definite.
A solution is stable in an open set $U$ if
\begin{equation}\label{eqn:1-3}
    Q_u(\phi)\geq0\qquad\text{for every }\phi\in C_c^\infty(U).
\end{equation} Then global stability is equivalent to $\operatorname{ind}(u)=0$ and finite Morse index is equivalent to
stability outside a compact set.

We will write $E_u(B)$ as the energy of the solution in the ball $B$. Our main result in this paper is the following upper bound on the energy growth:
\begin{theorem}\label{thm:1-1}
    Let $N\geq1$, and $W$ satisfy (W1) and (W2), and let $u$ be an entire
    solution of \eqref{eqn:1-2} with finite Morse index. There is a constant $C$ which only depends on $u$, $N$ and $W$ such that
    \begin{equation}\label{eqn:1-5}
        E_u(B_R(x))\leq C R^{N-1}
        \qquad\text{for every }x\in\R^N\text{ and }R>0.
    \end{equation}
\end{theorem}

This theorem extends OpenAI's Oct. 6 energy bound results to all dimensions, see also  \cite{LongZou} for the case of $N\leq 9$ with standard AC nonlinearity.

In two coming companion papers, we will show its dependence or independence with the Morse index. We would like to investigate the following questions:
	\begin{enumerate}
		\item For a fixed multiplicity $k$, find the least dimension in
		which an entire solution of finite Morse index has a blow-down limit
		supported on a plane with multiplicity $k$.
		
		\item Relate the precise energy growth rate to the
		Morse index in higher dimensions, in the spirit of the three-dimensional
		end bound of Liu, Wang, Wei, and Wu \cite{LiuThree}.
	\end{enumerate}

In dimension two, Wang and Wei proved linear energy growth 
\cite{WangWeiEnds}. In dimension three, Liu,
Wang, Wei and Wu proved quadratic growth for the quartic potential
$W(s)=(1-s^2)^2/4$ \cite{LiuThree}. For that potential,
the  estimate for stable solutions in dimension seven is
a step in OpenAI's proof of one-dimensional symmetry for monotone
solutions in dimension eight \cite[Theorems~1.1--1.2 and Section~10]{OpenAIDeGiorgi}. For further background,
see \cite{WangWang}. There are actually large amount of literatures on the study of entire solutions of the Allen-Cahn equation. Here we will not discuss them and instead focus on the energy growth problem.

Let $g_0$ be the increasing one-dimensional heteroclinic solution determined by
$g_0(0)=0$ and $g_0'=\sqrt{2W(g_0)}$, with
$g_0(\pm\infty)=\pm1$.

	\begin{corollary}\label{cor:1-1}
		Assume (W1) and (W2), and let $1\leq N\leq7$.
		Every globally stable solution of \eqref{eqn:1-2} is constant or
		has the form
		\[
			u(x)=g_0(a\cdot x-b),\qquad |a|=1,\quad b\in\R .
		\]
	\end{corollary}

	\begin{corollary}\label{cor:1-2}
		Let $1\leq N\leq8$, let $W$ satisfy (W1) and (W2), and let $e$ be
		a unit vector.
		\begin{enumerate}
			\item If $u$ solves \eqref{eqn:1-2} and $\partial_e u>0$, then
			\[
				u(x)=g_0(a\cdot x-b),\qquad |a|=1,\quad a\cdot e>0,
				\quad b\in\R .
			\]
			\item Suppose $W$ extends smoothly to $\R$ and $sW'(s)>0$ for
			$|s|>1$. Every bounded entire classical solution of $\Delta u=W'(u)$
			with $\partial_e u>0$ is one dimensional.
		\end{enumerate}
	\end{corollary}
    
   Our proof starts from the work of OpenAI
\cite[Sections~5--10]{OpenAIDeGiorgi} on stable solutions in
dimension seven. An important observation in that work is that
large normalized energy forces a large portion of the zero set
to have small reach. Roughly speaking, the reach measures how
far one can move along a normal direction before encountering
another part of the zero set at the same distance. OpenAI derived
a differential inequality for the reach and combined it with
the stability inequality using a suitable radial weight.
The success of this argument depends on precise inequalities
between several coefficients which depend on the dimension.

In Sections~\ref{sec:2}--\ref{sec:6}, we adapt the estimates
along normal lines and the curvature estimates of
\cite{OpenAIDeGiorgi} to general double well potentials and
solutions which are stable outside a compact set. In particular,
we obtain an integral estimate for the fourth power of the
second fundamental form of a suitable level set of $u$.
The main difference between the two proofs lies in the way
we use these estimates to control the total area of the level set.

Our main idea is to consider many consecutive intersections
of a straight line with the level set. Suppose that the line
intersects the level set transversely at $k$ consecutive points
with coordinates $r_1<\cdots<r_k$ along the line. We consider
the mean distance between consecutive intersections,
\[
             \frac{r_k-r_1}{k-1}.
\] 
Our choice of test functions in the stability inequality is closely related to that of
OpenAI \cite[Section~10]{OpenAIDeGiorgi}. In both arguments,
the test function involves a radial weight and a function
of the distance between sheets. In \cite{OpenAIDeGiorgi},
this distance is measured by the reach of the zero set.
To apply the stability inequality in $\mathbb R^7$, the
authors extend the test function along normal lines and
carefully interpolate its values between adjacent sheets.
Here we use the mean spacing of $k$ consecutive intersections
and apply the stability inequality established in
Section~\ref{sec:6} directly to the first and last sheets.
This avoids the interpolation between adjacent sheets.
Moreover, for a fixed direction, either of these two
intersections determines all the intermediate ones.
The resulting estimate for the two sheets is therefore
independent of $k$. Passing from their separation to the
mean spacing introduces a factor $1/(k-1)$ in the estimate.
The freedom to choose $k$ sufficiently large for each
fixed dimension is essential in removing the upper bound
on the dimension.

A further difficulty is that the intersections depend on
the direction of the line. We use this dependence to our
advantage by averaging over directions. More precisely, we
fix the last intersection and vary the first one on its
sheet. Integration by parts then produces a curvature term
with the favorable sign needed to control the errors arising
from the restriction on the directions. Together with a radial
weight and the integral estimates obtained earlier, this
argument bounds the number of sequences of $k$ consecutive
intersections whose first and last points are close, after
averaging over lines.

Finally, a straight line intersects a ball of radius $R$ in
a segment of length at most $2R$. Hence, if there are many
intersections in the ball, most sequences of $k$ consecutive
intersections must have their first and last points at a
distance much smaller than $R$. By integrating over lines
and using the area formula, we obtain a lower bound for the
number of such sequences in terms of the energy in the ball.
Combining the upper and lower bounds, we obtain the desired
energy estimate in every dimension $N\geq5$.

 This paper is organized as follows.
The basic ideas in Sections~\ref{sec:2}--\ref{sec:6} come
largely from the work of OpenAI
\cite[Sections~5 and~7--9]{OpenAIDeGiorgi}.
We extend their estimates to general double well potentials
and solutions of finite Morse index. Some additional arguments
are needed, especially when $W''(-1)\ne W''(1)$.

In Section~\ref{sec:2}, we derive a mean curvature estimate
using tangent balls. Section~\ref{sec:3} relates the curvature
of the level set to integrals along normal lines.
In Section~\ref{sec:4}, we study the geometry of the level set
using weighted chord lengths. Section~\ref{sec:5} estimates
the influence of neighboring sheets on the normal derivative
of $u$. In Section~\ref{sec:6}, we use stability outside a
compact set to derive a weighted $L^4$ estimate for the
second fundamental form.

The main new argument of this paper is contained in
Sections~\ref{sec:7}--\ref{sec:10}. In Section~\ref{sec:7},
we derive a stability inequality involving the first and
last sheets of a sequence of consecutive intersections.
Section~\ref{sec:8} is devoted to the construction of the
cutoff functions. In Section~\ref{sec:9}, we average the
stability inequality over directions and obtain an upper
bound for a weighted count of these intersections.
In Section~\ref{sec:10}, we combine this estimate with
a counting argument to prove the energy bound for $N\geq5$.

Finally, in Section~\ref{sec:12}, we prove the energy bound
in the remaining dimensions and derive the symmetry results
for stable and monotone solutions.
Appendix~\ref{sec:preliminaries} contains some preliminary
results.

 \section{Mean curvature estimates using tangent balls}\label{sec:2}
	
	Let's define $q=\sqrt{2W}$ on $[-1,1]$. For $p=\pm1$ and small $h\geq0$, by Taylor's
	formula at $p$ we have
	\[
	q(p(1-h))=h\left(2\int_0^1(1-v)W''(p(1-vh))\,dv\right)^{1/2}
	=\lambda_p h+O(h^2).
	\]
	Let's denote the square root by $B_p(h)$. It is smooth near zero, with
	$B_p(0)=\lambda_p>0$. Hence $q$ is smooth on $[-1,1]$ and
	$-p q'(p(1-h))=B_p(h)+hB_p'(h)=\lambda_p+O(h)$. Let's define
	\[
	\Phi(s)=\int_0^s\frac{dv}{q(v)}\qquad(-1<s<1).
	\]
	Since $q(p(1-h))\sim\lambda_p h$ at both wells, $\Phi$ increases
	from $-\infty$ to $+\infty$ and $\Phi(p(1-h))=O(1+|\log h|)$.
	For $b\in\R$, let's define $g_b(t)=\Phi^{-1}(t+b)$. Then
	$\lim_{t\to\pm\infty}g_b(t)=\pm1$, $g_b'=q(g_b)>0$, and
	$g_b''=q'(g_b)q(g_b)=W'(g_b)$. Conversely, for every strictly increasing entire solution
	$g$ of $g'=q(g)$ with values in $[-1,1]$, we have
	$-1\le g(t-1)<g(t)<g(t+1)\le1$ for all $t\in\R$.
	Thus $\Phi(g(t))$ is defined and $(\Phi(g))'=1$, so $g$ is one of these translates.
	By the change of variables
	$s=g_b(t)$, we have
	\[
	\sigma:=\int_{-1}^1q(s)\,ds=\int_{\R}(g_b')^2\,dt>0,\qquad
	\int_{\R}t(g_b')^2\,dt=\int_{-1}^1(\Phi(s)-b)q(s)\,ds .
	\]
	The last integral converges absolutely since its integrand is
	$O(h(1+|\log h|))$ at either end. It vanishes for exactly one translate,
	$b=b_*:=\sigma^{-1}\int_{-1}^1\Phi(s)q(s)\,ds$. For this choice of translate, $g=g_{b_*}$, we have
	\begin{equation}\label{eqn:2-1}
		t=\int_{g(0)}^{g(t)}\frac{ds}{q(s)},\qquad
		G=g'=q(g),\qquad \int_{\R}G^2\,dt=\sigma,\qquad
		\int_{\R}tG^2\,dt=0 .
	\end{equation}
	For a fixed translate, let's define $G_b=g_b'$ and $h(t)=1-pg_b(pt)$.
	By the expansion at the well, we have $h'=-q(p(1-h))=-\lambda_ph+O(h^2)$.
	For large $t$, $h'\le-\lambda_ph/2$, hence $h$ is integrable. Thus
	$(\log h+\lambda_p t)'=O(h)$ is integrable, and $e^{\lambda_p t}h$
	has a finite positive limit. In particular, for $t\ge0$,
	\begin{equation}\label{eqn:2-2}
		1-pg_b(pt)\asymp G_b(pt)\asymp e^{-\lambda_pt},\qquad
		G_b'(pt)/G_b(pt)=q'(g_b(pt))=-p\lambda_p+O(e^{-\lambda_pt}).
	\end{equation}
	Indeed $e^{\lambda_pt}h(t)$ and $e^{\lambda_pt}G_b(pt)$ have positive
	limits and positive minima on every compact interval $[0,T]$.
	
	For a nonconstant solution, we have $-1<u<1$ by Lemma \ref{lem:1-2}
	and $|\nabla u|^2\le 2W(u)$ by Modica's estimate in Section \ref{subsec:1-5}.
	By elliptic regularity, $u\in C^\infty$.
	Let's define
	\begin{equation}\label{eqn:2-3}
		d=g^{-1}(u),\quad r=1-|\nabla d|^2,\quad
		a=G'/G=q'(g),\quad \beta=a'=Gq''(g),\quad \Sigma=\{d=0\}=\{u=g(0)\}.
	\end{equation}
	Since $\nabla d=\nabla u/q(u)$, the quantity $r$ measures the
	deficit in Modica's gradient bound,
	\[
	r=\frac{2W(u)-|\nabla u|^2}{2W(u)}\in[0,1].
	\]
	Since $G'=W'(g)$, differentiating $u=g(d)$ we obtain
	\[
	G(d)\Delta d+G'(d)|\nabla d|^2=W'(u)=G'(d),
	\qquad \Delta d=a(d)r .
	\]
	At a regular point of any level $S=\{d=b\}$, let's define
	$\nu=\nabla d/|\nabla d|$, $A=D_S\nu$ and $H=\operatorname{tr}A$.
	In particular these definitions apply on
	$\Sigma_{\rm reg}=\{x\in\Sigma:|\nabla d(x)|>0\}$.
	If $l=|\nabla d|$ and $\tau_1,\ldots,\tau_{N-1}$ is an orthonormal
	tangent frame, then by differentiating $\nu=\nabla d/l$ and using
	$\nabla d\cdot\tau_j=0$ we obtain
	\[
	A_{ij}=\langle D_{\tau_i}\nu,\tau_j\rangle
	=l^{-1}D^2d(\tau_i,\tau_j),\qquad
	H=\sum_{i=1}^{N-1}A_{ii}
	=l^{-1}\big(\Delta d-D^2d(\nu,\nu)\big).
	\]
	For a smooth ambient function $\phi$, the gradient along the level is
	$\nabla_\Sigma\phi=\nabla\phi-(\nabla\phi\cdot\nu)\nu$.
	We write $s^+=\max(s,0)$, $s^-=\max(-s,0)$.
	\subsection{The two normal operators}\label{subsec:2-2}
	Let's define $n=N-1$, $V=a^2-\beta=((q')^2-qq'')\circ g$ and $P=-\partial_t^2+V$.
	On $\R^n\times\R$, let's define $\mathcal L=-\Delta_y+P$. On $L^2(\R)$, define $D=\partial_t-a$
	with domain $H^1(\R)$. Integration by parts in distributions identifies
	the adjoint as $D^*=-\partial_t-a$ with domain $H^1$, since $a$ is bounded.
	Moreover, $a$ and $a'=\beta$ are bounded, so multiplication by $a$ preserves $H^1$.
	For $v\in H^1$, the condition $v'\pm av\in H^1$ is therefore equivalent to
	$v\in H^2$. Thus both products have domain $H^2$. Differentiating
	$q^2=2W$ twice, we have $W''=(q')^2+qq''$, and hence
	\[
	DG=0,\qquad DD^*=-\partial_t^2+a^2-\beta=P,\qquad
	D^*D=-\partial_t^2+a^2+\beta=-\partial_t^2+W''(g).
	\]
	By \eqref{eqn:2-2}, $a(pt)\to-p\lambda_p$ and $G(pt)\to0$. Since $q''$
	is bounded, $\beta(pt)=G(pt)q''(g(pt))\to0$. Hence $V(pt)\to\lambda_p^2$
	for each $p=\pm1$ as $t\to\infty$.
	Use the smooth nonnegative extension from Lemma~\ref{lem:1-2},
	whose critical points are the two nondegenerate wells and the
	nondegenerate maximum at zero. We apply \cite[Lemma~4.8]{LiuEtAl}
	to the single increasing layer $g$. The conditions on the distances
	between adjacent layers are vacuous, and the orthogonality condition
	becomes $\langle f,G\rangle=0$. For real $f\in C_c^\infty(\R)$,
	we integrate the cross term by parts to obtain
	\[
	 \|Df\|_2^2=\int_\R\bigl(|f'|^2+(a^2+a')f^2\bigr)
	 =\int_\R\bigl(|f'|^2+W''(g)f^2\bigr).
	\]
	Both sides are continuous on $H^1(\R)$, so the identity extends
	to $H^1(\R)$ by density. By the cited lemma, we have
	$\|Df\|_2^2\ge m_W\|f\|_2^2$ on $H^1\cap G^\perp$, for some $m_W>0$.
	If $Df=0$, then $(f/G)'=(f'-af)/G=0$ weakly on every bounded
	interval because $G>0$ and $G'=aG$. Thus $f$ is a constant multiple
	of $G$ on $\R$. Conversely $G\in H^1$ by \eqref{eqn:2-2} and $DG=0$.
	Similarly, $D^*v=0$ implies $(Gv)'=0$, and $1/G\notin L^2$ by
	\eqref{eqn:2-2}. In the polar decomposition
	$D=U(D^*D)^{1/2}$, the initial space is $G^\perp$ and the final
	space is $(\ker D^*)^\perp=L^2$. Thus $DD^*=U(D^*D)|_{G^\perp}U^*$
	on $L^2$, and hence $P\ge m_W I$.
	Translating $g$ conjugates $P$ by the unitary translation on $L^2(\R)$.
	The moment condition $\int tG^2=0$ enters in Theorem \ref{thm:3-1}
	and Lemma \ref{lem:4-4}.

	For $v>0$ write $\Gamma_v^{(j)}(x)=(4\pi v)^{-j/2}
	\exp(-|x|^2/(4v))$ for the Gaussian on $\R^j$.
	For brevity, let's write $\Gamma_v=\Gamma_v^{(1)}$. The potential $V$ is
	bounded and continuous, so we may apply the Brownian-bridge Feynman--Kac
	formula \cite[Theorem 1.1]{SimonFeynmanKac} to $P/2$ at time $2v$.
	If $B$ denotes a standard Brownian bridge on $[0,1]$ from zero to zero,
	the kernel of $e^{-vP}$ is
	\[
	k_v(t,t')=\Gamma_v(t-t')\,
	\mathbb E\exp\!\left(-v\int_0^1
	V\big((1-s)t+st'+\sqrt{2v}\,B_s\big)\,ds\right).
	\]
	The exponential is positive and bounded by $e^{v\|V_-\|_\infty}$.
	Using the same bridge for all $(v,t,t')$, dominated convergence proves
	continuity for $v>0$. In particular,
	\begin{equation}\label{eqn:normal-heat-majorant}
		0\leq k_v(t,t')\leq e^{v\|V_-\|_\infty}\Gamma_v^{(1)}(t-t')
		\qquad(v>0,\ t,t'\in\R).
	\end{equation}
	Since $\mathcal L=(-\Delta_y)\otimes I+I\otimes P$ on separate $L^2$ factors,
	the spectral theorem for commuting self-adjoint operators implies
	$e^{-v\mathcal L}=e^{v\Delta_y}\otimes e^{-vP}$. Its kernel is therefore
	$\Gamma_v^{(n)}(y-y')k_v(t,t')$ on $\R^n\times\R$.
	
	\subsection{The phase at a contact point}\label{subsec:2-3}
	We use the phase $d$ defined in \eqref{eqn:2-3}. Let's write $p=\nabla d$, $B=D^2d$
	and $F=G(d)r$. By interior elliptic regularity for $\Delta u=W'(u)$ with smooth $W$,
	$u$ is smooth. Since $g'=G>0$ and $-1<u<1$, its phase $d=g^{-1}(u)$ is smooth as well.
	By differentiating $r=1-|\nabla d|^2$ and using
	$\Delta d=a(d)r$, $G'=aG$ and $G''=(a^2+\beta)G$, we obtain
	the following identities, where we evaluate $a$, $\beta$ and $G$ at $d$:
	\[
	\Delta r=-2|B|^2-2\beta |p|^2r-2a\,p\cdot\nabla r,\qquad
	\Delta[G(d)]=G\big(a^2+\beta |p|^2\big).
	\]
	In $\Delta(G(d)r)$ the mixed term $2aG\,p\cdot\nabla r$ cancels. Thus
	\begin{equation}\label{eqn:2-5}
		Bp=-\tfrac12\nabla r,\quad
		(-\Delta+V(d))F=2G(d)|B|^2-\beta(d)rF .
	\end{equation}
	Here $|B|^2=\sum_{ij}B_{ij}^2$.
	At any regular level, let $l=|p|$ and $\nu=p/l$. For a unit tangent
	vector $\tau$, the term $\partial_\tau(l^{-1})p$ is normal, so
	$\langle D_\tau\nu,\tau\rangle=l^{-1}D^2d(\tau,\tau)$.
	Taking the tangential trace and using $2l\,d_{\nu\nu}=-\partial_\nu r$ and
	$\partial_\nu F=G'(d)lr+G(d)\partial_\nu r$, we obtain
	\begin{equation}\label{eqn:2-6}
		H=\frac{\Delta d-d_{\nu\nu}}l
		=\frac{\partial_\nu F+a(d)lF}{2G(d)l^2}.
	\end{equation}
	
	\begin{lemma}\label{lem:2-4}
		Let $u$ be an entire solution with values in $(-1,1)$.
		\begin{enumerate}
			\item For every $j\geq0$, $|D^j r|\leq C_jr$ and $|D^j B|\leq C_j\sqrt r$.
			If $r(z)=0$ at one point, $d$ is affine of unit slope.
			\item For each unit $e$, let's define $P_e=q(u)-\partial_eu$. With $F=q(u)r$
			and $F/P_e=0$ where $P_e=0$,
			\begin{equation}\label{eqn:2-7}
				0\leq F\leq2P_e,\qquad \Delta P_e=c_eP_e,\qquad
				c_e=W''(u)-\beta(d)F/P_e,\qquad
				|c_e|\leq\|W''\|_\infty+2\|qq''\|_\infty .
			\end{equation}
			Either $P_e\equiv0$ or $P_e>0$ everywhere, and $|\nabla P_e|\leq CP_e$.
			At $z$ take $e=\nabla d(z)/|\nabla d(z)|$ if $\nabla d(z)\ne0$,
			and any unit $e$ otherwise. For $s>0$,
			\begin{equation}\label{eqn:4-4}
				r(x)+|\nabla d(x)-e|^2=\frac{2P_e(x)}{G(d(x))}
				\leq Ce^{Cs}r(z)\qquad(x\in B_s(z)).
			\end{equation}
			\item There are $c_1>0$ and $\delta_*\in(0,1/2)$ with the following property.
			Suppose $0<r(z)<\delta_*$ and $y\ne z$ belongs to the same level as $z$. Let's define $\ell=|y-z|$.
			Then
			\[
			s=\left|\nu(z)\cdot\frac{y-z}{\ell}\right|>0
			\quad\Longrightarrow\quad \frac{\ell}{s}\geq c_1\log(1/r(z)).
			\]
		\end{enumerate}
	\end{lemma}
	\begin{proof}
		If $u$ is constant, its value belongs to $(-1,1)$ and satisfies $W'(u)=0$,
		so $u\equiv0$ by (W1) and (W2). In this case $d\equiv g^{-1}(0)$,
		$r=1$, $B=0$, $P_e=F=q(0)$ and
		$c_e=W''(0)-q(0)q''(0)=0$. Otherwise, by interior Schauder estimates iterated in $\Delta u=W'(u)$
		and the smoothness of $g^{-1}$, both $u$ and $d$ are smooth.
		We use $p=\nabla d$ and $G(d)=q(u)$. By Modica's estimate and $|e|=1$, we have
		\[
		F=q(u)(1-|p|^2)\geq0,\qquad 2P_e-F=q(u)|p-e|^2 .
		\]
		By differentiating $W'=qq'$ and $\Delta u=W'(u)$, we obtain
		\[
		(-\Delta+W''(u))P_e=q''(u)(q(u)^2-|\nabla u|^2)=\beta(d)F .
		\]
		Since $F=0$ at every zero of $P_e$, this proves
		\eqref{eqn:2-7} there as well. On each unit ball,
		by Harnack's inequality for a bounded zeroth-order coefficient we have
		$\sup_{B_1}P_e\leq C\inf_{B_1}P_e$, using the equation on its double
		\cite[Theorem 8.20]{GilbargTrudinger}.
		A zero therefore propagates through overlapping balls. For $k>N$, by interior
		$W^{2,k}$ estimates and Sobolev embedding we have at the center $x$
		\[
		|\nabla P_e(x)|\leq C(\|P_e\|_{L^k(B_1(x))}
		+\|c_eP_e\|_{L^k(B_1(x))})\leq C\sup_{B_1(x)}P_e\leq C'P_e(x).
		\]
		Choose $e=p(z)/|p(z)|$ if $p(z)\ne0$ and any unit $e$ otherwise.
		For $\delta=r(z)$ one has $P_e(z)/G(d(z))=1-|p(z)|=\delta/(1+|p(z)|)$.
		If $P_e>0$, integrate $|\nabla\log(P_e/G(d))|\leq C+|a(d)p|\leq C'$
		along $[z,x]$. Thus $P_e(x)/G(d(x))\leq e^{C's}\delta$ on $B_s(z)$.
		The same bound holds if $P_e\equiv0$. By the identity for $2P_e-F$,
		we obtain \eqref{eqn:4-4}.
		If $\delta=0$, then by this bound on every ball we have $p=e$ everywhere.
		For $\delta>0$, let's define two dimensionless quantities by
		\[
		v=\frac{d-d(z)-e\cdot(x-z)}{\sqrt\delta},\qquad
		Z=\frac{1-\partial_e d}{\delta}=\frac{P_e}{\delta G(d)} .
		\]
		On $B_2(z)$,
		$|v|+|\nabla v|+|Z|+|\nabla Z|\le C$:
		use $v(z)=0$, the preceding bound, and
		$|\nabla\log(P_e/G(d))|\le C$ when $P_e>0$.
		Here $P_e\equiv0$ would force $p=e$ and $\delta=0$.
		Let's define $J=r/\delta$. By expanding $|e+\sqrt\delta\nabla v|^2$
		and differentiating $\Delta d=a(d)r$ in direction $e$, we obtain
		\[
		\begin{aligned}
			J&=2Z-|\nabla v|^2, &\Delta v&=\sqrt\delta\,a(d)J,\\
			\Delta Z&=-2a(d)\,p\cdot\nabla Z-\beta(d)(1-\delta Z)J .
		\end{aligned}
		\]
		For the last formula use
		$\partial_e r=-2p\cdot\nabla(\partial_e d)=2\delta p\cdot\nabla Z$.
		These right sides are bounded. By interior $W^{2,s}$ estimates with $s>N$,
		we have $v,Z\in C^{1,\alpha}$ with a uniform bound on a smaller ball.
		A $C^{i,\alpha}$ bound for $(v,Z)$ controls the two right sides in
		$C^{i-1,\alpha}$, since $p=e+\sqrt\delta\nabla v$. Indeed, at a
		well $p_0=\pm1$, we have the factorization from Section~\ref{sec:2},
		$q(p_0(1-h))=hB_{p_0}(h)$ with $B_{p_0}$ smooth and positive near
		$h=0$. Thus all one-sided derivatives of $q$ are bounded on
		$[-1,1]$. The rule $\partial_t=q(g)\partial_g$ now bounds each
		derivative of $a=q'(g)$ and $\beta=(qq'')(g)$ on $\R$.
		For $i\ge1$, we obtain the $C^{i+1,\alpha}$ bound on a smaller ball
		by interior Schauder estimates \cite[Chapters 6, 7 and 9]{GilbargTrudinger}.
		Iterating on nested balls between $B_2$ and $B_1$ proves
		$|D^j r|=\delta |D^j J|\le C_j\delta$ and
		$|D^j B|=\sqrt\delta |D^{j+2}v|\le C_j\sqrt\delta$ at $z$.
		
		For the last assertion, $\delta>0$ excludes the affine case, so $r>0$
		everywhere. Fix $C_1\geq1$ with $|\nabla\log r|\leq C_1$ and define
		$L=(2C_1)^{-1}\log(1/\delta)$. On $B_L(z)$ we have
		$r\leq\delta e^{C_1L}=\sqrt\delta$ and $|D^2d|\leq C\delta^{1/4}$.
		If $\ell\leq L$, then the chord direction is defined by $e_c=(y-z)/\ell$.
		By Taylor's formula along the chord, we have
		\[
		0=d(y)-d(z)=\ell\nabla d(z)\cdot e_c+
		\ell^2\int_0^1(1-t)D^2d(z+t\ell e_c)[e_c,e_c]\,dt .
		\]
		Since $|\nabla d(z)|=\sqrt{1-\delta}\geq1/\sqrt2$, it follows that
		\[
		s=\frac{|\nabla d(z)\cdot e_c|}{|\nabla d(z)|}
		\leq\frac{\ell}{2|\nabla d(z)|}\sup_{[z,y]}|D^2d|
		\leq C\ell\delta^{1/4}.
		\]
		Thus $\ell/s\geq C^{-1}\delta^{-1/4}\geq c_1\log(1/\delta)$
		for small $\delta$. If $\ell>L$, use $\ell/s\geq\ell>L$.
	\end{proof}
	
	For a nonconstant solution, let's write $q=q(u)$ in ambient integrals and define
	$J_u=|D^2u|^2-|\nabla|\nabla u||^2$ almost everywhere.
	For every compactly supported Lipschitz $\zeta$, by the geometric identity of
	\cite[proof of Proposition 1, following (4.2)]{TonegawaStable} and the equation for $q(u)$, we have
	\begin{equation}\label{eqn:2-8}
		\begin{aligned}
			Q_u(|\nabla u|\zeta)&=\int|\nabla u|^2|\nabla\zeta|^2-\int J_u\zeta^2,\\
			Q_u(q\zeta)&=\int q^2|\nabla\zeta|^2+\int\beta(d)q^2r\zeta^2 .
		\end{aligned}
	\end{equation}
	For the first identity, each $u_i$ solves
	$(-\Delta+W''(u))u_i=0$. We test this equation with $u_i\zeta^2$
	and sum over $i$. The first identity follows since $\sum_i u_i\nabla u_i
	=|\nabla u|\nabla|\nabla u|$ almost everywhere, including on the
	critical set. For the second identity, we use the chain rule:
	$\Delta(q(u))=q''(u)|\nabla u|^2+q'(u)W'(u)$. Since
	$W'=qq'$ and $W''=(q')^2+qq''$, the terms containing $(q')^2q$ cancel.
	Using $\nabla u=q(u)\nabla d$ and $\beta(d)=q(u)q''(u)$, we obtain
	\[
	(-\Delta+W''(u))q(u)=q''(u)\big(q(u)^2-|\nabla u|^2\big)=\beta(d)q(u)r .
	\]
	Multiplication by $q(u)\zeta^2$ and integration by parts prove the second identity.
	Since $|\nabla|\nabla u||\le|D^2u|$ almost everywhere, we have
	$J_u\ge0$. If $U$ is stable and $\zeta$ is Lipschitz with compact
	support in $U$, then $|\nabla u|\zeta$ is Lipschitz with compact
	support there as well. Mollification inside $U$ approximates it by
	$C_c^\infty(U)$ functions in $H^1$. Since $W''(u)$ is bounded,
	$Q_u$ is continuous in $H^1$ and $Q_u(|\nabla u|\zeta)\ge0$.
	From the first line of \eqref{eqn:2-8} we therefore obtain
	$\int J_u\zeta^2\le\int|\nabla u|^2|\nabla\zeta|^2$
	\cite[Proposition~1]{TonegawaStable}.
	
	Let $u$ be stable off a closed ball $K$, allowing $K=\varnothing$
	for a globally stable solution. Choose $0\le\theta\le1$ equal to
	zero on a neighborhood of $K$ and one off its concentric enlargement
	by two units, with $|D\theta|\le2$. Take $\theta=1$ for $K=\varnothing$.
	Choose a cutoff satisfying $\chi=1$ in $B_R(x)$, supported in $B_{2R}(x)$, with $|D\chi|\le2/R$.
	With $\theta\chi$ as a test function in \eqref{eqn:2-8}, we obtain
	\begin{equation}\label{eqn:11-2}
		\int_{B_R(x)}J_u
		\le \int |\nabla u|^2|D(\theta\chi)|^2
		+\int_{B_R(x)}(1-\theta^2)J_u
		\le C_K+C_{N,W}R^{N-2}\qquad(R\ge1).
	\end{equation}
	Here $|\nabla u|$ and $J_u$ are bounded by unit interior estimates,
	and $C_K=0$ in the globally stable case.
	
	We recall the local rigidity criterion used below. In dimension
	$M=\max(N,3)$, for fixed $0\le b<1$, $L>0$ and $\varepsilon>0$ there are
	$R_*>\max(L,1)$ and $c_*>0$ such that a solution $v$ into $[-1,1]$,
	stable in $B_{R_*}$ and with $|v(0)|\le b$, satisfies
	\begin{equation}\label{eqn:2-10}
		\int_{B_1}J_v<c_*\quad\Longrightarrow\quad
		\inf_{|e|=1}\|v-g(e\cdot X+g^{-1}(v(0)))\|_{C^2(B_L)}<\varepsilon .
	\end{equation}
	This is the full-gradient version of \cite[Lemma 2.2, after (2.8)]{LiuEtAl},
	at scale one. The potential extension in Lemma \ref{lem:1-2} meets their
	assumptions. If $g(t)=g_0(t+\tau)$, then $g^{-1}(a)=g_0^{-1}(a)-\tau$,
	so $g(t+g^{-1}(a))=g_0(t+g_0^{-1}(a))$ for every $a\in(-1,1)$.
	When $M>N$, extend $u$ by $U(x,y)=u(x)$. For a test in
	the larger ball, each horizontal slice is a test in the smaller one and
	\begin{equation}\label{eqn:2-9}
		Q_U(\zeta)=\int Q_u(\zeta(\cdot,y))\,dy+\int |\nabla_y\zeta|^2\ge0.
	\end{equation}
	Also $J_U(x,y)=J_u(x)$ almost everywhere, by its Hessian formula.
	Thus $\int_{B_1^M}J_U\le |B_1^{M-N}|\int_{B_1^N}J_u$ by slicing.
	When $M=N$, take the slicing factor to be one.
	
	For $0<a<k$, choose a finite set $\mathcal E\subset\mathbb S^{N-1}$
	with $\max_{e\in\mathcal E}e\cdot\theta\ge a/k$ for every unit $\theta$
	(a net of mesh $\sqrt{2(1-a/k)}$ suffices).
	If $0\le v\le M$ and $\Delta v\ge k^2v$ in $B_D(x)$, compare $v$
	with $b(y)=M e^{-aD}\sum_{e\in\mathcal E}e^{k e\cdot(y-x)}$.
	Each summand solves $\Delta b_e=k^2b_e$, and $b\ge M$ on the sphere.
	By the maximum principle, we have
	\begin{equation}\label{eq:phase-ball-exp}
		v(x)\le b(x)=|\mathcal E| M e^{-aD}.
	\end{equation}
	
	\begin{lemma}\label{lem:2-5}
		Fix $c\in(-1,1)$, $p=\pm1$ and $0<a<\lambda_p$. If $u$ is stable
		on $B_D(x)\subset\{p(u-c)>0\}$, then
		$1-pu(x)\le C_{N,W,c,a,p}e^{-aD}$.
	\end{lemma}
	\begin{proof}
		For $W_p(s)=W(ps)$, we have $W_p''(1)=W''(p)=\lambda_p^2$ and
		$W_p''(pu)=W''(u)$. Thus replacing $(u,c,W)$ by $(pu,pc,W_p)$
		preserves the stability form and reduces the proof to the positive side.
		Use the smooth nonnegative extension of the potential in Lemma \ref{lem:1-2}.
		First let $v\ge c$
		be globally stable. If $v$ is constant, then it equals $1$, since $c>-1$ and
		$Q_0(\zeta_R)<0$ by \eqref{eqn:1-7}. Suppose $v$ is nonconstant.
		By Section~\ref{sec:2}, the function $g:\R\to(-1,1)$ is an increasing
		bijection with $g(-\infty)=-1$. If $d_0=\sup v<1$, we set
		$b=\max(|c|,|d_0|)<1$. By Tonelli and \eqref{eqn:11-2},
		\[
		\fint_{B_R}\!\left(\int_{B_1(y)} J_v(x)\,dx\right)dy
		\le \frac{|B_1|}{|B_R|}\int_{B_{R+1}}J_v\le C R^{-2}.
		\]
		Let's define $\varepsilon=(1+c)/4$ and choose $L$ with
		$g(g^{-1}(d_0)-L/2)<c-2\varepsilon$.
		For large $R$, we can choose $y$ so that the integral of $J_v$ over
		the unit ball centered at $y$ is less than $c_*$ even after extending
		$v$ to $M$ dimensions as in \eqref{eqn:2-9}. We apply \eqref{eqn:2-10}
		with $y$ as the origin. At $X=-Le/2$, the approximating function
		takes the value $g(g^{-1}(v(y))-L/2)\le g(g^{-1}(d_0)-L/2)$.
		Since $v\ge c$ everywhere, this contradicts the error bound $\varepsilon$.
		
		Thus $\sup v=1$. Suppose $\iota=\inf v<1$, so $-1<c\le\iota<1$.
		We apply the positive-potential case of the ball comparison in
		\cite[proof of Theorem~3.1, pp.~8--9]{RizziSmyrnelis}. To keep its
		boundary values strictly separated, take $-1<d_0<d_1<\iota$ and
		choose a smooth cutoff on $[d_0,d_1]$ to interpolate by a convex
		combination between a positive constant and $W$. The resulting
		smooth nonnegative $\widehat W$ is constant below $d_0$, agrees
		with $W$ on $[d_1,\infty)$ and is positive on $[d_0,\iota]$.
		Minimize $E_{\widehat W}$ on $d_0+H^1_0(B_R)$. Clipping a
		minimizing sequence to $[d_0,1]$ preserves its trace and cannot
		increase either energy term. The clipped sequence is bounded in
		$H^1$, with a weakly convergent subsequence converging almost
		everywhere by compactness in $L^2$. By weak lower semicontinuity
		of the gradient term and dominated convergence for the potential
		term, the limit $w_R$ minimizes the energy on $d_0+H^1_0(B_R)$
		and satisfies $d_0\le w_R\le1$. Using compactly supported smooth
		variations, we obtain $\Delta w_R=\widehat W'(w_R)$ weakly.
		Since the right side is bounded and the ball has smooth boundary,
		the Dirichlet $W^{2,q}$ estimates for $w_R-d_0$ with $q>N$ imply
		continuity up to the boundary. By interior Schauder estimates,
		$w_R$ is a classical solution \cite[Chapters~6 and 9]{GilbargTrudinger}.
		We compare $w_R$ with a function equal to $1$ on $B_{R-1}$ and
		linear in the radius from $1$ to $d_0$ on $B_R\setminus B_{R-1}$.
		If $\max w_R\le\iota$, we obtain
		\[
		  |B_R|\min_{[d_0,\iota]}\widehat W
		  \le E_{\widehat W}(w_R;B_R)\le C R^{N-1}.
		\]
		This fails for large $R$. We fix such an $R$ and set
		$\sigma_R=\max w_R$. By the strong maximum principle,
		$\iota<\sigma_R<1$. For the nonnegative function $h=1-v$ we have
		$\Delta h=b(x)h$, where
		$b(x)=\int_0^1 W''(1+s(v(x)-1))\,ds$, because $W'(1)=0$.
		The bound $|b|\le\|W''\|_{L^\infty([-1,1])}$ is independent of
		the center. If $v(y_j)\to1$, we obtain from Harnack's inequality on $B_{2R}(y_j)$
		that $\sup_{B_R(y_j)}(1-v)\le C_R(1-v(y_j))\to0$, so $v$ exceeds
		the translated $w_R$ throughout the ball for all large $j$.
		Along any path of centers the boundary gap is at least $\iota-d_0>0$.
		At a first interior contact both values exceed $d_1$ in a neighborhood.
		Writing $w$ for the translated minimizer and $h=v-w\ge0$, there
		$\Delta h=h\int_0^1W''(w+sh)\,ds$. Harnack's inequality makes
		the zero set of $h$ open as well as closed in the ball. Equality
		on the whole ball contradicts the boundary gap. We may therefore
		slide a maximum point of $w_R$ to any point. It follows that
		$v\ge\sigma_R>\iota$ everywhere, a contradiction. Thus $v\equiv1$.

		Choose $a<k<\lambda_+$. Since $W'(1)=0$ and
		$-W'(s)/(1-s)\to W''(1)=\lambda_+^2$ as $s\uparrow1$,
		there is an $h>0$ for which $-W'(s)\ge k^2(1-s)$ on $1-h<s\leq1$. There is a $Q$ such that stability and $u>c$ on $B_Q$
		imply $u(0)>1-h$. Otherwise, by \eqref{eq:translate-compactness} we could extract a
		limit $v\geq c$ on $\R^N$ with $v(0)\leq1-h$. For every fixed compact test,
		$Q_v(\zeta)=\lim_j Q_{u_j}(\zeta)\geq0$ as in Lemma \ref{lem:1-1}.
		By the classification just proved, $v\equiv1$, a contradiction.
		For $D>Q$ apply this implication at each point of $B_{D-Q}(x)$.
		There $\Delta(1-u)\ge k^2(1-u)$, so by \eqref{eq:phase-ball-exp}
		we have $1-u(x)\le 2C_{N,a/k}e^{-a(D-Q)}$. Increasing the
		constant covers $D\le Q$.
	\end{proof}
	
	For a solution stable off a closed ball $K_0$, fix $c'\in(-1,1)$ and let
	$d_*=\operatorname{dist}(x,K_0\cup\{u=c'\})$. Take $p=\operatorname{sgn}(u(x)-c')$
	when $u(x)\ne c'$, and either sign at equality.
	For $0<d_*<\infty$ the ball $B_{d_*}(x)$ misses $K_0$ and $\{u=c'\}$.
	It is stable, and $u-c'$ has the sign of $u(x)-c'$ throughout the ball
	by continuity and connectedness. If $d_*=\infty$, every
	finite ball centered at $x$ has this property, so one may let its
	radius tend to infinity. With $a=\min_p\lambda_p/(4\sqrt N)$,
	by Lemma \ref{lem:2-5}, Modica's bound and Taylor's formula, we have
	\begin{equation}\label{eq:ext-clearing-core}
		1-pu(x)\le Ce^{-a d_*},\qquad
		e_u(x)\le 2W(u(x))\le C(1-pu(x))^2\le Ce^{-2a d_*}.
	\end{equation}
	When $d_*=0$, use $1-pu\le2$ and $e_u\le2\|W\|_\infty$.
	
	\begin{lemma}\label{lem:2-6}
		Fix $c\in(-1,1)$ and $0<\delta\leq1$. There are constants
		$M_\delta>1$ and $a_\delta>0$ depending only on $N,W,c,\delta$.
		If $u:B_{M_\delta}(z)\to[-1,1]$ solves $\Delta u=W'(u)$, is
		stable in this ball, and $u(z)=c$ with
		$r(z)=1-|\nabla u(z)|^2/q(c)^2\geq\delta$, then
		$\int_{B_1(z)}J_u\geq a_\delta$.
		For a nonnegative weight $w$ and a unit-separated set $X$ of such points,
		$w(z)\leq A w(x)$ a.e.
		on $B_1(z)$ implies $a_\delta\sum_X w(z)\leq3^N A\int_{\cup B_1(z)}wJ_u$.
	\end{lemma}
	\begin{proof}
		By Section~\ref{sec:2}, a layer through $c$ has gradient of
		length $g'(g^{-1}(c))=q(c)>0$ at $z$, whereas
		\[
		q(c)-|\nabla u(z)|\ge d_*:=q(c)(1-\sqrt{1-\delta})>0 .
		\]
		Apply \eqref{eqn:2-10} with $b=|c|<1$, error $d_*/2$ and $L=1$,
		and define $M_\delta=R_*$. With $M=\max(N,3)$ use \eqref{eqn:2-9}
		if $M>N$. Since $q(c)-|\nabla u(z)|\ge d_*$, the approximation
		in \eqref{eqn:2-10} fails at $z$. Thus the $M$-dimensional integral
		is at least $c_*$. By slicing, we have
		$\int_{B_1(z)}J_u\ge a_\delta:=c_*/\omega_{M-N}$, with $\omega_0=1$.
		For fixed $x$, the disjoint $B_{1/2}(z)$ with $x\in B_1(z)$ lie in
		$B_{3/2}(x)$, so $\sum_z\mathbf1_{B_1(z)}(x)\le3^N$. Since $J_u\ge0$,
		\[
		a_\delta\sum_{z\in X}w(z)\le\sum_{z\in X}\int_{B_1(z)}w(z)J_u
		\le A\int_{\cup_z B_1(z)}wJ_u\sum_{z\in X}\mathbf1_{B_1(z)}
		\le 3^NA\int_{\cup_z B_1(z)} wJ_u .
		\]
	\end{proof}
	
	\subsection{The tangent-ball estimate}\label{subsec:2-4}
	\begin{theorem}\label{thm:2-1}
		Let $N\ge2$, fix $c\in(-1,1)$ and let $u$ be a nonconstant solution of
		\eqref{eqn:1-2}. Suppose $u$ is globally stable or satisfies the following phase clearing bound at level $c$
		for some $C_{\rm cl},\kappa_{\rm cl}>0$ and both $p=\pm1$:
		\[
		1-pu(x)\leq C_{\rm cl}e^{-\kappa_{\rm cl}\operatorname{dist}(x,\{u=c\})}
		\qquad\big(p(u(x)-c)>0\big).
		\]
		If $B_R(x_0)$ lies in $\{u>c\}$ or $\{u<c\}$ and
		$z\in\partial B_R(x_0)\cap\{u=c\}$, then the level is regular at $z$ for
		large $R$. The lower bound on $R$ may also depend on the two phase
		clearing constants if we assume the clearing bound directly. The normal pointing into the ball is $(x_0-z)/R$, and
		\[
		H_{\rm in}(z)+b_{\rm ball}r(z)\leq C R^{-1-\gamma_{\rm ball}}
		\]
		where $b_{\rm ball}$ is defined by \eqref{eqn:2-12} and $\gamma_{\rm ball}>0$ depends only on $N,W,c$. If there are two opposite balls
		of radii at least $R$, then the same bound holds for $|H|+b_{\rm ball}r$.
	\end{theorem}
	Translate and rotate so that $z=0$ and $x_0=Re_N$. Since $u-c$ is
	continuous and nonzero on the connected ball, its sign $\iota$ is constant there.
	Let's define
	\[
	\widetilde u=\iota u,\quad \widetilde c=\iota c,\quad
	\widetilde W(v)=W(\iota v),\quad
	\widetilde g(t)=\iota g(g^{-1}(c)+\iota t),\quad
	\widetilde d=\iota(d-g^{-1}(c)).
	\]
	Since $g^{-1}(c)+\iota\widetilde d=d$, we have
	$\widetilde g(\widetilde d)=\iota g(d)=\widetilde u$ and
	$\widetilde g(0)=\widetilde c$. Moreover,
	$\Delta\widetilde u=\widetilde W'(\widetilde u)$,
	$\widetilde W''(\widetilde u)=W''(u)$, and $|\nabla\widetilde d|=|\nabla d|$.
	Thus the two stability forms agree on each compactly supported test function in these
	coordinates, so stability transfers to $\widetilde u$. For $\widetilde p=\pm1$ take $p=\iota\widetilde p$. The clearing estimate
	has the same constants since
	\[
	1-\widetilde p\widetilde u=1-pu,\quad
	\widetilde p(\widetilde u-\widetilde c)=p(u-c),\quad
	\{\widetilde u=\widetilde c\}=\{u=c\}.
	\]
	Put $s_0=g^{-1}(c)$ and $(Tf)(t)=f(s_0+\iota t)$. Then $T$ is unitary
	on $L^2(\R)$ and $\widetilde g'(t)=G(s_0+\iota t)$. Taking the
	logarithmic derivative, we obtain $\widetilde a(t)=\iota a(s_0+\iota t)$,
	so $\widetilde V(t)=\widetilde a(t)^2-\widetilde a'(t)=V(s_0+\iota t)$.
	Consequently $\widetilde P=TPT^{-1}$, and the kernel of
	$e^{-v\widetilde P}=Te^{-vP}T^{-1}$ satisfies
	\[
	  \widetilde k_v(t,t')=k_v(s_0+\iota t,s_0+\iota t')
	  \le e^{v\|V_-\|_\infty}\Gamma_v(t-t')
	\]
	by \eqref{eqn:normal-heat-majorant} and the evenness of $\Gamma_v$.
	Dropping tildes in these coordinates, we have
	$g(0)=c$, the interior phase is $u>c$, and the positive tail rate
	is $\lambda=\lambda_\iota$. Let's define $s=R-|x-Re_N|$, $Q=\sqrt R$ and
	$v=(x-Re_N)/|x-Re_N|$. On $0\le s\le Q<R$, $R-s>0$ and
	\[
	\nabla s=-v,\qquad D^2s=-(I-v\otimes v)/(R-s),\qquad
	\Delta s=-(N-1)/(R-s).
	\]
	
	\begin{lemma}\label{lem:2-7}
		Use the inward coordinates $u(0)=c$, $B_R(Re_N)\subset\{u>c\}$,
		$g(0)=c$ and $d=g^{-1}(u)$. Suppose $u$ is globally stable or that
		$1-u(x)\le C_{\rm cl}e^{-\kappa_{\rm cl}\operatorname{dist}(x,\{u=c\})}$
		on $\{u>c\}$. For large $R$ the level is regular
		at zero with inward normal $e_N$, and $r(0)\leq C/R$.
		For fixed $c_2>0$ and $0\le s=R-|x-Re_N|\le c_2\log R$,
		\begin{equation}\label{eqn:2-11}
			d(x)\ge s-Cs/R .
		\end{equation}
	\end{lemma}
	\begin{proof}
		Let's write $n=N-1$ and $Q=\sqrt R$, and let $\kappa$ denote the clearing rate
		(in the stable case use $\min_p\lambda_p/(4\sqrt N)$).
		Take $K>2n+1$ and $\epsilon=e^{-\kappa Q/2}$, and define
		\[
		A_R(v)=q(v)^2-\frac{2K}{R}\int_v^1q(\tau)\,d\tau
		\qquad(c\le v<1).
		\]
		As $q(v)\sim\lambda(1-v)$ at $1$, the quotient
		$q(v)^{-2}\int_v^1q$ is bounded on $[c,1)$.
		Hence $(1-C/R)q^2\le A_R\le q^2$ for large $R$.
		Let's define $h$ by
		\[
		h(0)=c+\epsilon,\qquad h'=\sqrt{A_R(h)},\qquad
		h''=\tfrac12 A'_R(h)=W'(h)+(K/R)q(h).
		\]
		The increasing solution exists for all $t\ge0$ since
		$\int_{c+\epsilon}^1 A_R^{-1/2}\ge\int_{c+\epsilon}^1 q^{-1}=\infty$.
		Subtracting a constant, we obtain a smooth barrier
		$b(t)=h(t)-\epsilon$, with $b(0)=c$ and $b<1-\epsilon$.
		
		For $0\le l\le s\le Q$ evaluate $h,b$ at $s-l$. Since $h'\le q(h)$,
		\[
		\Delta[b(s-l)]-W'(b)
		\ge\left(\frac K R-\frac n{R-Q}\right)q(h)
		+W'(h)-W'(h-\epsilon)>0 .
		\]
		Indeed choose $v_0<1$ such that $W''>0$ on a neighborhood of
		$[v_0,1]$. For $h\ge v_0$ the last difference is nonnegative.
		On $[c,v_0]$, $q\ge c_*>0$, and $\|W''\|_\infty\epsilon=o(R^{-1})$.
		If $s(x)=Q$, then
		$B_Q(x)\subset B_R(Re_N)\subset\{u>c\}$ and
		$\operatorname{dist}(x,\{u=c\})\ge Q$.
		For a globally stable $u$ use Lemma \ref{lem:2-5} on $B_Q(x)$.
		Under the alternative assumption use the phase clearing bound at $x$.
		In both cases $1-u(x)\le Ce^{-\kappa Q}<\epsilon$ for large $R$.
		On $s=l>0$ one has $u>c$. Slide $l$ from $Q$ down to zero.
		The outer boundary inequality is uniform, and the inner one is strict for $l>0$. At a first contact with $l>0$, the interior minimum test would imply
		$0\le\Delta(u-b)=W'(b)-\Delta b<0$. The minima depend continuously
		on $l$ by parametrizing $s=l+(Q-l)\tau$, $0\le\tau\le1$.
		Thus $u\ge b(s)$ throughout $0\le s\le Q$.
		
		To estimate the phase, let's define $D_h=g^{-1}(h)$ and $D_b=g^{-1}(b)$.
		Then $0<D_h'\le1$ and $D_h(0)=O(\epsilon)$. Since
		$(\log G(D_h))'=a(D_h)D_h'\ge-\|a\|_\infty$ and
		$G(D_h(0))=q(c+\epsilon)\ge q(c)/2$ for large $R$, by integration we have
		$q(h(t))\ge(q(c)/2)e^{-\|a\|_\infty t}$. For $0\le t\le c_2\log R$,
		it follows from the Lipschitz bound for $q$ that
		\[
		D_b'(t)=\frac{\sqrt{A_R(h)}}{q(h)}\frac{q(h)}{q(h-\epsilon)}
		=1+O(R^{-1})+O(\epsilon e^{\|a\|_\infty t})
		=1+O(R^{-1}).
		\]
		Integrate from $D_b(0)=0$. At the tangent point $u=c$ minimizes
		$u$ on the sphere, so its tangential derivatives vanish.
		By differentiating $u(te_N)\ge b(t)$ at $t=0$, we obtain
		$u_N(0)\ge b'(0)=q(c)D_b'(0)>0$. Thus, by Modica's bound, we have
		$0\le r(0)=1-u_N(0)^2/q(c)^2\le1-D_b'(0)^2\le C/R$.
		Since $u(x)\ge b(s)$, by integrating $D_b'\ge1-C/R$ we obtain
		$d(x)\ge D_b(s)\ge s-Cs/R$.
	\end{proof}
	
	\begin{proof}[Proof of Theorem \ref{thm:2-1}]
		Use the inward coordinates of Lemma \ref{lem:2-7}, $n=N-1$,
		$F=G(d)r$ and $P=-\partial_t^2+V$. By \eqref{eqn:2-6} it suffices to
		bound $F_t(0,0)+(a(0)+2b_{\rm ball})F(0,0)$.
		The same constants work for both choices of $\iota$.
		
		\smallskip\noindent\textit{Step 1. A test function on a finite interval.}
		In the inward coordinates, let's write $\sigma_+=\int_0^\infty G^2$ and define the following constant.
		\begin{equation}\label{eqn:2-12}
			b_{\rm ball}=\frac{q(c)^2}{8\max\{\int_{-1}^c q,\int_c^1 q\}} .
		\end{equation}
		By $v=g(t)$, $\sigma_+$ is one of these two integrals, with $q$
		and $c$ understood in the original orientation.
		By the factorization of $P$, we have $P(Y/G)=-G(Y'/G^2)'$.
		Take $0<\varepsilon<\lambda$ so small that
		$\int_0^\infty e^{\varepsilon s}G(s)^2\,ds\le2\sigma_+$;
		this is possible by \eqref{eqn:2-2}. For $T\ge1$, let's define
		\[
		f_T(t)=\frac1{G(t)}\int_t^T e^{\varepsilon s}G(s)^2\,ds ,
		\qquad 0\le t\le T .
		\]
		Three direct identities supply the boundary estimate:
		\[
		Pf_T=\varepsilon e^{\varepsilon t}G(t),\qquad
		(f_T'+af_T)(0)=-G(0),\qquad
		f_T(T)=0,\quad -f_T'(T)=e^{\varepsilon T}G(T).
		\]
		Indeed, $(Gf_T)'/G^2=-e^{\varepsilon t}$. By the exponential bounds for $G$, we have
		$G(t+s)/G(t)\le C e^{-\lambda s}$ for $s,t\ge0$. Hence
		\[
		0\le f_T(t)\le C_1 e^{\varepsilon t}G(t),\qquad
		0<c\le f_T(0)\le 2\sigma_+/G(0).
		\]
		The lower bound follows by integrating over $[0,1]$. Choose
		$0<\rho\le\min(1,\varepsilon/C_1)$ and $k=\lambda-\varepsilon>0$.
		If $v\ge0$ and $(P-\rho)v\le D$ on $[0,T]$, $D\ge0$, then
		\[
		[f_Tv'-f_T'v]_0^T=\int_0^T\{v(P-\rho)f_T-f_T(P-\rho)v\}
		\ge-D\int_0^T f_T .
		\]
		Now $G(0)/f_T(0)\ge G(0)^2/(2\sigma_+)\ge2b_{\rm ball}$, $\int_0^T f_T\le C$ and
		$-f_T'(T)\le C e^{-kT}$. Substituting the boundary values, we obtain
		\begin{equation}\label{eqn:wronskian}
			v'(0)+(a(0)+2b_{\rm ball})v(0)\le C D+C e^{-kT}v(T).
		\end{equation}
		
		\smallskip\noindent\textit{Step 2. Two estimates for the phase difference.}
		Take $L=\alpha\log R$, $0<\alpha\le1$, $e=e_N$ and $w=d-t$.
		First observe that the phase difference satisfies the following homogeneous equation.
		\[
		r=-(\nabla d+e)\cdot\nabla w,\qquad
		\Delta w+a(d)(\nabla d+e)\cdot\nabla w=0.
		\]
		At either well, the factorization $q(p(1-h))=hB_p(h)$ in
		Section~\ref{sec:2} implies that all one-sided derivatives of $q$ are
		bounded on $[-1,1]$. Repeated use of $\partial_t=q(g)\partial_g$
		therefore bounds every fixed derivative of $a=q'(g)$ and
		$V=a^2-a'$. Since $|\nabla d|\le1$ and Lemma~\ref{lem:2-4}
		bounds $D^2d$ and its derivatives, we obtain uniform bounds for
		the drift and its derivatives of each fixed order by the chain rule. At
		$t_+=5L+1$, $|y|\le5L$, the distance $s$ inside the tangent ball satisfies
		\[
		0\le t_+-s=\frac{|y|^2}{\sqrt{(R-t_+)^2+|y|^2}+R-t_+}
		\le C L^2/R,\qquad d(y,t_+)\ge s-Cs/R .
		\]
		The second bound is \eqref{eqn:2-11} since $0<s\le6\log R$.
		Since $w_t\le0$, throughout $|y|,|t|\le5L$ we have
		$w\ge-K$, $K=C(1+L)^2/R$. Thus $Z=w+2K\ge K$ solves the same
		homogeneous equation, with $Z(0,0)=2K$. By applying Harnack's inequality on
		$O(1+L)$ overlapping unit balls, we obtain $\sup Z\le C K e^{CL}$ on
		$|y|,|t|\le9L/2$. By interior estimates for this equation, we have
		\begin{equation}\label{eqn:local-contact}
			\|w\|_{C^5}+\|r\|_{C^4}+\|F\|_{C^4}
			\le C R^{-1}e^{C_0 L}\qquad (|y|,|t|\le4L).
		\end{equation}
		Indeed, $r=-(\nabla d+e)\cdot\nabla w$ and $F=G(d)r$. The clearing constants enter the bound on $Z(0,0)=2K$ only
		through the factor $C$ in $K=C(1+L)^2/R$ and the lower bound on $R$.
		The drift and its derivatives in the equation for $Z$ are bounded by
		Lemma \ref{lem:2-4} in terms of $N,W,c$. Each unit-ball Harnack factor
		has this same dependence, and the number of balls is at most $C_N(1+L)$.
		Thus $C_0$ can be chosen independently of the clearing constants, including
		the fixed increase needed to absorb $(1+L)^2$. With $V=a^2-\beta$,
		by \eqref{eqn:2-5} the error is quadratic. In fact,
		\begin{equation}\label{eqn:strip-forcing}
			\begin{aligned}
				H_0=\mathcal L F
				&=2G(d)|D^2w|^2-\beta(d)rF+[V(t)-V(d)]F,\\
				\|H_0\|_{C^2(B_{2L})}&\le C R^{-2}e^{C_1 L}.
			\end{aligned}
		\end{equation}
		For the last product use $V(d)-V(t)=w\int_0^1 V'(t+sw)\,ds$.
		The coefficient and its first two derivatives are uniformly bounded since
		$V$ has bounded derivatives and the jets of $d$ of positive order are
		bounded by Lemma \ref{lem:2-4}. Every differentiated product has two
		factors controlled by \eqref{eqn:local-contact}, so we may take
		$C_1=2C_0+1$, also for $H_1$ below. The clearing constants may affect
		the multiplicative constants and the lower bound on $R$, while the later
		choices of $b$, $\alpha$ and $\gamma_{\rm ball}$ use only $N,W,c$.
		
		It remains to bound the growth in $y$ on the inward side $t\ge0$.
		Let's define $A(y)=\int_0^L G^2 Z\,dt$. Since $Z_t=d_t-1\le0$, we have
		$A(0)\le2\sigma K$. Since $Z\ge K$, $A(y)\ge cK$. On the strip,
		\[
		\Delta_y Z+G^{-2}\partial_t(G^2 Z_t)=
		[2(a(t)-a(d))e-a(d)\nabla w]\cdot\nabla w=:H_1,
		\qquad |H_1|\le C R^{-2}e^{C_1L}
		\]
		by \eqref{eqn:local-contact}, increasing $C_1$ if needed.
		For $|y|\leq3L+1$, by Harnack's inequality on a fixed neighborhood of
		$\{y\}\times[0,1]$, we have $Z(y,t)\geq C^{-1}Z(y,0)$ for $0\leq t\leq1$.
		Thus, using $Z_t\leq0$ and the unit-scale interior gradient estimate,
		\[
		A(y)\geq C^{-1}Z(y,0)\int_0^1G^2\,dt,\qquad
		|Z_t(y,L)|\leq C Z(y,L)\leq C Z(y,0)\leq C' A(y).
		\]
		Integrating in $t$, we obtain
		\[
		\Delta_y A=\int_0^L G^2 H_1\,dt+G(0)^2 Z_t(y,0)-G(L)^2 Z_t(y,L)
		\le C R^{-2}e^{C_1L}+Ce^{-2\lambda L}A\le CL^{-2}A,
		\]
		where $C_1\alpha<1/2$ and $A\geq cK$. The coefficient
		$CR^{-2}e^{C_1L}/(cK)+Ce^{-2\lambda L}$ is $o(L^{-2})$.
		For large $R$ it is at most $(8L)^{-2}$. For $(y,v)\in B_{3L}^{n+1}$,
		\[
		\Delta_{y,v}\big(A(y)\cos(v/(8L))\big)
		=\cos(v/(8L))\big(\Delta_y A-(8L)^{-2}A\big)\leq0.
		\]
		The cosine is positive on that ball, and the mean value
		inequality bounds the average by $A(0)$. By integrating
		on the subcylinder $B_{5L/2}^n\times[-L,L]$, we obtain
		\[
		\int_{B_{5L/2}^n} A(y)\,dy\le C L^n A(0)\le C L^n K .
		\]
		For $|y|\le2L+2$, by Harnack's inequality on unit balls and the bound $G^2\ge c$ on $[1,3]$,
		we therefore have $Z(y,-1)\le C\int_{B_1(y,2)} Z\le C L^n K$.
		Since $Z_t\le0$ and $|\nabla Z|\le C Z$ by the unit interior
		estimate and Harnack's inequality, it follows from $r=-(\nabla d+e)\cdot\nabla Z$ that
		\begin{equation}\label{eqn:tangential-growth}
			0\le F(y,t)\le C R^{-1}(1+L)^{n+2}
			\qquad(|y|\le2L,\ 0\le t\le L/2).
		\end{equation}
		
		\smallskip\noindent\textit{Step 3. The horizontal Laplacian on the inward ray.}
		Choose $0\leq\chi_0\leq1$ in $C_c^\infty(B_{3/2}^{n+1})$ equal to one
		on $B_1^{n+1}$ and define $\chi(y,t)=\chi_0((y,t)/L)$. Thus
		$|D^j\chi|\leq C_jL^{-j}$ for $1\leq j\leq4$, and all of its derivatives
		are supported where $L\leq |(y,t)|\leq3L/2$.
		Let's define $E_s=e^{-s\mathcal L}(\chi F)$ and $M=\|V_-\|_\infty$.
		For $D=1$ or $D=\Delta_y$, by commutation with $D$ we have on $B_{L/4}$
		\[
		D(E_S-F)=-\int_0^S e^{-v\mathcal L}
		D\,[\chi H_0-2\nabla\chi\cdot\nabla F-F\Delta\chi]\,dv .
		\]
		The differentiated first term is bounded by $C R^{-2}e^{C_1L}$,
		by \eqref{eqn:strip-forcing}. The commutator terms are bounded by
		$C R^{-1}e^{C_0L}$ by \eqref{eqn:local-contact}. For
		$X=(y,t)\in B_{L/4}^{n+1}$ the commutator is supported at
		$|X-X'|\geq3L/4$. The product kernel is bounded by
		$e^{Mv}\Gamma_v^{(n+1)}(X-X')$, and
		\[
		\int_{|Z|\geq3L/4}\Gamma_v^{(n+1)}(Z)\,dZ
		\leq2^{(n+1)/2}e^{-9L^2/(128v)}
		\int_{\mathbb R^{n+1}}\Gamma_{2v}^{(n+1)}(Z)\,dZ .
		\]
		Integrating over $0<v\leq S$, we obtain
		\[
		|E_S-F|+|\Delta_y(E_S-F)|
		\le C S e^{MS}\big(R^{-2}e^{C_1L}
		+R^{-1}e^{C_0L-cL^2/S}\big)
		\le C R^{-1}e^{-2L}.
		\]
		Here $S=bL$: take $0<b<1/16$ with $C_0+Mb-c/b<-4$, and decrease
		$\alpha$ so $(C_1+Mb+4)\alpha<1$.
		
		For $S\ge1$, let's write $q=|y|^2/(4S)$ and compare the Gaussian with the one
		at twice the horizontal time. We have
		\[
		\frac{[(\Delta_y-\rho)\Gamma_S^{(n)}(y)]^+}{\Gamma_{2S}^{(n)}(y)}
		=2^{n/2}e^{-q/2}\left(\frac{q-n/2}{S}-\rho\right)^+
		\le C_n e^{-\rho S/4}.
		\]
		Indeed the positive part requires $q\ge\rho S$, and $q e^{-q/4}$ is bounded.
		By positivity of $k_S$ and $\Gamma_{2S}=\Gamma_S*\Gamma_S$ this implies
		\[
		(\Delta_y-\rho)E_S(0,t)
		\le C e^{-\rho S/4}(\Gamma_S^{(n)}*_y E_S)(0,t).
		\]
		For $0\le t\le L/8$, on $|y|\le L/8$, by the approximation above and
		\eqref{eqn:tangential-growth} we have $E_S\le CR^{-1}(1+L)^{n+2}$.
		On the complement use $\|E_S\|_\infty\le CR^{-1}e^{C_0L+MS}$
		and $\int_{|y|>L/8}\Gamma_S^{(n)}\le C e^{-c L^2/S}$.
		Decreasing $b$ in $S=bL$ makes this tail $O(R^{-1}e^{-L})$.
		Thus the convolution is $O(R^{-1}(1+L)^{n+2})$. Returning from
		$E_S$ to $F$, the factor $e^{-\rho b L/4}$ absorbs this polynomial.
		For a fixed $c_4>0$ we obtain
		\begin{equation}\label{eqn:axis-deficit}
			(P-\rho)F(0,t)=(\Delta_y-\rho)F(0,t)+H_0(0,t)
			\le C R^{-1}e^{-c_4 L}\qquad(0\le t\le L/8),
		\end{equation}
		where \eqref{eqn:strip-forcing} bounds $H_0$.
		
		\smallskip\noindent\textit{Step 4. Curvature at contact.}
		Let's define $\vartheta=1/8$ and $T=\vartheta L$. By \eqref{eqn:tangential-growth},
		$F(0,T)\le C R^{-1}(1+L)^{n+2}$. By \eqref{eqn:wronskian}
		and \eqref{eqn:axis-deficit}, we have
		\[
		F_t(0,0)+(a(0)+2b_{\rm ball})F(0,0)
		\le C R^{-1}\big[e^{-c_4L}+(1+L)^{n+2}e^{-kL/8}\big].
		\]
		At the contact point the normal is $e_N$ and $l=\sqrt{1-r}=1+O(R^{-1})$.
		There $|F|+|F_t|\le C/R$ by Lemmas \ref{lem:2-4} and \ref{lem:2-7}.
		Thus, by \eqref{eqn:2-6}, we have
		\[
		H_{\rm in}+b_{\rm ball}r
		=\frac{F_t+(a(0)+2b_{\rm ball})F}{2G(0)}+O(R^{-2})
		\le C R^{-1-\gamma_{\rm ball}} .
		\]
		Indeed $L=\alpha\log R$, so any positive
		$\gamma_{\rm ball}<\min(1,\alpha c_4,\alpha k/8)$ works.
		Take the smaller exponent for the two orientations. With opposite
		balls apply the inequality to both $H$ and $-H$.
	\end{proof}
	
	\section{Curvature estimates from integrals along normal lines}\label{sec:3}
	\subsection{A signed integral and the values of $U$ at the two ends}\label{subsec:3-1}
	Let $A=(A_i)$ be a finite array of entire harmonic functions on
	$\R^n$ of at most exponential growth. In coordinates
	$(y,t)\in\R^n\times\R$, let $U\ge0$ solve $\mathcal LU=2G(t)K(y)$ with $U$ of at most
	exponential growth, where $K=\sum_i A_i^2$ and $n\ge1$. Let's define
	\[
	\begin{aligned}
		M_T(U)&=\int_{-T}^{T}(-\beta)G U(0,t)\,dt,&
		C_T(U)&=\sum_{p=\pm1}\lambda_pG(pT)U(0,pT),\\
		H_U(y)&=\frac{U_t(y,0)+a(0)U(y,0)}{2G(0)} .
	\end{aligned}
	\]
	\begin{lemma}\label{lem:3-1}
		For all sufficiently large $T$,
		\[
		M_T(U)\ge cU(0,0),\qquad
		M_T(U)\ge(1-C_W e^{-\lambda_0T})[\sigma K(0)+C_T(U)],
		\qquad \lambda_0=\min_p\lambda_p .
		\]
		The constants and the lower bound on $T$ are independent of $U$ and $A$.
		Moreover, $\Delta_y U\ge0$ and $\Delta_y^2U\ge0$. For $f=U$ and for
		$f=\Delta_y U$, we have
		$\sup_t G(t)f(y,t)+|f_t(y,0)|\le C_W f(y,0)$ for every $y$.
	\end{lemma}
	\begin{proof}
		Let's define $K_j=\Delta_y^jK$. Since each $A_i$ is harmonic,
		\[
		K_j=2^j\sum_{i,i_1,\dots,i_j}
		|\partial_{i_1}\cdots\partial_{i_j}A_i|^2\ge0 .
		\]
		For fixed $j$, the interior derivative estimate for harmonic functions
		on the unit ball reads $|D^jA_i(y)|\le C_{n,j}\sup_{B_1(y)}|A_i|$.
		The exponential growth bound for the finite array therefore
		applies to its derivatives, with adjusted constants. In particular
		$K_j$ and $G K_j$ have at most exponential growth for $j=0,1,2$.
		We need just the two consequences
		\begin{equation}\label{eqn:mass-pos}
			\Delta_yU\ge0,\qquad \Delta_y^2U\ge0 .
		\end{equation}
		Let's define $S_v=e^{v\Delta_y}e^{-vP}$.
		For $f=\Delta_y^jU$, $j=0,1$, by integrating
		$\partial_vS_vf=-2S_v(GK_j)$ we obtain
		\begin{equation}\label{eqn:mass-heat}
			f=S_bf+2\int_0^b S_v(GK_j)\,dv .
		\end{equation}
		To justify the semigroup identity for these possibly nonintegrable
		functions, use a cutoff $\chi_D$ equal to one on $B_D$ and supported
		in $B_{2D}$, with derivatives of orders one and two bounded by
		$C/D$ and $C/D^2$. The ordinary semigroup identity applies to
		$\chi_D f$. By unit-ball elliptic estimates, $|f|+|\nabla f|$
		grows at most exponentially. Thus on each fixed compact set the
		convolution of $[\mathcal L,\chi_D]f$ is
		$O_b(e^{CD-cD^2/b})$ uniformly for $0<v\le b$, by the kernel
		majorant \eqref{eqn:normal-heat-majorant} and its Gaussian tail.
		The commutator vanishes in the limit, and the same majorant permits
		passage to the limit in the two remaining terms.
		For the integral down to $v=0$, integrate by parts in the horizontal
		variables of the Gaussian to get
		$\Delta_y S_v(GK_j)=S_v(GK_{j+1})$. If $|GK_{j+1}(X)|\le C e^{c|X|}$,
		then by the Gaussian majorant we have, for $0<v\le b$,
		\[
		|S_v(GK_{j+1})(X)|\le C e^{b\|V_-\|_\infty+c|X|}
		\int\Gamma_v^{(n+1)}(Z)e^{c|Z|}\,dZ
		\le 2^{n+1} C e^{b\|V_-\|_\infty+c|X|+(n+1)c^2b}.
		\]
		The last inequality uses $|Z|\le\sum_i|Z_i|$ and completion of the
		square in each coordinate. This bound is locally uniform in $X$ and integrable in $v$.
		If $f\ge0$, kernel positivity and
		$\Delta_y\Gamma_b/\Gamma_b=|y|^2/(4b^2)-n/(2b)$ imply
		\[
		\Delta_y f=\Delta_y S_b f+2\int_0^b S_v(GK_{j+1})\,dv
		\ge-\frac n{2b}S_bf\ge-\frac n{2b} f .
		\]
		Let $b\to\infty$ first at $j=0$, then at $j=1$. This proves
		\eqref{eqn:mass-pos} and $Pf=\Delta_y f+2GK_j\ge0$ for both $f$.
		
		For fixed $y$, let's define $M_T=\int_{-T}^T(-\beta)G U(y,t)\,dt$. Let's define $s(t)=\int_{-\infty}^t G^2$, $s_0=s(0)$,
		$J(s)=G(t)^2$ and $Y(s)=G(t)U(y,t)$. Differentiating with respect to $s$, we obtain
		\begin{align}
			J'=2a,\qquad &J''=2\beta/G^2,\label{eqn:mass-J}\\
			Y'=(U_t+aU)/G,\qquad &-Y''=(2GK+\Delta_yU)/G^3.\label{eqn:mass-Y}
		\end{align}
		For $f=U$ or $\Delta_yU$, $Y_f=Gf$ is nonnegative and $-Y_f''=Pf/G^3\ge0$.
		Its tangent at $s_0$ bounds it above, hence it has finite one-sided
		limits at $0,\sigma$. By evaluating the tangent at both ends, we have
		$-Y_f(s_0)/(\sigma-s_0)\le Y_f'(s_0)\le Y_f(s_0)/s_0$ and thus
		\begin{equation}\label{eqn:mass-vert}
			\sup_t G(t)f(y,t)+|f_t(y,0)|\le C f(y,0)
			\qquad (f=U,\ \Delta_y U).
		\end{equation}
		
		We set $l=s(-T)$ and $b=s(T)$ and subtract from $J$ the line
		through $(l,J(l))$ and $(b,J(b))$:
		\[
		D_T(s)=J(s)-\frac{(b-s)J(l)+(s-l)J(b)}{b-l}.
		\]
		By the tail bounds \eqref{eqn:2-2}, we have
		$D_T'(l)=2\lambda_-+O(e^{-\lambda_0 T})$,
		$D_T'(b)=-2\lambda_++O(e^{-\lambda_0 T})$.
		The slope of the subtracted line tends to zero as $T\to\infty$.
		Since $J'=2a$ tends to $2\lambda_-$ at $0$ and to $-2\lambda_+$
		at $\sigma$, we can fix neighborhoods of $0$ and $\sigma$ such that,
		for all large $T$, $D_T'\ge\lambda_-/2$ in the first and
		$D_T'\le-\lambda_+/2$ in the second. Integrating from $l$ and $b$ proves
		$D_T\ge c\min(s-l,b-s)$ there. On the intervening compact interval
		$J$ has positive minimum, while the subtracted line tends uniformly
		to zero, so the same estimate holds there after decreasing $c$.
		Integrating by parts twice and using $D_T(l)=D_T(b)=0$, we obtain
		\begin{equation}\label{eqn:mass-chord}
			2M_T=-\int_l^b J''Y
			=D_T'(l)Y(l)-D_T'(b)Y(b)+\int_l^b D_T(-Y'')\,ds .
		\end{equation}
		The Dirichlet Green function
		$H(s)=(\min(s,s_0)-l)(b-\max(s,s_0))/(b-l)$ satisfies
		$H\le\min(s-l,b-s)\le CD_T$. Integrating its two linear pieces, we obtain
		\[
		Y(s_0)=\tfrac{(b-s_0)Y(l)+(s_0-l)Y(b)}{b-l}
		+\int_l^b H(-Y'')\,ds\le C M_T .
		\]
		For the second bound insert $-Y''\ge2K/J$ in \eqref{eqn:mass-chord}.
		Since $0\le J-D_T\le\max(J(l),J(b))=O(e^{-2\lambda_0T})$,
		\[
		\int_l^b D_T/J\,ds=\int_{-T}^T D_T(s(t))\,dt
		=\sigma+O((1+T)e^{-2\lambda_0T}).
		\]
		This proves
		\begin{equation}\label{eqn:mass-finite}
			M_T\ge(1-Ce^{-\lambda_0T})
			[\lambda_-Y(l)+\lambda_+Y(b)+\sigma K(y)] .
		\end{equation}
		This is the second assertion at $y=0$.
	\end{proof}
	
	\begin{lemma}\label{lem:3-2}
		Assume that $g$ is centered, so that $\int tG^2\,dt=0$, and define
		$A_S=\fint_{B_S}U(y,0)\,dy$. For $S\ge1$, $p=\pm1$, and large $T$,
		\[
		\lambda_p[pH_U(0)]^+\le
		\frac{\lambda_pG(pT)U(0,pT)}{2\sigma}
		+C(e^{-2\lambda_0T}+T/S^2)A_S,\qquad
		|\nabla H_U(0)|\le C A_S/S.
		\]
	\end{lemma}
	\begin{proof}
		By Lemma \ref{lem:3-1}, the pointwise estimates
		\eqref{eqn:mass-pos} and \eqref{eqn:mass-vert} hold. Thus both $U(\cdot,0)$ and $\Delta_y U(\cdot,0)$
		are nonnegative and subharmonic. Take a nonnegative smooth cutoff
		$\chi$ in $B_S$, equal to one on $B_{3S/4}$ and with
		$|\Delta\chi|\le C S^{-2}$. For $x\in B_{S/2}$, by the mean-value
		inequality on $B_{S/4}(x)$ and integration by parts, we have
		\[
		U(x,0)\le C A_S,\qquad
		\Delta_y U(x,0)\le C S^{-n}\!\int\chi\Delta_y U
		= C S^{-n}\!\int U\Delta\chi\le C S^{-2}A_S .
		\]
		Since $2G(0)H_U=U_t+a(0)U$ at $t=0$, \eqref{eqn:mass-vert} applied
		to $U$ and $\Delta_y U$ bounds $|H_U|+S^2|\Delta_yH_U|\le C A_S$
		there. By the rescaled interior gradient estimate for Poisson's equation
		\cite[Chapters 7 and 9]{GilbargTrudinger}, we have $|\nabla H_U(0)|\le C A_S/S$.
		
		Use $s(t)$, $s_0$ and $Y(s(t))=G(t)U(y,t)$ from
		\eqref{eqn:mass-Y}, with $y$ fixed.
		For the signed estimate, let's define
		\begin{equation}\label{eq:centered-source-primitive}
			\Psi(s(t))=2\int_t^\infty vG(v)^2\,dv,\qquad Z(s)=Y(s)-K(y)\Psi(s).
		\end{equation}
		Since $\int_{\R}vG^2=0$, we have $\Psi(0)=\Psi(\sigma)=0$ and
		$\Psi\ge0$ (for $t<0$ use $-2\int_{-\infty}^t vG^2$).
		From the identities $\Psi'=-2t$ and $-\Psi''=2/G(t)^2$, we obtain
		\[
		-Z''=\Delta_yU/G^3\ge0,\qquad Z'(s_0)=2H_U(y),\qquad 0\le Z\le Y .
		\]
		Indeed $Y\ge0$ and $K\Psi\to0$ at both ends, so the one-sided
		lower limits of $Z=Y-K\Psi$ are nonnegative. By the chord inequality for
		the concave function $Z$ on $[\epsilon,\sigma-\epsilon]$, we have
		$Z\ge0$ as $\epsilon\downarrow0$. Since $K\Psi\ge0$, we also have $Z\le Y$.
		
		Let's define $b=s(T)$. By letting $\epsilon\downarrow0$ in
		$Z(\epsilon)\le Z(s_0)+(\epsilon-s_0)Z'(s_0)$, we obtain
		$Z(s_0)\ge s_0Z'(s_0)$. By Taylor's formula with integral remainder, we have
		\[
		\begin{aligned}
			2bH_U(y)
			&\le Z(b)+\int_{s_0}^b(b-s)(-Z''(s))\,ds\\
			&\le G(T)U(y,T)+C\Delta_y U(y,0)
			\int_0^T\frac{\int_t^\infty G(v)^2\,dv}{G(t)^2}\,dt
			\le G(T)U(y,T)+CT\Delta_y U(y,0).
		\end{aligned}
		\]
		Here \eqref{eqn:mass-vert} bounds $G(t)\Delta_yU(y,t)$, and the ratio
		in the integral is bounded by \eqref{eqn:2-2}. Since
		$\sigma-b=\int_T^\infty G(t)^2\,dt\le C e^{-2\lambda_+T}$
		by \eqref{eqn:2-2}, and $|H_U(y)|\le C U(y,0)$ by \eqref{eqn:mass-vert}
		at $t=0$, we have
		$2(\sigma-b)|H_U(y)|\le C e^{-2\lambda_0T}U(y,0)$.
		Reflecting $t\mapsto-t$ replaces $(G,U,H_U)$ by
		$(G(-t),U(y,-t),-H_U)$, so the same argument applies at the other end.
		
		Apply the two bounds at $x=0$ from the start of the proof, and use
		$G(pT)U(0,pT)\ge0$ to take the positive part.
	\end{proof}
	
	\subsection{The normalized phase and curvature}\label{subsec:3-2}
	
	At a regular base point $z$, for any normal depth $P_0>0$, let's define
	\[
	I_{P_0}(z)=\sigma^{-1}\int_{-P_0}^{P_0}\big[(-\beta(d))q(u)F\big](z+t\nu)\,dt,
	\qquad C_{p,P_0}(z)=\sigma^{-1}\lambda_p G(pP_0)F(z+pP_0\nu).
	\]
	
	\begin{theorem}\label{thm:3-1}
		Assume (W1) and (W2), $N\geq2$ and $\int tG^2=0$. Fix $0<\eta<1/4$.
		For each $P_0\geq P_*(N,W,\eta)$ there are $S=S(N,W,P_0,\eta)\geq1$
		and $\delta=\delta(N,W,P_0,S,\eta)\in(0,1)$ with the following properties.
		Let $u$ be a nonconstant solution of \eqref{eqn:1-2} and
		$z\in\Sigma$ with $r(z)<\delta$. Let's denote by $D_s(z)$ the graph disk
		over $B_s\subset T_z\Sigma$ through $z$.
		\begin{enumerate}
			\item With $c_I=c_I(N,W)>0$ and $C_{P_0}=C(N,W,P_0)<\infty$,
			\[
			c_I r(z)\leq I_{P_0}(z)\leq C_{P_0}r(z).
			\]
			\item The quantities $C_{p,P_0}\ge0$ and the curvature satisfy
			\[
			\begin{aligned}
				\sum_p C_{p,P_0}(z)+(1-\eta)|A(z)|^2&\leq(1+\eta) I_{P_0}(z),\\
				\lambda_p[pH(z)]^+&\leq\tfrac12 C_{p,P_0}(z)
				+\eta\fint_{D_S(z)}r\,dS,\qquad p=\pm1 .
			\end{aligned}
			\]
			\item For each fixed $S_1\geq1$, decrease $\delta$ if necessary. Then
			\[
			|\nabla_\Sigma H(z)|\leq\frac C{S_1}\fint_{D_{S_1}(z)}r\,dS ,
			\]
			where $C$ is independent of $S_1$.
		\end{enumerate}
	\end{theorem}
	\begin{proof}
		By Lemma \ref{lem:1-2}, $d=g^{-1}(u)$ is defined on $\R^N$.
		If $r(z)=0$, the phase is affine and all the quantities vanish.
		Otherwise, if $r(z)<1$, then the normal exists and by Lemma \ref{lem:2-4} we have
		\[
		|I_{P_0}(z)|\le \frac{2P_0}{\sigma}\|\beta\|_\infty
		\|q\|_\infty^2 e^{CP_0}r(z).
		\]
		Choose $c_I=cG(0)/(2\sigma)$ with $c$ from Lemma \ref{lem:3-1}.
		Fix a tolerance $0<\eta'<\eta/[2(1+G(0))]$. First take $P_0$
		large in Lemmas \ref{lem:3-1} and \ref{lem:3-2}, then $S$ large, so
		the mass coefficient is at least $(1+\eta')^{-1}$ and the signed
		curvature error coefficient is at most $\eta'$. Fix $S_1$ for part (3).
		
		If the asserted estimates fail for arbitrarily small $r(z)>0$, translate
		and rotate a sequence of failing points to $0$, with upward normal
		$e=e_N$ and $\delta_j=r_j(0)\to0$. Let's write $x=(y,t)$ and define $B_j=D^2d_j/\sqrt{\delta_j}$.
		
		Let's define $v_j=(d_j-t)/\sqrt{\delta_j}$, $J_j=r_j/\delta_j$,
		and $U_j=G(d_j)J_j$. Integrating the estimate of Lemma \ref{lem:2-4} along
		$[0,x]$, we obtain
		\[
		e^{-C|x|}\le J_j(x)\le e^{C|x|},\quad
		|D^kJ_j(x)|\le C_k e^{C|x|},\quad
		|D^{k+2}v_j(x)|\le C_k e^{C|x|}\quad(k\ge0).
		\]
		Since $v_j(0)=0$ and
		$\nabla v_j(0)=-\sqrt{\delta_j}\,e/(1+\sqrt{1-\delta_j})$,
		the same local bounds hold in orders zero and one. Thus on a subsequence
		$v_j\to v$ and $U_j\to U$ in $C^\infty_{\rm loc}$, with
		$d_j=t+\sqrt{\delta_j}v_j\to t$. Two scalar identities identify
		the limiting shape:
		\[
		\Delta v_j=\sqrt{\delta_j}\,a(d_j)J_j,\qquad
		\partial_t v_j=-\tfrac12\sqrt{\delta_j}\big(J_j+|\nabla v_j|^2\big).
		\]
		The second follows by expanding $r_j=1-|e+\sqrt{\delta_j}\nabla v_j|^2$.
		Their right sides tend to zero locally smoothly. Hence $v=v(y)$,
		$\Delta_y v=0$, and
		\[
		B_j=\frac{D^2d_j}{\sqrt{\delta_j}}=D^2v_j\longrightarrow
		B=\begin{pmatrix}D_y^2v&0\\0&0\end{pmatrix},\qquad
		v(0)=0,\quad \nabla_y v(0)=0.
		\]
		In particular $B$ is harmonic, trace free and of at most exponential
		growth. Dividing the defect equation \eqref{eqn:2-5} by $\delta_j$, we obtain
		$(-\Delta+V(d_j))U_j=2G(d_j)|B_j|^2-\beta(d_j)r_jU_j$.
		Consequently $\mathcal L U=2G|B|^2$, $U(0,0)=G(0)$, and
		\[
		0\le U(x)=\lim_j G(d_j(x))J_j(x)\le \|G\|_\infty e^{C|x|}.
		\]
		
		On any fixed cylinder $B_S\times[-1,1]$, $d_j\to t$ smoothly.
		Thus, for large $j$, we have $\partial_t d_j>1/2$ and
		$d_j(y,-1)<0<d_j(y,1)$ for $y\in B_S$.
		The implicit functions $X_j(y)=(y,h_j(y))$ with $d_j(X_j)=0$
		satisfy $h_j\to0$ smoothly on the fixed disk (use a larger cylinder
		for the boundary). Let's define $T_i=\partial_i X_j$, $l_j=|\nabla d_j|$,
		$g^{ik}_j=(T_i\cdot T_k)^{-1}$ in matrix notation, and evaluate on $X_j$.
		The three limits follow by substitution:
		\[
		\begin{aligned}
			(A_j)^i{}_k/\sqrt{\delta_j}
			&=g_j^{ih}B_j[T_h,T_k]/l_j\longrightarrow B_{ik}(y),\\
			H_j/\delta_j
			&=\frac{\partial_{\nu_j}U_j+a(0)l_j U_j}{2G(0)l_j^2}
			\longrightarrow H_U(y),\qquad
			r_j/\delta_j=U_j/G(0)\longrightarrow U(y,0)/G(0).
		\end{aligned}
		\]
		The repeated tangent index $h$ is summed. Since $T_i\to e_i$,
		$l_j\to1$ and $\nu_j\to e$ locally smoothly, the same substitutions
		prove convergence after tangential differentiation.
		
		Use the linear quantities of Section \ref{subsec:3-1} with the
		harmonic array consisting of the entries of $B$, so $K(y)=|B(y)|^2$.
		At $0$, let's define $m=M_{P_0}(U)/\sigma$, $c_p=\lambda_p G(pP_0)U(0,pP_0)/\sigma$,
		$K=|B(0)|^2$ and $R_s=\fint_{B_s}U(y,0)/G(0)\,dy$. Since
		$d_j\to t$, the normal integral divided by $\delta_j$ tends to $m$
		and $C_{p,P_0}/\delta_j\to c_p$. The graph area elements tend to $dy$.
		Thus the limiting inequalities of the two linear lemmas are
		\[
		m\ge2c_I,\quad \sum_p c_p+K\le(1+\eta')m,\quad
		\lambda_p[pH_U]^+\le c_p/2+\eta'G(0)R_S,\quad
		|\nabla H_U|\le C_1 G(0) R_{S_1}/S_1 .
		\]
		Since $U(0,0)=G(0)>0$, $R_S,R_{S_1}>0$. Taking $C=2C_1G(0)$
		in part (3), all four target inequalities are strict at the limit.
		They hold for all sufficiently large $j$, a contradiction.
		For parts (1)--(2) only the disk $D_S$ is needed.
	\end{proof}
	
	\section{Weighted chord lengths and the geometry of the level set}\label{sec:4}
	\subsection{Weighted chord lengths and the fourth moment}\label{subsec:4-1}
	Let $u$ be a finite Morse index solution, stable outside
	$\overline B_{A_0}(0)$ by Lemma \ref{lem:1-1}. The local arguments
	in this section apply for $m=N-1\ge3$. For $s>0$, let's define
	\begin{equation}\label{eqn:4-1}
		K(s)=1+\sup_{y\in\R^{m+1}} M_s^u(y).
	\end{equation}
	By Modica's estimate, $e_u\leq 2\|W\|_\infty$. Covering a ball
	of radius $as$ by at most $C_m a^{m+1}$ balls of radius $s$, we obtain
	\[
	K(s)\leq1+2\omega_{m+1}\|W\|_\infty s,\qquad
	K(as)-1\leq C_m a\,(K(s)-1)\quad(a\geq1).
	\]
	By the density formula, $K(s_1)\leq K(s_2)$ for $s_1\leq s_2$.
	We assume $M_s^u(0)\to\infty$. The bounded-density alternative is treated by \eqref{eqn:1-8}. The constant wells have zero
	energy. Here a planar layer means $u(x)=g(e\cdot x-b)$ with $|e|=1$,
	for which $e_u(x)=G(e\cdot x-b)^2$. By slicing, we have
	$M_s^u(y)\le\omega_m\int_\R G^2=\sigma\omega_m$.
	The middle constant fails exterior stability by \eqref{eqn:1-7}.
	If $u(x)=v(e\cdot x)$ is nonconstant, take $|e|=1$ and choose a unit $b\perp e$.
	Since $u(\cdot+jb)=u$, the solution is globally stable by Lemma \ref{lem:1-1}.
	Here $D^2u=v''e\otimes e$ and $|\nabla u|=|v'|$, so $J_u=0$ a.e.
	The zeros of $v'$ are isolated by uniqueness for $v''=W'(v)$.
	By Lemma \ref{lem:1-2}, $|u(0)|<1$. Apply \eqref{eqn:2-10} with $L=i$ and error $1/i$,
	lifting by \eqref{eqn:2-9} if $N<3$. A subsequence of the unit directions
	converges to $a$, and $u(x)=g(a\cdot x+g^{-1}(u(0)))$.
	Since $g'>0$, all added components of $a$ vanish.
	Thus under $M_s^u(0)\to\infty$ the solution is nonplanar,
	and $r=1-|\nabla d|^2>0$ by Lemma \ref{lem:2-4}.
	Let's define $c=g(0)$ and $\Sigma=\{u=c\}$.
	
	For any fixed $c'\in(-1,1)$, let's define $S'=\{u=c'\}$. If $S'$ were
	empty, then by \eqref{eq:ext-clearing-core} we would have
	$e_u(x)\le C e^{-2a\operatorname{dist}(x,K_0)}\in L^1$,
	contradicting $M_s^u(0)\to\infty$. Choose $z_*\in S'$ and
	$K_0=\overline B_{b_0}(0)$ as in that estimate. Then
	\[
	\operatorname{dist}(x,S')\le\operatorname{dist}(x,K_0)+b_0+|z_*|,
	\qquad 1-pu(x)\le C_u e^{-a\operatorname{dist}(x,S')}
	\quad(p(u(x)-c')>0).
	\]
	The distance comparison and pure-level clearing apply whenever
	$S'\ne\varnothing$ and \eqref{eq:ext-clearing-core} holds, in every
	$N\ge2$. We use this bound at $c'=0,c$ in the tangent-ball and graph estimates.
	For the trace estimate, \eqref{eq:ext-clearing-core} itself keeps
	the prefactor independent of the exceptional ball.
	
	\paragraph{The weight on chord angles.}\label{par:4-1}
	Fix $\eta>0$ small. Take a smooth nonincreasing cutoff $\chi=1$ on $(-\infty,0]$,
	$\chi=0$ on $[1,\infty)$, define $a_0=1-\delta_1,\ s_0=1-\delta_1e^{-L_\Gamma}$, and prescribe
	\[
	\Gamma(s)=s^{-1}\ (0<s\leq a_0),\qquad
	\Gamma'(s)=-s^{-2}\chi\!\left(L_\Gamma^{-1}\log\frac{\delta_1}{1-s}\right)\ (a_0<s<1),
	\qquad G_1=\Gamma(1).
	\]
	All positive-order derivatives of $\chi$ vanish at $0$ and $1$.
	Thus $\Gamma'$ agrees to all orders with $-s^{-2}$ at $a_0$ and
	with $0$ at $s_0$. Hence $\Gamma$ is smooth at both joins.
	Since $-s^{-2}\leq\Gamma'\leq0$ for $s\geq a_0$,
	by integrating from $a_0$ we obtain $1/s\leq\Gamma(s)\leq1/a_0$ there.
	For $s\geq s_0$ the function is constant, with value $G_1$. Writing
	$v=L_\Gamma^{-1}\log(\delta_1/(1-s))$, we have on $(a_0,1)$
	\[
	0\leq (1-s)\Gamma''(s)
	=2(1-s)s^{-3}\chi(v)-s^{-2}\chi'(v)/L_\Gamma
	\leq 2\delta_1/a_0^3+\|\chi'\|_\infty/(L_\Gamma a_0^2) .
	\]
	Multiplying by $1+s\leq2$, we obtain
	\[
	\eta_\Gamma:=\sup_{a_0<s<1}(1-s^2)\Gamma''(s)
	\leq 4\delta_1/a_0^3+2\|\chi'\|_\infty/(L_\Gamma a_0^2).
	\]
	Thus $1/s\leq\Gamma(s)\leq1/(a_0s)$ on $(0,1]$. We choose $\delta_1$
	small, then $L_\Gamma$ large.
	
	Let $z\in\Sigma$ be regular and define $\nu(z)=\nabla u(z)/|\nabla u(z)|$.
	For $p=\pm1$, the unit normal $N=p\nu(z)$ points into the phase
	$\{p(u-c)>0\}$. For $y\in\Sigma\setminus\{z\}$, let's define
	$\ell=|y-z|$, $e=(y-z)/\ell$, $s=N\cdot e$.
	Let's define the one-sided chord infima and their minimum by
	\[
	D_p(z)=\inf_{\substack{y\in\Sigma\setminus\{z\}\\s>0}}\ell\Gamma(s),
	\qquad \rho(z)=\min\{D_+(z),D_-(z)\}.
	\]
	The weight has a geometric interpretation. If $s>0$, the sphere
	through $y$ tangent to $\Sigma$ at $z$ with center $z+bN$ has
	$|y-z-bN|^2=b^2$, hence diameter $2b=\ell/s$.
	For $0<s\le a_0$ this diameter is the weighted length. For $s\ge s_0$
	the weighted length is $G_1\ell$.
	We use $\inf\varnothing=+\infty$ and $e^{-\infty}=0$. Let's define
	$E_p=e^{-\lambda_pD_p/G_1}$ and $E_*=\max_p E_p$.
	In formulas involving surface moments we abbreviate $E_*$ to $E$.
	$E(B)$ always denotes energy. Fix $0<\delta\le1/2$ and define $\Sigma_g=\Sigma\cap\{r<\delta\}$,
	$a=|A|$, $H=\operatorname{tr}A$, $X=\Sigma\setminus\Sigma_g$. Let
	$\mathcal X$ be a maximal unit-separated net of $X$. For a ball center $x_0\in\R^{m+1}$ and $R\geq1$, let's define
	\[
	d_R(z)=\sqrt{R^2+|z-x_0|^2},\qquad
	\chi(z)=e^{-d_R(z)/R},\qquad w(z)=\chi(z)^2.
	\]
	In ambient coordinates $|\nabla d_R|\leq1$ and
	$D^2d_R=(I-\nabla d_R\otimes\nabla d_R)/d_R$. Consequently
	\[
	|\nabla\chi|\leq\chi/R,\qquad
	|\nabla w|\leq2w/R,\qquad \|D^2w\|_{\rm op}\leq6w/R^2,
	\qquad w(z)/w(y)\leq e^{2|z-y|/R}.
	\]
	On $B_{bR}(x_0)$ one has $w\geq e^{-2\sqrt{1+b^2}}$ for each fixed $b$.
	For each $b<\infty$, the set $\{D_p<b\}$ is open on the regular level.
	Indeed, at any of its points choose $y\ne z$ with $s>0$ and
	$|y-z|\Gamma(s)<b$. With $y$ fixed, both strict inequalities persist
	as $z$ varies on the regular level, since $\nu$ is continuous there.
	Thus $D_p$ and $E$ are Borel measurable, including at points where a
	one-sided infimum is infinite. Unless stated otherwise, integrals below
	use the induced area on $\Sigma_g$. Let's define
	\[
	\begin{gathered}
		A_R=\int wa^4,\qquad Z_R=\int w(r^2+E^2),\qquad J_R=\int wrE,\\
		N_R=\sum_{\xi\in\mathcal X}w(\xi),\qquad V_R=K(R)R^{m-4},
		\qquad \mathcal A_R=\int w .
	\end{gathered}
	\]
	The following local area estimate holds in every ambient dimension
	$N\ge2$ for every nonconstant solution of \eqref{eqn:1-2}, including
	solutions with bounded energy density. Fix $0<\delta\le1/2$, $c=g(0)$
	and $\Sigma_g=\{u=c,\ r<\delta\}$. Suppose
	$|\nabla u|\ge b_*>0$ on $\Sigma_g$. Indeed, since $u=c$, we have
	$|\nabla u|=q(c)|\nabla d|=q(c)\sqrt{1-r}\ge q(c)/\sqrt2$
	there, so we may take $b_*=q(c)/\sqrt2$. For $0\le\eta\in C_c^1(\R^{m+1})$,
	\begin{equation}\label{eq:phase-band-area}
		b_*\int_{\Sigma_g}\eta\,dS
		\le C_{c,W}\int (\eta+|\nabla\eta|)e_u\,dx .
	\end{equation}
	Indeed, take $0\le\psi\in C_c^1((-1,1))$ equal to one near $c$.
	Let $0\le H_\varepsilon\le1$ increase smoothly from zero to one on
	$[0,\varepsilon]$. Test $\Delta u=W'(u)$ with
	$\eta\psi(u)H_\varepsilon(u-c)$. Writing $H_\varepsilon,H'_\varepsilon$
	at $u-c$, we obtain
	\[
	\int \eta\psi H'_\varepsilon |\nabla u|^2
	=-\int H_\varepsilon
	[\psi\nabla\eta\cdot\nabla u+\eta\psi W'(u)+\eta\psi'|\nabla u|^2]
	\le C_{c,W}\int (\eta+|\nabla\eta|)e_u .
	\]
	Here $W$ is bounded below by a positive constant on $\operatorname{supp}\psi$
	and $|\nabla u|\le\|q\|_\infty$. In any regular level chart, using
	$s=u-c$ as transverse coordinate, we have $dx=|\nabla u|^{-1}dS_s\,ds$.
	Thus the left integral on a compactly supported chart cutoff tends to
	$\int_{\{u=c\}}\eta |\nabla u|\,dS$ with that cutoff.
	By a partition of unity and exhaustion of the regular level, we obtain
	\eqref{eq:phase-band-area}, since the omitted integrand is nonnegative.
	
	Fix $0<b<1/3$ so small that $\|q'\|_\infty\|q\|_\infty b<q(c)/2$.
	Then $q(u)\ge q(c)/2$ on $B_b(z)$ whenever $u(z)=c$, so
	$E_u(B_b(z))\ge |B_b|q(c)^2/8$. Taking $\eta=1$ on $B_s(y)$,
	supported in $B_{s+b}(y)$ with $|\nabla\eta|\le 2/b$, we obtain
	$|\Sigma_g\cap B_s(y)|\le C E_u(B_{s+b}(y))$. In particular each
	unit ball or unit cube meets $\Sigma_g$ in uniformly bounded area since $e_u\le2\|W\|_\infty$.
	Summing this estimate on the shells $nR\le |z-x_0|<(n+1)R$, we obtain
	\[
	\int_{\Sigma_g}w\le C\sum_{n\ge0} e^{-2n} E_u(B_{(n+2)R}(x_0))
	\le C K(R)R^m\sum_{n\ge0}e^{-2n}(n+2)^{m+1}.
	\]
	
	\begin{proposition}\label{prop:4-1}
		Let $m=N-1\ge4$. For a finite Morse index solution as above with
		$M_s^u(0)\to\infty$, choose $\delta>0$ sufficiently small for this
		solution. For every center $x_0\in\R^{m+1}$ and all sufficiently large $R$,
		\begin{equation}\label{eqn:4-3}
			A_R+Z_R+N_R+\int w(|\nabla_\Sigma A|^2+H^2)
			\leq C_u K(R)R^{m-4}.
		\end{equation}
		Both $C_u$ and the lower bound on $R$ are independent of $x_0$.
	\end{proposition}
	
	The proof uses three estimates. Lemma \ref{lem:5-7} bounds
	$Z_R$ by $A_R+J_R+N_R$. Lemma \ref{lem:6-6} bounds
	$A_R$ by a small multiple of $Z_R$ and the terms $N_R+V_R$.
	Lemma \ref{lem:6-9} controls $N_R$ and the integral
	needed for $J_R$.
	
	\subsection{A scale with one sheet}\label{subsec:4-2}
	The chord and tangent-ball calculations up to Lemma \ref{lem:4-1}
	hold in every $N\ge2$ for a nonconstant solution with clearing
	at its centered level. Fix a regular point $z\in\Sigma$. By Lemma \ref{lem:1-2} we have
	$-1<u<1$, so $u=g(d)$ and $0\le r\le1$ by Section~\ref{sec:2}.
	Choose $r_0>0$ so that $\Sigma\cap B_{r_0}(z)$ lies on a $C^2$ graph
	over $T_z\Sigma$. By Taylor's formula, we have
	$|p\nu(z)\cdot(y-z)|\le C_z|y-z|^2$ there, with $C_z\ge1$.
	Thus for $s>0$ and $\ell=|y-z|$,
	\[
	\ell\Gamma(s)\ge\ell/s\ge C_z^{-1}\quad(0<\ell<r_0),\qquad
	\ell\Gamma(s)\ge r_0\quad(\ell\ge r_0).
	\]
	In particular $D_p(z)>0$. We use $b_{\rm ball},\gamma_{\rm ball}$
	from Theorem \ref{thm:2-1} at $c=g(0)$.
	For $\mathbf n=p\nu(z)$, by the definition of $D_p$ and the bound $s\Gamma(s)\le C_\Gamma:=\sup s\Gamma(s)$, we have for every $y\in\Sigma$
	\begin{equation}\label{eq:reach-tangent}
		(\mathbf n\cdot(y-z))^+\le\frac{C_\Gamma}{D_p}|y-z|^2,\qquad
		|y-z-b\mathbf n|^2-b^2\ge\tfrac12|y-z|^2
		\quad(0<b\le D_p/(4C_\Gamma)).
	\end{equation}
	Indeed for a chord with $s=\mathbf n\cdot(y-z)/|y-z|>0$ multiply
	$D_p\le |y-z|\Gamma(s)$ by $s$; if $D_p=\infty$ no such chord exists.
	The second inequality is the expansion of the square.
	Thus $B_b(z+b\mathbf n)$ misses the level and is on side $p$, as one sees
	at $z+t\mathbf n$ for small $t>0$.
	
	If $D_p=\infty$, this holds for every $b$. In tangent-plane
	coordinates the level graph through $z$ lies below
	$b-\sqrt{b^2-|y'|^2}$. Its height $j$ thus satisfies
	$D^2j(0)\le I/b$. With the upward normal $\mathbf n=p\nu(z)$, we therefore have
	$pH(z)=-\operatorname{tr}D^2j(0)\ge-m/b$, and by
	Theorem \ref{thm:2-1} we obtain
	$b_{\rm ball}r(z)\le m/b+Cb^{-1-\gamma_{\rm ball}}\to0$.
	By \eqref{eqn:2-12} the coefficient $b_{\rm ball}$ is positive.
	Hence $r(z)=0$, and by Lemma \ref{lem:2-4} we have
	$u(x)=g(e\cdot x-b')$ for a unit vector $e$. For such a layer every
	chord of $\Sigma$ is tangent, so $D_+(z)=D_-(z)=+\infty$. For every
	nonlayer solution both infima are finite; this applies under the
	unbounded-density hypothesis of Section \ref{subsec:4-1}. For small positive
	$r(z)$, by the same lemma we have
	$\ell\Gamma(s)\ge\ell/s\ge c_1\log(1/r(z))$ at admissible chords, hence
	$\rho(z)\ge c_1\log(1/r(z))$. In particular $\inf_{\Sigma_g}\rho$ exceeds any prescribed constant
	if $\delta$ is sufficiently small.
	
	For a nonlayer solution, let's define $b=\rho/(4C_\Gamma)$. By \eqref{eq:reach-tangent} there are two opposite
	phase balls. Applying Theorem \ref{thm:2-1}, we obtain
	$|H(z)|+b_{\rm ball}r(z)\le Cb^{-1-\gamma_{\rm ball}}$.
	
	\begin{lemma}\label{lem:4-1}
		Assume the finite-index solution in Section \ref{subsec:4-1} has
		$M_s^u(0)\to\infty$. Let's define $\varepsilon_* =\min(\gamma_{\rm ball},1/2)/16$ and
		$h=\rho^{1-\varepsilon_*}$. At each regular point $z$ with $\rho(z)$ sufficiently
		large, $u$ is stable on $B_h(z)$. For each fixed $c_*>0$,
		$\limsup_{\rho\to\infty} M_{c_*h}^u(z)\le\sigma\omega_m$.
	\end{lemma}
	\begin{proof}
		Use coordinates $z=0$, $\nu(z)=e_N$. Let's define $e=e_u$, $q=q(u)$,
		$\delta_M=e-|\nabla u|^2=W-|\nabla u|^2/2\ge0$, and
		$S=eI-\nabla u\otimes\nabla u$. Since $2e=q^2+|\nabla u|^2$,
		by matrix multiplication we have
		\[
		q^2 S-S^2=e\delta_M I\ge0,\qquad
		S_{NN}=\delta_M+|\nabla_{x'}u|^2 .
		\]
		Since $\sum_i\partial_iS_{ij}=(W'(u)-\Delta u)\partial_j u=0$,
		for $s\ge8$ take $\zeta=1$ on $B_s$, supported in $B_{2s}$, with
		$|\nabla\zeta|\le C/s$. Testing $\operatorname{div}S=0$ against
		$x_N\zeta^2 e_N$ and using $|Se_N|^2\le q^2S_{NN}$, we obtain
		\[
		\int\zeta^2 S_{NN}
		=-2\int x_N\zeta\nabla\zeta\cdot Se_N
		\le2\Big(\int\zeta^2S_{NN}\int x_N^2 q^2|\nabla\zeta|^2\Big)^{1/2}.
		\]
		On $B_s\setminus B_{s/8}$, the radial derivative is
		$|x|^{-1}(x'\cdot\nabla_{x'}u+x_N\partial_Nu)$.
		Since $|x|\ge s/8$ and $|\partial_Nu|\le q$, its magnitude is at most
		$|\nabla_{x'}u|+8q|x_N|/s$. Squaring, we obtain
		$|\partial_{\rm rad}u|^2\le2|\nabla_{x'}u|^2+128q^2 x_N^2/s^2$.
		By integrating the density derivative in Section \ref{subsec:1-5}
		and applying the coarea formula, we obtain, with $M_t=M_t^u(0)$,
		\[
		M_s-M_{s/8}\le C s^{-m}\left(\int_{B_s}\delta_M+
		\int_{B_s\setminus B_{s/8}}|\partial_{\rm rad}u|^2\right)
		\le Cs^{-m}\int_{B_{2s}}(x_N/s)^2q^2 .
		\]
		
		By \eqref{eq:reach-tangent}, $\Sigma\cap B_{3s}\subset\{|x_N|\leq a\}$
		with $a=9C_\Gamma s^2/\rho$. For $x\in B_{2s}$, let's write $v=(|x_N|-a)_+\leq 2s$.
		Points of $\Sigma\setminus B_{3s}$ are at distance at least $s$ from $x$.
		By the clearing bound at $c$ from Section \ref{subsec:4-1}
		and the estimate $q(u)\leq C(1-pu)$ on $p(u-c)\geq0$, we have uniformly in $z,s$
		\[
		\operatorname{dist}(x,\Sigma)\ge\min(s,v)\ge v/2,\qquad
		q(u(x))^2\le Ce^{-cv}.
		\]
		Use $|x_N|^2\le2a^2+2v^2$ and $q^2\le2e_u$. In horizontal slices
		of $B_{2s}$ the area is at most $\omega_m(2s)^m$, whence
		\[
		s^{-m}\int_{B_{2s}}(x_N/s)^2q^2
		\le C(s/\rho)^2 M_{8s}
		+Cs^{-2}\int_0^\infty v^2e^{-cv}\,dv .
		\]
		We set $b=\sqrt{\log\rho}$. By the estimate for the two tangent balls,
		$r(0)\le C_u\rho^{-1-\gamma_{\rm ball}}$. Taking $e=e_N$ in
		\eqref{eqn:4-4}, we obtain
		$E:=\|\nabla d-e_N\|_{L^\infty(B_{8b})}\le C_u e^{Cb}\rho^{-1/2}$.
		Since $d(0)=0$, integration along the segment from $0$ to $x$ shows that
		$|d(x)-x_N|\le8bE$, so
		\[
		\begin{aligned}
			|u-g(x_N)|&\le8b\|G\|_\infty E,\\
			|\nabla u-G(x_N)e_N|
			&\le |G(d)|\,|\nabla d-e_N|+|G(d)-G(x_N)|\\
			&\le(\|G\|_\infty+8b\|G'\|_\infty)E .
		\end{aligned}
		\]
		Here $G'=W'(g)$ is bounded. Hence
		\[
		\|u-g(x_N)\|_{C^1(B_{8b})}\le C_u(1+b)e^{C b}\rho^{-1/2},
		\qquad M_{8b}\le\sigma\omega_m+o(1).
		\]
		The energy density is Lipschitz on the bounded range of $(u,\nabla u)$ and the
		normalized volume is $O(b)$. The comparison layer contributes at most
		$\omega_m\int_\R G^2=\sigma\omega_m$ by slicing.
		For $s\ge8b$, sum the preceding increment estimate on the radii
		$s_j=s8^{-j}$ down to the first $s_j<8b$. By monotonicity,
		$M_{8s_j}\le M_{8s}$, and the sums of $s_j^2$ and $s_j^{-2}$ are
		bounded by $2s^2$ and $2b^{-2}$, respectively. Thus
		\begin{equation}\label{eqn:4-5}
			M_s\le D_\rho+C_u(s/\rho)^2M_{8s},\qquad
			D_\rho=M_{8b}+C_u b^{-2}\le\sigma\omega_m+o(1).
		\end{equation}
		Choose an integer $n>1/(2\varepsilon_*)$ and define $s=c_*h$.
		For fixed $c_*>0$ we have
		$s/(8b)=c_*\rho^{1-\varepsilon_*}/(8\sqrt{\log\rho})\to\infty$,
		so every radius $8^j s$, $0\le j<n$, is at least $8b$ for large $\rho$.
		At $s,8s,\ldots,8^{n-1}s$ the coefficient in \eqref{eqn:4-5}
		is at most $q=C_u(8^n c_*)^2\rho^{-2\varepsilon_*}=o(1)$.
		Iterating $n$ times and using $M_{8^n s}\le C8^n s$, we obtain
		\[
		M_{c_*h}\le D_\rho\sum_{i=0}^{n-1}q^i+q^n M_{8^ns}
		\le D_\rho/(1-q)+O(\rho^{1-2n\varepsilon_*}).
		\]
		Return to the original coordinates for the stability assertion.
		If $B_h(z)\cap\overline B_{A_0}(0)\ne\varnothing$ along a sequence
		with $\rho\to\infty$, then $|z|\le A_0+h$, and for $h>A_0$,
		\[
		B_h(0)\subset B_{2h+A_0}(z)\subset B_{3h}(z),\qquad
		M_h^u(0)\le3^mM_{3h}^u(z)\le3^m(\sigma\omega_m+o(1)).
		\]
		This contradicts $M_h^u(0)\to\infty$ in Section \ref{subsec:4-1}.
	\end{proof}
	
	\begin{lemma}\label{lem:4-2}
		Assume the finite-index and unbounded-density hypotheses of
		Lemma \ref{lem:4-1}. Let $h$ be the radius from that lemma and rotate $\nu(z)$ to $e_N$.
		For sufficiently large $\rho(z)$, the following assertions hold on a smaller
		cylinder of radius comparable to $h$.
		\begin{enumerate}
			\item The zero and centered levels are single graphs with uniformly
			bounded physical derivatives of each fixed positive order. The zero
			graph has bounded rescaled $C^{2,1/2}$ norm and $|A_0|\le C/h$.
			\item At every interior zero $X$ the defect satisfies $r(X)\le C/h$.
			For its increasing normal $\nu_0$ and $|t|<c_1h$, $X$ is the
			unique nearest zero to $X+t\nu_0(X)$.
			The centered graph is $X+\tau(X)\nu_0(X)$ with
			$\tau=g_0^{-1}(c)+O(h^{-1/2})$.
		\end{enumerate}
	\end{lemma}
	\begin{proof}
		After rotating at $z$ as above, take $\varepsilon=h^{-1}$ and recall the definition
		$M_h^u(z)=h^{-m}E_u(B_h(z))$ from Section \ref{subsec:1-5}. Let's define
		$v_h(X)=u(z+hX)$, $e_\varepsilon(v)=\varepsilon|Dv|^2/2+W(v)/\varepsilon$.
		Then $|v_h|\le1$, $\varepsilon^2\Delta v_h=W'(v_h)$ and
		\[
		\int_{B_1}e_\varepsilon(v_h)=M_h^u(z)\le\sigma\omega_m+o(1),\qquad
		Q_{\varepsilon,v_h}(\zeta)=h^{-m}Q_u(\zeta((\cdot-z)/h))\ge0 .
		\]
		Here $Q_{\varepsilon,v}(\zeta)=\int(\varepsilon|\nabla\zeta|^2+
		\varepsilon^{-1}W''(v)\zeta^2)$ for $\zeta\in C_c^1(B_1)$.
		The upper bound is the limiting estimate of Lemma~\ref{lem:4-1}.
		The scaling identity proves stability for tests in $C_c^\infty(B_1)$.
		For $\zeta\in C_c^1(B_1)$, we mollify $\zeta$ to obtain smooth tests
		converging to $\zeta$ in $C^1$ and supported in a fixed compact subset of
		$B_1$. For each fixed $h$, both integrals in $Q_{\varepsilon,v_h}$
		converge because $W''(v_h)$ is bounded. The inequality therefore
		holds for $\zeta$ as well.
		
		\emph{The limiting measure.}
		For fixed $X\in\overline B_1$ with $pX_N>0$, $p=\pm1$, take the
		tangent ball of radius $b=\rho/(4C_\Gamma)$ on side $p$ from \eqref{eq:reach-tangent}.
		By Theorem \ref{thm:2-1}, we have $\gamma_{\rm ball}>0$. Hence the
		exponent $\varepsilon_*$ of Lemma \ref{lem:4-1} is positive and
		$h/b=4C_\Gamma\rho^{-\varepsilon_*}\to0$.
		The signed distance of $z+hX$ from its boundary, positive inside, is
		\[
		b-|hX-pbe_N|
		=\frac{2bh\,p X_N-h^2|X|^2}{b+|hX-pbe_N|}
		=h\big(pX_N+o(1)\big)\longrightarrow\infty .
		\]
		Since $\rho=\min_p D_p$, it follows from \eqref{eq:reach-tangent} that this ball lies in
		the $p$ phase. Its depth bounds the distance to
		$\Sigma$ from below. By the clearing inequality at level $c$ in
		Section \ref{subsec:4-1}, we have $v_h\to p$ uniformly on
		each cap $pX_N\ge b'>0$.
		For $P_0(s)=\int_{-1}^s q(v)\,dv$, it follows by dominated convergence that
		$P_0(v_h)\to\sigma\mathbf1_{\{X_N>0\}}$ in $L^1(B_1)$.
		Let $\mu$ be any subsequential local weak limit of $e_\varepsilon(v_h)\,dX$.
		For $0\le\varphi\in C_c^1(B_1)$, Young's inequality implies
		\[
		\int\varphi\,d\mu
		\ge\lim_{h\to\infty}\int\varphi\,\partial_NP_0(v_h)
		=-\sigma\int_{B_1\cap\{X_N>0\}}\partial_N\varphi
		=\sigma\int_{B_1\cap\{X_N=0\}}\varphi\,d\mathcal H^m .
		\]
		The mass bound $\mu(B_1)\le\sigma\omega_m$ forces equality of
		$\mu$ with $\sigma\mathcal H^m\lfloor\{X_N=0\}$ in $B_1$.
		For $0<c_*<1$ the boundary of $B_{c_*}$ has zero $\mu$-mass.
		By local weak convergence, we have
		$c_*^m M_{c_*h}^u(z)\to\mu(B_{c_*})=\sigma\omega_m c_*^m$.
		Every convergent subsequence of the measures has this same limit.
		For $c_*\ge1$, we have $M_{c_*h}^u(z)\ge M_{h/2}^u(z)$ by monotonicity.
		Combining these bounds with the upper bound in Lemma~\ref{lem:4-1}, we obtain
		$M_{c_*h}^u(z)\to\sigma\omega_m$ for every fixed $c_*>0$ as
		$\rho(z)\to\infty$.
		To identify the gradient measure in the sheeting theorem, let's define
		$A_h=\sqrt{\varepsilon}\,Dv_h$ and
		$B_h=e_N q(v_h)/\sqrt{\varepsilon}$. Then
		\[
		\tfrac12|A_h-B_h|^2=e_\varepsilon(v_h)-\partial_N P_0(v_h).
		\]
		The two terms on the right have the same limit against each
		$0\leq\varphi\in C_c^1(B_1)$. Hence $\int\varphi|A_h-B_h|^2\to0$ and
		\[
		\left|\int\varphi\big(\varepsilon|Dv_h|^2-\partial_N P_0(v_h)\big)\right|
		\leq\left(2\int\varphi e_\varepsilon(v_h)\right)^{1/2}
		\left(\int\varphi|A_h-B_h|^2\right)^{1/2}\longrightarrow0 .
		\]
		Since the energy integrals are bounded, we may approximate by smooth test functions
		to conclude that $\varepsilon|Dv_h|^2\,dX\rightharpoonup\mu$ locally in $B_1$.
		The extension constructed in Lemma \ref{lem:1-2} is smooth and nonnegative.
		Its only critical points are the three specified in the hypotheses, and its second
		derivatives have the signs prescribed in (W1) and (W2). These are precisely the assumptions on the potential
		in \cite[(1.1)]{LiuEtAl}, and their $\sigma_0$ equals $\int_{-1}^{1}q=\sigma$.
		From any sequence with $h\to\infty$, we may extract a subsequence with
		$\varepsilon=h^{-1}\downarrow0$. The rescaled equation, stability in $B_1$
		and the gradient-measure limit above verify the hypotheses of
		\cite[(1.5), Proposition 5.2]{LiuEtAl} with $Q=1$ and $n=m\geq3$.
		By this proposition, the zero level is a single graph with locally uniform $C^{2,\theta}$
		bounds for $0<\theta<1$. A subsequence argument extends this assertion to
		all sufficiently large $h$.
		Thus on every fixed product $B_{r_0}^m\times(-b',b')\Subset B_1$
		the zero set is a single graph $X_N=f_h(X')$ for large $h$, with
		uniformly bounded $C^{2,1/2}$ norm. In physical coordinates,
		$f_0(x')=h f_h(x'/h)$ has $D^2 f_0=h^{-1}D^2 f_h(x'/h)$.
		For the upward normal the graph has metric
		$\gamma_{ij}=\delta_{ij}+(f_0)_i(f_0)_j$ and second fundamental
		form $(A_0)_{ij}=-(f_0)_{ij}/\sqrt{1+|Df_0|^2}$. Since
		$\gamma^{-1}\le I$, $|A_0|_\gamma\le |D^2f_0|\le C/h$.
		
		By uniform convergence on the caps, we have $\|f_h\|_\infty=o(1)$
		on interior disks. By Taylor's formula
		with step $d$, we have $|Df_h|\le 2\|f_h\|_\infty/d+C d$ there.
		Taking $d=\sqrt{\|f_h\|_\infty}$, we obtain $Df_h=o(1)$. The conclusion also holds
		when the function vanishes identically.
		
		\emph{A common formula for vertical and normal crossings.}
		Return to physical coordinates $X=(y,f_0(y))$ on a smaller interior
		disk of the zero sheet, with upward normal $\nu_0$. For every other zero $Y$,
		\[
		|\nu_0\cdot(Y-X)|\le C|Y-X|^2/h .
		\]
		For $Y$ on the graph this is the second-order Taylor bound
		$|D^2 f_0|\le C/h$. If $Y$ lies outside the graph cylinder, we use $|Y-X|\ge ch$.
		Consequently for $|t|<h/(4C)$,
		\[
		|Y-X-t\nu_0|^2-t^2\ge\tfrac12|Y-X|^2 .
		\]
		Thus the nearest point is unique, and we obtain a tangent ball on each side of the level.
		The phase above the graph is positive by convergence on the upper
		cap and the absence of further zeros on the vertical line.
		Applying the level-zero clearing inequality of Section \ref{subsec:4-1}
		in Lemma \ref{lem:2-7} with the upper tangent ball, we obtain
		$r(X)\le C/h$. In particular, $\nu_0$ is the increasing normal.
		For $t_c=g_0^{-1}(c)$, since $g(t)=g_0(t+t_c)$, we have
		$d=g_0^{-1}(u)-t_c$. The two phase variables therefore have
		identical gradients and defects, and $d(X)=-t_c$. Using
		\eqref{eqn:4-4} and the identity
		$d(X+v)-d(X)-\nu_0\cdot v=\int_0^1(\nabla d(X+sv)-\nu_0)\cdot v\,ds$,
		we have, on every fixed ball $|v|\le T$,
		\[
		|\nabla d(X+v)-\nu_0|+
		|d(X+v)+t_c-\nu_0\cdot v|\le C_T h^{-1/2}.
		\]
		At a centered-level point with $c\ne0$, the clearing estimate at zero implies
		$1-|c|\le C_u e^{-\kappa_{\rm cl}\operatorname{dist}(\cdot,\{u=0\})}$.
		Thus every such point lies within a fixed distance $M$ of a zero. For $c=0$, take $M=0$.
		Its vertical distance from the zero graph is then at most
		$(1+\|Df_0\|_\infty)M\le2M$. Choose $T>4M+4|t_c|+4$.
		For either $b=e_N$ or $b=\nu_0$, we have $\nu_0\cdot b\ge1/2$.
		By the preceding estimate, $d(X-Tb)<0<d(X+Tb)$ and
		$\partial_b d(X+tb)\ge1/4$ on $[-T,T]$. Thus the unique crossing is at
		\[
		d(X+t_b b)=0,\qquad
		t_b=\frac{t_c}{\nu_0\cdot b}+O_T(h^{-1/2}).
		\]
		The vertical crossings exhaust the $c$-graph by the $2M$ bound.
		Shrink the cylinder once more by a fixed factor, so its physical
		distance to the boundary of the interior cylinder carrying the
		tangent-ball estimates exceeds $M+T$ for large $h$. A closest zero
		to a centered-level point is at distance at most $M$, so its base
		coordinate lies in the disk carrying these estimates. For the
		normal crossings, stationarity of the squared distance implies that the
		displacement is normal. By the squared-distance estimate above, the closest zero is unique,
		hence $\tau=t_{\nu_0}=t_c+O_T(h^{-1/2})$. On both graphs $u_N$
		is bounded below, since $u_N=q(u)d_N$ and $q(0),q(c)>0$.
		Both graphs are smooth by the implicit function theorem. In
		$D^j[u(y,f(y))]=0$ the coefficient of $D^j f$ is $u_N$. By
		\eqref{eq:translate-compactness}, the $C^{2,1/2}$ bounds on all unit
		balls are uniform if we choose the Sobolev exponent $>2N$.
		Bootstrapping $\Delta u=W'(u)$ on concentric smaller balls by the
		interior Schauder estimate \cite[Theorem 6.2]{GilbargTrudinger}
		bounds each fixed $C^j$ norm uniformly, since $|u|\le1$ and
		$W$ has bounded derivatives on $[-1,1]$. By induction, we obtain the stated
		physical derivative bounds. All estimates hold on fixed smaller
		products, uniformly along every sequence with $\rho\to\infty$.
	\end{proof}
	
	\subsection{Normal coordinates and the zero trace}\label{subsec:4-3}
	In coordinates $X(y)=(y,f(y))$ over the tangent plane at the center of the box, let's define
	$F(y,t)=X(y)+t\nu(y)$, $\gamma_0=I+Df\otimes Df$. With $A=D_\Sigma\nu$,
	\[
	\gamma_t(v,w)=\gamma_0((I+tA)v,(I+tA)w),\quad
	K_t=\partial_t\log\sqrt{\det\gamma_t}=\operatorname{tr}(A(I+tA)^{-1}).
	\]
	The single sheet has physical radius comparable to $h=\rho^{1-\epsilon_*}$.
	We use tangent boxes $|y_i|,|t|\le R=(\log h)^2$, so $R/h\to0$.
	Each interior estimate below uses a smaller box, with only finitely
	many such restrictions.
	We write $O_*(h^{-a})$ when the quantity is $O_\eta(h^{-a+\eta})$ for every $\eta>0$.
	Powers of $R$ are absorbed in this notation. For a fixed order $j$, on a smaller unit ball,
	\[
	\|D^j v\|_\infty\leq C_{j,k}
	(\|v\|_\infty^{1-j/k}\|v\|_{C^k}^{j/k}+\|v\|_\infty),\qquad k>j .
	\]
	This follows from Taylor interpolation on line segments and polarization.
	For the ambient derivatives of $u$, start with the uniform
	$C^{2,\alpha}$ estimate \eqref{eq:translate-compactness} on a ball
	of radius two. If $\|u\|_{C^{k,\alpha}}$ is uniformly bounded,
	the chain rule and the smoothness of $W$ on the fixed range
	$[-1,1]$ uniformly bound $\|W'(u)\|_{C^{k,\alpha}}$ there.
	By interior Schauder estimates for $\Delta u=W'(u)$, we obtain a uniform
	$C^{k+2,\alpha}$ bound on a smaller concentric ball. For each
	fixed order, finitely many nested radii between two and one suffice.
	If $\|v\|_\infty=O_*(h^{-b})$ and all higher derivatives are bounded by
	powers of $R$, fix $\eta>0$ and choose $k>j$ with
	$\max(b,0)j/k<\eta/3$. Using $\|v\|_\infty=O_\eta(h^{-b+\eta/3})$,
	we may absorb the fixed power of $R=(\log h)^2$ into $O_\eta(h^{\eta/3})$.
	The first term above is $O_\eta(h^{-b+\eta})$, and so is the second.
	Thus each fixed derivative satisfies the same $O_*$ bound. This applies to $u\circ F$ and the
	metric coefficients by the unit graph bounds and the formula for $F$.
	
	On a reference graph of any fixed level $a\in(-1,1)$ with the
	uniform physical derivative bounds of Lemma \ref{lem:4-2}, let's define
	$b_a=\Phi(a)$ and use the translate $g_{b_a}$ from Section~\ref{sec:2}. Then
	$g_{b_a}(0)=a$. Let's define $G_{b_a}=g_{b_a}'$ and $\phi=u\circ F-g_{b_a}$.
	Assume the pure-level clearing bound at $a$ and
	$\operatorname{dist}(F(y,t),\{u=a\})=|t|$ for $|t|\le R$.
	Since the normal points in the direction of increasing phase, we have
	$\operatorname{sgn}(u(F(y,t))-a)=\operatorname{sgn}t$ for small
	nonzero $t$. The distance identity excludes a level intersection
	for the rest of each normal segment, so the sign persists. When
	$|t|\ge2$, the connected unit ball about $F(y,t)$ has distance at
	least $|t|-1>0$ from the level and stays in that same phase.
	Thus for $2\le|t|\le R$, $p=\operatorname{sgn}t$ and
	$x\in B_1(F(y,t))$, the clearing estimate at $a$ implies
	$|u(x)-p|=1-pu(x)\le C e^{-c\operatorname{dist}(x,\{u=a\})}
	\le Ce^{-c(|t|-1)}$. The hypotheses hold on the zero chart by
	Section \ref{subsec:4-1} and Lemma \ref{lem:4-2}. Lemma~\ref{lem:4-4}
	obtains the same exponential tails on the centered chart by comparison
	with the zero sheet.
	Let's define $v=u-p$ and $a_p(x)=\int_0^1 W''(p+bv(x))\,db$.
	By the uniform interior bounds for $u$ on unit balls and the smoothness of $W$ on
	$[-1,1]$, we have $\|a_p\|_{C^{j,\alpha}(B_1)}\le C_j$ for each fixed
	$j$ and $\alpha=1/2$. By the interior Schauder estimates for
	$\Delta v=a_pv$, we have
	$|D^jv(F(y,t))|\le C_j\|v\|_{L^\infty(B_1(F(y,t)))}$.
	Each fixed derivative of $F=X+t\nu$ is bounded in absolute value by
	$C_j(1+|t|)$ by the unit graph bounds. To estimate the derivatives of
	$g_{b_a}$, we set $B_1=1$, $B_{j+1}=(qB_j)'$. By induction from $g_{b_a}'=q(g_{b_a})$,
	we have $g_{b_a}^{(j)}=G_{b_a} B_j(g_{b_a})$ for $j\ge1$, with
	$B_j$ bounded on $[-1,1]$ by one-sided smoothness of $q$. By the chain
	rule and \eqref{eqn:2-2}, for each fixed $j$ and some $c'>0$, we have
	\[
	|D_{y,t}^j\phi(y,t)|\le C_j(1+|t|)^j e^{-c'|t|}
	\qquad(2\le|t|\le R).
	\]
	
	For the following projection multiply $\phi$ by $\xi(t)=\xi_0(t/R)$
	with fixed smooth $\xi_0$ equal to one on $[-1/8,1/8]$ and supported
	in $(-1/4,1/4)$. Thus $|\xi^{(j)}|\le R^{-j}\|\xi_0^{(j)}\|_\infty$.
	Extend the product by zero to
	$\R_t$. By the preceding bound on the phase derivatives on $|t|\asymp R$,
	each cutoff error and its fixed derivatives are $O(h^{-l})$ for
	all $l$. After restricting to a smaller box, we use the same fractions of its radius.
	
	\begin{lemma}\label{lem:4-3}
		Fix $a\in(-1,1)$ and $0<\theta<1$. Let's define $R=(\log h)^2$ and
		$Q_R=(-R,R)^m$ for $h$ large.
		Let's define $b_a=\Phi(a)$ and write
		$g_{b_a}(t)=\Phi^{-1}(t+\Phi(a))$, $G_{b_a}=g_{b_a}'$, and
		$L_a=-\partial_t^2+W''(g_{b_a})$. Thus $g_{b_a}(0)=a$.
		Let $\Psi,H,E$ be smooth on $Q_R\times\R$, with $H=H(y)$,
		$\Psi$ supported in a bounded $t$-interval, $\Psi(y,0)=0$, and
		\[
		(-\Delta_y+L_a)\Psi=HG_{b_a}+E,\qquad
		B_i=\sup_{y\in Q_R}\|\partial_y^i E(y,\cdot)\|_{L^2(dt)}<\infty
		\quad\text{for every multi-index }i.
		\]
		Suppose each fixed horizontal derivative of $\Psi$ is bounded in
		$L_t^2$, uniformly on $Q_R$, by a fixed power of $h$ times a constant.
		Then on $Q_{\theta R}$, for every multi-index $i$ and every $l>0$,
		\[
		|\partial_y^iH|+\|\partial_y^i\Psi\|_{H_t^2}
		\leq C_i\sum_{|j|\leq4} B_{i+j}+C_{i,l}h^{-l}.
		\]
		The constants are independent of $h$ and may depend on $a,\theta$ and
		the assumed polynomial bounds.
	\end{lemma}
	\begin{proof}
		Let's define $G=G_{b_a}$ and $V=W''(g_{b_a})$, and let $\Pi$ denote the
		orthogonal projection onto $G^\perp$ in $L^2(dt)$. Use the global
		nonnegative extension in Lemma \ref{lem:1-2}. It has exactly the
		three critical points required by (1.1) of \cite{LiuEtAl} and agrees
		with $W$ on the range of $g_{b_a}$. By the one-layer
		case of \cite[Lemma 4.8]{LiuEtAl}, there exists $m_*>0$ such that
		\[
		Q_{L_a}(v):=\int_\R (|v'|^2+Vv^2)\,dt\ge m_*\|v\|_2^2
		\qquad (v\in H^1(\R),\ \langle v,G\rangle=0).
		\]
		A single translate has no separation condition. Since $L_a G=0$
		and the normal cutoff ensures bounded $t$-support for $\Psi$,
		we may differentiate under the projection and integrate by parts to obtain
		\[
		v_i=\Pi\partial_y^i\Psi,\qquad E_i=\partial_y^i E,\qquad
		(-\Delta_y+L_a)v_i=\Pi E_i .
		\]
		Using the square $S_i(y)=\|v_i(y,\cdot)\|_2^2$, the product rule, and
		$2B_i\sqrt{S_i}\le m_*S_i+B_i^2/m_*$, we obtain
		\[
		\begin{aligned}
			-\Delta_y S_i
			&=-2\|\nabla_y v_i\|_2^2-2Q_{L_a}(v_i)+2\langle v_i,E_i\rangle
			\le -m_* S_i+B_i^2/m_* .
		\end{aligned}
		\]
		Let's define $f=S_i-B_i^2/m_*^2$. Then $(-\Delta_y+m_*)f\leq0$ and $f\leq Ch^C$.
		For $y\in Q_{\theta R}$ take $D=(1-\theta)R/2$, so $B_D(y)\Subset Q_R$.
		Let's define $M=Ch^C$, $k=\sqrt{m_*}$ and $a=k/2$. Take a fixed finite
		set $\mathcal E\subset\mathbb S^{m-1}$ such that for every unit $\theta$
		some $e\in\mathcal E$ satisfies $e\cdot\theta\ge1/2$.
		For $x\in B_D(y)$ define
		$b(x)=M e^{-aD}\sum_{e\in\mathcal E}\exp(k e\cdot(x-y))$.
		Every summand solves $(-\Delta+m_*)b_e=0$. On $|x-y|=D$, one summand
		in the sum is at least $e^{kD/2}$, so $b\ge M\ge f$. By comparison,
		$f(y)\le b(y)=|\mathcal E|M e^{-aD}$, where $|\mathcal E|$ depends only on $m$.
		Since $R=(\log h)^2$, we conclude that
		\[
		\|v_i(y,\cdot)\|_2
		\le B_i/m_*+\big(Ch^C e^{-a(1-\theta)R/2}\big)^{1/2}
		\le B_i/m_*+C_{i,l}h^{-l}.
		\]
		
		Finally $v_i''=Vv_i-\Delta_yv_i-\Pi E_i$ in $t$, and
		$\|v_i'\|_2^2=-\langle v_i,v_i''\rangle$. The one-dimensional
		trace bound $|v_i(y,0)|^2=-2\int_0^\infty v_i v_i'\,dt
		\le2\|v_i\|_2\|v_i'\|_2$ follows since $v_i$ tends to zero at infinity.
		Hence
		\[
		\|v_i\|_{H_t^2}+|v_i(y,0)|
		\le C\Big(\|v_i\|_2+\sum_j\|v_{i+2e_j}\|_2+B_i\Big).
		\]
		Since the trace vanishes, we can project the equation onto $G$ to obtain the exact
		reconstruction formulas
		\[
		\partial_y^i\Psi=v_i-\frac{v_i(y,0)}{G(0)}G,\qquad
		\partial_y^iH=\frac{\sum_j v_{i+2e_j}(y,0)}{G(0)}
		-\frac{\langle E_i,G\rangle}{\sigma}.
		\]
		The first formula uses at most two horizontal derivatives of $E$ and the
		second at most four. The claimed estimate follows.
		
	\end{proof}
	
	\begin{lemma}\label{lem:4-4}
		On a smaller portion of the centered graph in Lemma \ref{lem:4-2}, we have
		\[
		|A|\le C h^{-1},\qquad |H|\le C h^{-2},\qquad
		|\nabla_\Sigma H|+|\nabla_\Sigma^2H|\le C h^{-7/2}.
		\]
	\end{lemma}
	\begin{proof}
		Use the boxes and the notation $O_*$ of Section \ref{subsec:4-3}.
		By Lemma \ref{lem:4-2}, the derivatives of each fixed order on both graphs
		are uniformly bounded in the original coordinates. Thus the derivatives of $X+t\nu$ are
		bounded by $C_j(1+R)$, and the interpolation estimate above applies
		to the coefficients and errors on smaller boxes.

		At any point of a smaller disk of radius comparable to $h$ we may use
		coordinates over its tangent plane once $|A|\leq C/h$ is known.
		Indeed, on a graph $X(v)=(v,f(v))$ of bounded slope, we then have
		$|D^2X|\leq C/h$. If $\pi$ is tangent projection at $v=0$,
		the inverse of $J=\pi DX(0)$ satisfies $\|J^{-1}\|\leq1$. On $|v|\leq2\sqrt m R$ the map
		$J^{-1}\pi(X(v)-X(0))$ has derivative $I+O(R/h)$.
		Let $Y$ denote this map. For $w\in Q_R$, the map
		$v\mapsto J^{-1}w-(Y(v)-v)$ has Lipschitz constant
		$\varepsilon=\|DY-I\|_\infty<1/2$. Its norm on the ball is at most
		$\sqrt m R+2\varepsilon\sqrt m R\leq2\sqrt m R$, since $Y(0)=0$.
		Its fixed point determines the inverse on $Q_R$. Implicit differentiation
		bounds all fixed derivatives of the inverse. Each application of Lemma \ref{lem:4-3} may halve
		the cube. Since $R/2^j=(\log h^{2^{-j/2}})^2$, the error after finitely many
		such restrictions remains $O(h^{-l})$ for every $l$.

		On a reference graph of level $a$, let's define $\phi=u(X+t\nu)-g_{b_a}(t)$,
		$G=G_{b_a}$, $T_a=-\Delta_y+L_a$, $M=I+tA$ and $H=\operatorname{tr}A$.
		By the formula for $\gamma_t$ above and the identity $g_{b_a}''=W'(g_{b_a})$, we have
		\[
		\begin{aligned}
		 T_a\phi&=HG+(K_t-H)G+K_t\phi_t+
		                 (\Delta_{\gamma_t}-\Delta_y)\phi+N(\phi),\\
		 K_t&=\operatorname{tr}(AM^{-1}),\qquad K_t-H=-t\operatorname{tr}(A^2M^{-1}),\\
		 N(\phi)&=W''(g_{b_a})\phi-W'(g_{b_a}+\phi)+W'(g_{b_a})=O(\phi^2).
		\end{aligned}
		\]
		On a tangent box, $Df=O(R/h)$. Thus $\gamma_t=M^{\mathsf T}\gamma_0M$
		has $\gamma_t-I=O_*(h^{-1})$. In the divergence formula for
		$\Delta_{\gamma_t}$, both the second- and first-order coefficients of
		$\Delta_{\gamma_t}-\Delta_y$ are $O_*(h^{-1})$, by interpolation.
		Whenever the phase tails from Section \ref{subsec:4-3} hold, we may
		apply Lemma \ref{lem:4-3} with the normal cutoff $\xi$ from that section.
		Indeed $\phi(y,0)=0$, and
		\[
		 T_a(\xi\phi)-HG=\xi(T_a\phi-HG)+(\xi-1)HG-2\xi'\phi_t-\xi''\phi.
		\]
		The last three terms and their horizontal derivatives are $O(h^{-l})$
		in $L_t^2$ for all $l$. On the support of $\xi$, passing from a
		supremum bound to an $L_t^2$ bound introduces a factor of at most $C\sqrt R$.

		First take $a=0$. By Lemma \ref{lem:4-2}, we have $|A_0|\leq C/h$,
		$r(X)\leq C/h$ and $\operatorname{dist}(X+t\nu_0,\{u=0\})=|t|$.
		By integrating \eqref{eqn:4-4} from $X$, we obtain the first bound below.
		The second follows from the clearing estimate at level zero and
		the exponential convergence of $g_0$ to the wells.
		\[
		 |\phi_0|\leq C\min\{h^{-1/2}e^{C|t|},e^{-c'|t|}\}
		 \leq C h^{-\beta},\qquad \beta=\frac{c'}{2(C+c')}>0.
		\]
		Here the phase along the normal is fixed until its next crossing.
		If $\phi_0=O_*(h^{-b})$, the four terms after $HG$ in the equation
		are respectively $O_*(h^{-2}),O_*(h^{-1-b}),O_*(h^{-1-b})$ and
		$O_*(h^{-2b})$. By Lemma \ref{lem:4-3} and the embedding $H^2(\R)\hookrightarrow
		L^\infty(\R)$, we have
		\[
		 H_0,\phi_0=O_*(h^{-\min(2,1+b,2b)}).
		\]
		Away from $\{\xi=1\}$ the same bound for $\phi_0$ follows from its
		exponential tails. Starting with $\beta$, the exponent doubles as long as it is below
		one. Once it reaches or exceeds one, we obtain $H_0,\phi_0=O_*(h^{-2})$
		at the next step.

		Let's define $t_c=g_0^{-1}(c)$. On the centered graph $X_c=X+\tau\nu_0$,
		Lemma \ref{lem:4-2} implies $|\tau-t_c|=o(1)$. Now
		$g_0(\tau)+\phi_0(y,\tau)=c$ and $g'_0$ is bounded below near $t_c$.
		By the mean value theorem, $\tau-t_c=O_*(h^{-2})$. By implicit
		differentiation, the same bound holds for its fixed derivatives
		because $g_0'(\tau)+\partial_t\phi_0(y,\tau)$ is bounded below.
		Comparing in $C^2$ with the parallel surface $X+t_c\nu_0$, we obtain
		\[
		 \nu_c-\nu_0=O_*(h^{-2}),\qquad
		 A=A_0(I+t_cA_0)^{-1}+O_*(h^{-2}).
		\]
		Taking the norm and the trace, we obtain $|A|\leq C/h$ and $H=O_*(h^{-2})$.
		Since $g(t)=g_0(t_c+t)$ and $|\nabla u|\leq C$,
		\[
		 X_c+t\nu_c=X+(t_c+t)\nu_0+O_*(h^{-2}),\qquad
		 \phi=u(X_c+t\nu_c)-g(t)=O_*(h^{-2})\quad(|t|\leq R/2).
		\]
		For $|t|\geq2|t_c|+8$, the comparison point has distance $|t+t_c|$
		to the zero level. The ball of radius two about $X_c+t\nu_c$ thus
		lies in the same phase at distance at least $|t+t_c|-3$.
		The clearing estimate therefore bounds $v=u-p$ on this ball by $Ce^{-a|t|}$,
		where $p$ is the well of that phase. We have $\Delta v=bv$ with
		$b=\int_0^1W''(p+\tau(u-p))\,d\tau$. The ambient bounds just proved control
		each fixed $C^{j,\alpha}$ norm of $b$. By interior estimates for this linear equation
		on smaller concentric balls, we have $\|v\|_{C^j(B_1)}\le C_j\|v\|_{L^\infty(B_2)}$.
		We combine this bound with the exponential estimates for $g$ near the wells
		and the polynomial bounds on the derivatives of $X_c+t\nu_c$.
		It follows that $\phi$ and its derivatives of each fixed order decay exponentially
		on the support of the centered cutoff derivatives.

		We next improve the estimates for the derivatives of $A$. On a fixed smaller macroscopic
		graph, let's define $\widetilde f(y)=(f(hy)-f(0))/h$. Then
		$|D\widetilde f|+|D^2\widetilde f|\leq C$ and
		\[
		 -a^{ij}(D\widetilde f)\widetilde f_{ij}=\widetilde H=hH(hy),
		 \qquad a^{ij}(p)=\partial_{p_j}(p_i/\sqrt{1+|p|^2}).
		\]
		By interpolation on unit physical disks, we have $DH=O_*(h^{-2})$.
		For any $0<\alpha<1$,
		\[
		 [\widetilde H]_\alpha\leq
		 (2h\|H\|_\infty)^{1-\alpha}(h^2\|DH\|_\infty)^\alpha
		 =O_*(h^{\alpha-1}).
		\]
		The coefficients are uniformly elliptic and Lipschitz. By the interior
		Schauder estimates \cite[Chapter 6]{GilbargTrudinger}, we have
		$[D^2\widetilde f]_\alpha\leq C_\alpha$. Hence on a unit physical
		disk about $x_0$, $|D^2f-D^2f(x_0)|\leq C_\alpha h^{-1-\alpha}$.
		Take $\alpha$ arbitrarily close to one and apply unit-scale
		interpolation to this difference. Every positive derivative of $D^2f$
		is $O_*(h^{-2})$. From the formula $A=-\gamma_0^{-1}D^2f/\sqrt{1+|Df|^2}$
		we obtain the same order for the positive derivatives of $A$. These bounds
		also hold in the tangent boxes because the change of graph coordinates has
		bounded Jacobian and inverse, and all derivatives of order at least
		two are $O_*(h^{-1})$ by differentiating the projection map and its inverse.

		Finally, on a centered tangent box, let's define $A_j=\operatorname{tr}(A^j)$.
		Expanding $M^{-1}$ in the equation for $\phi$, we obtain
		\[
		 \begin{aligned}
		 T_c\phi&=HG-tGA_2+E,\\
		 E&=t^2A_3G-t^3\operatorname{tr}(A^4M^{-1})G
		      +K_t\phi_t+(\Delta_{\gamma_t}-\Delta_y)\phi+N(\phi).
		 \end{aligned}
		\]
		The five terms of $E$ have orders at least $3,4,4,3,4$, respectively, in powers of
		$h^{-1}$ under the $O_*$ convention. Indeed, $K_t=H-t\operatorname{tr}(A^2M^{-1})
		=O_*(h^{-2})$. Since $D_y^i A_j=O_*(h^{-j-1})$ for $|i|\geq1$,
		applying Lemma \ref{lem:4-3} to $\partial_{y_d}\phi$, we obtain
		$D_y^i H,D_y^i\phi=O_*(h^{-3})$ for all $|i|\geq1$. It follows that
		$D_y^i E=O_*(h^{-4})$ for $|i|\geq1$, since differentiation of $A_3$ gains
		one power, and the metric error contains a coefficient
		$O_*(h^{-1})$ times a positive horizontal derivative of $\phi$.

		By Simons' identity \cite{Huisken1984}, we have
		\[
		 \tfrac12\Delta_\Sigma A_2
		 =|\nabla A|^2+A:\nabla^2H+HA_3-A_2^2=O_*(h^{-4}).
		\]
		In the tangent box both $\gamma_0^{ij}-\delta^{ij}=-f_if_j/(1+|Df|^2)$
		and $\Gamma^k_{ij}=f_k f_{ij}/(1+|Df|^2)$ are $O_*(h^{-2})$.
		Hence $(\Delta_\Sigma-\Delta_y)A_2=O_*(h^{-5})$. By interpolation,
		we have $\Delta_y A_2=O_*(h^{-4})$ with all fixed derivatives.
		Since the coefficients of $T_c$ are independent of $y$,
		\[
		 T_c(\Delta_y\phi)=(\Delta_yH)G-tG\,\Delta_y A_2+\Delta_y E,
		 \qquad (\Delta_y\phi)(y,0)=0.
		\]
		The first term is parallel to the translation mode $G$, and the
		remaining two are $O_*(h^{-4})$. By Lemma~\ref{lem:4-3}, we obtain
		$\Delta_y\phi=O_*(h^{-4})$ with its horizontal derivatives.
		Testing the centered equation against $G$ now uses $L_cG=0$ and
		$\int tG^2=0$ from \eqref{eqn:2-1}. With the normal cutoff understood,
		\[
		 \sigma H=-\int_\R G(\Delta_y\phi+E)\,dt+O(h^{-l})
		 \quad\text{for every }l.
		\]
		It follows that $H=O_*(h^{-3})$ and $D_yH,D_y^2H=O_*(h^{-4})$.
		The covariant Hessian subtracts $\Gamma^k_{ij}\partial_kH$, of the same
		or smaller order. Choosing the exponent loss in $O_*$ to be less than $1/2$ proves the bounds.
	\end{proof}
	
	\subsection{Minimizing chords and limiting tangent directions}\label{subsec:4-4}
\begin{figure}[tbp]
		\centering
		\begin{tikzpicture}[x=1.12cm,y=1.12cm,>=stealth,font=\small,
			line cap=round,line join=round]
			\filldraw[fill=black!6,draw=black!55] (0,.55) circle[radius=.55];
			\draw[thick] (-2.3,.21) .. controls (-1.6,.27) and (-.66,0) .. (0,0)
			.. controls (.70,0) and (1.59,-.13) .. (2.38,-.06);
			\draw[thick] (-2.30,2.13) .. controls (-1.21,2.34) and (.23,2.21) .. (1.50,2.04)
			.. controls (1.79,2.00) and (2.16,1.99) .. (2.38,2.03);
			\node[right] at (2.38,-.06) {$\Sigma$};
			\node[right] at (2.38,2.03) {$\Sigma$};
			\draw[dashed] (0,0) -- (1.50,2.04);
			\draw[->,thick] (0,0) -- (0,1.63) node[above] {$N=p\nu(z)$};
			\draw[->] (.65,.884) -- (1.08,1.469) node[midway,right] {$e$};
			\draw (.0,.37) arc[start angle=90,end angle=53.68,radius=.37];
			\fill (0,0) circle[radius=1.6pt] node[below=3pt] {$z$};
			\fill (1.50,2.04) circle[radius=1.6pt] node[above=1pt] {$y$};
			\fill (0,.55) circle[radius=1pt];
			\draw[black!65] (0,.55) -- (-.81,.94) -- (-1.04,.94);
			\node[anchor=east,inner sep=2pt] at (-1.04,.94) {$z+bN$};
		\end{tikzpicture}
		\caption{An admissible chord $y-z=\ell e$ in the plane of $e$ and the
			inward normal $N=p\nu(z)$. The cosine of the marked angle is $s=N\cdot e>0$.
			The ball of radius $b=D_p(z)/(4C_\Gamma)$ centered at $z+bN$
			touches $\Sigma$ at $z$ and lies in $\{p(u-c)>0\}$.}
		\label{fig:4-1}
	\end{figure}
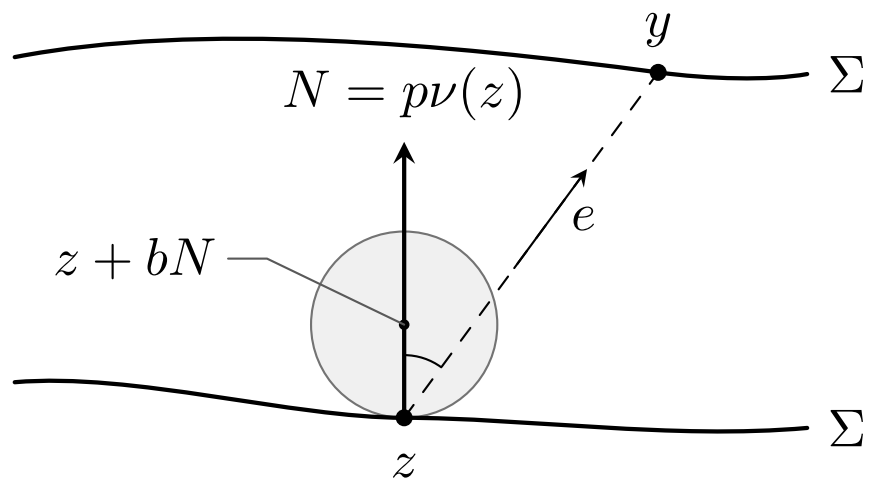

	\begin{proposition}\label{prop:4-2}
		For fixed $p=\pm1$, let's define $D=D_p$ on the regular level where $D_p<\infty$.
		\begin{enumerate}
			\item $D>0$ is locally Lipschitz and locally semiconcave in graph
			coordinates. On $\{|\nabla u|\ge c_1\}$, $|\nabla_\Sigma (1/D)|\le C_{c_1}$
			almost everywhere.
			\item For each $z$, either a chord $[z,y]$ attains $D_p(z)$ or a
			sequence $y_j\to z$ realizes the infimum with
			$(y_j-z)/|y_j-z|\to v\in T_z\Sigma$, $|v|=1$.
			For each $z$ we can select one such point $y\ne z$ or limiting
			tangent direction $v$ so that the choice is Borel measurable in $z$.
			The phase $\{p(u-c)>0\}$ contains a ball of radius $c_\Gamma D$
			tangent at $z$. For every minimizing chord $[z,y]$ with $y\ne z$,
			it also contains a ball of the same radius tangent at $y$.
		\end{enumerate}
	\end{proposition}
	\begin{proof}
		Let's define $N=p\nu(z)$ and $e=(y-z)/|y-z|$, and extend $P=1/\Gamma$
		from $(0,1]$ to $[-1,1]$ by $P(s)=s$ for $s\leq0$. The extension
		is smooth since $P(s)=s$ for $0<s\leq a_0$. At a regular $z$, Taylor's
		formula on a local graph implies $|N\cdot(y-z)|\le C_z|y-z|^2$
		for $0<|y-z|<r_z$, with $C_z,r_z>0$. Every admissible chord in
		this ball has cost at least $|y-z|^2/(N\cdot(y-z))\ge1/C_z$.
		Farther chords cost at least $r_z$ since $\Gamma\ge1$. Hence $D_p(z)>0$.
		Where $D_p$ is finite, we may therefore write
		\[
		 \kappa(z)=1/D_p(z)=\sup_{y\in\Sigma,\ y\ne z} L(z,y),\qquad
		 L(z,y)=\frac{P(N\cdot e)}{|y-z|}.
		\]
		Points $y$ with $N\cdot e\le0$ contribute only nonpositive values to
		the supremum. Where $D_p<\infty$, we can fix a point $y$ with
		$N\cdot e>0$ so that $\kappa\geq d>0$ throughout a smaller patch.

		We use the compact family of chord branches from the proof of
		\cite[Proposition~7.7, p.~45]{OpenAIDeGiorgi}, where the authors take
		the absolute value of the scalar product to minimize over both signs.
		For the chosen sign the short-chord numerator is signed, and the branches
		with positive reciprocal cost suffice.
		In a graph $z=X(v)=(v,f(v))$ about $z_0=X(0)$, choose $r>0$ so that
		$X$ is defined on $\overline B^m_{3r}$ and its image contains $\Sigma\cap B_{2r}(z_0)$.
		Decreasing $r$ if necessary, we have $|N\cdot e|<a_0$ for horizontal
		chords of length at most $2r$ in the patch. This follows from $N\cdot DX(v)=0$
		and the local bound on $D^2X$. For $|z-z_0|<r/4$, we parametrize nearby
		points $y\ne z$ on $\Sigma$ by $y=X(v+t\theta)$, $0<t\le2r$, $|\theta|=1$.
		Their reciprocal costs extend to the compact family $0\le t\le2r$ by
		\[
		 L=\frac{\int_0^1(1-b)N\cdot D^2X(v+bt\theta)[\theta,\theta]\,db}
		         {|\int_0^1 DX(v+bt\theta)\theta\,db|^2}.
		\]
		The denominator is at least one. Locally $u\in C^{2,\alpha}$ by
		\eqref{eq:translate-compactness}, so $W'(u)\in C^{2,\alpha}$. By interior Schauder
		estimates for $\Delta u=W'(u)$, we have $u\in C^{4,\alpha}$ on a smaller ball.
		At a regular point, $X$ has the same regularity by the implicit function
		theorem. This bounds two base derivatives of the displayed quotient. A second compact family
		uses $y\in\Sigma$ with $r\le |y-z_0|\le R_0$, where $|y-z|\ge3r/4$.
		The far tail has $|L|<d$ for $R_0$ sufficiently large.
		Hence $\kappa=\max L$. The value of an active branch is at least $d$, so
		its reciprocal has uniformly bounded first and second base derivatives on
		a smaller neighborhood where $L\ge d/2$. A uniform bound on $D_vL$ lets
		us choose this neighborhood independently of the parameter. The maximum of the
		branches $L$ is locally Lipschitz, as is its positive reciprocal. For semiconcavity,
		an active reciprocal branch bounds $D_p$ from above at both neighboring
		points, so its Hessian bound implies the same upper second-difference bound
		for $D_p$, as in the cited theorem. If an active
		parameter has $t=0$, its positive value is approached by admissible chords
		with direction tending to $DX(v)\theta/|DX(v)\theta|$. Every other active
		parameter corresponds to a point $y\ne z$ on $\Sigma$.

		If $|\nabla u(z_0)|\geq c_1$, align $e_N$ with $\nabla u(z_0)$.
		The interior estimate \eqref{eq:translate-compactness} bounds $u$ in
		$C^{2,\alpha}$ on every ball of radius two, uniformly in its center.
		Each $u_i$ solves $\Delta u_i=W''(u)u_i$ with uniformly bounded
		$C^{0,\alpha}$ right-hand side there. By interior Schauder estimates
		for $u_i$ on the concentric unit ball, $\|D^3u\|_\infty\le C_{N,W}$.
		By the uniform second derivative bound, we have $u_N\geq c_1/2$ in $B_{4b}(z_0)$ for all sufficiently small $b=b(c_1)>0$.
		In coordinates centered at $z_0$, $|u(v,0)-c|\leq C|v|^2$.
		Choose $3r<b$ with $C(3r)^2<c_1b/2$. By monotonicity on
		$[-b,b]$, the level is a unique graph there. Implicit differentiation
		bounds its $C^3$ norm by $C_{c_1}$. Decrease $r$ uniformly for the
		angle condition above. Thus the near quotient has
		$|D_vL|\leq C_{c_1}$. For the other family,
		\[
		 |\nabla_\Sigma L|\leq \|P'\|_\infty
		   \left(\frac{|A|}{|y-z|}+\frac{1}{|y-z|^2}\right)
		             +\frac{\|P\|_\infty}{|y-z|^2}\leq C_{c_1}.
		\]
		The same Lipschitz bound holds for the maximum in graph
		coordinates. Since the induced metric is $\gamma_0=I+Df\otimes Df$,
		$\gamma_0^{-1}\leq I$. It follows from Rademacher's theorem that
		$|\nabla_\Sigma\kappa|\leq C_{c_1}$ almost everywhere.

		On each patch the graph of the maximizing parameters is closed
		and its sections are nonempty compact subsets of the disjoint union
		of the two parameter sets. By the selection theorem
		\cite[Theorem 18.18]{Kechris}, we can choose a Borel maximizer.
		For $t=0$ we take the corresponding tangent direction at $z$.
		In all other cases we take the point $y\ne z$ on $\Sigma$.
		Using the first available patch in a countable cover, we obtain a Borel
		choice on the whole level.

		For the two tangent balls we use the normalized chord region in
		\cite[proof of Proposition~7.7, p.~45]{OpenAIDeGiorgi}. For the chosen sign it is
		\[
		 \Omega_N=\{te:N\cdot e>0,\ 0<t<P(N\cdot e)\}.
		\]
		Every point of $z+D_p\Omega_N$ lies off $\Sigma$ by the definition
		of $D_p$. This set is connected by its radial parametrization and
		contains $z+\epsilon N$ for all small $\epsilon>0$, so it lies in the
		required phase. Its normalized boundary near zero is the sphere
		$|x|^2=N\cdot x$ since $P(s)=s$ near zero and
		$\min_{[a_0,1]}P>0$. Elsewhere the boundary is a smooth positive
		radial graph. This compact smooth boundary admits a common interior
		ball radius $c_\Gamma$, independent of $N$ by rotation. The origin lies on
		this boundary, as does $(y-z)/D_p=P(N\cdot e)e$ whenever $[z,y]$ minimizes
		the weighted length.
		After dilation, we obtain the asserted balls (Figure \ref{fig:4-1}).
	\end{proof}
	
	\begin{lemma}\label{lem:4-6}
		Under the assumptions of Section \ref{subsec:4-1}, let $m\ge3$, fix
		$C_*\ge1$, $0<\eta_g<10^{-4}$, and take $\rho$ sufficiently large.
		Choose $\Gamma$ as in the proof. Suppose $D=D_p(z)\le C_*\rho$.
		For each minimizer in Proposition \ref{prop:4-2}, let $s=p\nu(z)\cdot e$
		for a chord and take $s=0$ for a limiting tangent direction.
		There is a smooth function $D_*\ge D_p$ near $z$ with $D_*(z)=D$
		and the following derivatives at $z$. Let's define $a=|A(z)|$.
		\begin{enumerate}
			\item For $0\le s<s_0$,
			\[
			\Delta_\Sigma D_*\leq(1+\eta_g+e_D)a^2D
			+(b_p+e_D)|\nabla_\Sigma D_*|^2/D,\qquad
			e_D=C D^{-\gamma},\qquad
			\gamma=\tfrac14\min\{1,\gamma_{\rm ball},1/2\}>0 .
			\]
			Here $b_p\leq2$, and $b_p\leq1$ if $D\leq D_{-p}(z)$.
			For $0\le s\le a_0$ one has $b_p\le aD$.
			For $a_0<s<s_0$ one may take $b_p=\eta_g$.
			If $aD\le1/4$ and $s<s_0$, then
			$|\nabla_\Sigma D_*|\geq g_\Gamma:=\sqrt{1-s_0^2}>0$.
			\item For $s\ge s_0$, the minimum is attained by a chord $[z,y]$ with
			$y\ne z$. The inward normal at $y$ is $p\nu(y)=(z-y)/|z-y|$, and
			\[
			\Delta_\Sigma D_*=G_1(H_y+sH_z)
			+\frac{1-s}{1+s}\frac{|\nabla_\Sigma D_*|^2}{D}.
			\]
			Here $H_z,H_y$ are the mean curvatures in the normals pointing into
			the common phase, and $s=p\nu(z)\cdot(y-z)/|y-z|$.
		\end{enumerate}
	\end{lemma}
	\begin{proof}
		Let $N=p\nu(z)$, $A=D_\Sigma N$, $D'=D_{-p}(z)$ and
		$h=\rho^{1-\varepsilon_*}$. Along a unit-speed geodesic $Y$ from $z$ with initial tangent $v$,
		$Y''(0)=-A(v,v)N$. Since $\Gamma(s)=1/s$ near zero, it follows from the two one-sided infima that
		\begin{equation}\label{eq:one-sided-curvatures}
		 \lim_{t\to0}\frac{N\cdot(Y(t)-z)}{|Y(t)-z|^2}=-\frac{A(v,v)}2,
		 \qquad -2I/D\leq A\leq2I/D'.
		\end{equation}
		For a minimizing chord $[z,y]$ with $y\ne z$, we set $\ell=|y-z|$, $e=(y-z)/\ell$,
		$b=e-sN$, $\beta=|b|$, $c_s=\Gamma-s\Gamma'$ and $Z=c_se+\Gamma'N$.
		By Proposition \ref{prop:4-2}, the phase contains a ball of radius $c_\Gamma D$ tangent at $y$.
		By Theorem \ref{thm:2-1} and the clearing bound of Section \ref{subsec:4-1},
		this point is regular and $H_y\leq C D^{-1-\gamma_{\rm ball}}$.
        The level set is smooth near both $z$ and $y$. Indeed, for every $j\ge0$,
        $u\in C^{j,\alpha}_{\rm loc}$ implies $W'(u)\in C^{j,\alpha}_{\rm loc}$,
        so $u\in C^{j+2,\alpha}_{\rm loc}$ by interior Schauder estimates.
        We iterate and apply the implicit function theorem at $z$ and $y$.
		The gradient of $\ell\Gamma(s)$ with respect to $y$ is $Z$. Since $s>0$,
		the restriction to $\Sigma$ has a local minimum at $y$.
		Thus $Z$ is normal to $\Sigma$ at $y$.
		The open chord misses the level, since any intervening point would have
		the same direction $e$ and angle $s$ at $z$, with strictly smaller cost.
		As $Z\cdot e=\Gamma>0$, the unit normal $N_y=-Z/|Z|$ points into the phase
		containing this chord. Since $s>0$, the incidence stays positive under
		small variations of $z$ and $y$, so we can differentiate the
		smooth cost $\ell\Gamma(s)$ on this branch.
		For any isometry $T:T_z\Sigma\to T_y\Sigma$,
		the cost of the pair $(\exp_z w,\exp_y(Tw))$ is a smooth upper support
		$D_*$ near $w=0$. Its first derivative is
		\[
		 \nabla D_*=(-c_s I+\ell\Gamma' A)b
		\]
		since $Z\cdot Tw=0$. All derivatives below are evaluated at $z$.

		\emph{The range $0<s\leq a_0$.}
		Here $D=\ell/s$ and $N_y=N-2se$. Take the reflection in $e^\perp$ for $T$
		and define $M=I+DA/2$. We denote the vector from $\exp_z w$ to
		$\exp_y(Tw)$ by $\xi$ and set $U=|\xi|^2$, $B=N\cdot\xi$.
		Along a paired geodesic in direction $v_i$ the chord velocity is
		$w_i=(T-I)v_i=-2(b\cdot v_i)e$. At the base point,
		$B=\ell s$, $\nabla U=-4\ell b$ and
		$\nabla B=\ell Ab-2s b$. The sum of the chord accelerations is
		$-H_yN_y+H_zN$, and $\Delta_\Sigma N=\nabla_\Sigma H_z-a^2N$
		as an ambient vector by Codazzi's identity. Differentiating $U,B$
		along an orthonormal frame of paired geodesics, we obtain
		\[
		\begin{aligned}
		\Delta U&=8|b|^2+2\ell s(H_y+H_z),\\
		\Delta B&=\ell b\cdot\nabla H_z-\ell s a^2-4 b\cdot Ab
		          -(1-2s^2)H_y+H_z .
		\end{aligned}
		\]
		Since $U/B$ agrees with the weighted length to second order at the base point,
		we obtain by differentiation
		\[
		 \begin{aligned}
		 \nabla D_*&=-2Mb/s,\qquad
		 Q=\frac{H_y-(1-2s^2)H_z-\ell b\cdot\nabla H_z}{s^2},\\
		 \Delta D_*&=a^2D+\frac{8}{Ds^2}(|Mb|^2-b\cdot Mb)+Q .
		 \end{aligned}
		\]
		These formulas also hold at $s=a_0$, since $\Gamma$ and $1/s$
		agree there up to second order.
		By \eqref{eq:one-sided-curvatures}, $0\leq M\leq L_M I$ for
		$L_M=1+D\|A\|_{\rm op}/2$. Thus $|Mb|^2\leq L_M b\cdot Mb$,
		and the gradient coefficient is at most
		$2-2/L_M\leq\min(2,aD)$. If $D\leq D'$, then by the same curvature bounds,
		$L_M\leq2$, so the coefficient is at most one.

		For $\ell<c h$ with fixed small $c$, it follows from Lemmas \ref{lem:4-2} and \ref{lem:4-4} that
		$y$ lies on the graph through $z$ at horizontal displacement $\ell b$.
		On this tangent graph the slope is bounded and $|A|\le C/h$.
		The graph formula for $A$ thus bounds its Hessian by $C/h$.
		Since the height and slope vanish at $z$, Taylor's theorem bounds the height
		at $\ell b$ by $C\ell^2/h$. Hence $s\leq C\ell/h$, so
		$N_y\cdot N=1-2s^2>0$. In this graph $|D^2H|\leq C h^{-7/2}$ by
		Lemma \ref{lem:4-4} and $|\Gamma^k_{ij}|\leq C/h$.
		By Taylor's formula, we have $H_y-H_z-\ell b\cdot\nabla H_z=O(\ell^2h^{-7/2})$.
		For $\ell\geq ch$ use the bound for $H_y$ above. Since $s=\ell/D$,
		\[
		 Q\leq C\begin{cases}
		 h^{-2}+D^2h^{-7/2},&\ell<ch,\\
		 (D/h)^2(D^{-1-\gamma_{\rm ball}}+h^{-2})+D^2h^{-9/2},&\ell\geq ch .
		 \end{cases}
		\]
		Both bounds are $O(D^{-1-\gamma})$ since $h\geq c_*D^{1-\varepsilon_*}$ and
		$\gamma=4\varepsilon_*$, $16\varepsilon_*\leq\min(\gamma_{\rm ball},1/2)$.

		\emph{The diagonal $s=0$.}
		By the graph Taylor formula used in \eqref{eq:one-sided-curvatures},
		the limiting direction $v_1$ maximizes $S=-A$ with eigenvalue
		$\lambda=S(v_1,v_1)=2/D$. In particular $aD\geq2$.
		For a smooth unit extension $V$ of $v_1$, let's define $f=S(V,V)>0$ near $z$.
		At each nearby point, using the short chords in direction $V$, we obtain the upper
		support $D_*=2/f$. Let $\lambda_i$ be the eigenvalues of $S$ in a
		principal frame starting with $v_1$. Let's define $\iota=1$ if $D\leq D'$ and
		$\iota=0$ otherwise. Choose $V$ so that its first derivatives at $z$ satisfy
		\[
		 \langle\nabla_iV,v_j\rangle=
		 \begin{cases}
		 \iota(\nabla_i S)_{1j}/(\lambda-\lambda_j),&\lambda_j<\lambda,\\
		 0,&\lambda_j=\lambda .
		 \end{cases}
		\]
		These vectors are orthogonal to $v_1$, so a smooth extension with
		these derivatives can be normalized to unit length. Differentiating $f=S(V,V)$ twice, using
		$\langle\Delta_\Sigma V,V\rangle=-|\nabla_\Sigma V|^2$ at $z$, and
		applying Simons' identity \cite[proof of Proposition~7.7, (7.26)]{OpenAIDeGiorgi}, we obtain
		\[
		 \begin{aligned}
		 \Delta f&=(\Delta S)_{11}
		   +2\iota\sum_{\lambda_j<\lambda}\frac{|\nabla S_{1j}|^2}{\lambda-\lambda_j},\\
		 (\Delta S)_{11}&=-\nabla^2 H_z(v_1,v_1)-H_z\lambda^2-a^2\lambda .
		 \end{aligned}
		\]
		For $\iota=1$, \eqref{eq:one-sided-curvatures} implies
		$\lambda_j\ge -2/D'\ge-\lambda$, so $\lambda-\lambda_j\le2\lambda$.
		For every unit top eigenvector $v$, the geodesic in direction $v$ satisfies
		$2N\cdot(Y(t)-z)/|Y(t)-z|^2
		=\lambda+t(\nabla_vS)(v,v)/3+O(t^2)\leq\lambda$
		for both signs of $t$. Here $Y''(0)=\lambda N$,
		$N\cdot Y^{(3)}(0)=(\nabla_v S)(v,v)$ and
		$|Y(t)-z|^2=t^2+O(t^4)$. The linear term must vanish.
		By Codazzi's identity, the covariant three-tensor $\nabla S$ is fully symmetric.
		It therefore vanishes on the top eigenspace by polarization. Thus $\nabla_j f=(\nabla_1 S)_{j1}$
		vanishes for $\lambda_j=\lambda$, and the sum with factor $2$
		bounds $|\nabla f|^2/\lambda$ from below. For either $\iota$ we obtain
		\[
		 \Delta(2/f)\leq a^2D+(2-\iota)|\nabla D_*|^2/D
		             +(D^2/2)|\nabla^2 H_z|+2|H_z|.
		\]
		The last two terms are $O(D^{-1-\gamma})$ by Lemma \ref{lem:4-4}.

		\emph{The range $a_0<s\leq1$.}
		Use the rotation $T$ taking $N$ to $Z/|Z|$ in $\operatorname{span}(N,e)$
		and fixing its orthogonal complement. For $\beta=0$ take $T=I$.
		For an orthonormal frame $v_i$, let's define $w_i=(T-I)v_i$ and $P_e=I-e\otimes e$.
		With $\widehat b=b/\beta$, the only moved tangent direction has
		$(T-I)\widehat b=(\cos\vartheta-1)\widehat b-\sin\vartheta N$.
		Here $|\sin\vartheta|=c_s\beta/|Z|\leq C\beta$ and
		$1-\cos\vartheta\leq C\beta^2$, since $Z\cdot N=\Gamma s+(1-s^2)\Gamma'>0$
		for small $\delta_1$. Consequently
		$|P_e w_i|\leq C\beta^2$ and $|w_i\cdot Av_i|\leq C a\beta^2$.
		To compute the trace, regard the cost as
		$C(\xi,N)=|\xi|\Gamma(N\cdot\xi/|\xi|)$.
		At the chosen pair $C_\xi=Z$, $C_N=\ell\Gamma'e$. Differentiating twice
		in the direction $(w,dN)$, we obtain
		\[
		D^2C[(w,dN),(w,dN)]
		=\ell^{-1}c_s|P_e w|^2+2\Gamma' w\cdot dN+
		\ell\Gamma''\big(e\cdot dN+\ell^{-1}P_eN\cdot w\big)^2 .
		\]
		Indeed $d|\xi|=e\cdot w$ and
		$ds=e\cdot dN+\ell^{-1}P_eN\cdot w$. We take $w=w_i$ and
		$dN=Av_i$ and sum over $i$. Adding the first derivative applied to the
		summed accelerations $-H_yN_y+H_zN$ and $\nabla_\Sigma H_z-a^2N$, we obtain
		\[
		 \begin{aligned}
		 \Delta D_*={}& |Z|H_y+(Z\cdot N)H_z+\ell\Gamma'b\cdot\nabla H_z
		                     -\ell s\Gamma'a^2\\
		 &+\sum_i\left(\ell^{-1}c_s|P_e w_i|^2+2\Gamma'w_i\cdot Av_i
		 +\ell\Gamma''[b\cdot Av_i+\ell^{-1}(P_eN)\cdot w_i]^2\right).
		 \end{aligned}
		\]
		For $a_0<s<s_0$, we have $|P_eN|=\beta$,
		$\Gamma''\beta^2\leq\eta_\Gamma$, $-s\Gamma'\leq\Gamma$ and $\ell\asymp D$.
		The first line is at most $a^2D+O(D^{-1-\gamma})$ by the curvature
		bounds above. The second is bounded by
		$C\eta_\Gamma a^2D+Ca\beta^2+C(1+\eta_\Gamma)\beta^4/D$.
		Since $c_s\geq1$, it follows from the first derivative formula that
		$\beta\leq|\nabla D_*|+C D a\beta$. As $\beta^2\leq2\delta_1$,
		\[
		 \beta^4/D\leq C\delta_1|\nabla D_*|^2/D+C\delta_1^2a^2D,\qquad
		 Ca\beta^2\leq(\eta_g/4)a^2D+C_{\eta_g}\beta^4/D .
		\]
		Choose $\delta_1$ small and then $L_\Gamma$ large as in
		Section \ref{subsec:4-1}. By these bounds, the excess is at most
		$\eta_g(a^2D+|\nabla D_*|^2/D)+O(D^{-1-\gamma})$.

		On the plateau, including $s=s_0$, we have $\Gamma=G_1$ and
		$\Gamma'=\Gamma''=0$. The same rotated upper support has $N_y=-e$ and
		$\nabla D_*=-G_1b$. For $\beta>0$ take $v_1=b/\beta$.
		Then $e=sN+\beta v_1$ and $Tv_1=sv_1-\beta N$, so
		$P_e(T-I)v_1=(1-s)Tv_1$. The rotation fixes the other tangent
		frame vectors. Thus $\sum_i|P_e w_i|^2=(1-s)^2$, also valid
		at $s=1$ where $T=I$. Substituting in the trace formula, we obtain
		\[
		    \Delta_\Sigma D_*=G_1(H_y+sH_z)+\frac{G_1}{\ell}(1-s)^2 .
		\]
		Since $D=G_1\ell$ and $|\nabla_\Sigma D_*|^2=G_1^2(1-s^2)$,
		this proves part~(2).

		For a minimizing chord $[z,y]$ with $y\ne z$ and $aD\leq1/4$,
		we have $\ell a\leq s/4$ because
		$\Gamma\geq1/s$. Hence
		$|\nabla D_*|\geq[\Gamma+(s-\ell a)|\Gamma'|]\beta\geq\beta$.
		For $s<s_0$ this is at least $g_\Gamma$. If $aD>1/4$, including
		at a diagonal minimizer, then $a^2D>1/(16D)$.
		Thus $C D^{-1-\gamma}\leq C' D^{-\gamma}
		(a^2D+|\nabla D_*|^2/D)$ in all cases of part (1).
	\end{proof}
	
	\begin{lemma}\label{lem:4-7}
		Let $N\ge2$ and let $u$ be a nonconstant solution with the
		two-sided clearing bound of Theorem \ref{thm:2-1} at $c$.
		Let $p(z)\in\{-1,1\}$ be Borel measurable on the regular centered
		level and restrict to $D_{p(z)}(z)<\infty$. For this sign we use the Borel
		choice of minimizer from Proposition \ref{prop:4-2}. Whenever the selected
		minimizer is a chord $[z,y]$ with $y\ne z$, we set $Y(z)=y$. Let
		$\mathcal P$ be a Borel set on which these chords have $s\ge s_0$ and
		$p(z)H(Y(z))>0$. If $s_0^{-1}<1.005$ and $D_{p(z)}(z)$ is
		sufficiently large on $\mathcal P$, then every Borel $b\ge0$ on $\Sigma$ satisfies
		\[
		\int_{\mathcal P} b(Y(z))\,dS_z
		\leq 1.01\int_{Y(\mathcal P)}b(y)\,dS_y .
		\]
		This applies, in particular, to a sign minimizing
		$h_p(D_p(z))$ for the continuous functions $h_p$ of Section \ref{subsec:6-3}.
		When comparing the signs, extend each cost by $h_p(+\infty)=+\infty$.
		The area estimate applies when the selected distance is finite.
		The sign $+1$ is selected on the Borel set
		$\{h_+(D_+)\le h_-(D_-)\}$, which includes ties, since the $D_p$
		are Borel and $h_p$ are continuous. The area bound applies even if
		$D_{p(z)}(z)>D_{-p(z)}(z)$.
	\end{lemma}
	\begin{proof}
		Let's define $p=p(z)$, $y=Y(z)$ and $\ell=|y-z|$. The phase ball at $y$ has
		radius $c_\Gamma D$, where $D=D_p(z)=G_1\ell$. By
		Proposition \ref{prop:4-2} and Theorem \ref{thm:2-1} with the assumed clearing,
		$y$ is regular and $0<pH(y)\leq C D^{-1-\gamma_{\rm ball}}$.
		Since $\Gamma'(s)=0$, it follows from stationarity at $y$ that $(y-z)\perp T_y\Sigma$.
		A level point inside the chord would shorten its cost at the same angle.
		Since $p\nu(z)\cdot(y-z)>0$, the open chord lies in phase $p$. Thus
		$z=y+\ell N_y$, $N_y=p\nu(y)$, and $|\nu(z)\cdot N_y|=s\geq s_0$.

		The sign $p=\operatorname{sgn}H(y)$ is determined by $y$.
		If two selected bases lie on its $N_y$-ray, the nearer one is a
		strictly shorter competitor from the farther base at the same angle.
		Thus $Y$ is injective, for either ordering of the two reaches.
		In a neighborhood of each pair the sign of $H(y)$ is fixed. The
		equation $u(y+tN_y)=c$ has $|\partial_t u(y+tN_y)|_{t=\ell}
		=|\nabla u(z)|s>0$. It defines a smooth local inverse branch
		$F(y)=y+\ell(y)N_y$ for selected pairs in that neighborhood.

		Along a unit geodesic at $y$, it follows from minimality and $\Gamma'=\Gamma''=0$
		that $\tfrac12(|y(t)-z|^2)''_{t=0}=1+\ell A_{N_y}(v,v)\geq0$.
		Thus $M=I+\ell A_{N_y}$ is positive semidefinite. For $v\in T_y\Sigma$, we have $DF(v)=Mv+d\ell(v)N_y$, so its
		orthogonal projection onto $T_y\Sigma$ equals $Mv$. Projection from
		$T_z\Sigma$ to $T_y\Sigma$ fixes their common directions. In the
		remaining direction its absolute length factor is the cosine of the angle
		between the two hyperplanes, namely $|\nu(z)\cdot N_y|=s$. For coincident
		hyperplanes this factor is one. Thus $sJ_F=\det M$, the geometric Jacobian in
		\cite[Proposition~7.7, (7.24)]{OpenAIDeGiorgi}. Since $M$ is positive semidefinite,
		by the arithmetic--geometric mean inequality we have
		\[
		 J_F=\frac{\det M}{s}\leq\frac1{s_0}
		   \left(1+\frac{\ell pH(y)}m\right)^m
		 \leq s_0^{-1}(1+C D^{-\gamma_{\rm ball}})\leq1.01
		\]
		for all sufficiently large $D$, using $s_0^{-1}<1.005$.

		Take a countable cover of the selected pairs by these inverse charts
		and assign each pair to its first chart. The base sets $\mathcal P_i$
		are Borel since $Y$ is Borel. For the branch $F_i$ on $U_i$, the image
		\[
		 Y(\mathcal P_i)=\{y\in U_i:F_i(y)\in\mathcal P_i,\ Y(F_i(y))=y\}
		\]
		is Borel, and these sets are disjoint by injectivity. By the area formula
		on each $Y(\mathcal P_i)$, we have
		$\int_{\mathcal P_i}b(Y(z))\,dS_z
		=\int_{Y(\mathcal P_i)}b(y)J_{F_i}(y)\,dS_y$.
		Summing proves the assertion.
	\end{proof}
	
	\section{Normal derivatives and interactions between neighboring sheets}\label{sec:5}
	For $y\in\Sigma_{\rm reg}=\{d=0,\ |\nabla d|>0\}$, let's define
	$\nu=\nabla d(y)/|\nabla d(y)|$ and $\varphi(y,t)=u(y+t\nu)-g(t)$.
	By the chain rule along the fixed normal,
	$\varphi_t(y,0)=g'(d(y))\nabla d(y)\cdot\nu-g'(0)$.
	Since $d(y)=0$ and $\nabla d(y)\cdot\nu=|\nabla d(y)|=\sqrt{1-r(y)}$, we have
	\[
	\varphi(y,0)=0,\qquad \varphi_t(y,0)
	=G(0)(\sqrt{1-r(y)}-1)=-\frac{G(0)r(y)}{1+\sqrt{1-r(y)}} .
	\]
	
	\subsection{The curvature bound and the domains on either side of the level}\label{subsec:5-1}
	Fix a closed ball $K_0=\overline B_d(0)$ for which
	\eqref{eq:ext-clearing-core} holds at the centered level $c$. Let's define
	$d_K(x)=\operatorname{dist}(x,K_0)$ and $a(y)=|D_\Sigma\nu(y)|$
	on $\Sigma_g=\Sigma\cap\{r<\delta\}$. For $\alpha>0$, let's define
	\[
	J(x)=\max\Big\{\sup_{y\in\Sigma_g}e^{-\alpha|x-y|}a(y)^2,\,
	\sup_{y\in X}e^{-\alpha|x-y|},\,e^{-\alpha d_K(x)}\Big\},
	\qquad b=\max(3,\lceil(m+4)/4\rceil),\quad p_0=2b .
	\]
	An empty supremum is zero. On $\Sigma_g$, for $\delta\leq 1/2$,
	\[
	 |\nabla d|=\sqrt{1-r}\geq1/\sqrt2,\qquad
	 |\nabla u|\geq G(0)/\sqrt2,\qquad
	 D_v\nu=\frac{(I-\nu\otimes\nu)D^2d\,v}{|\nabla d|}\quad(v\in T_y\Sigma).
	\]
	Thus $a^2\leq2|D^2d|^2\leq Cr$ by Lemma \ref{lem:2-4}. By definition, we have
	$0<J<\infty$ everywhere and $J\geq1$ on $X\cup K_0$.
	By the triangle inequality for $|x-v|$ and $d_K$, we have
	$J(y)\leq e^{\alpha|x-y|}J(x)$.
	
	\begin{lemma}\label{lem:5-1}
		Let's define $\beta_*=p_0\alpha$ and take $0<\delta\le1/2$.
		For positive smooth ambient $w$ with $\|\nabla\log w\|_\infty\le\beta_*/2$,
		\[
		\int_{\Sigma_g}wJ^{p_0}
		\le C\left(\int_{\Sigma_g}wa^4+\sum_{\xi\in\mathcal X}w(\xi)\right)
		+ C e^{\beta_*d} w(0).
		\]
		Here $C$ is independent of $K_0$ and $\delta$.
		For any $\gamma>0$, let's define
		$T_\gamma f(x)=\int_{\Sigma_g}e^{-\gamma|x-y|}f(y)\,dS_y$.
		If $\|\nabla\log w\|_\infty\le\gamma/2$, then $T_\gamma w\le M_\gamma w$
		with $M_\gamma$ in \eqref{eq:trace-kernel-mass}, independent of $K_0$ and $\delta$.
		This includes $T_\gamma1\le M_\gamma$.
	\end{lemma}
	\begin{proof}
		The shell $i\leq|y-x|<i+1$ meets at most
		$\omega_{m+1}[(i+1+D)^{m+1}-(i-D)_+^{m+1}]\leq C_m(1+i)^m$
		unit lattice cubes, since their interiors are disjoint and $D=\sqrt{m+1}$ is their diameter.
		For $N\geq2$, we apply \eqref{eq:phase-band-area} with a cutoff equal to one on such a cube $Q$,
		supported in the concentric ball of radius $2D$ with $|\nabla\eta|\leq C_m$,
		and obtain $|\Sigma_g\cap Q|\leq C\int(\eta+|\nabla\eta|)e_u\leq C_{m,W}$.
		Here $\delta\leq1/2$ and $e_u\leq2\|W\|_\infty$.
		For $N=1$, by Rolle's theorem applied between distinct good points, we have
		$q(c)/\sqrt2\leq |u'(y_1)|\leq \|W'\|_\infty|y_2-y_1|$,
		so the number in a unit interval is bounded as well.
		Since $|\nabla\log w|\leq\gamma/2$, the integrand on this shell satisfies
		$e^{-\gamma|x-y|}w(y)\leq e^{-\gamma i/2}w(x)$. Summing over the shells, we obtain
		\begin{equation}\label{eq:trace-kernel-mass}
			T_\gamma w(x)\le M_\gamma w(x),\qquad
			M_\gamma=C\sum_{i\ge0}(1+i)^m e^{-\gamma i/2}.
		\end{equation}
		At $y\in\Sigma_g$, $|\nabla u(y)|\geq c_0=q(c)/\sqrt2$.
		By Lemma \ref{lem:2-4} and $r\le1$, the first three derivatives of $d$
		are bounded. Since $g'=q(g)$ and $q,q',q''$ are bounded on $[-1,1]$,
		so are $g',g'',g'''$. The chain rule applied to $u=g(d)$ therefore
		implies $\|D^2u\|_\infty+\|D^3u\|_\infty\leq C_W$ (with the dimension fixed). Let's define
		$M=1+\|D^2u\|_\infty$. Center coordinates $(x',t)$ at $y$, with
		$\partial_t=\nu(y)$, and take $\rho=\min(1/4,c_0/(8M))$.
		In $|x'|,|t|\le\rho$, $|\nabla u-\nabla u(y)|\le2M\rho\le c_0/4$.
		Thus $\partial_tu\ge3c_0/4$, $|\nabla' u|\le c_0/4$ and
		$\pm(u(x',\pm\rho)-c)\ge c_0\rho/2$. Each vertical segment
		meets the level once, and its graph has slope at most
		$(c_0/4)/(3c_0/4)=1/3$. Differentiating
		$A=P D^2u P/|\nabla u|$, $P=I-\nu\otimes\nu$, we obtain
		$a+|\nabla_\Sigma A|\le C$ by the uniform $C^3$ bound above.
		Let $C_1\ge1$ bound $a+|\nabla_\Sigma A|$ on these graphs
		and define $\varepsilon=\rho/(4C_1)$. If $a(y)>0$ and
		$\operatorname{dist}(y,X)>1$, the projected radius
		$\varepsilon a(y)\le\rho/4$ lies inside the chart. A radial lift has
		length $\ell\le\sqrt{1+1/9}\,\varepsilon a(y)\le2\varepsilon a(y)<1$.
		Hence every point on this lifted radius lies in $\Sigma_g\cap B_1(y)$ and satisfies
		$a\ge a(y)-C_1\ell\ge a(y)/2$.
		The area over this subdisk is at least $\omega_m(\varepsilon a(y))^m$. Since
		$2p_0=4b\ge m+4$ and $a$ is bounded, we get
		\[
		a(y)^{2p_0}\le C a(y)^{m+4}
		\le C\int_{\Sigma_g\cap B_1(y)} a^4 .
		\]
		If $\operatorname{dist}(y,X)\le1$, a nearest $x_X\in X$ belongs to
		$\overline B_1(\xi)$ for some $\xi\in\mathcal X$ by maximality
		of the unit-separated set $\mathcal X$. Hence $|y-\xi|\le2$.
		For $v\in B_1(y)$ we have
		$e^{-\beta|x-y|}\le e^\beta e^{-\beta|x-v|}$, and for the
		nearby net point $e^{-\beta|x-y|}\le e^{2\beta}e^{-\beta|x-\xi|}$.
		In the latter case use $a(y)\le C$ for a good level point.
		Since $K_0=\overline B_d(0)$, $d_K(x)\ge|x|-d$. Taking the supremum with
		$\beta=\beta_*$, we obtain
		\[
		J(x)^{p_0}\le C T_\beta(a^4)(x)
		+ C\sum_{\xi\in\mathcal X}e^{-\beta|x-\xi|}
		+e^{\beta d-\beta|x|}.
		\]
		The balls $B_{1/2}(\xi)$, $\xi\in\mathcal X$, are disjoint and each
		contains a rational point, so $\mathcal X$ is countable.
		Multiply by $w$ and apply Tonelli and \eqref{eq:trace-kernel-mass}.
	\end{proof}
	
	At a center $z\in\Sigma_g$ with $j=J(z)<j_c<1$, let's define
	\[
	P_0=B_0\log(1/j),\qquad
	k=(j e^{C_0\alpha P_0})^{1/2}\le j^{1/4},
	\qquad 2 C_0\alpha B_0<1 .
	\]
	For $v\in\Sigma\cap B_{C_0P_0}(z)$ we have
	$J(v)\le je^{C_0\alpha P_0}=k^2\le\sqrt j<1$. Hence
	$v\notin X$ and $a(v)^2\le J(v)\le k^2$. For each fixed $l\ge0$,
	\[
	kP_0^l\le B_0^l\sup_{q\ge\log(1/j_c)}q^l e^{-q/4}
	\longrightarrow0\qquad(j_c\downarrow0).
	\]
	Since $J(z)\ge e^{-\alpha d_K(z)}$,
	\[
	C_0P_0\le C_0B_0\alpha d_K(z)<d_K(z)/2.
	\]
	Hence $\operatorname{dist}(x,\Sigma)\le|x-z|\le
	\operatorname{dist}(x,K_0)$ on this ball. The clearing bound there is
	\begin{equation}\label{eqn:5-1}
		1-pu(x)\le C_{\rm cl}e^{-\kappa_{\rm cl}\operatorname{dist}(x,\Sigma)}
		\quad(p(u(x)-c)>0),\qquad
		\kappa_{\rm cl}=\frac{\min_p\lambda_p}{4\sqrt N}.
	\end{equation}
	
	\begin{lemma}\label{lem:5-2}
		Fix a small angle $\theta>0$ and $T\ge1$. Take $C_0$ sufficiently
		large, $B_0,\alpha>0$ with $2C_0\alpha B_0<1$, and $j_c,\delta$
		sufficiently small. Let $z\in\Sigma_g$ have $0<j=J(z)<j_c$ and
		$P_0=B_0\log(1/j)>10T+30$. Use the increasing normal at $z$ as
		the vertical axis.
		\begin{enumerate}
			\item In the box $|x'|_\infty\le8P_0$, $|x_N|\le21P_0$ the
			centered level is the intersection of that box with finitely many
			graphs over the horizontal cube. The graphs have slope at most
			$\tan\theta$ and are ordered by their heights on the axis through $z$.
			\item On side $p$, let $b$ be the graph through $z$. If the next graph
			in the vertical ordering has intercept $H$ with $|H|\le20P_0$, take
			as outer face the plane lying between the graphs and equidistant
			from their tangent planes at the axis. Otherwise take the plane $x_N=2pP_0$.
			Let $\Omega_p$ be the domain between $b$ and this face over
			$|x'|_\infty<4P_0$. Every $x\in\Omega_p$ has $|x_N|<21P_0$ and
			unique normal coordinates from $b$, with projected foot $|y|_\infty\le6P_0$. It
			contains the normal segment of length $2T+3$ into side $p$ from
			each $(y,b(y))$ with $|y|\le2P_0$.
		\end{enumerate}
	\end{lemma}
	\begin{proof}
		Let's take $P=P_0$, $z=0$, $e_N=\nu(z)$. Choose $0<\vartheta\leq\theta$ with
		$9\sqrt m\tan\vartheta<1/4$. Take $L/P$ large in terms of $m,\vartheta$,
		and then require $C_0P>10L$. By the preceding bounds, $kL^2\to0$ as $j_c\downarrow0$.
		The base is a graph $b$ on $B^m_{2L}$. In fact, along the lift of a radial segment
		of length $\leq2L$, the normal turns by at most $4kL$ until the lifted length reaches $4L$.
		The lifted length is then at most $2L\sec(4kL)<3L$, so continuation in the compact
		regular level inside $\overline B_{4L}$ extends the lift over the entire segment. Indeed, writing $\pi$ for horizontal
		projection, the lift over $t\xi$ satisfies $X(0)=z$ and
		$X'(t)=(D\pi|_{T_{X(t)}\Sigma})^{-1}\xi$. The angle bound keeps the
		inverse smooth throughout the segment. By smooth dependence for this ODE,
		$X(1)$ is smooth in $\xi$ and projects to $\xi$, as required for a graph.
		For any of the graphs $X(y)=(y,f(y))$ below, the absolute value of
		$f_{ij}$ equals $\sqrt{1+|Df|^2}\,|A(\partial_iX,\partial_jX)|$.
		Thus a bounded slope and $|A|\le k$ imply $|D^2f|\le C_m k$.
		On the base $b(0)=0$ and $Db(0)=0$, so by integrating along each radius we have
		\[
		 |D^2b|\leq C_m k,\qquad |Db(y)|\leq C_m k|y|,\qquad |b(y)|\leq C_m k|y|^2 .
		\]
		For $w$ on the level with $|w'|_\infty\leq10P$, $|w_N|\leq28P$, take the unit-speed
		geodesic $X$ from $w$ with any unit tangent $v$. Since $|w|<L$, it stays in
		$B_{2L}$ for $|s|\leq L$ and continues there by compactness of the regular level
		and its unit tangent directions. From $|X''|\leq k$ and the graph bound,
		\[
		 X_N(\pm L)-b(\pi X(\pm L))=w_N\pm Lv_N+O_m(kL^2),
		\]
		where $\pi$ denotes horizontal projection. If the geodesic meets the graph, it
		stays on it by local uniqueness and continuation. Both differences then
		vanish. Otherwise their product is positive. In either case
		$L|v_N|\leq |w_N|+C_m kL^2$, so $|v_N|<\sin\vartheta$.
		Thus radial lifts over the cube
		$|x'|_\infty\leq9P$ change height by at most $9\sqrt m P\tan\vartheta<P/4$.
		Every level point there with $|x_N|\leq22P$ lifts back to an axis intercept $|H|<23P$.
		Every such intercept lifts forward over the cube, since the height stays below $28P$
		in absolute value. The graphs are ordered by uniqueness of lifts.
		The zeros of $H\mapsto u(0,H)-c$ in $[-23P,23P]$ form a compact
		set, and $|\partial_N u(0,H)|>0$ at each zero by the angle bound.
		An infinite set of zeros would accumulate at another zero in the
		closed interval, contradicting transversality there. This proves (1).

		Orient the vertical coordinate into side $p$. If the adjacent graph $b_1$ has
		intercept $0<H\leq20P$, apply Lemma \ref{lem:2-4} to its vertical chord from
		$Y=(y,b(y))$. Since $Y\in\Sigma_g$, either $r(Y)=0$ and the whole level is a plane,
		or
		\[
		 b_1(y)-b(y)\geq c_1\cos\vartheta\log(1/r(Y))
		 \geq c_1\cos\vartheta\log(1/\delta)>10T+30=:D_* .
		\]
		Let's define $t_1=x_N$ and $t_2=n\cdot((0,H)-x)$, where $n$ is the upward unit normal to $b_1$
		at its intercept. Both graphs have second derivatives bounded by $C_mk$.
		Thus $|b|+|t_2(y,b_1(y))|\leq C_mkP^2=:\eta<1$ on the inner cube. It follows that
		\[
		 (t_2-t_1)(y,b(y))\geq D_*\cos\vartheta-\eta,
		 \qquad(t_1-t_2)(y,b_1(y))\geq D_*-\eta .
		\]
		Since $\partial_N(t_1-t_2)=1+n_N>0$, the plane $t_1=t_2$ lies between the graphs.
		Its height $x_N^{\rm face}$ over $y$ satisfies
		\[
		x_N^{\rm face}=b(y)+\frac{(t_2-t_1)(y,b(y))}{1+n_N}
		\geq -1+\frac{D_*\cos\vartheta-1}{2}>0.
		\]
		A segment of length $2T+3$ along the inward unit normal stays below the plane because
		$|\nabla(t_2-t_1)|\leq2$. It stays above the base because along it
		$\frac{d}{ds}(x_N-b(\pi x))\geq\cos\vartheta-\tan\vartheta\sin\vartheta>0$.
		For $|y|\leq2P$ it stays inside the lateral cube since $2T+3<P$.
		If the horizontal face is used, $|b|+2T+3<2P$ instead. Any intervening graph
		would lift back to $0<H\leq2P+P/4<20P$, which excludes that case. Thus each
		segment stays in the indicated phase by the sign of its initial normal derivative.

		Finally $|x_N|<21P$ in $\Omega_p$ by $|b|<1$ and the bound $H+P/4$ on $b_1$.
		For $x=(x',h)$ the normal foot solves $y=F(y):=x'+(h-b(y))Db(y)$.
		By the graph bounds on $B^m_{2L}$, we have
		\[
		 |F(y)-x'|\leq(21P+C_mkL^2)C_mkL<1,\qquad
		 \|DF\|\leq C_m\{k^2L^2+(21P+C_mkL^2)k\}<1/2 .
		\]
		Thus $F$ maps the closed cube of half-side $6P$ into itself and is a contraction
		there. Every other candidate foot on the graph also lies in this cube by the
		first bound. The fixed point depends smoothly on $x$. In the original coordinates
		with the increasing normal, the signed normal coordinate is
		$t=(h-b(y))\sqrt{1+|Db(y)|^2}$, so $|t|<24P$.
		This coordinate cannot vanish in $\Omega_p$. The domain is connected and contains
		$z+s p\nu(z)$ for small $s>0$, where $t=ps$. Thus $pt>0$ on $\Omega_p$.
		Since the two graph faces over the cube are separated, the domain is Lipschitz.
	\end{proof}
	
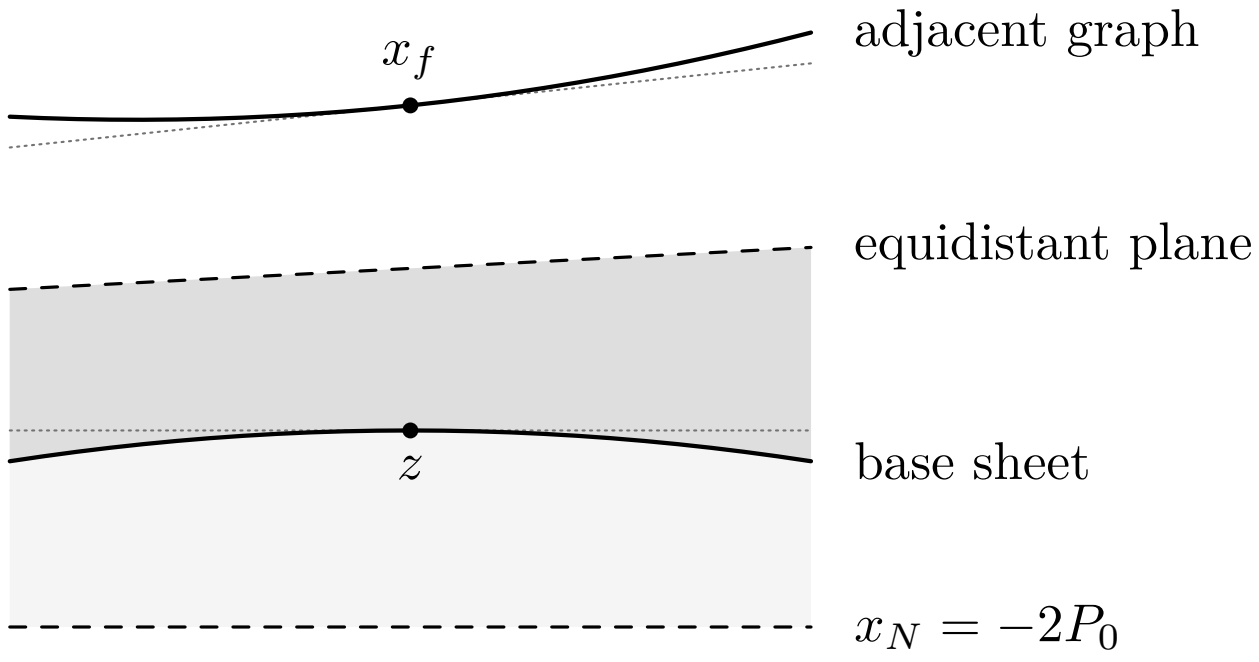
\begin{figure}[tbp]
		\centering
		\begin{tikzpicture}[x=1cm,y=1cm,>=stealth,font=\small,
			line cap=round,line join=round]
			\pgfmathsetmacro{\roofheight}{2.15}
			\pgfmathsetmacro{\roofslope}{.105}
			\pgfmathsetmacro{\midratio}{1/(1+sqrt(1+\roofslope*\roofslope))}
			\fill[black!4] (-2.65,-1.3) -- (2.65,-1.3)
			-- (2.65,{\midratio*(\roofheight+2.65*\roofslope)})
			-- (-2.65,{\midratio*(\roofheight-2.65*\roofslope)}) -- cycle;
			\fill[black!13] plot[domain=-2.65:2.65,samples=25]
			(\x,{-.029*\x*\x})
			-- (2.65,{\midratio*(\roofheight+2.65*\roofslope)})
			-- (-2.65,{\midratio*(\roofheight-2.65*\roofslope)}) -- cycle;
			\draw[black!55,densely dotted] (-2.65,0) -- (2.65,0);
			\draw[black!55,densely dotted]
			(-2.65,{\roofheight-2.65*\roofslope})
			-- (2.65,{\roofheight+2.65*\roofslope});
			\draw[thick] plot[domain=-2.65:2.65,samples=25]
			(\x,{-.029*\x*\x});
			\draw[thick] plot[domain=-2.65:2.65,samples=25]
			(\x,{\roofheight+\roofslope*\x+.029*\x*\x});
			\draw[semithick,dashed] (-2.65,{\midratio*(\roofheight-2.65*\roofslope)})
			-- (2.65,{\midratio*(\roofheight+2.65*\roofslope)});
			\draw[semithick,dashed] (-2.65,-1.3) -- (2.65,-1.3);
			\fill (0,0) circle[radius=1.5pt] node[below=1pt] {$z$};
			\fill (0,\roofheight) circle[radius=1.5pt] node[above=1pt] {$x_f$};
			\node[anchor=west] at (2.80,2.63) {adjacent graph};
			\node[anchor=west] at (2.80,1.22) {equidistant plane};
			\node[anchor=west] at (2.80,-.20) {base sheet};
			\node[anchor=west] at (2.80,-1.30) {$x_N=-2P_0$};
		\end{tikzpicture}
		\caption{The solid curves are the graph through $z$ and the adjacent graph, with
			their tangent planes shown dotted at $z$ and $x_f$. On the upper dashed face the perpendicular
			distances to these two planes agree. The lower
			dashed face is the plane $x_N=-2P_0$. Each shaded domain
			runs from the base sheet to its dashed face. The slopes are exaggerated.}
		\label{fig:5-1}
	\end{figure}

	Figure \ref{fig:5-1} shows the two choices of outer boundary.
	
	Let $y$ be tangent projection at $z$. On the base graph put
	$U_z=\{|y|<P_0\}$, $V_z=\{|y|_\infty<6P_0\}$ and
	$w_z(y)=\exp(-\kappa\sqrt{1+|y|^2})$. We use $\Omega_\pm$ with
	$|x'|_\infty<4P_0$. By the contraction estimate for the normal foot
	in Lemma~\ref{lem:5-2}, $|y-x'|<1$, so $Y=(y,b(y))\in V_z$.
	\subsection{Boundary influence from a neighboring sheet}\label{subsec:5-2}
	In the signed distance $t$ along the increasing base normal, write
	$dt^2+\gamma_t$ for the normal metric and $J_t=\det(I+tA)$.
	Subtracting $g''=W'(g)$ from the equation for $u$, we obtain
	\[
	L(u-g)=H_tG,\quad H_t=\partial_t\log J_t,\quad
	L=-\Delta+V,\qquad V=\int_0^1 W''(g+h(u-g))\,dh .
	\]
	In these coordinates $\Delta=\Delta_{\gamma_t}+\partial_t^2+H_t\partial_t$. We
	write $c_*=V-W''(g)$. On side $p$, orient the vertical axis inward and
	define $P=P_0$, $s=|t|$, $g_p(s)=p g(ps)$, $W_p(v)=W(pv)$ and $\lambda=\lambda_p$.
	The oriented solution $pu$ approaches the well $1$.
	Let $t_1=x_N$. When an adjacent graph determines the outer face, use its tangent plane at the intercept
	$x_f$ and its upward unit normal $n$. For the horizontal outer face, use the auxiliary plane through
	$x_f=4P e_N$ with $n=e_N$. Then in both cases
	\[
	t_2=n\cdot(x_f-x),\qquad
	t_1=t_2\text{ on the upper face},\qquad t_1\le t_2\quad\text{in }\Omega_p.
	\]
	The outer lateral distances are $D_{i,\pm}=8P\pm x_i$ ($1\le i\le m$).
	Let's define $d_*=\min(t_1,t_2,\min_{i,\pm}D_{i,\pm})$.
	The full comparison domain is
	$\mathcal P=\{t_1>0,\ t_2>0,\ |x'|_\infty<8P\}$.
	It contains points on both sides of the plane $t_1=t_2$.
	The upper plane has height at most
	$20P+8\sqrt mP\tan\theta\le21P$ in the adjacent-graph case
	and height $4P$ otherwise. We take $8\sqrt m\tan\theta\le1$
	and $C_0>\sqrt{64m+441}$, so every point of $\mathcal P$
	has $|x-z|\le P\sqrt{64m+441}<C_0P$.
	By the graph formula for the second fundamental form, the slope bound,
	and $a\le k$, we have $|D^2 b_i|\le C_m k$ on each graph.
	Taylor's formula therefore bounds its deviation from its tangent plane
	at the intercept by $C_m kP^2$ throughout the outer cube.
	
	For $d_*(x)>Q>2$, the ball of radius $(d_*(x)-1)/2$ lies in the
	positive phase of the oriented solution. Indeed, all its face distances
	exceed one, while the base and adjacent graphs differ vertically from their
	planes by $C_mkP^2<1$. In the first case the adjacent graph has intercept at most $20P$,
	so its plane stays below $21P$ on the outer cube. In the horizontal-face case
	the upper plane is at $4P$, and any further graph between the base
	and that plane would have an intercept in $(0,4P+8\sqrt mP\tan\theta]$
	by Lemma \ref{lem:5-2}, although the first intercept exceeds $20P$
	or is absent. Thus the ball stays in the phase reached immediately above the base graph.
	For $h=1-pu$, by \eqref{eqn:5-1} and Taylor's theorem, we have
	\[
	0\le h\le Ce^{-c d_*},\qquad \Delta h\ge\lambda^2h-Ah^2 .
	\]
	Choose $B>2A/\lambda^2$, then $Q$ so large that
	$2ABh\le B\lambda^2-A$ on $d_*>Q$. There
	\[
	(\Delta-\lambda^2)(h+Bh^2)
	\ge (B\lambda^2-A-2ABh)h^2+2B|\nabla h|^2\ge0.
	\]
	For each distance $D=t_1,t_2,D_{i,\pm}$,
	$(\Delta-\lambda^2)e^{-\lambda D}=0$ because $|\nabla D|=1$.
	On the boundary of $\{d_*>Q\}$ one such exponential equals
	$e^{-\lambda Q}$ and $h+Bh^2\le2+4B$. By comparison on this bounded
	polyhedron, the following estimate holds throughout $\mathcal P$.
	For any $d_*\le Q$ it follows directly from
	$h\le2\le2e^{\lambda Q}e^{-\lambda d_*}$. Thus we have
	\begin{equation}\label{eq:chamber-face-decay}
		1-pu\le C\Big(e^{-\lambda t_1}+e^{-\lambda t_2}
		+\sum_{i,\pm}e^{-\lambda D_{i,\pm}}\Big).
	\end{equation}
	
	In $\Omega_p$ write $x=Y+t\nu(Y)$ with $Y\in\Sigma_g$ on the base graph.
	As $|Y'|\le6\sqrt m P$, $Db(0)=0$ and $|D^2b|\le C_m k$,
	it follows from Taylor's formula that $|b(Y')|\le C_mkP^2<1$ and $|Db(Y')|\le C_mkP$.
	Thus $1-|\nu_N(Y)|=1-(1+|Db(Y')|^2)^{-1/2}\le |Db(Y')|^2/2$.
	By the vertical identity $t_1=b(Y')+s|\nu_N(Y)|$, we have
	$s\le(21P+1)\sec\theta<24P$ and
	$|s-t_1|\le C_m(kP^2+k^2P^3)\le C_mkP^2=:d_0<1$. For $t_1>0$,
	$D_{i,\pm}\ge4P\ge4t_1/21$ and $t_2\ge t_1$. Thus, by
	\eqref{eq:chamber-face-decay} and the decay of $1-g_p$ in \eqref{eqn:2-2},
	we obtain the following bound with $c=4\lambda/21$.
	For $t_1\le0$ the same bound follows from $|u|,|g_p|\le1$ and
	$e^{-ct_1}\ge1$. In both cases
	$|1-pu|+|1-g_p(s)|+|1-g_p(t_1)|\le Ce^{-c t_1}$
	with $c>0$ uniform for the prescribed angles $\theta$. On the other hand,
	the base has $Y\in\Sigma_g$, hence $r(Y)<\delta$. By estimate
	\eqref{eqn:4-4} of Lemma \ref{lem:2-4}, centered at this $Y$, we have
	$|\nabla d(Y+pv\nu(Y))-\nu(Y)|\le C\sqrt\delta\,e^{Cv}$.
	Since $d(Y)=0$, we may integrate over $0\le v\le s$ to obtain
	$|p d-s|\le C\sqrt\delta\,e^{Cs}$. Let's define
	\[
	V=\int_0^1W_p''\big(g_p(s)+h(pu-g_p(s))\big)\,dh,\qquad
	V_0(t_1)=W_p''(g_p(t_1)).
	\]
	By Lipschitz continuity of $W_p''$ and $g_p$, with $\epsilon=\sqrt\delta+d_0$,
	\begin{equation}\label{eq:chamber-coefficient}
	 |V-V_0(t_1)|\le C_1\min\{e^{-ct_1},\epsilon e^{C_2t_1}\}
	  \le C_1\epsilon^{c/(c+C_2)} .
	\end{equation}
	The last inequality follows by raising the two bounds to the powers
	$C_2/(c+C_2)$ and $c/(c+C_2)$ and multiplying. It is uniform in $t_1$.
	
	A single function of the affine height $t_1$ will control the
	Dirichlet form and the side faces. For $G_p(s)=g_p'(s)=G(ps)$, let's define
	\[
	h(s)=G_p(s)\left(1+\int_0^s\frac{1-g_p(v)}{G_p(v)^2}\,dv\right).
	\]
	Differentiating $g_p''=W_p'(g_p)$, we obtain $G_p''=V_0G_p$.
	Consequently $-[G_p^2(h/G_p)']'=-G_p h''+G_p''h=G_p$,
	so $-h''+V_0 h=1$.
	By \eqref{eqn:2-2}, $G_p(s)\asymp 1-g_p(s)\asymp e^{-\lambda s}$ for
	$s\ge0$. By the formula for $h$ and $h'=(G_p'/G_p)h+(1-g_p)/G_p$,
	we have $0<c\le h\le C$ and $|h'|\le C$ for $s\ge0$.
	Since $G_p(0)>0$, the defining formula is smooth near zero and $h(0)=G_p(0)>0$.
	By continuity the same bounds hold on $[-h_0,\infty)$ for some $h_0>0$
	common to both signs, after adjusting $c,C$. Require $d_0<h_0$ and $\|V-V_0\|_\infty\|h\|_\infty<1/2$.
	Because $t_1$ is affine, $Lh(t_1)=1+(V-V_0)h\ge1/2$. For
	$f\in C_c^1(\Omega_p)$, we have by the product rule
	\[
	Q_V(f)=\int h^2|\nabla(f/h)|^2+\int (Lh/h)f^2
	\ge (2\|h\|_\infty)^{-1}\|f\|_2^2 .
	\]
	By density and $\|\nabla f\|_2^2\le Q_V(f)+\|V_-\|_\infty\|f\|_2^2$,
	$Q_V(f)\ge c_D\|f\|_{H^1}^2$ on $H^1_0(\Omega_p)$ with
	\[
	c_D=\big[1+2\|h\|_\infty(1+\|W''\|_\infty)\big]^{-1}>0 .
	\]
	Here $\|h\|_\infty$ on $[-h_0,\infty)$ depends only on the two functions
	$g_p$ for $p=\pm1$, and $\|W''\|_\infty$ is taken over $[-1,1]$.
	Since $|t|k\le24Pk<1/2$, we have
	$|H_t|=|\sum_i\kappa_i/(1+t\kappa_i)|\le2\sqrt m\,k$.
	Thus $H_tG\in L^2(\Omega_p)$ on the bounded domain.
	By the Lax--Milgram theorem, there exists $\psi\in H^1_0(\Omega_p)$ solving $L\psi=H_tG$.
	Then $v=u-g-\psi$ satisfies $Lv=0$ with boundary trace $u-g$.
	On the base $t=0$ and $u=g(0)$, so this trace vanishes.
	
	\begin{lemma}\label{lem:5-4}
		Use the chart of Lemma \ref{lem:5-2} and assume
		\eqref{eqn:5-1} throughout $B_{C_0P_0}(z)$. Fix its slab depth $T$.
		Choose the angle $\theta$ sufficiently small, then $B_0$ sufficiently large.
		For suitably small $j_c,\delta$, the following estimate holds on either
		domain $\Omega_p$. Let $Y$ be a base point of projected coordinate
		$y$ with $|y|<3P_0/2$, and define $X=Y+t\nu(Y)$, $0\le pt\le2T$.
		For the homogeneous solution $v$ on that side,
		\begin{namedequation}{$\mathrm{T}_0$}\label{eqn:5-2}
			|v(X)|
			\le C_T\big(E_p(Y)+J(z)^{p_0}\big),\qquad
			E_p(Y)=e^{-\lambda_pD_p(Y)/G_1}.
		\end{namedequation}
		The constant is uniform in the center and in the choice of side.
	\end{lemma}
	\begin{proof}
		Let $d_{i,\pm}=4P\pm x_i$, $D_{i,\pm}=4P+d_{i,\pm}$ and
		$q_*=t_1+t_2$. Decrease $j_c$ so $d_0=C_m kP^2<\min(1,h_0)$.
		Then $t_1\ge s-d_0\ge-h_0$, so throughout $\Omega_p$ we have
		$0<c\le h(t_1)\le C$ and $|h'(t_1)|\le C$. In the average
		defining $V$, each argument is $v_\xi=(1-\xi)g_p(s)+\xi pu$, $0\le\xi\le1$.
		Since $|W_p''(v_\xi)-\lambda^2|\le\|W_p'''\|_\infty(1-v_\xi)$,
		we integrate in $\xi$ and use the bounds on $1-pu$ and $1-g_p(s)$ to obtain
		\[
		|V-\lambda^2|\le C\big(1-pu+1-g_p(s)\big)
		\le C\Big(e^{-\lambda t_1}+\sum_{i,\pm}e^{-\lambda D_{i,\pm}}\Big).
		\]
		Here we use $|s-t_1|<1$ and $t_2\ge t_1$ when $t_1>0$. If $t_1\le0$,
		the same bound holds because $1-pu+1-g_p(s)\le4\le4e^{-\lambda t_1}$.
		For any affine $q$,
		\[
		e^{\sigma q}L(e^{-\sigma q}h(t_1))
		=Lh(t_1)+2\sigma(\nabla q\cdot e_N)h'-\sigma^2|\nabla q|^2h .
		\]
		Here $Lh\ge1/2$. For $q=q_*$, $\nabla q=e_N-n$, so
		$\nabla q\cdot e_N=1-n_N=|\nabla q|^2/2$. For $q=d_{i,\pm}$,
		the two factors are zero and one. Choose $\theta$ so small that
		$2(1-\cos\theta)(\lambda\|h'\|_\infty+\lambda^2\|h\|_\infty)\le1/4$,
		and then $0<c_1\le\lambda$ with $c_1^2\|h\|_\infty\le1/4$,
		for both choices of $p$. From the identity above, we obtain
		\[
		L(e^{-\lambda q_*}h)\ge\tfrac14e^{-\lambda q_*},\qquad
		L(e^{-c_1d_{i,\pm}}h)\ge\tfrac14 e^{-c_1d_{i,\pm}} .
		\]
		Also $L(e^{-\lambda t_2})=(V-\lambda^2)e^{-\lambda t_2}$.
		Since $t_2\ge-1$ and $D_{i,\pm}=4P+d_{i,\pm}$, the negative part of
		this last expression is bounded by
		$C(e^{-\lambda q_*}+\sum_{i,\pm}e^{-c_1d_{i,\pm}})$.
		Consequently for fixed $A$ large,
		\[
		S=e^{-\lambda t_2}
		+Ah(t_1)\Big(e^{-\lambda q_*}+\sum_{i,\pm} e^{-c_1d_{i,\pm}}\Big)
		\qquad\text{satisfies }LS\ge0.
		\]
		On the base, $v=0$. On a lateral face, $|v|\le2\le CS$. On the
		remaining face $t_1=t_2$. Thus, by \eqref{eq:chamber-face-decay} and
		$|s-t_1|<1$, we have
		$|v|\le (1-pu)+(1-g_p(s))\le CS$. Test $L(CS\pm v)\ge0$ with
		$(CS\pm v)^-$. By coercivity, $|v|\le CS$ almost everywhere.
		In particular $v$ and $\Delta v=Vv$ are locally bounded. By interior
		and boundary Hölder regularity for Poisson's equation, with zero
		trace on the smooth base, the solution has a continuous representative up
		to the base \cite[Chapter 8]{GilbargTrudinger}. Hence the bound
		holds at every interior point and at $t=0$, where $v=0$.
		Since $|X-Y|\le2T$, we have $d_{i,\pm}(X)>P$ and $t_2(X)\ge t_2(Y)-2T$.
		Since $t_1\ge-1$ and $h\le C$ in $S$, we have
		\[
		|v(X)|\le C_T(e^{-c_1P}+e^{-\lambda t_2(Y)}).
		\]
		With the auxiliary plane at height $4P$, $t_2(Y)=4P-Y_N\ge4P-1$.
		When the adjacent graph determines the tangent plane, let's define $d=t_2(Y)$ and $\zeta=C_m kP^2<1$.
		Let $n_b$ be the inward base normal and $l=2T+3$.
		By Lemma \ref{lem:5-2}, we have $t_2(Y+ln_b)\ge t_1(Y+ln_b)$, so
		\[
		d\ge Y_N+l[(n_b)_N+n\cdot n_b]
		\ge -1+l(\cos\theta+\cos(2\theta))>2 .
		\]
		Also $d=n_N(H-Y_N)-n'\cdot y\le20P+1+(3P/2)\sin\theta<22P$.
		Take $C_0>\sqrt{64m+441}$ as allowed in Lemma \ref{lem:5-2}.
		Both graphs over $|x'|_\infty\le8P$ have
		$|x_N|\le20P+8\sqrt m P\tan\theta<21P$, so their portions used
		below lie in $B_{C_0P}(z)$ where $|A|\le k$.
		The graph Hessian estimate in Lemma~\ref{lem:5-2} and Taylor's
		formula bound the vertical deviation of the adjacent graph from
		its tangent plane at the intercept by $\zeta=C_m kP^2$ on this cube.
		Set $W_0=Y+dn$, a point of the tangent plane.
		Both $W_0\pm2\zeta n$ have horizontal norm at most
		$3P/2+(22P+2)\sin\theta<5P/2$.
		The height at $W_0$ differs from the intercept by at most
		$(5P/2)\tan\theta$, so the two heights have absolute value at most
		$20P+(5P/2)\tan\theta+2\zeta<21P$. Both points are in the outer box.
		Their signed distances to the plane are $\mp2\zeta$, while the
		adjacent graph differs vertically from it by at most $\zeta$. The segment
		therefore meets that graph at $Y+\ell n$ with $0<\ell\le d+2\zeta$,
		including $\ell=d$ when $\zeta=0$. The point $Y+\ell n$
		belongs to $\Sigma\setminus\{Y\}$ and the incidence is
		$n_b\cdot n\ge\cos(2\theta)>s_0$. It is therefore a competitor
		in $D_p(Y)$ with cost $\ell\Gamma(n_b\cdot n)=G_1\ell$. Hence
		\[
		e^{-\lambda t_2(Y)}\le e^{2\lambda\zeta}E_p(Y).
		\]
		Take the same $c_1$ for both signs and define $c_{\rm cap}=c_1$.
		Since $c_{\rm cap}B_0\ge p_0$,
		$e^{-c_{\rm cap}P}=J(z)^{c_{\rm cap}B_0}
		\le J(z)^{p_0}$. Combining these inequalities, we obtain \eqref{eqn:5-2}.
	\end{proof}
	
	\begin{lemma}\label{lem:5-5}
		Use the chart of Lemma \ref{lem:5-2} and assume
		\eqref{eqn:5-1} throughout $B_{C_0P_0}(z)$. There is $0<\kappa\leq1$
		depending on $m,W$ such that for each $b_\kappa>0$ one can choose $T$, then the chart constants and a
		sufficiently small upper bound on $\delta$, so that
		\begin{namedequation}{T}\label{eqn:5-3}
			\int_{U_z} w_z r^2
			\le C\int_{V_z}w_z a^4+b_\kappa\int_{V_z}w_zr^2
			+C_T\int_{V_z} w_z (E+J(z)^{p_0})^2 .
		\end{namedequation}
		Here $U_z$ is the base disk of projected radius $P_0$ and $V_z$ is the
		base graph over the cube of half-side $6P_0$. Both carry the weight
		$w_z(y)=\exp(-\kappa\sqrt{1+|y|^2})$ and the area of the base sheet.
	\end{lemma}
	\begin{proof}
		Let's define $w=w_z$ and $j=J(z)$. In $L^2(V_z,w\,dS_0)$, let's define
		$Y=\|r\|$, $Z=\|a^2\|$, $B=\|E+j^{p_0}\|$. On each side write
		$\varphi=u\circ\Phi-g=\psi+v$ with $L\psi=H_tG$, $\psi\in H^1_0(\Omega_p)$,
		$Lv=0$. Extend $w$ constantly along the base normals. By Lemma \ref{lem:5-2},
		$|t|<24P_0$. Since $C_0$ is large enough to contain the base graph over $V_z$
		in $B_{C_0P_0}(z)$, we have $|A|\le k$ there. By decreasing $j_c$, we have
		$24P_0 k<1/2$, so $|tA|<1/2$ and $dx=\det(I+tA)\,dS_0\,dt\asymp dS_0\,dt$.
		For $l=|\nabla d|\geq1/\sqrt2$ on the base, by the phase equation and the identity
		$2l d_{\nu\nu}=-\partial_\nu r$, we have
		\[
		 H=q'(c)r/l+\partial_\nu r/(2l^2),\qquad
		 H_t=\operatorname{tr}(A(I+tA)^{-1})=H-t\operatorname{tr}(A^2(I+tA)^{-1}).
		\]
		Thus $|H|\leq Cr$, $|H_t-H|\leq2|t|a^2$ by Lemma \ref{lem:2-4}. Since
		$\int_{\mathbb R}(1+t^2)G^2\,dt<\infty$, we have $\|\sqrt w H_tG\|_{L^2(dx)}\leq C(Y+Z)$.
		For $b=\sqrt w$, $|\nabla b|\leq C_m\kappa b$ by $\|(I+tA)^{-1}\|\leq2$.
		Testing with $b^2\psi$ and using the preceding bound on the Dirichlet form, we obtain
		\[
		 c_D\|b\psi\|_{H^1}^2\leq Q_V(b\psi)=\int b^2\psi H_tG+\int|\nabla b|^2\psi^2
		 \leq C(Y+Z)\|b\psi\|_2+C_m\kappa^2\|b\psi\|_2^2 .
		\]
		Choose $\kappa$ so $C_m\kappa^2\leq c_D/2$ and
		$\|\nabla_{\gamma_0}\log w\|_\infty\leq\sqrt{m_W}/2$, where $m_W$ is the gap
		of $P$ in Section \ref{subsec:2-2}. Both constants are independent of $T$.
		Absorbing the last term, we obtain $\|\psi\|_{H^1(w)}\leq C(Y+Z)$ on the whole domain.

		On the one-sided slabs $S=\{|y|<4P_0/3,\ 0<\pm t<3T/2\}$ we also have
		\[
		 \|\psi\|_{H^2(S,w)}\leq C_T(Y+Z),\qquad \|v\|_{H^2(S,w)}\leq C_T B .
		\]
		Indeed, on the larger slabs $|y|<3P_0/2$, $|t|<2T$, we integrate the estimate of
		Lemma \ref{lem:5-4} to obtain $\|v\|_{L^2(w)}\leq C_T B$. We then apply the interior or
		zero-Dirichlet estimate $\|f\|_{H^2}\leq C_T(\|Lf\|_2+\|f\|_2)$ on fixed-radius
		patches, evaluating the right-hand side on patches of twice the radius \cite[Chapter 9]{GilbargTrudinger}.
		By Lemma \ref{lem:5-2} the only boundary reached by these patches is the base,
		where both traces vanish. To bound the chart constants, we use the identity
		$A=l^{-1}D^2d|_{T\Sigma}$, from which we obtain $|A|+|\nabla A|\leq C\sqrt\delta$ by
		Lemma \ref{lem:2-4}. Moreover, the normal map has tangential differential $I+tA$.
		The weight is comparable to its value at the center throughout each doubled patch. Since these patches have bounded overlap, summation proves the claims.

		Take $\chi=\alpha(y)\theta(t)$, equal to one on $|y|\leq P_0$, $|t|\leq T$ and
		supported in $|y|<4P_0/3$, $|t|<3T/2$, by rescaling fixed smooth cutoffs.
		For $M_0=-\Delta_{\gamma_0}-\partial_t^2+W''(g)$ and $\Psi=\chi\varphi$, subtracting the equations, we obtain
		\[
		\begin{split}
		 M_0\Psi&=\alpha HG+q,\\
		 q&=\chi(H_t-H)G+\alpha(\theta-1)HG+[M_0,\chi]\varphi\\
		 &\quad+\chi\{H_t\partial_t+\Delta_{\gamma_t}-\Delta_{\gamma_0}-c_*\}\varphi .
		\end{split}
		\]
		We now use the product norm $L^2(w\,dS_0\,dt)$. In this norm the first two terms in $q$ are bounded by
		$CZ+Ce^{-\lambda_0T}Y$, where $\lambda_0=\min_p\lambda_p$.
		For $B_t=(I+tA)^{-2}$, the tangential Laplacian is
		$\Delta_{\gamma_t} f=J_t^{-1}\operatorname{div}_{\gamma_0}
		(J_t B_t\nabla_{\gamma_0}f)$. When $|t|a\le1/2$, we differentiate
		the inverse and the determinant to obtain
		\[
		|B_t-I|\le C|t|a,\qquad
		|\nabla B_t|+|\nabla\log J_t|\le C_m |t|\,|\nabla A|.
		\]
		Here derivatives on the right use $\gamma_0$. Thus
		\[
		|(\Delta_{\gamma_t}-\Delta_{\gamma_0})f|
		 \le C_m |t|\big(a|\nabla^2 f|+|\nabla A|\,|\nabla f|\big).
		\]
		On the cutoff support these coefficients and $H_t$ are bounded
		by $C_T\sqrt\delta$. Integrating \eqref{eqn:4-4} along the normal at the
		base point $y$, we obtain $|d(y+t\nu)-t|\leq C_T\sqrt\delta$.
		Since $W''$ and $g$ are Lipschitz, the same bound holds for $|c_*|$.
		The commutator is $-2\nabla\chi\cdot\nabla\varphi-(\Delta\chi)\varphi$ in the
		product metric. In projected coordinates the slope and curvature bounds control
		the first derivatives of $\gamma_0$ and $\gamma_0^{-1}$ independently of $T$.
		By the divergence formula, we have
		$|\Delta_{\gamma_0}\alpha|\le C(P_0^{-2}+P_0^{-1})$.
		With the rescaled bounds on $\theta',\theta''$, the commutator coefficients
		are bounded by $C(P_0^{-1}+T^{-1})$ with $C$ independent of $T$.
		Use the whole-domain $H^1(w)$ bound for its $\psi$ term and the slab bounds for
		all remaining derivatives. Combining these estimates, we obtain
		\[
		 \|q\|\leq CZ+C_T B+\epsilon(Y+Z),\qquad
		 \epsilon=C_T\sqrt\delta+C(P_0^{-1}+T^{-1}+e^{-\lambda_0T}).
		\]

		Let's define $D=\partial_t-G'/G$, $D^*=-\partial_t-G'/G$, $v_0=D\Psi$.
		The function $\Psi=\chi(u\circ\Phi-g)$ is smooth through $t=0$.
		In particular, $\varphi(y,0)=0$ and
		\[
		\partial_t\varphi(y,0^+)=\partial_t\varphi(y,0^-)
		=G(0)(\sqrt{1-r(y)}-1).
		\]
		Since $D(\alpha HG)=0$, $D^*D=-\partial_t^2+W''(g)$ and $DD^*=P$,
		we have $(-\Delta_{\gamma_0}+DD^*)v_0=Dq$ in distributions across
		$t=0$. The test $wv_0$ has compact support and $w$ is independent
		of $t$, so $\langle Dq,wv_0\rangle=(q,D^*v_0)_w$. Hence
		\[
		\begin{split}
		 X^2&:=\|\nabla_{\gamma_0}v_0\|^2+\|D^*v_0\|^2\\
		 &=(q,D^*v_0)_w-(v_0\nabla_{\gamma_0}\log w,\nabla_{\gamma_0}v_0)_w
		 \leq\|q\|X+X^2/4 ,
		\end{split}
		\]
		using $\sqrt{m_W}\|v_0\|\leq\|D^*v_0\|$ and the choice of $\kappa$.
		Since $G'/G$ is bounded, we now have $\|v_0\|+\|\partial_t v_0\|\leq C\|q\|$.
		At $t=0$, $\varphi=0$ and $\partial_t u=G(0)\sqrt{1-r}$. Hence
		\[
		 \frac{G(0)^2}{4}\int_{U_z}wr^2\,dS_0
		 \leq\int w|v_0(y,0)|^2\,dS_0
		 \leq 2\|v_0\|\|\partial_t v_0\|\leq C\|q\|^2,
		\]
		where the middle estimate integrates $-\partial_t(v_0^2)$ for $t>0$.
		Choose $T$ large, then the chart constants, and finally $j_c,\delta$ small. Since
		$P_0\geq B_0\log(1/j_c)$, we can make $\epsilon\leq1$ and the coefficient of $Y^2$
		after squaring at most $b_\kappa$. This proves \eqref{eqn:5-3}.
	\end{proof}
	
	\subsection{The contribution from each well}\label{subsec:5-3}
	\begin{lemma}\label{lem:5-6}
		Use the chart of Lemma \ref{lem:5-2} and assume
		\eqref{eqn:5-1} throughout $B_{C_0P_0}(z)$. Fix
		$0<\omega<\min(1/4,1/(32\sqrt m))$ and take the chart angle so small that
		$\omega+\sqrt m\sin\theta<\min(1,2\cos\theta)$. Choose $B_0$ sufficiently large, then
		$0<\alpha<(2C_0B_0)^{-1}$, and finally $j_c,\delta$ sufficiently
		small. Each side of every chart then satisfies
		\[
		E_p(z)\leq C\bigl(r(z)+J(z)^b\bigr),\qquad
		E_p=e^{-\lambda_pD_p/G_1}.
		\]
		Here $b=p_0/2$.
	\end{lemma}
	\begin{proof}
		Write $j=J(z)$ and $P=B_0\log(1/j)$.
		If $j\ge j_c$, then $E_p(z)\le j_c^{-b} j^b$. The claim also holds directly
		if $E_p(z)\le j^b$. Assume therefore that $j<j_c$ and $E_p(z)>j^b$. Choose $B_0>4G_1 b/(\omega\min_p\lambda_p)$. Then
		\[
		D_p(z)< bG_1\lambda_p^{-1}\log(1/j)<\omega P/4 .
		\]
		We orient the $p$-side upward with $z=0$, $e=e_N$ and use the solution
		$pu$, the potential $W_p(v)=W(pv)$ and the heteroclinic
		$g_p(s)=p g(ps)$. Its centered value is $pc$, its phase is $pd$,
		and $g_p'(0)=G(0)$. Below $u,d,W,g,q,G$ denote these oriented
		quantities, and $\lambda=\lambda_p$. In the infimum
		defining $D_p$, we choose a point
		$y\in\Sigma\setminus\{0\}$ with $e\cdot y>0$ and weighted length
		$C(y)<D_p+\varepsilon<\omega P/2$. Since $\Gamma(s)\ge1/s$ and
		$s=y_N/|y|$, we have $|y|<\omega P/2$. The base graph satisfies
		$b_0(0)=0$ and $Db_0(0)=0$ in these coordinates. Along the segment $[0,y']$
		we have $|A|\le k$ and $|Db_0|\le\tan\theta$. By the graph formula for
		the second fundamental form, $|D^2b_0|\le C_m k$. By Taylor's theorem
		$b_0(y')\le C_m k|y'|^2$. Since $kP\ll1$, we have
		\[
		y_N\ge |y|^2/C(y)>2|y|^2/(\omega P)>C_m k|y'|^2\ge b_0(y').
		\] By the ordering of
		Lemma \ref{lem:5-2}, the graph through $y$ has an intercept
		$0<H_y\le y_N+|y'|\tan\theta<\omega P$. By Lemma~\ref{lem:5-2},
		there are only finitely many such intercepts. The smallest positive one
		determines the adjacent graph $b_f$.
		Let $H<\omega P$ denote the intercept of $b_f$ and $n$ its upward normal there.
		Let's define $\ell=n_NH$, $t_1=x_N$, $t_2=\ell-n\cdot x$, and $\zeta=C_m kP^2<1$.
		Over $|x'|_\infty\le8P$ the two graphs have
		$|x_N|\le H+8\sqrt m P\tan\theta<21P$.
		Since $C_0>\sqrt{64m+441}$, these portions of the graphs lie inside $B_{C_0P}(z)$.
		There $r<\delta$ and, by the graph Hessian bound in
		Lemma~\ref{lem:5-2}, $|D^2b_f|\le C_m k$.
		By Taylor's theorem on $b_f$ and the inequalities $b_f(y')\le y_N$ and $\Gamma\ge G_1$, we have
		\[
		\ell\le n\cdot(y',b_f(y'))+\zeta\le |y|+\zeta
		\le (D_p+\varepsilon)/G_1+\zeta .
		\]
		Let $\varepsilon\downarrow0$. It remains to show $e^{-\lambda\ell}\le Cr(z)$.
		
		\emph{Comparison across the gap.}
		For $P_e=q(u)-\partial_eu$, let's define
		$V_e=W''(u)+2(-q(u)q''(u))^+$ and $V_+=(V_e-\lambda^2)^+$.
		By \eqref{eqn:2-7} and $0\le qr\le2P_e$,
		$\mathcal L_*P_e\ge0$ for $\mathcal L_*=-\Delta+\lambda^2+V_+$.
		Use $\Omega=\{t_1,t_2>Q,\ |x'|_\infty<P\}$ with $Q>2$ fixed below.
		Here $t_2<\ell+\sqrt mP|n'|<P$ and
		$x_N\le(\ell+\sqrt mP|n'|)/n_N<2P$.
		Since $Q>0$ and $P<8P$, $\Omega\subset\mathcal P$ on both sides
		of the midplane, so \eqref{eq:chamber-face-decay} holds throughout $\Omega$.
		In these oriented variables $|W''(u)-W''(1)|\le\|W'''\|_\infty(1-u)$ and
		$|q(u)q''(u)|\le\|q'\|_\infty\|q''\|_\infty(1-u)$.
		Thus $V_+\le C(1-u)$ and
		\[
		V_+\le C(e^{-\lambda t_1}+e^{-\lambda t_2}+e^{-7\lambda P})
		\le C(e^{-\lambda t_1}+e^{-\lambda t_2}).
		\]
		On $t_2=Q$, $|(x+Qn)'|_\infty\le P+Q<8P$ for small $j_c$.
		Let $Y_f$ be the point on the adjacent graph with this horizontal
		coordinate. Since $x+Qn$ is on the tangent plane,
		$|Y_f-(x+Qn)|\le\zeta$ and $|x-Y_f|\le Q+1$.
		Here $r(Y_f)<\delta$ and $d(Y_f)=0$. In the oriented coordinates
		$u-u(0)>0$ just above the base since $\partial_eu>0$ there.
		It stays positive up to the adjacent graph, because there is no
		intervening level. Thus $\partial_eu(Y_f)\le0$. By regularity and
		the slope bound, we have $\nu(Y_f)\cdot e\le-\cos\theta$.
		Apply \eqref{eqn:4-4} of
		Lemma \ref{lem:2-4} in $B_{Q+1}(Y_f)$ and use $|\nabla d|\le1$ to obtain
		\[
		\partial_e d(x)\le-\cos\theta+C_Q\sqrt\delta<0,\quad
		|d(x)|\le Q+1,\quad P_e(x)\ge c_Q:=\min_{|s|\le Q+1}G(s)>0 .
		\]
		
		Fix $0<a<\lambda/2$ and define $f=1+e^{-a(t_2-Q)}-2e^{-a(t_1-Q)}$.
		For $\mathcal D=\Delta+2\lambda n\cdot\nabla$,
		\[
		\mathcal D f=a(2\lambda+a)e^{-a(t_2-Q)}
		+2a(2\lambda n_N-a)e^{-a(t_1-Q)}\ge 2V_+
		\]
		once $Q$ is large, since $n_N\ge\cos\theta$. As $f\le2$,
		$\mathcal L_*(e^{-\lambda(t_2-Q)}f)
		=e^{-\lambda(t_2-Q)}(V_+f-\mathcal Df)\le0$.
		Each lateral face distance $d_{i,\pm}=P\pm x_i$ satisfies
		$\mathcal L_*e^{-\lambda d_{i,\pm}}=V_+e^{-\lambda d_{i,\pm}}\ge0$.
		By comparison, we therefore have throughout $\Omega$
		\[
		P_e\ge c_Q\left[\tfrac12e^{-\lambda(t_2-Q)}f
		-\sum_{i,\pm}e^{-\lambda d_{i,\pm}}\right].
		\]
		Indeed the bracket is $\le1$ on $t_2=Q$, $\le0$ on $t_1=Q$
		because $f\le0$, and $\le0$ on each lateral face.
		
		Choose $B=(\log4)/a$ and $x_0=(Q+B)e$. We can require
		$\ell>2Q+B+1$. Otherwise, $H\le(2Q+B+1)/\cos\theta$ and
		by \eqref{eqn:4-4} at $z$, we would have $\partial_e d>1/2$ on $[0,He]$,
		contrary to $d(He)=d(0)=0$. Then $x_0\in\Omega$, $f(x_0)\ge1/2$.
		Since $\ell<\omega P$, we may bound the lateral terms at $x_0$ to obtain
		\[
		P_e(x_0)\ge c_Q(e^{-\lambda\ell}/4-2m e^{-\lambda P})
		\ge (c_Q/8)e^{-\lambda\ell}
		\]
		for large $P$. Finally $|\nabla P_e|\le CP_e$ by Lemma \ref{lem:2-4}, so
		$P_e(x_0)\le e^{C(Q+B)}P_e(0)$ and
		$P_e(0)=G(0)r(0)/(1+\sqrt{1-r(0)})$. The required bound follows.
	\end{proof}
	
	\begin{lemma}\label{lem:5-7}
		Let $m\ge3$ and suppose the nonconstant solution $u$ satisfies
		\eqref{eq:ext-clearing-core} with the closed ball $K_0$ used above.
		Let's define $r=1-|\nabla u|^2/q(u)^2$ and $E=\max_{p=\pm1}E_p$, and let $\mathcal X$ be the maximal
		unit-separated net of $X=\Sigma\setminus\Sigma_g$.
		For a positive smooth ambient weight $w$ integrable on $\Sigma_g$, write
		$A_w=\int wa^4$, $J_w=\int wrE$, $Z_w=\int w(r^2+E^2)$ and
		$N_w=\sum_{\xi\in\mathcal X}w(\xi)$.
		There exist $D_m,\delta_0,\Lambda_0>0$, depending only on $m,W$ and
		the fixed trace and clearing parameters, such that for
		$\delta\le\delta_0$ and $\|\nabla\log w\|_\infty\le\Lambda_0$,
		\begin{equation}\label{eq:weighted-trace}
			Z_w\le D_m(A_w+J_w+N_w)+C_{K_0}w(0) .
		\end{equation}
		The same $D_m$ works under further decreases of $\delta$ and is fixed
		before $\epsilon_0$ in Lemma \ref{lem:6-6}.
	\end{lemma}
	\begin{proof}
		By Lemma \ref{lem:1-2}, we have $|u|<1$, so the relative derivative
		estimates of Lemma \ref{lem:2-4} apply. The unit-area bound for
		$r<1/2$ also bounds the area of $r<\delta$
		for every $\delta\le1/2$. Fix $\kappa$ as in
		Lemma \ref{lem:5-5}. On the base graph above
		$|y|\le1$, $|x-z|\le\sqrt2$, $w_z(y)\ge e^{-\sqrt2}$, and
		$r(x)\ge e^{-C\sqrt2}r(z)$ by Lemma \ref{lem:2-4}.
		Its area is at least $\omega_m$. With
		$C_*=\omega_m^{-1}e^{(1+2C)\sqrt2}$ and $\gamma=\kappa/\sqrt2$,
		every chart satisfying these hypotheses with $P_0>1$ obeys
		\[
		r(z)^2\le C_*\int_{U_z}w_zr^2,\qquad
		w_z(y)\le e^{-\gamma|x-z|}\quad(x\in V_z),
		\]
		since $|x-z|\le\sqrt2|y|$ throughout $V_z$.
		
		Choose $b_\kappa$ with $C_* b_\kappa M_\gamma<1/4$, using
		the kernel bound in Lemma \ref{lem:5-1}, then $T$ as in Lemma \ref{lem:5-5}.
		Take the angle $\theta$ as in Lemma \ref{lem:5-4}, with
		$\theta\le(100\sqrt m)^{-1}$ and $\cos(2\theta)>s_0$.
		Choose $C_0$ as in Lemma \ref{lem:5-2}, with $C_0>\sqrt{100m+784}$.
		Take $B_0$ large enough to satisfy both
		Lemmas \ref{lem:5-4} and \ref{lem:5-6}, then choose
		\[
		0<\alpha<(2C_0B_0)^{-1},
		\qquad \Lambda_0=\tfrac12\min(\gamma,p_0\alpha).
		\]
		These choices are independent of $K_0$ and precede $j_c,\delta$.
		
		For $j=J(z)<j_c$, by our choice of $P_0$, we have
		$P_0\ge B_0\log(1/j_c)$ and $k\le j^{1/4}$.
		The full comparison polyhedron lies in $|x'|_\infty\le8P_0$,
		$|x_N|\le21P_0$. Its unit patches and fixed-depth neighborhoods
		of radius $Q+1$ in the interaction proof lie in $|x'|_\infty<10P_0$,
		$|x_N|<28P_0$ once $P_0>Q+2$. This enlarged box is contained in
		$B_{P_0\sqrt{100m+784}}(z)\subset B_{C_0P_0}(z)$, where
		\eqref{eqn:5-1} holds. Indeed, by the construction of the envelope, this
		inequality holds on the entire ball $B_{C_0P_0}(z)$, as required by the clearing
		hypothesis of Lemmas \ref{lem:5-4}--\ref{lem:5-6}.
		Thus, after decreasing $j_c$ and then $\delta$, we may apply all
		the local estimates.
		Apply \eqref{eqn:5-3} to each such center. At $x\in V_z$, by the
		slope bound, we have $|x-z|\le6\sqrt m P_0\sec\theta<C_0P_0$,
		so $r(x)<\delta$ by the envelope bound and $V_z\subset\Sigma_g$.
		Multiply by $C_*$ and enlarge its nonnegative integrals to $\Sigma_g$
		using $w_z\le e^{-\gamma|x-z|}$.
		The contribution of $j^{2p_0}$ is at most $M_\gamma j^{p_0}$, since
		$T_\gamma1\le M_\gamma$ and $j<1$. By Modica's bound, $0\le r\le1$.
		For each $y\in\Sigma\setminus\{z\}$ with positive incidence,
		$|y-z|\Gamma(s)\ge0$. Thus $D_p\ge0$ and
		$0\le E\le1$, also for an empty infimum. Hence on $j\ge j_c$,
		$r^2,E^2\le1\le j_c^{-p_0}j^{p_0}$ and
		$\int wr^2\le\int w<\infty$. Consequently
		\[
		\begin{aligned}
			r^2&\le Cj^{p_0}+C T_\gamma(a^4+E^2)+C_*b_\kappa T_\gamma(r^2),\\
			E^2&\le C(rE+j^{p_0}).
		\end{aligned}
		\]
		Indeed $E\le C(r+j^{p_0/2})$ by Lemma \ref{lem:5-6}. Multiplying
		by $E$ and applying Young's inequality, we obtain $E^2\le C(rE+j^{p_0})$.
		By Tonelli and \eqref{eq:trace-kernel-mass}, $\int wT_\gamma f
		=\int fT_\gamma w\le M_\gamma\int wf$ for $f\ge0$. Thus
		\[
		\tfrac34\int wr^2\le C\int w(j^{p_0}+a^4+E^2),\qquad
		Z_w\le C\left(A_w+J_w+\int wJ^{p_0}\right).
		\]
		By Lemma \ref{lem:5-1}, we obtain \eqref{eq:weighted-trace}.
		As $\delta$ decreases, we keep $j_c,T$ and all other numerical bounds fixed
		and continue to take $P_0(z)=B_0\log(1/J(z))$.
		The bounds on $\{J\ge j_c\}$ use only $j_c^{-p_0}$. For $M_\gamma$ we use
		the area bound with $\delta=1/2$. The factor absorbed on the left
		is $C_*b_\kappa M_\gamma<1/4$. The change
		of $X$ with $\delta$ enters the right side through $N_w$.
	\end{proof}

	\section{Stability and integral curvature estimates}\label{sec:6}
	Lemma \ref{lem:5-7} estimates the phase and interaction moment $Z_R$.
	Here we use exterior stability to estimate the curvature moment $A_R$ and
	the weighted count $N_R$ of excluded points. We combine these estimates
	at the end of the section to prove Proposition \ref{prop:4-1}.
	
	\subsection{Stability test functions near and away from the regular level}\label{subsec:6-1}
	
	Set $s_X=\operatorname{dist}(\cdot,X)$, with $s_X=+\infty$ if $X=\varnothing$.
	Write $w=\chi^2$, $N_\chi=N_R$, $\beta(d)=q(u)q''(u)$ and
	$\lambda_0=\min_{p=\pm1}\sqrt{W''(p)}>0$.
	As in Section~\ref{subsec:4-1}, let $\Sigma=\{d=0\}$ and
	$\Sigma_g=\{z\in\Sigma:r(z)<\delta\}$ with $0<\delta\le1/2$.
	On $\Sigma_g$, $|\nabla u|=G(0)\sqrt{1-r}>0$ and $\nu=\nabla u/|\nabla u|$.
	Restricting $D^2u=G(d)D^2d+G'(d)\nabla d\otimes\nabla d$ to $T_z\Sigma$, we obtain
	\[
	 A=\frac{D^2u|_{T_z\Sigma}}{|\nabla u|}=\frac{D^2d|_{T_z\Sigma}}{|\nabla d|},
	 \qquad a^2=|A|^2=\sum_i\kappa_i^2,\qquad S=(a^2+I_T)/2 .
	\]
	In the notation of Theorem \ref{thm:3-1}, since $F=q(u)r$, we have
	\[
	 I_T(z)=\frac1{\sigma}\int_{-T}^T [(-q''(u))q(u)^3r](z+t\nu)\,dt,\qquad
	 C_{p,T}(z)=\frac{\lambda_p G(pT)}{\sigma}(q(u)r)(z+pT\nu)\geq0 .
	\]
	For $0<\eta<1/4$, first fix $T\geq P_*(N,W,\eta)$, then the disk radius
	$S_d=S(T,\eta)$ in $T_z\Sigma$, then take $r$ sufficiently small.
	By Theorem \ref{thm:3-1}(1), we have $0\leq c_Ir(z)\leq I_T(z)\leq C_T r(z)$.
	
	\begin{lemma}\label{lem:6-1}
		Let $N\geq2$ and let $u$ be a bounded entire solution of
		\eqref{eqn:1-2} for $W$ satisfying (W1) and (W2).
		Fix $\eta>0$ and $0<\alpha<1/4$. For $T$ sufficiently large
		and $\delta$ sufficiently small there are $a_*>0$ and $C<\infty$
		such that at each $z\in\Sigma_g$, with $a(z)^2=|A(z)|^2=\sum_i\kappa_i(z)^2$,
		$\Phi(z,s)=z+s\nu(z)$, $J_s=\det(I+sA)$ and
		a smooth cutoff $0\leq\gamma=\gamma(|s|a)\leq1$ supported in
		$|s|a<\alpha$ and equal to one for $|s|a\leq\alpha/2$, one has
		\begin{namedequation}{J1}\label{eqn:6-1}
			\begin{aligned}
				\mathcal D_s&=J_s'GG'+[W''(g)-W''(u\circ\Phi)]G^2J_s,\\
				\int\gamma^2\mathcal D_s\,ds&\geq(1-\eta)\sigma S(z),&
				\int\gamma^2|\mathcal D_s|(1+|s|)e^{a_*|s|}\,ds&\leq C r(z).
			\end{aligned}
		\end{namedequation}
		The same base point satisfies
		\[
		 |H(z)|\le Cr(z),\qquad |A(z)|+|\nabla_\Sigma A(z)|\le C\sqrt{r(z)} .
		\]
		For each $\epsilon>0$ and $p=\pm1$, there is a fixed well
		neighborhood $1-pu<b$ in which, for every unit $e$ with $P_e>0$,
		\begin{equation}\label{eqn:6-2}
			|\nabla\log P_e|\leq\lambda_p+\epsilon .
		\end{equation}
		For $e=\nu(z)$ and $z\in\Sigma_g$, after reducing $\delta$
		in terms of $\epsilon$, along the full ray towards the $p$ well,
		\begin{equation}\label{eqn:6-3}
			P_e(z+pt\nu(z))+|u(z+pt\nu(z))-g(pt)|
			\leq C_\epsilon r(z)e^{(\lambda_p+\epsilon)t}
			\qquad(t\geq0).
		\end{equation}
		These conclusions require no stability hypothesis.
	\end{lemma}
	\begin{proof}
		\emph{Growth along a ray.}
		By Lemma \ref{lem:1-2}, a nonconstant solution takes values in $(-1,1)$.
		Thus $d=g^{-1}(u)$, $r=1-|\nabla d|^2$ and $B=D^2d$ in
		Lemma \ref{lem:2-4} are defined everywhere. We use
		$G=g'=q(g)$, $\sigma=\int G^2$ and, by \eqref{eqn:2-2},
		$c e^{-\lambda_pt}\le G(pt)\le C e^{-\lambda_pt}$ for $t\ge0$.
		By the one-sided smoothness of $q$ at the wells, we have
		$\sup_{[-1,1]}|q''|<\infty$.
		For $P_e>0$, it follows from equation \eqref{eqn:2-7} that
		\[
		\frac{\Delta P_e}{P_e}=W''(u)-\beta(d)\frac{q(u)r}{P_e},
		\qquad 0\le q(u)r/P_e\le2 .
		\]
		If $u(x_j)\to p$, then $u(x_j+\cdot)\to p$ locally uniformly.
		For nonconstant solutions, this follows from $|\nabla d|\le1$ and $p d(x_j)\to\infty$.
		Thus the displayed coefficient tends to $\lambda_p^2$ locally uniformly,
		also for varying unit directions $e_j$, since $\beta(d)=q(u)q''(u)$.
		The normalized translates $P_{e_j}(x_j+\cdot)/P_{e_j}(x_j)$
		have, by Harnack and interior $W^{2,k}$ estimates ($k>N$), a positive
		$C^1_{\rm loc}$ limit along a subsequence. It solves $\Delta v=\lambda_p^2v$
		and $v(0)=1$. The function $h(x,t)=e^{\lambda_p^2t}v(x)$ is a
		positive solution of the heat equation on $\mathbb R^N\times(0,\infty)$.
		By the Li--Yau gradient estimate on complete manifolds of nonnegative
		Ricci curvature \cite[Theorem 1.3(i)]{LiYau1986}, we have
		\[
		|\nabla\log v|^2-\lambda_p^2
		=|\nabla\log h|^2-\partial_t\log h\leq\frac{N}{2t}.
		\]
		Letting $t\to\infty$, we obtain $|\nabla\log v|\leq\lambda_p$.
		Convergence of the gradients at zero excludes any sequence violating
		\eqref{eqn:6-2}.
		For a constant well solution, $P_e=0$. At the middle equilibrium, $\Sigma_g$
		and the two well neighborhoods are empty. If $r(z)=0$, then by the rigidity
		clause of Lemma \ref{lem:2-4}, we have $d(x)=e\cdot(x-z)$ with
		$e=\nu(z)$. Hence $1-\partial_e d=P_e=0$, $u(z+se)=g(s)$,
		$A=0$, $J_s=1$, and $r=I_T=\mathcal D_s=0$. This proves
		\eqref{eqn:6-1} and \eqref{eqn:6-3} in that case.
		Now suppose $r_0=r(z)>0$ and take $e=\nu(z)$.
		
		Orient the ray toward $p$ by taking $v(t)=p u(z+pte)$,
		$g_p(t)=p g(pt)$ and $q_p(v)=q(pv)$. Since $d(z)=0$ and
		$|\nabla d|\le1$, we have $p d(z+pte)\le t$ and hence
		$v(t)=g_p(p d(z+pte))\le g_p(t)$.
		The difference $h=g_p-v$ and the function $P(t)=P_e(z+pte)$ satisfy
		\[
		h'=B(t)h+P,\quad B(t)=\int_0^1q_p'(v+\theta h)\,d\theta,\quad
		h(0)=0,\quad P(0)=\frac{q(g(0))r_0}{1+\sqrt{1-r_0}} .
		\]
		Choose $b>0$ so $q_p'\le0$ and \eqref{eqn:6-2} holds with loss
		$\epsilon$ when $1-v<3b$. Fix $T_b$ with $1-g_p<b$ for $t\ge T_b$.
		On $[0,T_b]$, it follows from $|P'|\le CP$ and $|B|\le\|q'\|_\infty$ that
		$P+h\le C_b r_0$. Choose $\delta<b/C_b$. Then $h(T_b)<b$, so
		$1-v(T_b)=1-g_p(T_b)+h(T_b)<2b$.
		Until the first exit from $1-v<3b$,
		\[
		P(t)\le C_b r_0e^{(\lambda_p+\epsilon)t},\qquad
		0\le h(t)\le h(T_b)+\int_{T_b}^tP\le C_{b,\epsilon}r_0e^{(\lambda_p+\epsilon)t}.
		\]
		At such an exit $h\ge2b$. For all later $t$ the last exponential
		majorant is therefore bounded below by $2b$, whereas $P+h\le
		2\|q\|_\infty+2$. Increasing its constant proves \eqref{eqn:6-3} on
		the full ray.
		
		\emph{The potential contribution.}
		Let's define $d_s=d(z+se)$, $r_s=r(z+se)$ and $D_e=P_e/q(u)=1-\partial_e d$.
		By Lemma \ref{lem:2-4}, we have $|\nabla D_e|\le CD_e$, since
		$|\nabla P_e|\le CP_e$ and $|\nabla\log q(u)|\le\|q'\|_\infty$.
		Along the entire ray, we have
		\begin{equation}\label{eq:ray-deficit-transport}
			(d_s-s)'=-D_e,\qquad (\nabla d(z+se)-e)'=-\nabla D_e,\qquad
			2D_e=r_s+|\nabla d(z+se)-e|^2 .
		\end{equation}
		On $|s|\le T$ we have $D_e\le C_T r_0$ by its logarithmic bound.
		By the second identity and $|\nabla d(z)-e|\le r_0$, we have
		$|\nabla d-e|\le C_T r_0$. From the other two identities, we now obtain
		$d_s-s=-\tfrac12\int_0^s r_v\,dv+O_T(r_0^2)$.
		
		Let's define $B(s)=\beta(s)G(s)^2=q''(g(s))G(s)^3$.
		Since $g'=q(g)$, by differentiation we have
		\[
		B'(s)=\big(q(g)q'''(g)+3q'(g)q''(g)\big)G(s)^3
		=W'''(g)G(s)^3 .
		\]
		Expanding in $d_s-s$ by Taylor's formula and integrating by parts, we obtain
		\[
		\int_{-T}^T [W''(u\circ\Phi)-W''(g)]G^2
		=\tfrac12\int_{-T}^TB(s)r_s\,ds
		-\tfrac12\left[B(s)\int_0^s r_v\,dv\right]_{-T}^T+O_T(r_0^2).
		\]
		Since $B(s)=B(d_s)+O_T(r_0)$ and $r_s\le C_T r_0$,
		$\tfrac12\int_{-T}^TB(s)r_s\,ds=-\sigma I_T/2+O_T(r_0^2)$.
		For the boundary term first decrease $\delta$ at fixed $T$ until
		$G(d_s)\ge G(s)/2$ there. Fix $0<\epsilon<\lambda_0/4$.
		From $G(d_s)r_s\le2P_e$, \eqref{eqn:6-3} and the exponential estimates for $g$ near the wells, we obtain
		\[
		r_{pt}\le C_\epsilon r_0 e^{(2\lambda_p+\epsilon)t}\quad(0\le t\le T),
		\qquad |B(pt)|\le C e^{-3\lambda_pt}.
		\]
		Thus the boundary term is bounded in absolute value by $C_\epsilon e^{-(\lambda_0-\epsilon)T}r_0$,
		with $C_\epsilon$ independent of $T$. The omitted potential tails satisfy the same bound since, by \eqref{eqn:6-3}, for every $t\ge0$ we have
		\[
		G(pt)^2|W''(u\circ\Phi)-W''(g(pt))|
		\le C_\epsilon r_0 e^{-(\lambda_p-\epsilon)t}.
		\]
		On the support of the cutoff, $|J_s|\le(1+\alpha)^m$. At the base,
		$a\le |D^2d|/\sqrt{1-r_0}\le C\sqrt{r_0}$ by Lemma \ref{lem:2-4}
		with $\delta\le1/2$. At fixed $T$, decrease $\delta$ until
		$TC\sqrt\delta\le\alpha/2$. Then $\gamma=1$ on $[-T,T]$ and
		$|J_s-1|\le C_T a\le C_T\sqrt{r_0}$.
		Restoring the factor $\gamma^2 J_s$ therefore introduces an error of at most
		$C_T r_0^{3/2}+C_\epsilon e^{-(\lambda_0-\epsilon)T}r_0$.
		
		\emph{The Jacobian contribution.}
		For $l=|\nabla d(z)|$, it follows from the phase equation and the identity
		$D^2d\,\nabla d=-\nabla r/2$ that
		\[
		H=(G'/G)(0)r_0/l+\partial_\nu r/(2l^2),\quad
		A=l^{-1}D^2d|_{T\Sigma},\quad
		|H|\le Cr_0,\qquad a+|\nabla_\Sigma A|\le C\sqrt{r_0}.
		\]
		For the derivative bound, we fix a unit tangent direction $v$ and extend the
		unit tangent vectors $X,Y$ so that their intrinsic derivatives along $v$ vanish at $z$.
		Their ambient derivatives there are $-A(v,X)\nu$ and $-A(v,Y)\nu$. Differentiating
		$lA(X,Y)=D^2d(X,Y)$ at $z$, we obtain
		\[
		 l(\nabla_v^\Sigma A)(X,Y)=D^3d(v,X,Y)
		 - A(v,X)D^2d(\nu,Y)- A(v,Y)D^2d(X,\nu)
		 -(\partial_v l)A(X,Y).
		\]
		By Lemma \ref{lem:2-4}, $|D^j d|\le C_j\sqrt{r_0}$ for $j=2,3$ and
		$|\partial_v l|=|\partial_v r|/(2l)\le Cr_0$. Since $l\ge1/\sqrt2$ and
		$|A|\le|D^2d|/l$, the same calculation applies at every point
		of $\Sigma$ with $r(z)\le1/2$. In particular,
		\begin{equation}\label{eq:regular-curvature-derivative}
		 a(z)+|\nabla_\Sigma A(z)|
		 \le C\bigl(\sqrt{r(z)}+r(z)+r(z)^{3/2}\bigr)
		 \le C'\sqrt{r(z)} .
		\end{equation}
		On $|s|a\le\alpha$, differentiating $\prod_i(1+s\kappa_i)$, we obtain
		$J_s'=H+s(H^2-a^2)+O_m(s^2a^3)$. Since
		$\int GG'=0$, $\int sGG'=-\sigma/2$ and
		$|1-\gamma^2|\le 2|s|a/\alpha$, it follows from the integrability of the moments of $|GG'|$ that
		\[
		\int\gamma^2 J_s'GG'=\tfrac{\sigma}{2}(a^2-H^2)
		+O_{m,\alpha}\big(a^3+a|H|+aH^2\big).
		\]
		Adding the two contributions, we obtain
		\[
		\left|\int\gamma^2\mathcal D_s-\sigma S\right|
		\le C_T r_0^{3/2}+C_\epsilon e^{-(\lambda_0-\epsilon)T}r_0 .
		\]
		Apply Theorem \ref{thm:3-1} with the auxiliary tolerance
		$\min(\eta/2,1/8)$. By this theorem, $S\ge c_I r_0/2$ for sufficiently
		large $T$ and then sufficiently small $\delta$. First increase $T$ so that
		$C_\epsilon e^{-(\lambda_0-\epsilon)T}\le\eta\sigma c_I/4$,
		and next decrease $\delta$ so that $C_T\sqrt\delta\le\eta\sigma c_I/4$.
		The error is then at most $\eta\sigma c_I r_0/2\le\eta\sigma S$,
		which proves the relative lower bound. Finally, $|J_s'|\le C_{m,W}(1+|s|)^m r_0$ on the support. By
		the same absolute bound for the potential and the tails of $GG'$, we obtain the
		weighted estimate for any $0<a_*<\lambda_0-\epsilon$.
	\end{proof}
	
	We shall also need a lower bound for test functions that meet the excluded ball.
	Let's define $K_0=\overline B_{A_0+2}(0)$ and choose a smooth
	$\vartheta$ equal to zero on $B_{A_0+1}$ and to $\pi/2$ off $K_0$.
	For any compactly supported $H^1$ function $V$,
	\[
	|\nabla(V\sin\vartheta)|^2+|\nabla(V\cos\vartheta)|^2
	=|\nabla V|^2+V^2|\nabla\vartheta|^2 .
	\]
    The compact support of $V\sin\vartheta$ is a positive distance from $\overline B_{A_0}$.
    By mollification, we approximate $V\sin\vartheta$ in $H^1$ by smooth tests
    supported in the stable exterior. Since $W''(u)$ is bounded, $Q_u$ is continuous in $H^1$, so
    $Q_u(V\sin\vartheta)\ge0$.
	The support of $V\cos\vartheta$ lies in $K_0$. Hence
	\begin{equation}\label{eqn:11-1}
		\begin{aligned}
			Q_u(V)&=Q_u(V\sin\vartheta)+Q_u(V\cos\vartheta)
			-\int |\nabla\vartheta|^2 V^2\\
			&\geq -\bigl(\|W''\|_\infty+\|\nabla\vartheta\|_\infty^2\bigr)
			\int_{K_0} V^2 .
		\end{aligned}
	\end{equation}
	
	To join the two estimates, fix $0<\tau<1/10$, $L>1$, and a locally
	Lipschitz function $F:\Sigma_g\to[0,1]$ equal to one where $s_X\le10L$.
	For $R\ge L$, write
	\[
	D_{\rm sw}=\int_{\Sigma_g\cap\{3L/2\le s_X\le4L\}}wr\,dS,\qquad
	U=\int_{\Sigma_g\cap\{s_X\ge4L\}}wSF^2\,dS .
	\]
	Below, integrals in the base variable $z$ use the area measure of $\Sigma_g$.
	Let's define $b(x)=\sin\theta(s_X(x))$ and $c_\theta(x)=\cos\theta(s_X(x))$, where
	$\theta$ rises from $0$ to $\pi/2$ on $[2L,3L]$ with Lipschitz
	constant $C/L$. Let $\mu(z)$ rise from zero to one on $[L/2,L]$
	as a function of $s_X(z)$, with $|\nabla\mu|\leq C/L$. For $0<\iota<1$, use the
	following functions at $x$. The third is evaluated once for each normal-coordinate pair $(z,s)$ with $z\in\Sigma_g$ and $\Phi(z,s)=x$
	\[
	\sqrt{1-\iota}\,|\nabla u|\chi c_\theta,\qquad
	\sqrt{\iota}\,q\chi c_\theta,\qquad
	G(s)\,Z(z,s),\qquad Z=\gamma\mu F\chi(\Phi)b(\Phi).
	\]
	Multiply by cutoffs equal to one for $|x|,|s|\le K$ and zero beyond
	$2K$, with derivatives bounded by $C/K$. For the functions in normal coordinates
	the support then satisfies
	\[
	|s|\le2K,\quad |z|\le |x|+|s|\le4K,\quad s_X(z)\ge L/2,\quad |s|a\le\alpha<1,
	\qquad D\Phi(v,h)=(I+sA)v+h\nu .
	\]
	These inequalities define a compact subset of the regular normal domain.
	Indeed a limit of such $z$ belongs to the closed level $\Sigma$ and
	has $s_X(z)\ge L/2$, so $z\notin X$. If $X=\varnothing$, all level
	points are regular. The bound $|s|a\le\alpha<1$ persists at the limit.
	The fiber of $\Phi$ over each $x$ in this compact set is discrete by
	invertibility of $D\Phi$, hence finite. Choose inverse charts at its
	points. The compact complement of these charts in the support has image
	a positive distance from $x$. Thus these finitely many inverses suffice
	on a neighborhood of $x$, and $V=(\sum_i v_i^2)^{1/2}$ is compactly
	supported and Lipschitz. Completing
	the square, we obtain, at almost every $x$ with $V>0$,
	\[
	\begin{aligned}
		\mathcal V&:=\sum_i|\nabla v_i|^2-|\nabla V|^2
		=\inf_{\zeta\in\R^N}\sum_i|\nabla v_i-v_i\zeta|^2,\\
		\sum_i|\nabla v_i-v_i\zeta|^2&=\mathcal V+|V\zeta-\nabla V|^2,
		\qquad Q_u(V)=\sum_i Q_u(v_i)-\int\mathcal V .
	\end{aligned}
	\]
	On the common zero set all gradients vanish almost everywhere. The sum
	of forms integrates the local branches with multiplicity, so the terms in normal coordinates have Jacobian $J_s=\det(I+sA)$.
	
	On $K_0=\overline B_{A_0+2}$, let's define $B=w(0)$. Then
	$|Z|^2\le w(x)\le C_uB$, $J_s\le (1+\alpha)^m$ on the support of $Z$, and
	$|s|\ge d_K(z):=\operatorname{dist}(z,K_0)$ whenever $\Phi(z,s)\in K_0$.
	By the area formula and $G^2\le Ce^{-2\lambda_0|s|}$, we have
	\[
	\int_{K_0}\sum_{\Phi(z,s)=x}|G(s)Z|^2\,dx
	\le C_u B\int_{\Sigma_g}\int_{|s|\ge d_K(z)} e^{-\lambda_0|s|}\,ds\,dS_z
	\le C_u B\sum_{j\ge0}(1+j)^{m+1}e^{-\lambda_0 j}\le C_u B .
	\]
	Here $\{j\le d_K<j+1\}$ is covered by
	$C_u(1+j)^{m+1}$ unit balls. By estimate \eqref{eq:phase-band-area}
	and $e_u\le2\|W\|_\infty$, we have $|B_1(y)\cap\Sigma_g|\le C$
	uniformly in $y$. Also $w(x)/w(0)\le e^{2(A_0+2)/R}$ on $K_0$.
	The squared ambient amplitudes are bounded by
	$w(x)(|\nabla u|^2+q(u)^2)\le C_u B$ on $K_0$.
	Thus, by \eqref{eqn:11-1}, we have $Q_u(V)\ge-C_u w(0)$ uniformly in the truncations.
	
	On the cutoff support $\|(I+sA)^{-1}\|\le(1-\alpha)^{-1}$.
	By \eqref{eq:regular-curvature-derivative}, $a+|\nabla_\Sigma A|\le C\sqrt r$
	uniformly on $\Sigma_g$ whenever $\delta\le1/2$.
	Since $|\nabla_\Sigma a|\le|\nabla_\Sigma A|$ almost everywhere,
	\[
	|\nabla_x\gamma(|s|a)|\le \|\gamma'\|_\infty
	\big(a+(1-\alpha)^{-1}|s|\,|\nabla_\Sigma a|\big)
	\le C_\alpha(1+|s|)\sqrt r\le C_\alpha(1+|s|).
	\]
	Using this estimate together with $|G'|\le CG$,
	$|\nabla\chi|\le\chi/R$ and $|\nabla\mu|+|\nabla b|\le C/L$,
	we obtain, for $K\ge1$ and $R\ge2/\lambda_0$,
	\[
	(|\nabla_x v_i|^2+v_i^2)J_s
	\le C_\alpha w(z)(1+|\nabla_\Sigma F|^2)(1+s^2)e^{-\lambda_0|s|}.
	\]
	Here $w(\Phi)\le w(z)e^{2|s|/R}$ and
	by \eqref{eqn:2-2}, we have $G(ps)\le Ce^{-\lambda_ps}$
	for $s\ge0$. The right side is integrable if
	$\int w|\nabla_\Sigma F|^2<\infty$, since $\int w=\mathcal A_R<\infty$
	on $\Sigma_g$. For the ambient amplitudes, use the global Hessian
	bound \eqref{eq:translate-compactness} and Modica's estimate to obtain
	\[
	 |\nabla|\nabla u||\leq |D^2u|\leq C,\qquad
	 |\nabla q(u)|\leq \|q'\|_\infty q(u),\qquad
	 |\nabla(\chi c_\theta)|\leq C\chi(R^{-1}+L^{-1}).
	\]
	Their densities have absolute value at most $Cw(x)$, with
	$w(x)\le e^{-2|x-x_0|/R}\in L^1(\R^N)$. Thus both gradient bounds
	are integrable uniformly in the truncation parameter when
	$\int_{\Sigma_g}w|\nabla_\Sigma F|^2<\infty$.
	Write $\mathcal V_K$ for the variance of the truncated functions
	and $\mathcal V=\inf_\zeta\sum_i|\nabla v_i-v_i\zeta|^2$ for the
	untruncated functions, summing over the two ambient amplitudes and
    all normal preimages on the cutoff support. The angle estimate below uses
    the pointwise infimum defining $\mathcal V$ directly.
	\begin{lemma}\label{lem:6-2}
		In the finite-index setting of Section \ref{subsec:4-1} with
		$m\ge3$ and $M_s^u(0)=s^{-m}E_u(B_s(0))\to\infty$,
		let's define $B_b=\int_{\Sigma_g}w\mu^2F^2 b^2 S$ and the two signed gains
		\[
		\begin{aligned}
			\mathcal S_a&=(1-\iota)\int J_u w c_\theta^2
			-\iota\int\beta q^2r w c_\theta^2,\\
			\mathcal S_b&=\int_{\Sigma_g}\int\gamma^2\mu^2F^2
			(w b^2)(\Phi)\,\mathcal D_s\,ds\,dS .
		\end{aligned}
		\]
		Choose $\eta,\alpha$ sufficiently small, then $T$ sufficiently large and
		$\delta$ sufficiently small. We can then fix $0<\iota\le1/2$ and $d_0,n_0>0$ independently of $L,R$
		so that, for all sufficiently large $L$ and then all sufficiently large $R$, we have
		\begin{namedequation}{J3}\label{eqn:6-6}
			\mathcal S_a+\mathcal S_b-\tfrac{\tau\sigma}8 B_b
			\ge (1-\tau/2)\sigma U+(d_0-C/L)D_{\rm sw}
			+(n_0-o_L(1))N_\chi-C_{u,\delta}w(0).
		\end{namedequation}
		Two estimates used below hold in the same setting. For $0<\xi<\lambda_0/8$
		and $p(u(x)-c)>0$, let $t=\operatorname{dist}(x,\Sigma)$. Then
		\[
		 1-pu(x)+q(u(x))\le C_{u,W,\xi}e^{-(\lambda_p-\xi)t}.
		\]
		For every $H\ge0$ and $R\ge1$ we also have
		\[
		 \int_{\{s_X\le H\}}w\,d\mu_0
		 \le C_{m,W}(1+H)^{m+1}e^{2(H+2)/R}N_\chi
		 \qquad (d\mu_0=dx\ \text{or}\ d\mu_0=dS|_{\Sigma_g}).
		\]
		Here $dx$ is ambient volume and $dS|_{\Sigma_g}$ is area on the good
		level, extended by zero off $\Sigma_g$. Both estimates are uniform in the
		center of the weight.
	\end{lemma}
	\begin{proof}
		Since the solution is nonplanar, by Lemma \ref{lem:2-4} we have $r>0$.
		Choose $T$ sufficiently large and then $\delta$ sufficiently small. By
		Theorem \ref{thm:3-1}(1), we then have $I_T(z)\ge c_Ir(z)$ on $\Sigma_g$.
		The bound $0\leq J_u\leq |D^2u|^2\leq C$ follows from
		\eqref{eq:translate-compactness}. The volume of the shell
		$j\leq |x-x_0|<j+1$ is at most $C(1+j)^m$. The same bound holds
		for the number of net points on that shell, since their disjoint
		balls of radius $1/2$ lie between radii $(j-1/2)_+$ and $j+3/2$.
		On the shell $w\leq e^{-2j/R}$, so
		\[
		\int J_u w+N_\chi\leq C\sum_{j\geq0}(1+j)^m e^{-2j/R}<\infty .
		\]
		The other signed integrals converge since $|\beta|q^2r$ is bounded,
		$w\in L^1(\R^{m+1})$, and \eqref{eqn:6-1} bounds the absolute
		normal integral by $C\int_{\Sigma_g}wr$ for $2/R\le a_*$. Here
		$0\le r\le1$ and $\int_{\Sigma_g}wr\le\mathcal A_R<\infty$ by
		the weighted area bound of Section \ref{subsec:4-1}.
		On each $B_1(z)$ with $z\in\mathcal X$, we have $c_\theta=1$. A center $z\in\mathcal X$ whose ball
		$B_{M_\delta}(z)$ meets $\overline B_{A_0}$ satisfies $|z|\le A_0+M_\delta$.
		Since these centers are separated by at least one, their number is bounded by $C_{u,\delta}$, and
		$w(z)\le e^{2(A_0+M_\delta)/R}w(0)$ there. For the other centers
		Lemma \ref{lem:2-6} applies. The balls $B_1(z)$ have overlap at most $3^{m+1}$, so
		\[
		\int J_u\chi^2c_\theta^2\ge c_\delta N_\chi-C_{u,\delta}w(0),
		\qquad c_\delta=3^{-(m+1)}e^{-2}a_\delta .
		\]
		Off $\Sigma$ the distance to this closed set is differentiable almost
		everywhere. At such a point $x$, each nearest point $z$ determines an upper support
		$y\mapsto |y-z|$ touching the distance at $x$, hence
		\[
		\nabla\operatorname{dist}(x,\Sigma)=(x-z)/|x-z|,\qquad
		z=x-\operatorname{dist}(x,\Sigma)\nabla\operatorname{dist}(x,\Sigma).
		\]
		At a regular nearest point $z$, if we differentiate $|x-y|^2/2$ along
		$v\in T_z\Sigma$, we obtain $(z-x)\cdot v=0$. Thus $x=z+s\nu(z)$ with
		$|s|=\operatorname{dist}(x,\Sigma)$.
		The nearest pairs form the relatively closed set
		$\{(z,s)\in\Sigma_g\times\R:\operatorname{dist}(\Phi(z,s),\Sigma)=|s|\}$.
		Cover this bundle by countably many relatively compact coordinate
		patches and bounded $s$-intervals, where the smooth map $\Phi$ is
		Lipschitz. In a principal frame,
		$D\Phi(e_i,0)=(1+s\kappa_i)e_i$ and $D\Phi(0,1)=\nu$, so the
		volume Jacobian is $|\det(I+sA)|$. Apply the area formula to the
		disjoint Borel pieces of this cover.
		By the uniqueness just proved, the multiplicity is one for almost every
		$x$ with a nearest point in $\Sigma_g$.
		At $x=z+s\nu(z)$, the Hessian on $\Sigma$ of $y\mapsto|x-y|^2/2$
		at its minimum $z$ is $I+sA$: along a unit-speed geodesic,
		$\nu\cdot y''=-\langle Ay',y'\rangle$. In particular
		\begin{equation}\label{eqn:6-4}
			0\le J_s=\prod_i(1+s\kappa_i)\le(1+|s|a)^m\le C_m(1+|s|)^m .
		\end{equation}
		Conversely, by Lemma \ref{lem:2-4}, we have
		$|\nu(z)\cdot(y-z)|\le |y-z|^2/[c_1\log(1/r(z))]$ for every other
		level point $y$ (also when the scalar product vanishes). Thus for
		$|s|\le T$ and $c_1\log(1/\delta)>4T$,
		\[
		|\Phi(z,s)-y|^2-s^2
		=|z-y|^2-2s\,\nu(z)\cdot(y-z)\ge\tfrac12|z-y|^2 .
		\]
		Thus throughout the interval $[-T,T]$ the base point is the unique nearest level point.
		By Lemma \ref{lem:2-4} and the level-set formula,
		$a(z)\le |D^2d(z)|/|\nabla d(z)|\le \sqrt2 C\sqrt{r(z)}\le\sqrt2 C\sqrt\delta$
		whenever $\delta\le1/2$. The constant is independent of any further
		decrease of $\delta$. Thus, for $|s|\le T$,
		the product for $J_s$ satisfies
		$|J_s-1|\le(1+TC\sqrt\delta)^m-1\le C_T\sqrt\delta$.
		Since Lemma \ref{lem:2-4} implies $|\nabla\log r|\le C$ whenever $r>0$, we have
		$r_s=r(z+s\nu)\le e^{CT}r(z)$. As $\beta$ and $q$ are bounded,
		\[
		\int_{-T}^T(-\beta)q^2rJ_s\,ds=\sigma I_T(z)+O_T(\sqrt\delta\,r(z)).
		\]
		For a nearest segment let $x=\Phi(z,s)$, $t=|s|$ and $p$ its phase.
		Fix $0<\xi<\lambda_0/8$ and $k_p=\lambda_p-\xi/2$. Choose $Q$ so
		that, everywhere at distance at least $Q$ from the level in phase $p$,
		$w_p=1-pu$ satisfies $\Delta w_p\geq k_p^2 w_p$ and lies
		in the well neighborhood of \eqref{eqn:6-2}
		with loss $\xi$. A common $Q$ exists because
		by Section \ref{subsec:4-1} we have
		$1-pu(x)\le C_u e^{-c\operatorname{dist}(x,\Sigma)}$ and
		$\Delta w_p=\lambda_p^2w_p+O(w_p^2)$ for both signs.
		Let's define $a=\lambda_p-\xi<k_p$. For $t=\operatorname{dist}(x,\Sigma)>Q$
		and $y\in B_{t-Q}(x)$, $\operatorname{dist}(y,\Sigma)\ge t-|x-y|>Q$.
		The ball is connected and contains $x$, so every $y$ is in phase $p$,
		regardless of the regularity of a nearest level point. Set $D=t-Q$.
		On $B_D(x)$ we have $0\le w_p\le2$ and $\Delta w_p\ge k_p^2w_p$.
		In \eqref{eq:phase-ball-exp} choose a finite set $\mathcal E$ of unit vectors
		with $\max_{e\in\mathcal E} e\cdot\theta\ge a/k_p$ for every unit $\theta$.
		The function $b(y)=2e^{-aD}\sum_{e\in\mathcal E}e^{k_pe\cdot(y-x)}$
		satisfies $\Delta b=k_p^2b$ and $b\ge2$ on $\partial B_D(x)$.
		By the maximum principle, $w_p(x)\le b(x)=2|\mathcal E|e^{-aD}$. Thus
		\[
		w_p(x)\le C_{a/k_p,N} e^{aQ}e^{-at},\qquad
		q(u(x))\le C_\xi e^{-(\lambda_p-\xi)t}.
		\]
		Here $q(u)\le C_W(1-pu)$, and $w_p\le2$ covers $t\le Q$.
		By the triangle inequality, the distance to the level at the end of each initial segment of a nearest ray equals
		the length of that segment. At the initial point,
		$\frac{d}{dv}[\operatorname{sign}(s)(u(z+v\operatorname{sign}(s)\nu)-c)]_{v=0}
		=|\nabla u(z)|>0$. Thus the phase is $p=\operatorname{sign}(s)$ for
		the full open segment, and $s=p t$.
		By the estimate \eqref{eqn:6-3} along the full ray, we have
		$P_{\nu(z)}(\Phi)\le C_\xi r(z)e^{(\lambda_p+\xi)t}$.
		Consequently
		\[
		|\beta|q^2 r\leq C q^2P_e\leq C_\xi r(z)e^{-(\lambda_p-3\xi)t}.
		\]
		For $\xi=\lambda_0/16$, the two tails beyond $T$ contribute at most
		$C_{u,m,W}(1+T)^m e^{-(\lambda_0-3\xi)T}r(z)$. Choose $T$ and then
		$\bar\delta$ so that the sum of this bound and $O_T(\sqrt\delta\,r)$ is at most
		$\sigma c_Ir/2$. If a nearest point belongs to $X$, then $\operatorname{dist}(x,\Sigma)=s_X(x)$.
		If $s_X(x)\leq H$, take a closest point in $X$ and a net point
		$\xi$ within distance one of it. Then $x\in B_{H+1}(\xi)$ and
		$w(x)\leq e^{2(H+1)/R}w(\xi)$. Each such ball is covered by at
		most $C_m(1+H)^{m+1}$ unit cubes. Each cube has bounded ambient
		volume and, by \eqref{eq:phase-band-area}, bounded area in $\Sigma_g$.
		Denoting either measure by $\mu_0$ and
		summing over $\xi$, we obtain
		\begin{namedequation}{J2}\label{eqn:6-5}
			\int_{s_X\leq H}\chi^2\,d\mu_0
			\leq C_{m,W}(1+H)^{m+1}e^{2(H+2)/R}N_\chi.
		\end{namedequation}
		Let's define $\mathcal R$ as the set of points with a nearest point in $X$. On
		$\mathcal R$, the clearing estimate implies $q\leq Ce^{-c s_X}$ for a fixed $c>0$.
		For $s_X=0$ use $q\leq\|q\|_\infty$. Since
		$|\beta|q^2r\leq\|q''\|_\infty q^3$,
		apply \eqref{eqn:6-5} with $H=j+1$ to obtain
		\[
		\int_{\mathcal R}w|\beta|q^2r
		\leq C N_\chi\sum_{j=0}^{\infty}(2+j)^{m+1}
		\exp[-3cj+2(j+3)/R]\leq C' N_\chi
		\quad (R\geq\max\{1,2/c\}).
		\]
		Let's define $C_X=C'$, which is independent of $L$ and $\iota$.
		In both integrals we use the following estimate to replace the weight at the point $x$ by its value at the base point $z$. For
		$h=c_\theta$ or $h=b$, let's define $d=s_X(z)$, $x=\Phi(z,s)$ and $t=|s|$.
		By the logarithmic derivative bound on $w$ and the support condition on $\theta'$, we have
		\[
		|w(x)h(x)^2-w(z)h(z)^2|
		\le Cw(z)t e^{2t/R}\left(R^{-1}h(z)^2+
		L^{-1}{\bf1}_{\{2L-t\le d\le3L+t\}}\right).
		\]
		For the first term, the absolute first moment along each ray is $O(r(z))$.
		This follows from \eqref{eqn:6-1} in normal coordinates and from the preceding estimate
		on nearest rays when $R$ is large. In the second term, if $t<L/2$, then
		$3L/2\le d\le4L$ and the contribution is bounded by $C D_{\rm sw}/L$.
		For $j\le t<j+1$, $j\ge L/2-1$, either absolute ray integral is
		$\le C e^{-a_*'j}r(z)$ for a fixed $a_*'>0$. Use $r\le1$,
		$d\le3L+j+1$ and \eqref{eqn:6-5}. The contribution from the remaining part of the rays is bounded by
		\[
		C e^{6L/R} N_\chi \sum_{j\ge L/2-1}
		(1+L+j)^{m+2} e^{-(a_*'-4/R)j}=o_L(1)N_\chi
		\qquad(R\ge L).
		\]
		The same sum starting at $j\ge M-1$ bounds any later positive
		ray error with density $C(1+t)^k e^{-a t}$, $t\ge M$,
		$d\le3L+t$, by $C(1+L+M)^{m+1+k}e^{-aM/2}N_\chi$ for large $R\ge L$.
		
		Set $A_c=\int_{\Sigma_g}wc_\theta^2r$. For $z\in\Sigma_g$, let
		$I_z=\{s:\operatorname{dist}(\Phi(z,s),\Sigma)=|s|\}$.
		This is an interval: the triangle inequality preserves the nearest-point
		property on the segment from $\Phi(z,s)$ to $z$. It contains $[-T,T]$ by
		the chord estimate above. We integrate on both sides of $z$, using the estimate
		on $[-T,T]$ and the absolute bound on $I_z\setminus[-T,T]$. We obtain
		\[
		\int_{I_z}(-\beta q^2r)(\Phi(z,s))J_s\,ds
		\ge \sigma I_T(z)-\tfrac12\sigma c_I r(z)\ge\tfrac12\sigma c_I r(z).
		\]
		In normal coordinates, the identity $(GG')'=(G')^2+W''(g)G^2$ identifies the signed
		integrand $\mathcal D_s$ in \eqref{eqn:6-1}. Since $r\le2S/c_I$,
		by the weight estimate we have
		\[
		\begin{aligned}
			\mathcal S_a+\mathcal S_b\ge{}&
			[(1-\iota)c_\delta-\iota C_X]N_\chi
			+\iota(\sigma c_I/2-C/R) A_c\\
			&+[(1-\eta)\sigma-C/R] B_b
			-C L^{-1}D_{\rm sw}-o_L(1)N_\chi-C_{u,\delta}w(0).
		\end{aligned}
		\]
		Choose $\eta\le\tau/16$ and
		$0<\iota\le\min(1/2,c_\delta/[4(1+C_X)])$,
		and then choose $R$ sufficiently large. The three coefficients are at least
		$n_0=c_\delta/4$, $\iota\sigma c_I/4$, and $(1-\tau/8)\sigma$.
		Subtract $(\tau/8)\sigma B_b$ from both sides. The coefficient
		of $B_b$ is still at least $(1-\tau/4)\sigma$.
		To estimate the two remaining terms pointwise, we use
		$\mu=F=1$ on $I=[3L/2,4L]$, $b=\mu=1$ on $d\ge4L$,
		and $c_\theta^2+b^2=1$. For
		$d_0=\sigma c_I\min(\iota/8,\tau/32)$ these imply
		\[
		(\iota\sigma c_I/4)c_\theta^2r+
		(1-\tau/4)\sigma\mu^2F^2 b^2 S
		\ge (1-\tau/2)\sigma SF^2{\bf1}_{d\ge4L}
		+d_0r {\bf1}_{d\in I}.
		\]
		Indeed on $d\in I$, after subtracting the first right-hand term,
		the coefficient of $b^2 S$ is still at least $\tau\sigma/4$,
		including at $d=4L$. Use $S\ge c_I r/2$ there.
		Integration proves \eqref{eqn:6-6}.
	\end{proof}
	
	\begin{lemma}\label{lem:6-3}
		Let the nonplanar finite-index solution, the weights, the test functions and the parameter
		$0<\iota\le1/2$ be as in Lemma \ref{lem:6-2}. For each ambient factor $j$, let's define
		$T_\chi(j)=\chi^2|\nabla j|^2+2\chi j\nabla\chi\cdot\nabla j$.
		With $h^2=q(u)^2[1-(1-\iota)r]$, let's define
		\[
		\mathcal A_\theta=\int_{\mathbb R^N} h^2 T_\chi(c_\theta)
		+\int_{\Sigma_g}\int G^2J_s(\gamma\mu F)^2
		T_\chi(b)(\Phi(z,s))\,ds\,dS_z .
		\]
		For $R\geq L$ sufficiently large, $\mathcal A_\theta-\int\mathcal V$ is at most
		$o_L(1)(D_{\rm sw}+N_\chi)$, where the coefficients tend to zero
		after $d_0,n_0$ in Lemma \ref{lem:6-2} have been fixed.
	\end{lemma}
	\begin{proof}
		We first justify the integral of $\mathcal V$ for the untruncated tests.
		On the support of the normal amplitudes $|s|a\le\alpha<1$, so
		$D\Phi$ is invertible. Choose a countable cover by inverse charts
		and subtract the earlier charts from each successive chart.
		The resulting Borel pieces count each preimage exactly once.
		On their images the amplitudes $v_i$ and their almost-everywhere
		gradients have measurable representatives. Extend these representatives
		by zero off each image, using the gradients of the original branches.
		Since $0\le F,\gamma,\mu,b\le1$, we obtain from the area formula
		\[
		\int_{\R^N}\sum_i v_i^2\,dx
		\le C\int_{\R^N}w\,dx+
		C\int_{\Sigma_g}w(z)\,dS_z
		     \int_\R G(s)^2e^{2|s|/R}\,ds <\infty .
		\]
		Here $J_s\le(1+\alpha)^m$, and $R$ is large enough that
		$2/R<2\lambda_0$. Thus $(v_i)_i\in\ell^2$ almost everywhere.
		At each such point, if $(\nabla v_i)_i\in\ell^2$, then
		$\sum_i|\nabla v_i-v_i\zeta|^2$ is a continuous quadratic
		function of $\zeta\in\R^N$, by Cauchy--Schwarz. Otherwise
		it is infinite for every $\zeta$, since $(v_i\zeta)_i\in\ell^2$.
		In either case
		\[
		  \mathcal V(x)=\inf_{\zeta\in\mathbb Q^N}
		                  \sum_i|\nabla v_i(x)-v_i(x)\zeta|^2
		\]
		is measurable as a countable infimum of nonnegative measurable sums.
		This argument also covers $\int_{\Sigma_g}w|\nabla_\Sigma F|^2=\infty$.

		\emph{Comparison on one ray.}
		Let's define $e=\nu(z)$, $x=z+se$, $t=|s|$, $p=\operatorname{sign}s$,
		$h^2=q(u)^2[1-(1-\iota)r]$ and
		$B_z(s)=r(z)e^{(2\lambda_p+\xi)t}$, with $0<\xi<\lambda_0/8$.
		First consider the normal-coordinate pairs satisfying $B_z(s)\le b_*$, with $b_*>0$ fixed and small.
		We choose $b_*$ smaller than the upper bound on $r(z)$ required in
		\eqref{eqn:6-3} with loss $\xi/8$. Then $r(z)\le B_z(s)\le b_*$.
		At points between $z$ and $z+s\nu(z)$, by \eqref{eqn:6-3} with loss $\xi/8$ we have
		\[
		\frac{|u(x)-g(s)|+P_e(x)}{G(s)}
		\le C_\xi r(z)e^{(2\lambda_p+\xi/8)t}=:p_z(t).
		\]
		The same estimate holds on every initial segment of the ray. Choose $C_\xi b_*$ small enough that
		$q(v)\ge G(s)/2$ between $u(x)$ and $g(s)$, using
		$|q(v)-G(s)|\le\|q'\|_\infty|u-g(s)|$. As $D_e=P_e/q(u)$, we have
		$r(x)\le2D_e\le4p_z(t)$. At $z$, $d=0$ and
		$|\nabla d-e|=1-\sqrt{1-r(z)}\le r(z)$.
		By Modica's inequality $|\nabla u|\le q(u)$ and $q(u)>0$, hence
		$|\nabla\log q(u)|=|q'(u)||\nabla u|/q(u)\le\|q'\|_\infty$.
		Differentiating $D_e=P_e/q(u)$ and applying Lemma \ref{lem:2-4}, we have
		$|\nabla D_e|\le |\nabla P_e|/q(u)+D_e|\nabla\log q(u)|\le CD_e$.
		Integrating \eqref{eq:ray-deficit-transport}, we obtain
		$|d(x)-s|+|\nabla d(x)-e|\le r(z)+C\int_0^t p_z(v)\,dv\le C p_z(t)$.
		Now use
		\[
		\nabla\log h=(G'/G)(d)\nabla d-
		\frac{(1-\iota)\nabla r}{2[1-(1-\iota)r]} .
		\]
		Since $|\nabla r|\le Cr$, $(G'/G)'$ is bounded and
		$t a\le C\sqrt{b_*}\,t e^{-\lambda_0 t}$, we obtain
		\begin{namedequation}{J4}\label{eqn:6-7}
			|h/G(s)-1|+|\nabla\log h-(G'/G)(s)e|+
			|d(x)-s|+|\nabla d(x)-e|\le C_\xi B_z(s)e^{-\xi t/2},
			\qquad \gamma=1 .
		\end{namedequation}
		
		At most one such pair maps to $x$. Indeed, its base point satisfies
		$|z-(x-d(x)\nabla d(x))|\le C_\xi b_*(1+t)e^{-\xi t/2}$. Thus
		two such points $z,z'$ have $|v|=|z'-z|<1$ for small $b_*$.
		By Lemma \ref{lem:2-4}, we have $|B|=|D^2d|\le C\sqrt r$ and
		$\sup_{[z,z']}r\le e^{C|v|}r(z)$. By Taylor's formula for $d(z')=d(z)$, we then have
		$|\nu(z)\cdot v|\le C\sqrt{r(z)}|v|^2$. Interchanging $z,z'$, we obtain
		the same bound at $z'$. Consequently
		\[
		|v|^2=(s\nu(z)-s'\nu(z'))\cdot v
		\le C\big(t\sqrt{r(z)}+t'\sqrt{r(z')}\big)|v|^2
		\le C\sqrt{b_*}\sup_{t\ge0}(2te^{-\lambda_0t})|v|^2 .
		\]
		The last coefficient is smaller than one.
		
		\emph{Cancellation on the transition region.}
		Only $2L\le s_X(x)\le3L$ contributes. For $z\in\Sigma_g$ and $t<L/2$ we have
		$3L/2\le s_X(z)\le4L$ and $\mu(z)F(z)=1$. Any nearest point at distance $t<L/2$ belongs to $\Sigma_g$, since a nearest point in $X$ would imply $s_X(x)\le t$.
		Let's define $c=c_\theta$ and $b=\sin\theta$. If $\Phi(z,s)=x$ with $t<L/2$ and $B_z(s)\le b_*$, then the two ambient functions have Euclidean norm $\chi hc$ and the function at $(z,s)$ equals
		$\chi G b$. For two amplitudes $v_1,v_2$, their contribution to the
		infimum defining $\mathcal V$ is
		$|v_1\nabla v_2-v_2\nabla v_1|^2/(v_1^2+v_2^2)$.
		Replacing the ambient pair by its length can only decrease the infimum
		by Cauchy--Schwarz. The contribution of this ray is therefore at least
		\[
		\chi^2\frac{h^2G^2}{h^2c^2+G^2b^2}
		|\nabla\theta+bc(\nabla\log G-\nabla\log h)|^2 .
		\]
		Here $D\Phi(v,h)=(I+sA)v+he$ is invertible since $|s|a<1$.
		On the pairs with $t<L/2$ and $B_z(s)\le b_*$, $J_s>0$ and
		$\Phi$ is injective by the uniqueness above. The area formula
		therefore sends $J_s\,ds\,dS_z$ to $dx$ on their image. The normal
		angle cost and the variance gain can be subtracted there as densities
		with respect to the same measure.
		As $(I+sA)v\perp e$, the differential of the inverse coordinate $s$
		is $e\cdot dx$, so $\nabla_x\log G=(G'/G)(s)e$. Let's define $A=h^2$ and $B=G^2$.
		After subtracting this gain from the two angle costs,
		the coefficient of $\chi^2|\nabla\theta|^2$ is
		\[
		Ab^2+Bc^2-\frac{AB}{Ac^2+Bb^2}=
		\frac{b^2c^2(A-B)^2}{Ac^2+Bb^2}.
		\]
		The cross term involving $\nabla\chi$ is $2\chi bc(B-A)\nabla\chi\cdot\nabla\theta$.
		Let's define $d_1=|\nabla\log G-\nabla\log h|$ and $Q=AB/(Ac^2+Bb^2)$.
		After subtracting the variance, the term quadratic in the log-gradient
		difference is nonpositive, and the mixed term is bounded above by
		$2\chi^2Q|bc|\,|\nabla\theta|d_1$. By \eqref{eqn:6-7} we have
		$A\asymp B$, $|A-B|\le C B B_z(s)$ and $d_1\le C B_z(s)$.
		Hence the remaining terms from these three amplitudes are bounded above by
		\[
		C_\xi w(x)G^2\left(\frac{B_z(s)^2}{L^2}
		   +\frac{B_z(s)}{RL}+\frac{B_z(s)}{L}\right)
		\le C_\xi w(x)G^2 B_z(s)/L ,
		\]
		since $B_z(s)\le b_*<1$ and $R\ge L\ge1$. Every other contributing pair with $t<L/2$ has
		$B_z(s)>b_*$ by uniqueness. If no pair with $t<L/2$ and $B_z(s)\le b_*$
		contributes, estimate the ambient terms using a nearest point. At a
		nearest point with $t<L/2$ we again have $B_z(s)>b_*$, since otherwise
		$\mu F=\gamma=1$ and its pair would contribute. The remaining terms
		with $t<L/2$ are bounded by $Cw(x)G^2/L$ per normal-coordinate
		preimage and $Cw(x)h^2/L$ at a nearest point.

		\emph{Integrating the residuals.}
		For $t<L/2$, the pointwise bound is
		\[
		\left.\begin{aligned}
			G^2 B_z &\quad(B_z(s)\le b_*)\\
			G^2 &\quad(B_z(s)>b_*)\\
			h^2 &\quad(B_z(s)>b_*,\ z\text{ nearest})
		\end{aligned}\right\}
		\ \le C_{\xi,b_*}\min\{e^{-\lambda_0t},r(z)e^{2\xi t}\}.
		\]
		Indeed, $G^2\le C e^{-2\lambda_pt}$. On a minimizing segment
		$z+pv\nu(z)$, $0<v\le t$, the derivative at $v=0$ of
		$p(u-c)$ equals $|\nabla u(z)|>0$, and there is no further level
		point. Thus the phase of $x$ has sign $p$. The nearest-ray bound
		of Lemma \ref{lem:6-2} with loss $\xi/2$ and the inequality
		$q(u)\le\|q'\|_\infty(1-pu)$ together imply
		$h^2\le q(u)^2\le C_\xi e^{-(2\lambda_p-\xi)t}$.
		Multiply the first bound by $B_z$ when $B_z\le b_*$. When $B_z>b_*$, use $1<B_z/b_*$ to obtain the second entry of the minimum.
		Let's define $\alpha_0=1/[2(m+1)]$ and choose $2\xi\le\lambda_0\alpha_0/2$.
		By $\min(A,B)\le A^{\alpha_0}B^{1-\alpha_0}$, the resulting bound is
		$C_{\xi,b_*}r(z)^{1-\alpha_0} e^{-\lambda_0\alpha_0 t/2}$.
		For large $R$ its integral against $(1+t)^m e^{2t/R}$ is bounded
		by $C r(z)^{1-\alpha_0}$. These factors majorize the Jacobian and
		$w(x)/w(z)$, respectively. Let's define
		$\Sigma_L=\{z\in\Sigma_g:3L/2\le s_X(z)\le4L\}$.
		Let's define $V$ as the set of points in the transition region with $\operatorname{dist}(x,\Sigma)<L/2$
		outside the image of $\{(z,s):z\in\Sigma_g,\ |s|<L/2,\ B_z(s)\le b_*\}$.
		This set of pairs is closed in $\Sigma_g\times(-L/2,L/2)$ and hence
		is a countable union of compact sets, so its image and $V$ are Borel.
		These are the points where the ambient $h^2$ term remains. Their nearest points lie in
		$\Sigma_L$. On the full normal bundle, let's define
		$\mathcal N=\{(z,s):z\in\Sigma_L,\ |s|=\operatorname{dist}(\Phi(z,s),\Sigma)<L/2\}$.
		For $x\in V$ the distance to the nonempty closed level $\Sigma$ is
		attained at some $z\in\Sigma_L$. Since this point is regular, we have
		$(x-z)\cdot v=0$ for $v\in T_z\Sigma$ by differentiating squared
		distance at its minimum, so $x=z+s\nu(z)$ with
		$|s|=\operatorname{dist}(x,\Sigma)$. This supplies a preimage in
		$\mathcal N$ for each $x\in V$. By the area formula, we therefore have
		\[
		\int_V wh^2\,dx\le
		\iint_{\mathcal N\cap\Phi^{-1}(V)}(wh^2)(\Phi)\,|J_s|\,ds\,dS_z .
		\]
		This uses every minimizing pair, including those with $\gamma=0$.
		The nonnegative upper bound just computed can then be integrated
		over all $z\in\Sigma_L$, $|s|<L/2$. Combining this bound with the other two
		residuals and applying H\"older's inequality and \eqref{eqn:6-5}, we obtain
		\[
		\frac C L\int_{\Sigma_L}w r^{1-\alpha_0}
		\le \frac C L D_{\rm sw}^{1-\alpha_0}
		(C L^{m+1}N_\chi)^{\alpha_0}
		\le C L^{-1/2}(D_{\rm sw}+N_\chi).
		\]
		
		For $t\ge L/2$ use $\mathcal V\ge0$. The base points satisfy
		$s_X(z)\le3L+t$ and $G^2J_s\le C(1+t)^m e^{-2\lambda_0t}$.
		Use $w(x)\le e^{2t/R}w(z)$ and \eqref{eqn:6-5} with $H=3L+t$.
		The cost from these preimages is at most
		\[
		C N_\chi\int_{L/2}^\infty
		(1+t)^m(1+3L+t)^{m+1}
		e^{-2\lambda_0 t+(6L+4+4t)/R}\,dt
		\le C e^{-\lambda_0 L/2}N_\chi .
		\]
		Indeed $3L\le6t$, $R\ge L\ge8/\lambda_0$ and
		$(1+t)^{2m+1}e^{-\lambda_0 t/2}\le C_{m,W}$.
		If $\operatorname{dist}(x,\Sigma)\ge L/2$, including the case where a nearest point belongs to $X$, then by the phase-ball comparison in Lemma \ref{lem:6-2} we have
		$h^2\le C e^{-cL}$. Its ambient weight on $s_X(x)\le3L$ is bounded
		by \eqref{eqn:6-5}. Counting ambient points once and normal-coordinate preimages with multiplicity, we have proved the explicit estimate
		\begin{namedequation}{J5}\label{eqn:6-8}
			\mathcal A_\theta-\int\mathcal V
			\ \le\ C L^{-1/2}(D_{\rm sw}+N_\chi)
			+C(1+L)^{2m+2}e^{-cL}N_\chi .
		\end{namedequation}
		This tends to zero in the asserted coefficient sense.
	\end{proof}
	
	\begin{lemma}\label{lem:6-4}
		Let $u$ be a nonplanar bounded entire solution of finite Morse index
		in $\R^{m+1}$, $m\ge3$, with $M_s^u(0)\to\infty$ and the level and weights of
		Section \ref{subsec:4-1}. Fix $0<\tau<1/10$. For every sufficiently
		large fixed $T$, then all sufficiently small fixed $\delta>0$, there are $L,c_0>0$ such that for $R$ sufficiently large,
		\begin{namedequation}{J}\label{eqn:6-9}
			(1-\tau)\int_{s_X\geq4L} w S F^2+c_0N_R
			\leq(1+\tau)\int w|\nabla_\Sigma F|^2+C R^{-2}\int w F^2+C_{u,\delta}w(0).
		\end{namedequation}
		Here $0\leq F\leq1$ is locally Lipschitz and $F=1$ for $s_X\leq10L$.
	\end{lemma}
	\begin{proof}
		By the area bound in Section \ref{subsec:4-1} and the unit separation
		of $\mathcal X$,
		\[
		\int_{\Sigma_g} wS\leq C\mathcal A_R<\infty,\qquad
		N_\chi\leq C\sum_{j\geq0}(1+j)^m e^{-2j/R}<\infty.
		\]
		Assume $\int w|\nabla_\Sigma F|^2<\infty$. Use the truncated test functions $V_K$
		defined above with $\iota$ from Lemma \ref{lem:6-2}.
		For each normal branch, expand $|\nabla(GZ)|^2$ using
		$|\nabla s|=1$ and $\nabla s\cdot\nabla Z=\partial_s Z$. Then use
		\[
		(G')^2Z^2+GG'\partial_s(Z^2)
		= \partial_s(GG' Z^2)-W''(g)G^2Z^2.
		\]
		Integrating the total derivative against $J_s$ has no boundary
		term for the truncated test functions. By the area formula the sum of their
		normal quadratic forms is therefore the integral of
		$G^2J_s|\nabla_x Z|^2-\mathcal D_sZ^2$, with $Z$ truncated.
		For $2/R\leq a_*$, by \eqref{eqn:6-1} we have
		$\int |\mathcal D_s|Z^2\,ds\leq Cw(z)r(z)$. In the ambient
		signed integral use $|\beta q^2r|+J_u\leq C$ and $w\in L^1$.
		The terms involving the squares of the derivatives of the truncating factors are bounded by
		\[
		\frac C{K^2}\left(\int_{\R^{m+1}}w+\int_{\Sigma_g}w
			\int_\R G(s)^2e^{2|s|/R}\,ds\right)\longrightarrow0 .
		\]
		The mixed terms tend to zero by Cauchy--Schwarz and the finite gradient
		integrals above Lemma \ref{lem:6-2}. Dominated convergence now
		removes the truncations from these integrals.

		At almost every $x$, by integrability and the area formula, we have
		$\sum_i(v_i^2+|\nabla v_i|^2)<\infty$ for the untruncated amplitudes.
		The infimum over $\zeta$ for the first $n$ amplitudes is
		\[
		M_n=\sum_{i\leq n}|\nabla v_i|^2-
		\frac{|\sum_{i\leq n}v_i\nabla v_i|^2}{\sum_{i\leq n}v_i^2}
		\longrightarrow
		\inf_\zeta\sum_i|\nabla v_i-v_i\zeta|^2=\mathcal V .
		\]
		We interpret the quotient as zero when its denominator vanishes. By Cauchy--Schwarz, the
		numerator sums converge, and the case $\sum_i v_i^2=0$
		uses only the first sum. For fixed $n$, the cutoffs equal one near
		each of the first $n$ preimages once $K>1+|x|+\max_{i\leq n}|s_i|$
		(omit $s_i$ for ambient test functions). Their amplitudes and gradients are unchanged.
		Therefore $\liminf_K\mathcal V_K(x)\geq M_n$, and by Fatou's lemma we have
		$\liminf_K\int\mathcal V_K\geq\int\mathcal V$. Combining
		$Q_u(V_K)\geq-C_uw(0)$ with \eqref{eqn:2-8}, we obtain
		\[
		\mathcal S_a+\mathcal S_b+\int\mathcal V
		\leq C_u w(0)+\int h^2|\nabla(\chi c_\theta)|^2
			+\iint G^2J_s|\nabla_x Z|^2\,ds\,dS .
		\]

		Let's define $U_i$ as the term in $\nabla_x Z$ obtained by differentiating the factor
		$i\in\{\chi,b,F,\mu,\gamma\}$. Integrals in normal coordinates carry $G^2 J_s\,ds\,dS_z$. Separate $U_b$ and apply Young's
		inequality to the four other terms:
		\[
		\begin{aligned}
			|\nabla Z|^2\le{}&
			|U_b|^2+2U_b\cdot U_\chi+(1+\varepsilon)|U_F|^2\\
			&+C_\varepsilon(|U_\chi|^2+|U_\mu|^2+|U_\gamma|^2)
			+2U_b\cdot(U_F+U_\mu+U_\gamma).
		\end{aligned}
		\]
		Since $U_b=(\gamma\mu F)\chi\nabla b$ and
		$U_\chi=(\gamma\mu F)b\nabla\chi$, the first two terms equal
		$(\gamma\mu F)^2T_\chi(b)$. With $h^2T_\chi(c_\theta)$ they
		sum to $\mathcal A_\theta$ of Lemma \ref{lem:6-3}.
		By the bounds $J_s\|(I+sA)^{-1}\|^2\leq(1+\alpha)^m/(1-\alpha)^2$
		and $w(\Phi)\leq e^{2|s|/R}w(z)$, we have
		\[
		\begin{aligned}
		\int_\R G^2(e^{2|s|/R}-1)\,ds
			&\leq \frac2R\int_\R |s|G^2 e^{2|s|/R}\,ds=O(R^{-1}),\\
		\iint G^2J_s|U_F|^2\,ds\,dS
			&\leq \sigma(1+C_m\alpha+C/R)\int w|\nabla_\Sigma F|^2.
		\end{aligned}
		\]
		Here $G(pt)^2\leq C e^{-2\lambda_p t}$ and $R\geq2/\lambda_0$.
		The terms quadratic in $\nabla\chi$ are bounded by
		$C_\varepsilon R^{-2}\int wF^2+C_LR^{-2}N_\chi$.
		Here we use $|\nabla\chi|\leq\chi/R$ and the preceding integral estimate for $G^2$
		on each normal line. On $s_X\leq3L$ we also use \eqref{eqn:6-5}.

		\emph{Terms at long distances.} Let's define $x=\Phi(z,s)$ and $t=|s|$.
		On $U_\mu\ne0$ we have $s_X(z)\le L$, $s_X(x)\ge2L$, hence $t\ge L$.
		On $U_b\cdot U_F\ne0$ we have $s_X(z)>10L$, $s_X(x)\le3L$, hence
		$t\ge7L$. In both cases $s_X(z)\le3L+t$. By Young's inequality, we have
		\[
		2|U_b\cdot U_F|\le\varepsilon |U_F|^2+
		C_\varepsilon|U_b|^2{\bf1}_{t\ge7L}
		\quad\text{on its support},\qquad
		2|U_b\cdot U_\mu|\le |U_\mu|^2+|U_b|^2{\bf1}_{t\ge L}.
		\]
		Here $|U_\mu|+|U_b|\le C\chi(x)/L$.
		Their squares contain $G^2J_s\le C(1+t)^m e^{-2\lambda_0t}$.
		More generally, by $w(x)/w(z)\le e^{2t/R}$ and \eqref{eqn:6-5}
		with $H=3L+t$, we have, for every fixed $j\ge0$,
		\begin{equation}\label{eq:long-stability-tail}
			\begin{aligned}
				&\int_{L/2}^\infty (1+t)^j e^{-\lambda_0t+2t/R}
				\int_{s_X\le3L+t}w(z)\,dS_z\,dt\\
				&\quad\le C N_\chi\int_{L/2}^\infty
				(1+7t)^{j+m+1}e^{-\lambda_0t+(6L+4+4t)/R}\,dt
				\le C_j e^{-\lambda_0 L/8}N_\chi ,
			\end{aligned}
		\end{equation}
		since $3L\le6t$ and $R\ge L\ge 8/\lambda_0$.
		This controls the indicated long squares with $j=m$.
		
		\emph{Terms differentiating $\gamma$.} On a regular inverse chart,
		$\nabla_x(|s|a)=\operatorname{sign}(s)a\nu+
		|s|(I+sA)^{-1}\nabla_\Sigma a$ almost everywhere.
		Since $a=|A|$ and $|\nabla_\Sigma a|\le|\nabla_\Sigma A|$,
		Lemma \ref{lem:6-1} bounds both by $C\sqrt r$. Hence
		\[
		{\bf1}_{ta\ge\alpha/2}\le (2ta/\alpha)^j
		\le C_{\alpha,j}t^j r^{j/2}\quad(j=1,2),\qquad
		|\nabla_x\gamma|\le C_\alpha(1+t)\sqrt r\,{\bf1}_{ta\ge\alpha/2}.
		\]
		Thus $|\nabla_x\gamma|^2\le C_\alpha(1+t)^4r^2$ and
		$|\nabla_x\gamma|\le C_\alpha(1+t)^2r$.
		Both polynomials are integrable against $G^2 e^{2t/R}$.
		Since $r^2\le\delta r$ and $S\ge I_T/2\ge c_Ir/2$
		by Theorem \ref{thm:3-1}(1), $r^2\le(2\delta/c_I)S$.
		First replace $b(x)^2$ by its value at $z$ in $|U_\gamma|^2$. The resulting term is bounded by
		\[
		C_{\varepsilon,\alpha}\int w\mu^2F^2 b(z)^2r^2
		\le (2C_{\varepsilon,\alpha}\delta/c_I)B_b,
		\qquad B_b=\int w\mu^2F^2 b(z)^2 S .
		\]
		In our initial choice of $\delta$, we require that this bound be at most
		the term $(\tau/8)\sigma B_b$ set aside in Lemma \ref{lem:6-2}.
		The freezing difference has $|b(x)^2-b(z)^2|\le Ct/L$ and is zero
		unless $2L-t\le s_X(z)\le3L+t$. The cross term $2U_b\cdot U_\gamma$
		has the same localization and a factor $C/L$ from $\nabla b$.
		Using the two polynomial bounds, their combined absolute cost is at most
		\[
		\frac{C_{\varepsilon,\alpha}}L
		\int_{\Sigma_g}w(z)r(z)\int_0^\infty
		(1+t)^5e^{-\lambda_0t}
		{\bf1}_{\,2L-t\le s_X(z)\le3L+t}\,dt\,dS_z .
		\]
		For $t<L/2$, the contribution is bounded by $C_{\varepsilon,\alpha}D_{\rm sw}/L$. For
		$t\ge L/2$ use $r\le1$ and \eqref{eq:long-stability-tail}
		with $j=5$ to obtain the bound $C_{\varepsilon,\alpha}e^{-cL}N_\chi$.
		
		Choose the parameter $\varepsilon$ in Young's inequality and the metric parameter $\alpha$ small
		enough that the total coefficient of the $F$ term is at most $(1+\tau)\sigma$
		for large $R$. Choose $\eta,T,\bar\delta$ for Lemma \ref{lem:6-2}
		and the preceding square with the weight evaluated at the base point. Fix $0<\delta\le\bar\delta$. This fixes
		$d_0,n_0>0$. By Lemma \ref{lem:6-3}, the angle loss is at most
		$o_L(1)(D_{\rm sw}+N_\chi)$ after fixing these two constants.
		Together with \eqref{eqn:6-6} and the preceding gradient estimates,
		the remaining loss is at most
		\[
		o_L(1)(D_{\rm sw}+N_\chi)+C_LR^{-2}N_\chi .
		\]
		Here the $O(L^{-1})$ loss and the polynomial multiples of $e^{-cL}$
		are included in $o_L(1)$, uniformly for $R\ge L$.
		First take $L$ and then $R$ so this is at most
		$(d_0D_{\rm sw}+n_0N_\chi)/2$.
		The two compact errors from \eqref{eqn:6-6} and
		$Q_u(V)\ge-C_u w(0)$ total at most $C_{u,\delta}w(0)$.
		After division by $\sigma$, the desired bound follows with
		$c_0=n_0/(2\sigma)$. If $X=\varnothing$, then $b=\mu=1$, the
		angle and collar terms vanish, and only the normal-coordinate term remains.
	\end{proof}
	
	\subsection{Curvature on the regular level}\label{subsec:6-2}
	For a nonconstant solution, we have $|u|<1$ by Lemma \ref{lem:1-2}.
	Let's define $d=g^{-1}\circ u$, $\Sigma=\{d=0\}$ and $r=1-|\nabla d|^2$.
	For $0<\delta\le1/2$, $|\nabla d|>0$ on
	$\Sigma_g=\{z\in\Sigma:r(z)<\delta\}$, an open regular hypersurface
	of dimension $m=N-1$. Take $v\in\operatorname{Lip}_c(\Sigma_g)$.
	All five integrals use
	the induced area and gradient on $\Sigma_g$, with
	$A=D_\Sigma\nu$, $a=|A|$, and $H=\operatorname{tr} A$.
	By elliptic regularity for $\Delta u=W'(u)$, the quantities $u,A,H$ are smooth on the
	regular level, and $a=|A|$ is locally Lipschitz. Its gradient is
	understood almost everywhere. Let's define
	\[
	F=\int v^2a^4,\quad U=\int v^2|\nabla a|^2,\quad
	Y=\int v^2|\nabla H|^2,\quad B'=\int v^2 |H|a^3,\quad
	L'=\int a^2|\nabla v|^2 .
	\]
	
	\begin{lemma}\label{lem:6-5}
		Let $m=N-1\ge1$, $\theta_m=\min(1,2/(2m-1))$ and $\tau=\theta_m/32$.
		For every compactly supported Lipschitz cutoff $v$ on $\Sigma_g$,
		\begin{equation}\label{eq:curvature-test}
			(1-\tau)F\le\int|\nabla(av)|^2
			\quad\Longrightarrow\quad
			U+F+\int v^2|\nabla A|^2\le C_m(Y+B'+L').
		\end{equation}
	\end{lemma}
	\begin{proof}
		At a point with $a=|A|>0$, use an orthonormal principal frame,
		$A_{ij}=\kappa_i\delta_{ij}$. In this frame, let's define $T_{ijk}=\nabla_i A_{jk}$.
		By the Codazzi identity, $T$ is symmetric in all three indices. Let's define
		\[
		D=\sum_{i,j}T_{ijj}^2,\qquad B=\sum_{i\ne j}T_{ijj}^2 .
		\]
		Since $\sum_j\kappa_j^2=a^2$, by Cauchy--Schwarz we have
		$|\nabla a|^2=\sum_i(\sum_j\kappa_jT_{ijj}/a)^2\le D$.
		Each off-diagonal entry in $B$ occurs at three ordered positions in
		$|T|^2$, so $|T|^2\ge D+2B$. Taking the trace, we find that
		$T_{iii}=\nabla_iH-\sum_{j\ne i}T_{ijj}$. Consequently
		\[
		D-B\le 2|\nabla H|^2+2(m-1)B,\qquad
		|\nabla A|^2\ge
		\left(1+\frac{2}{2m-1}\right)|\nabla a|^2-
		\frac4{2m-1}|\nabla H|^2 .
		\]
		The locally Lipschitz function $a=|A|$ is differentiable almost everywhere
		by Rademacher's theorem in local charts. At any differentiability point with
		$a=0$, it attains its minimum, so its differential vanishes. We may thus take $\theta_m=\min(1,2/(2m-1))$ below.
		With $A=D_\Sigma\nu$, Simons' identity
		\cite[Lemma 2.1(ii)]{Huisken1984} reads
		\[
		\tfrac12\Delta_\Sigma a^2=|\nabla A|^2+
		A:\nabla_\Sigma^2H+H\operatorname{tr}(A^3)-a^4.
		\]
		Let's define $D_A=\int v^2|\nabla A|^2$ and $X=\int va\,\nabla v\cdot\nabla a$.
		Integrating Simons' identity and using $\operatorname{div}_\Sigma A=\nabla H$, we obtain
		\[
		\begin{aligned}
			\tfrac12\int v^2\Delta a^2&=-2X,\\
			-\int v^2 A:\nabla^2H&=Y+2\int v A(\nabla v,\nabla H),\\
			D_A&=F+Y-\int v^2H\operatorname{tr}(A^3)
			+2\int v A(\nabla v,\nabla H)-2X .
		\end{aligned}
		\]
		By hypothesis $(1-\tau)F\le U+L'+2X$. Adding it to the identity
		for $D_A$ cancels $2X$. We have $|\operatorname{tr}(A^3)|\le a^3$ and
		\[
		2\left|\int v A(\nabla v,\nabla H)\right|
		\le\int \big(a^2|\nabla v|^2+v^2|\nabla H|^2\big)=L'+Y .
		\]
		Hence
		\[
		\begin{aligned}
			D_A-U&\le\tau F+2Y+B'+2L',\\
			\theta_m U&\le\tau F+C_m(Y+B'+L').
		\end{aligned}
		\]
		The second line uses the Codazzi lower bound for $D_A$ above.
		Also $(1-\tau)F\le2U+2L'$.
		Substituting the second bound into the first, we obtain
		\[
		\left(\theta_m-\frac{2\tau}{1-\tau}\right)U
		\le C_m(Y+B'+L'),\qquad
		\theta_m-\frac{2\tau}{1-\tau}\ge \frac{29}{31}\theta_m>0 .
		\]
		We can now bound $F$ by $2(U+L')/(1-\tau)$ and then bound $D_A$
		by the first line of the preceding two-line inequality. This proves \eqref{eq:curvature-test}.
	\end{proof}
	
	\begin{lemma}\label{lem:goodfoot}
		Let $N\ge2$ and let $u$ be a nonconstant bounded entire solution
		of \eqref{eqn:1-2} with finite Morse index.
		Fix $0<\tau<1/10$. For all sufficiently large $T$, then all sufficiently
		small $\delta>0$ (depending on $u,T,\tau$), the set
		$\Sigma_g=\{z\in\Sigma:r(z)<\delta\}$ satisfies
		\begin{equation}\label{eq:goodfoot}
			(1-\tau)\int_{\Sigma_g}S\psi^2\le\int_{\Sigma_g}|\nabla_\Sigma\psi|^2,
			\qquad S=(a^2+I_T)/2,\qquad \psi\in\operatorname{Lip}_c(\Sigma_g).
		\end{equation}
	\end{lemma}
	\begin{proof}
		By Lemmas \ref{lem:1-1} and \ref{lem:1-2}, $u$ is stable outside
		some $B_{A_0}$ and $|u|<1$ everywhere. For a planar layer
		$u=g(e\cdot x+b)$, $|e|=1$, the phase is affine, so
		$r=1-|e|^2=0$, $A=0$ and, by the definition of the integral, $I_T=0$.
		Thus $S=0$.
		Otherwise $r>0$ by Lemma \ref{lem:2-4}. By Theorem \ref{thm:3-1}(1),
		we have $I_T\ge c_Ir$ on $\Sigma_g$ for these choices of $T,\delta$.
		By Lemma \ref{lem:6-1},
		$a+|\nabla_\Sigma a|\le C\sqrt r$ almost everywhere, and by
		\eqref{eqn:2-2}, $G(pt)^2\le Ce^{-2\lambda_p t}$ for $t\ge0$.
		For $\psi\in\operatorname{Lip}_c(\Sigma_g)$, let's define
		$Z_K=\psi(z)\gamma(|s|a(z))\zeta_K(s)$, where $\zeta_K=1$ on
		$|s|\le K$, vanishes for $|s|\ge2K$, and $|\zeta_K'|\le2/K$.
		Let's define $C_K=\operatorname{supp}Z_K\subset\operatorname{supp}\psi\times[-2K,2K]$ and
		$V_K(x)=(\sum_{\Phi(z,s)=x}(GZ_K)^2)^{1/2}$. On $C_K$,
		$1+s\kappa_i\geq1-\alpha>0$. Indeed, $D\Phi(v,h)=(I+sA)v+h\nu$, so
		the normal map is locally invertible there with positive volume Jacobian
		$J_s=\prod_{i=1}^m(1+s\kappa_i)$. By local invertibility and compactness,
		finitely many inverse charts near each $x$ cover all contributing
		preimages. Thus $V_K$ is locally the Euclidean norm of Lipschitz functions,
		is supported in $\Phi(C_K)$, and belongs to $H^1_c(\R^N)$.
		On these charts $|\nabla V_K|^2\leq\sum|\nabla(GZ_K)|^2$ a.e.
		On each inverse chart, $\nabla_xs=\nu$ and $\nabla_xs\cdot\nabla_xZ_K=\partial_sZ_K$.
		Since $g'=q(g)$ and $q^2=2W$, we have
		$g''=q'(g)q(g)=W'(g)$. Differentiating once more and using
		$G=g'$, we obtain $G''=g'''=W''(g)G$. Hence
		\[
		|\nabla_x(GZ_K)|^2+ W''(u\circ\Phi)G^2Z_K^2
		=G^2|\nabla_x Z_K|^2+\partial_s(GG'Z_K^2)
		  +[W''(u\circ\Phi)-W''(g)]G^2 Z_K^2 .
		\]
		Integrating the $s$ derivative against $J_s\,ds$ leaves the term
		$-\int GG'J_s'Z_K^2\,ds$, since $Z_K$ has compact $s$-support.
		The area formula and the inequality for $|\nabla V_K|^2$ therefore imply
		\[
		Q_u(V_K)\le\iint\big(G^2 J_s|\nabla_x Z_K|^2-Z_K^2\mathcal D_s\big)\,ds\,dS .
		\]
		The $\zeta'_K$ term in the gradient has squared integral at most
		$C K^{-2}\|\psi\|_2^2\int_{|s|>K}G^2$. Its cross terms vanish by
		Cauchy--Schwarz. For the other terms apply Young to
		$\nabla(\psi\gamma)=\gamma\nabla_x\psi+\psi\nabla_x\gamma$.
		Using $a+|\nabla_\Sigma a|\le C\sqrt r$ and
		$\|(I+sA)^{-1}\|\le(1-\alpha)^{-1}$ on the support, we obtain
		\[
		\begin{aligned}
			\int G^2J_s\gamma^2|\nabla_x\psi|^2\,ds
			&\le (1+\alpha)^m(1-\alpha)^{-2}\sigma |\nabla_\Sigma\psi|^2,\\
			\int G^2J_s|\nabla_x\gamma|^2\,ds
			&\le C_\alpha r\int_{|s|\ge\alpha/(2C\sqrt\delta)}(1+s^2)G^2\,ds
			=o_{\delta\to0}(1)r .
		\end{aligned}
		\]
		These bounds justify removing $\zeta_K$ in the gradient integrals.
		For the signed term, by \eqref{eqn:6-1} we have the integrable majorant
		\[
		\iint \psi^2\gamma^2|\mathcal D_s|\,ds\,dS
		\le C\int_{\operatorname{supp}\psi}r\psi^2\,dS<\infty .
		\]
		Dominated convergence therefore applies to $Z_K^2\mathcal D_s$. For each
		$\epsilon>0$, we first choose the parameter in Young's inequality and $\alpha$
		small, then $T$ large and $\delta$ small. By \eqref{eqn:6-1}, we have
		$\int\gamma^2\mathcal D_s\ge(1-\epsilon/2)\sigma S$
		and $r\le 2S/c_I$. Combining these inequalities, we obtain
		\[
		\limsup_{K\to\infty} Q_u(V_K)
		\le (1+\epsilon)\sigma\int |\nabla_\Sigma\psi|^2
		-(1-\epsilon)\sigma\int S\psi^2 .
		\]
		
		To estimate the mass in $K_0=\overline B_{A_0+2}$, let's define
		$b=(1-\max_{K_0}|u|)/2>0$. Take $t_0$ such that $1-pg(pt)\le b$
		for $p=\pm1$ and $t\ge t_0$. Fix $0<\eta<\lambda_0$.
		If $\Phi(z,pt)\in K_0$ and $t\ge t_0$, then by \eqref{eqn:6-3} we have
		\[
		b\le |u(\Phi(z,pt))-g(pt)|\le C_\eta r(z)e^{(\lambda_p+\eta)t},
		\qquad G(pt)^2\le C_u r(z)e^{-(\lambda_p-\eta)t}.
		\]
		Fix $L>A_0+2+t_0$ and reduce $\delta$ below $\min_{\overline B_L}r>0$.
		Every $z\in\Sigma_g$ then satisfies $|z|>L$, so any ray reaching $K_0$ has
		$t\ge L-A_0-2$. Since $0\le\gamma,\zeta_K\le1$ and
		$J_s\le(1+\alpha)^m$ on their product support, by the area formula we have,
		uniformly in the truncation $K$,
		\[
		\int_{K_0} V_K^2\le
		C_u\int r\psi^2\int_{L-A_0-2}^\infty e^{-(\lambda_0-\eta)t}\,dt
		\le C_u e^{-(\lambda_0-\eta)(L-A_0-2)}\int S\psi^2 .
		\]
		The last inequality uses $I_T\ge c_Ir$. By \eqref{eqn:11-1},
		$Q_u(V_K)\ge-C_u\int_{K_0}V_K^2$. Take $\epsilon=\tau/4$ and choose
		$L$ large enough that the last lower bound is at least
		$-\sigma\tau\int S\psi^2/2$. Comparing this estimate with the upper bound, we obtain
		\eqref{eq:goodfoot}, since $(1-3\tau/4)/(1+\tau/4)\ge1-\tau$.
	\end{proof}
	
	\begin{lemma}\label{lem:6-6}
		Let $u$ be a nonplanar bounded entire solution of finite Morse index,
		with the moments of Section \ref{subsec:4-1}.
		For $m\ge4$ and $\epsilon_0>0$, choose a disk radius $S\geq1$ sufficiently
		large and then $\delta$ sufficiently small. For all large $R$,
		\[
		A_R+\int_{\Sigma_g}w|\nabla A|^2\leq\epsilon_0 Z_R+C_{u,\epsilon_0,\delta}(N_R+V_R).
		\]
		More generally, let $m\ge3$ and fix any $S\ge1$. We first choose the
		common normal depth $T$ sufficiently large as in the proof. We then choose
		$\delta>0$ sufficiently small depending on $u,m,W,T,S$. At each
		$z\in\Sigma_g$, the centered level through $z$ is a single graph over
		the tangent disk of radius $4S$, with slope at most $1/15$, and
		this graph contains every point of $\Sigma\cap B_{2S}(z)$. In particular
		$|\Sigma\cap B_{2S}(z)|\le\sqrt2\,\omega_m(2S)^m$. Its graph disk $D_S(z)$
		over the tangent disk of radius $S$ lies in $B_{2S}(z)$ and has area
		at least $\omega_m S^m$.
		Let's define
		\[
		\mathcal G_S=\{z\in\Sigma_g:D_S(z)\subset\Sigma_g\},\qquad
		T_S f(z)=\fint_{D_S(z)}f\,dS\quad(z\in\mathcal G_S).
		\]
		For any positive ambient weight $w$ with $\log w$ Lipschitz and
		$\|\nabla\log w\|_\infty\le\Lambda$, and any $f\in L^2(\Sigma_g,w\,dS)$,
		\[
		\int_{\mathcal G_S}w|T_S f|^2\,dS
		\le\sqrt2\,2^m e^{2S\Lambda}\int_{\Sigma_g}w|f|^2\,dS .
		\]
		For $v\in\operatorname{Lip}_c(\Sigma_g)$ with $|v|\le\sqrt w$ and
		$\operatorname{dist}(\operatorname{supp}v,X)\ge3S$, we have
		\[
		\begin{aligned}
		\int_{\Sigma_g}v^2\big(|\nabla_\Sigma a|^2+a^4+|\nabla_\Sigma A|^2\big)\,dS
		\le C_{m,W}\bigg[
		 &(S^{-2}e^{2S\Lambda}+\sqrt\delta)\int_{\Sigma_g}w(r^2+E^2)\,dS\\
		 &+\int_{\Sigma_g}a^2|\nabla_\Sigma v|^2\,dS\bigg].
		\end{aligned}
		\]
		The same bound holds for a locally Lipschitz $v$ under the same size
		and support conditions if $\int_{\Sigma_g}a^2|\nabla_\Sigma v|^2\,dS$
		and $\int_{\Sigma_g}wa^2\,dS$ are finite. For $X=\varnothing$ the
		support condition is automatic.
	\end{lemma}
	\begin{proof}
		Take $\eta>0$ so small that $(1-\eta)/(1+\eta)\ge1-\theta_m/32$.
		For this $\eta$, we choose $P_0=T$ large enough for both
		Lemma \ref{lem:goodfoot} and Theorem \ref{thm:3-1}. We then decrease $\delta$
		so that both results hold on the same $\Sigma_g$ at this depth.
		Since the terms $C_{p,T}$ in part (2) of the theorem are nonnegative, we obtain
		$(1+\eta)I_T\ge(1-\eta)a^2$. Every compactly supported $v$ on $\Sigma_g$ therefore satisfies
		\[
		(1-\theta_m/32)F\le \tfrac12(1-\eta)\int (a^2+I_T)(av)^2
		\le\int|\nabla(av)|^2 .
		\]
		We can therefore apply Lemma \ref{lem:6-5}.
		Let $w>0$ be an ambient weight satisfying $|\nabla\log w|\le\Lambda$, and take
		$|v|\le\sqrt w$ supported where $s_X\ge3S$ on $\Sigma_g$.
		Let's define $Z(w)=\int_{\Sigma_g} w(r^2+E^2)$.
		For fixed $S$, integrate the $D^2d$ bound and use the logarithmic
		bound for $r$ in Lemma \ref{lem:2-4}. At each $z\in\Sigma_g$ we then have
		\[
		\sup_{B_{12S}(z)}|\nabla d-\nu(z)|
		\leq r(z)+C S e^{CS}\sqrt{r(z)}\leq1/16
		\]
		after the bound $\delta$ is reduced. In tangent coordinates,
		$\partial_t d\geq15/16$ and $|d(y,t)-t|\leq(|y|+|t|)/16$. Hence for
		$|y|\leq4S$ there is exactly one zero between $-S$ and $S$, its graph
		has slope at most $1/15$. By monotonicity in the vertical direction, all points
		of $\Sigma\cap B_{2S}(z)$ lie on this graph. Thus in every fixed dimension $m$ we have
		\[
		D_S(z)\subset B_{2S}(z),\qquad |D_S(z)|\geq\omega_m S^m,
		\qquad |\Sigma\cap B_{2S}(z)|\leq\sqrt2\,\omega_m(2S)^m.
		\]
		For the gradient estimate alone, apply Theorem \ref{thm:3-1}(3)
		at the independent depth $P_0=P_*(N,W,1/8)$ and tolerance $1/8$.
		Its conclusion contains neither the depth nor $I_{P_0}$, so after
		reducing $\delta$ for the chosen $S$, we have the following estimate with $C=C(m,W)$:
		$|\nabla H(z)|\le C S^{-1}\fint_{D_S(z)}r$.
		Let's define $\mathcal G_S$ as the set of centers $z\in\Sigma_g$ with
		$D_S(z)\subset\Sigma_g$. On this set, let's define $T_S f(z)=\fint_{D_S(z)}f$.
		For $P_z=I-\nu(z)\otimes\nu(z)$, the preceding graph description shows that
		\[
		y\in D_S(z)\quad\Longleftrightarrow\quad
		y\in\Sigma,\quad |y-z|<2S,\quad |P_z(y-z)|<S .
		\]
		This relation is Borel in $(z,y)$ since $P_z$ is continuous on
		$\Sigma_g$. Its section in $z$ at each $y\in X$ is relatively open.
		The union of these sections is $\Sigma_g\setminus\mathcal G_S$,
		so $\mathcal G_S$ is relatively closed.
		By Jensen's inequality and a change in the order of integration, we have
		\begin{equation}\label{eq:disk-l2}
			\begin{aligned}
				\int_{\mathcal G_S}w|T_S f|^2
				&\le \int_{\Sigma_g}\frac{|f(y)|^2}{\omega_m S^m}
				\int_{\mathcal G_S\cap B_{2S}(y)}w(z)\,dS_z\,dS_y\\
				&\le \sqrt2\,2^m e^{2S\Lambda}\int_{\Sigma_g}w|f|^2 .
			\end{aligned}
		\end{equation}
		Indeed $w(z)\le e^{2S\Lambda}w(y)$ in the inner ball, whose intersection with $\Sigma_g$ satisfies the preceding area bound at $y$. If $v(z)\ne0$ then
		$s_X(z)\ge3S$, hence $D_S(z)\subset\Sigma_g$. If $Z(w)=\infty$,
		the localized inequality holds in the extended sense. Otherwise
		$\int wr^2\le Z(w)<\infty$, so \eqref{eq:disk-l2} applies to
		$f=r$, and we obtain $Y\le C S^{-2}e^{2S\Lambda} Z(w)$.
		Also, with $l=|\nabla d|\ge1/\sqrt2$, by the curvature identities of
		Lemma \ref{lem:6-1} and Lemma \ref{lem:2-4} we have
		$|H|\le |q'(c)|r/l+|\nabla r|/(2l^2)\le C_{m,W}r$ and
		$a\le l^{-1}|D^2d|\le C_{m,W}\sqrt r$. Thus
		$|H|a^3\le Cr^{5/2}\le C\sqrt\delta\,r^2$. Substituting into \eqref{eq:curvature-test}, we obtain
		\begin{equation}\label{eq:weighted-curvature}
			U+F+\int v^2|\nabla A|^2
			\le C_{m,W}\big[(S^{-2}e^{2S\Lambda}+\sqrt\delta)Z(w)+L'\big].
		\end{equation}
		The same conclusion holds for locally Lipschitz $v$ if
		$L'<\infty$ and $\int wa^2<\infty$. Indeed, for $0\le\chi_j\le1$ equal to one
		on $B_j$, supported in $B_{2j}$, with $|\nabla\chi_j|\le C/j$,
		the support of $v\chi_j$ lies in
		$\Sigma\cap\overline B_{2j}\cap\{s_X\ge3S\}$, a compact subset
		of $\Sigma_g$. When $X=\varnothing$, $\Sigma_g=\Sigma$ is closed.
		Moreover
		\[
		\|a\nabla(v\chi_j)\|_2\le\sqrt{L'}+(C/j)(\textstyle\int wa^2)^{1/2}.
		\]
		We now apply Fatou's lemma to the left-hand side of \eqref{eq:weighted-curvature}.
		
		Now use the weight of Section \ref{subsec:4-1}, so $\Lambda\le2/R$,
		$Z(w)=Z_R$ and $\int wa^2\le C\mathcal A_R<\infty$.
		Let's define $v=\sqrt w\,\mu(s_X)$ with $\mu=0$ on $[0,3S]$,
		$\mu=1$ on $[6S,\infty)$, and $|\mu'|\le1/S$;
		use $\mu=1$ if $X=\varnothing$. On $\Sigma_g$, by Lemma \ref{lem:6-1}
		we have $a^4+|\nabla A|^2\le C(r^2+r)\le C$.
		The balls $B_{6S+2}(\xi)$, $\xi\in\mathcal X$, cover $\{s_X\le6S\}$
		by maximality of the unit net. Each such ball can be covered by at most
		$C_m(1+S)^{m+1}$ unit balls. By the unit-ball area bound following
		\eqref{eq:phase-band-area}, their intersections with $\Sigma_g$ each
		have area at most $C$. Since $w(z)\le e^{2(6S+2)/R}w(\xi)$ in the ball
		centered at $\xi$, for $R\ge 2$ we have
		\[
		\int_{\Sigma_g\cap\{s_X\le6S\}}w\,dS
		\le C_m C(1+S)^{m+1}e^{6S+2}\sum_{\xi\in\mathcal X}w(\xi)
		\le C_{m,W,S}N_R .
		\]
		If $X$ is empty, both sides vanish.
		For $b>0$, expanding the nonnegative square $(\sqrt b\,a^2-C R^{-2}/(2\sqrt b))^2\ge0$,
		we have $C R^{-2}a^2\le b a^4+C^2R^{-4}/(4b)$. Consequently
		\[
		\begin{aligned}
			\int_{\Sigma_g}(w-v^2)(a^4+|\nabla A|^2)&\le C_S N_R,\\
			L'&\le C_SN_R+C R^{-2}\int wa^2
			\le C_SN_R+bA_R+C_b R^{-4}\mathcal A_R .
		\end{aligned}
		\]
		Since $R^{-4}\mathcal A_R\le C V_R$, choose $Cb\le1/4$ to absorb
		$CbA_R$. Then choose $S$ large, $\delta$ small, and $R$ large enough that
		$e^{4S/R}\le2$ and $2C(2S^{-2}+\sqrt\delta)\le\epsilon_0$.
		This proves the estimate for both curvature terms.
	\end{proof}
	
	\subsection{A common test for the two weighted chord infima}\label{subsec:6-3}
	The exponential decay rates on the two sides of a layer differ when
	$W''(1)\ne W''(-1)$. To construct a single test at each $z\in\Sigma_g$, we first reparametrize $D_+$ and $D_-$ so that they have
	the same initial slope $k$ and the prescribed limiting slopes $k_p=\lambda_p/G_1$.
	We can then use the minimum of $h_+(D_+)$ and $h_-(D_-)$
	as the argument of the test function. The next lemma records the inequalities
	we need when differentiating this function.
	\begin{lemma}\label{lem:6-7}
		Let $k_+,k_->0$, $k=\min_p k_p$, and $K_*=\max_p k_p$.
		Fix $B\ge1$, $0<\eta<.001$, and a nonincreasing $\omega\ge0$ with
		$\int^\infty \omega(s)\,ds/s<\infty$. For sufficiently large $t_m$,
		each $t_*\ge t_m$ and any $\eta_c,\epsilon_c>0$, one can choose
		$t_0>t_*$, $t_e>4t_0$, and $D_0>2t_e$ with the following properties.
		\begin{enumerate}
			\item There are smooth increasing $h_p:[0,\infty)\to[0,\infty)$ and
			constants $d_p\ge0$ such that $h_p(s)=ks$ for $ks\le D_0$,
			$h_p(s)=k_ps-d_p$ for large $s$, and
			\[
			k\le h_p'\le k_p,\qquad 1\le sh'_p/h_p\le1+\eta,
			\qquad |sh_p''/h_p'|\le\eta\quad(s>0).
			\]
			\item There is a locally Lipschitz $f>0$ on $[t_m,\infty)$ equal to one
			up to $t_*$ and to a constant times $e^{-t/2}$ after $t_e$. It satisfies
			\[
			0\le-(\log f)'\le1/2,
			\qquad e^{-t}\le f^2\le C_f e^{-t},\qquad
			t^3 f^2\le\epsilon_c\ (t\ge t_0).
			\]
			\item For $B_0(t)=1+\omega(t/K_*)+[(1+\eta)(B+\eta)+1]\mathbf1_{\{t\ge D_0\}}$
			there is a locally Lipschitz $P\ge0$ satisfying
			\[
			\begin{aligned}
				-P'&=f'^2+B_0P/t, & P&\le .251 f^2, &
				\int_t^\infty P(s)\,ds&\le C_f f(t)^2,\\
				P&\le\eta_c\quad(t\le t_*), & tP&\le .79 f^2\quad(t\le t_0).
			\end{aligned}
			\]
		\end{enumerate}
		Derivative bounds for $f,P$ hold almost everywhere.
	\end{lemma}
	\begin{proof}
		The scalar test for the quartic potential appears in
		\cite[Lemma 9.4, (9.16)]{OpenAIDeGiorgi}.
		Here we construct one function $f$ that decays exponentially at infinity
		and for which $P\le\eta_c$ on $[t_m,t_*]$.
		Fix $d=1.53$ and take $t_m\ge4$ so
		\[
		F_0=\exp\!\int_{t_m}^\infty\omega(s/K_*)\,ds/s<1.001,\qquad
		B_*=2+\omega(t_m/K_*)+(1+\eta)(B+\eta).
		\]
		Choose $0<\alpha<1$ with $3d\alpha/4<\eta_c t_m/(3F_0)$.
		Let's define $u=1$ for $t\le t_*$. For $t\ge t_*$, the function is defined by
		\[
		u(t)=\big[1-\alpha+\alpha(t/t_*)^{d\alpha}\big]^{-1/\alpha},
		\qquad -\frac{tu'}{u}=d\big[1-(1-\alpha)u^\alpha\big].
		\]
		The second identity follows by differentiating the first. The slope
		on the right increases to $d$. Changing variables from $s$ to $v=u(s)$
		and integrating, we obtain, also for $t\le t_*$,
		\[
		\int_t^\infty s u'(s)^2\,ds
		=d\int_0^{u(t)}v[1-(1-\alpha)v^\alpha]\,dv
		\le\min\left\{\tfrac d2 u(t)^2,\frac{3d\alpha}{2(2+\alpha)}\right\}.
		\]
		For the second bound evaluate the integral at $u=1$.
		Since $u(t)\le\alpha^{-1/\alpha}(t/t_*)^{-d}$ and $2d>3$, choose
		$t_0>\max(t_*,5000)$ so $t_0^3u(t_0)^2<\epsilon_c$ and
		$-t_0u'(t_0)/u(t_0)>3/2$.
		Then $t^3u^2$ and $tu^2$ decrease beyond $t_0$. Choose
		$t_e>\max(4t_0,1000B_*)$ so that
		\[
		t_eu(t_e)^2<\min\{.01u(t_0)^2,\eta_ct_m/(3F_0)\}.
		\]
		Let's define $D_0=3t_e$, $f=u$ up to $t_e$ and
		$f(t)=u(t_e)e^{-(t-t_e)/2}$ afterwards. On $(t_*,t_e)$ the formula for $u$ and
		$0<u\le1$ imply
		\[
		0\le-(\log f)'(t)=\frac{d}{t}\big[1-(1-\alpha)u(t)^\alpha\big]
		\le \frac d{t_m}\le\frac{1.53}{4}<\frac12 .
		\]
		The logarithmic slope is zero below $t_*$ and $-(\log f)'=1/2$ above
		$t_e$. Thus the stated bounds hold almost everywhere, including when
		$t_*=t_m$. Integrating $-2(\log f)'\le1$, we obtain $f^2\ge e^{-t}$,
		and $t^3f^2$ continues to decrease on the exponential tail.
		
		Using the integrating factor $\pi$, we can express $P$ explicitly as
		\[
		\pi(t)=\exp\!\int_{t_m}^t B_0(s)\,ds/s,\qquad
		P(t)=\pi(t)^{-1}\int_t^\infty\pi(s)f'(s)^2\,ds .
		\]
		Since $B_0\le B_*$, $\pi$ grows at most polynomially, and the
		exponential tail of $f'$ makes the integral finite.
		On every compact interval, $\pi,\pi^{-1}$ are Lipschitz since
		$B_0(t)/t$ is bounded. The integral has almost-everywhere derivative
		$-\pi(t)f'(t)^2$ and is itself Lipschitz there because $f'$ is bounded.
		Thus $P$ is locally Lipschitz, including at the joins.
		For $t\ge t_e$ we have $\pi(t+v)/\pi(t)\le e^{B_*v/t_e}$. Thus
		$P\le q_e f^2$ there, with $q_e=[4(1-B_*/t_e)]^{-1}$.
		For $t\le s\le t_e$, $\pi(s)/\pi(t)\le F_0 s/t$. Splitting the
		integral at $t_e$, we obtain
		\[
		tP(t)\le F_0\left[\min\{d u(t)^2/2,3d\alpha/4\}+q_e t_eu(t_e)^2\right].
		\]
		On $[t_m,t_*]$, by the $3d\alpha/4$ bound we have $P\le\eta_c$.
		For $t\le t_0$, $tP/f^2\le F_0(d/2+.01q_e)<.79$.
		For $t_0\le t\le t_e$, using $t_eu(t_e)^2\le tu(t)^2$, we obtain
		$P/f^2\le F_0(d/(2t_0)+q_e)<.251$. This bound holds everywhere
		since $.79/t_m<.251$ and $q_e<.251$. The bounds $f^2\le C_f e^{-t}$
		and $\int_t^\infty P\le C_f f(t)^2$ follow on the exponential tail
		and then on the compact interval $[t_m,t_e]$, where $f>0$.
		
		Let's define $b=D_0/k$ and choose a smooth nondecreasing cutoff $\chi$,
		zero on $(-\infty,0]$ and one on $[1,\infty)$. Let's define $h_p(0)=0$ and
		\[
		h_p'(s)=k+(k_p-k)\chi\!\left(\frac{\log(s/b)}L\right).
		\]
		We then have $k\le h_p'\le k_p$ and the two affine formulas, with
		$d_p=\int_0^{be^L}(k_p-h'_p)\,ds$. Choose $L$ so that
		$0\le s h_p''/h_p'\le (K_*/k)\|\chi'\|_\infty/L\le\eta$.
		Integrating from $v$ to $s$, we obtain
		$h_p'(s)(v/s)^\eta\le h_p'(v)\le h_p'(s)$ for $0<v<s$.
		Integrating once more, we find $1\le sh_p'(s)/h_p(s)\le1+\eta$.
	\end{proof}
	
	As in Section \ref{subsec:4-1}, assume $m\ge3$ and let $u$ be
	a bounded entire solution of finite Morse index with
	$M_s^u(0)=s^{-m}E_u(B_s(0))\to\infty$.
	Thus the centered level is nonempty and both phases satisfy
	$1-pu(x)\le C_u e^{-a\operatorname{dist}(x,\Sigma)}$, as shown above.
    The upper and lower area factors for disk averaging in Lemma~\ref{lem:6-6}
    have ratio $\sqrt2\,2^m$. To choose the tolerance before constructing
    the disks, we record the numerical inequality used in Lemma~\ref{lem:6-9},
	\[
	(1+10^{-4})(.251)\,2(1.01)(1+1.01^2)\sqrt2\,2^m\eta
	< 2^{m+1}\eta .
	\]
	Fix $\eta<\min(10^{-4},.0029 c_I/2^{m+1},\theta_m/64)$, with
	$\theta_m$ from Lemma \ref{lem:6-5}. Then
	$(1-\eta)/(1+\eta)\ge1-\theta_m/32$ as needed in
	Lemma \ref{lem:6-6}. Choose $T$ sufficiently large for
	Theorem \ref{thm:3-1}, Lemmas \ref{lem:6-1} and \ref{lem:goodfoot} at
	this tolerance and for Lemma \ref{lem:6-4} at $\tau=10^{-4}$. Fix
	the disk radius $S$ of Theorem \ref{thm:3-1}(2), then the angular cutoff,
	with $s_0^{-1}<1.005$ and
	$(\max_p\lambda_p)S\sqrt{1-s_0^2}<(\log2)/3$.
	Indeed $s_0=1-\delta_1e^{-L_\Gamma}\uparrow1$ as $L_\Gamma\to\infty$.
	The upper bound $4\delta_1/a_0^3+2\|\chi'\|_\infty/(L_\Gamma a_0^2)$
	for $\eta_\Gamma$ decreases, preserving the transition bound in
	Lemma \ref{lem:4-6}.
	Fix the chart angle with $\cos(2\theta)>s_0$ as well.
	In Lemma \ref{lem:6-7} take $k_p=\lambda_p/G_1$ with
	$G_1=\Gamma(1)$, $B=2$ and $0<\eta'<10^{-4}$ as the scalar tolerance.
	The following comparisons hold uniformly for all choices of its four
	cutoffs $t_*,t_0,t_e,D_0$. We fix their values after the geometric scales.
	At a base point $z$, choose $p\in\{-1,1\}$ attaining $t(z)=\min_{q=\pm1}h_q(D_q(z))$, using $p=1$ in case of a tie. Let's define $D=D_p(z)$,
	$\xi=Dh_p'(D)/t$ and $v=Dh_p''(D)/h_p'(D)$. Then
	\[
	kD\le t\le h_q(\rho)\le K_*\rho \quad(D_q=\rho),\qquad
	t\le D_0\ \Longrightarrow\ D=\rho,\quad \xi=1,\quad v=0 .
	\]
	Indeed each $h_q$ lies between $ks$ and $K_*s$. If $t\le D_0$, then
	$D\le D_0/k$, and both $h_q$ equal $ks$ on $[0,D]$. A smaller
	$D_q$ would contradict minimality of $t$. By Lemma \ref{lem:4-6}
	one may take $e_D\le C_\Gamma D^{-\gamma}$ for $D\ge1$.
	Choose $\omega(s)=2^{1+\gamma}C_\Gamma(1+s)^{-\gamma}$.
	Since $h_p(0)=0$ and $h_p'\le K_*$, we have $t=h_p(D)\le K_* D$,
	so $1+t/K_*\le1+D\le2D$ for $D\ge1$. Hence
	\[
	(1+\eta')e_D\le\omega(t/K_*),\qquad
	\int_1^\infty\omega(s)\,ds/s\le 2^{1+\gamma}C_\Gamma/\gamma .
	\]
	Indeed $D\le2t/k\le(2K_*/k)\rho$, so Lemma \ref{lem:4-6}
	applies with $C_*=2K_*/k$ when $\rho$ is large.
	For the resulting smooth upper support $D_*\ge D_p$ touching at $z$,
	$h_p(D_*)\ge h_p(D_p)\ge t$ near $z$, with equality at $z$ even
	when both signs attain the minimum. If $\Delta D_*\le L+b_D|\nabla D_*|^2/D$
	at $z$, then by the chain rule for the upper support we have
	\[
	\mathcal S=h_p' L,\qquad b=(b_D+v)/\xi .
	\]
	In Lemma \ref{lem:4-6}(1) replace $b_p$ by $\max(b_p,0)$.
	This increases the upper bound for the Laplacian and preserves all
	its stated coefficient bounds, which are nonnegative. In part (2),
	$(1-s)/(1+s)\ge0$. Hence $b_D\ge0$ in both cases, and
	$b\ge-\eta'$ since $|v|\le\eta'$ and $\xi\ge1$.
	As in Lemma \ref{lem:4-6}, let's define $s=0$ for a limiting tangent direction.
	When $t<D_0$ we have $D=\rho$. Before adding $e_D$, the coefficient
	is at most one for $0\le s\le a_0$, at most $\eta_g$ for $a_0<s<s_0$,
	and equals $(1-s)/(1+s)\le1$ for $s\ge s_0$.
	For $t\ge D_0$ it is at most two. Thus
	\[
	\begin{array}{c|c|c}
		& b\text{ bounded above by}& B_0-b\text{ bounded below by}\\ \hline
		t<D_0 &1+\omega(t/K_*)&0\\
		t\ge D_0 &(1+\eta')(2+\eta')+\omega(t/K_*)&2
	\end{array}
	\]
	by Lemma \ref{lem:6-7}(1), (3). Let's define $F=f(t)$ and $\tau=10^{-4}$.
	For later use its scalar bounds are
	\[
	-P'=f'^2+B_0P/t,\quad P\le.251 F^2,\quad
	tP\le .79 F^2\ (t<t_0),\quad t^3 F^2\le\epsilon_c\ (t\ge t_0).
	\]
	
	We choose $t_m$ large enough for Lemma \ref{lem:6-7} and require
	$\omega(t_m/K_*)<.01$. We increase it until Lemmas \ref{lem:4-6} and
	\ref{lem:4-7} and the contact and disk estimates below apply whenever
	$\rho\ge t_m/K_*$ and $D\le (2K_*/k)\rho$. By Section \ref{subsec:4-2}, both $D_p$ are finite for this
	nonplanar solution. If $r(z)=0$, then by Lemma \ref{lem:2-4} the
	phase is affine with unit slope. This would imply a planar layer, excluded by
	Section \ref{subsec:4-1} under the assumed energy divergence.
	Thus on $\Sigma_g$ we have $0<r(z)<\delta$. For $\delta$ sufficiently small,
	Lemma \ref{lem:2-4} implies that every admissible chord satisfies $\ell\Gamma(s)\ge\ell/s
	\ge c\log(1/r)$. Taking the infimum in both signs
	preserves this lower bound for $\rho$. Hence, if we choose
	$\delta$ sufficiently small, then $t\ge k\rho/2\ge t_m$ on $\Sigma_g$.
	At the same time decrease $\delta$ for Lemma \ref{lem:6-4} at the fixed
	$T,\tau$ and for the graph and area bounds of Lemma \ref{lem:6-6}
	at radii $S$ and $2S$. The latter bounds depend only on the level
	geometry, so any auxiliary depth used there leaves $I_T$ unchanged.
	Now fix $L,c_0$ by Lemma \ref{lem:6-4} and set
	\[
	\mathcal C_0=\{s_X<4L\},\qquad
	\mathcal C_1=\{s_X<10L+10S+2\}.
	\]
	Take $0\le\mu\le1$ equal to zero on $s_X\le L/2$ and one on $s_X\ge L$,
	with $|\nabla\mu|\le3/L$. If $X=\varnothing$, take $\mu=1$.
	
	We take $x=z$. If the minimizing chord from $z$ to $y$ satisfies
	$s\ge s_0$, we also consider $x=y$. At $x$ we take a tangent ball of radius
	$R_b=c_\Gamma D$ with inward normal $N=p\nu(x)$. For a unit-speed
	geodesic $Y$ of the level with $Y(0)=x$ and $Y'(0)=v$, the function
	$|Y(t)-x-R_bN|^2$ has a minimum at zero. Thus
	\begin{equation}\label{eq:inward-ball-lower}
		0\le \tfrac12(|Y-x-R_bN|^2)''(0)
		=1+R_b A_N(v,v),\qquad -m/R_b\le pH(x).
	\end{equation}
	The clearing estimate of Section \ref{subsec:4-1} holds throughout
	each phase at the centered level, so Theorem \ref{thm:2-1} applies.
	By \eqref{eqn:2-12}, its coefficient is
	$b_{\rm ball}=q(c)^2/(8\max\{\int_{-1}^c q,\int_c^1q\})>0$.
    By the theorem, $pH(x)+b_{\rm ball}r(x)\le C D^{-1-\gamma_{\rm ball}}$.
    Combining this with $-m/R_b\le pH(x)$ and $r(x)\ge0$, we obtain
    $|H(x)|\le C/D$ and $b_{\rm ball}r(x)\le m/R_b+C D^{-1-\gamma_{\rm ball}}$.
	If $x\in\mathcal C_1$, choose $x'\in X$ with
	$|x-x'|<10L+10S+3$. Then
	$r(x)\ge r(x')e^{-C|x-x'|}\ge\delta e^{-C(10L+10S+3)}$
	by Lemma \ref{lem:2-4}. Consequently
	\[
	r_c:=\delta e^{-C(10L+10S+3)}\le r,\qquad
	b_{\rm ball} r_c\le m/(c_\Gamma D)+C D^{-1-\gamma_{\rm ball}}
	\quad(D\text{ large}) .
	\]
	Thus $D\le D_c$ with $D_c$ fixed before $t_*,t_0,t_e,D_0$. Take
	$t_*>\max(t_m,K_*D_c)$: at each such base point $z$, $F=1$ and $P\le\eta_c$.
	Let's define $U$ as the set of points $z\in\Sigma_g$ with $z\in\mathcal C_1$ or with
	$s\ge s_0$ and $y(z)\in\mathcal C_1$. Only on this contributing set
	do we use $P(t(z))\le\eta_c$. If $y(z)\in\mathcal C_1$, then
	$|z-y(z)|=D/G_1\le D_c/G_1$. Thus $U\subset\{s_X\le H_c\}$ with
	$H_c=10L+10S+2+D_c/G_1$. For $s<s_0$, the pointwise bound
	$|A(z)|\le C\sqrt{r(z)}$ in Lemma \ref{lem:6-1} implies
	$a(z)^2=|A(z)|^2\le C^2r(z)$. Hence
	\[
	(1+\eta_g+e_D)\xi a^2t
	\le (1+\eta_g+C_\Gamma)(1+\eta')Cr K_*D_c .
	\]
	For $s\ge s_0$, we use $|H(x)|\le C/D$ at $x=z$ and $x=y$ to obtain
	$G_1 h_p'|s\,pH(z)+pH(y)|\le 2C\max_p\lambda_p/D$.
	Since $D\ge1$, both bounds are independent of the four scalar
	cutoffs. The curvature contribution is therefore at most
	\[
	C_{\rm col}\int_U w P(t(z))\,dS_z
	\le C_{\rm col}\eta_c\int_{\Sigma_g\cap\{s_X\le H_c\}}w\,dS
	\le C'_{\rm col}\eta_c N_R
	\]
	by the collar estimate in Lemma \ref{lem:6-2} with
	$d\mu_0=dS|_{\Sigma_g}$, $N_\chi=N_R$ and $H=H_c$.
	Here $H_c$ is already fixed, so $e^{2(H_c+2)/R}$ is bounded
	uniformly for all sufficiently large $R$.
	
	For the sign $p$ above, apply Lemma \ref{lem:4-6} with $C_*=2K_*/k$.
	Its estimates at $z$ follow from Lemmas \ref{lem:4-2} and \ref{lem:4-4},
	with clearing at both levels by Section \ref{subsec:4-1}. The tangent balls at $z$
	and at each $y\ne z$ in Proposition \ref{prop:4-2} have radii $\ge c_\Gamma D$,
	so Theorem \ref{thm:2-1} applies. The resulting upper support has
	$\Delta t\le\mathcal S+b|\nabla t|^2/t$, where
	\[
	\mathcal S=
	\begin{cases}
		(1+\eta_g+e_D)\xi a^2t,&0\le s<s_0,\\
		G_1h_p'(D)[s\,pH(z)+pH(y)],&s\ge s_0.
	\end{cases}
	\]
	Here $\eta_g,\eta'<10^{-4}$ and $(1+\eta')e_D\le\omega(t/K_*)<.01$.
	\begin{lemma}\label{lem:6-8}
		Assume $m\ge3$ and let $u$ be a bounded entire solution of finite
		Morse index with $M_s^u(0)\to\infty$. For the choices of parameters
		above, let $t=\min_p h_p(D_p)$, $F=f(t)$ and $w=\chi^2$.
		Take a Lipschitz cutoff $0\le\mu\le1$ with $\mu=0$ on $s_X\le L/2$,
		$\mu=1$ on $s_X\ge L$ and $|\nabla\mu|\le3/L$; take $\mu=1$ if
		$X=\varnothing$. Then the distributional upper bound on $\Delta_\Sigma t$ implies
		\[
		\int w|\nabla F|^2\leq
		\int\mu^2 w\{P\mathcal S-(B_0-b)P|\nabla t|^2/t\}
		+\int P\nabla t\cdot\nabla(\mu^2w).
		\]
		The part of the last integral with $\mu^2\nabla w$ is at most
		\[
		C_fR^{-2}\int wF^2+
		C_fR^{-1}\bigg(N_R+\int_{\mathcal C_0^c}wI_TF^2\bigg).
		\]
		The part with $2\mu w\nabla\mu$ has absolute value at most
		$C_{\rm col}\eta_c N_R$, where $C_{\rm col}$ is independent of
		$t_*,t_0,t_e,D_0$ and $\eta_c$.
	\end{lemma}
	\begin{proof}
		Both $D_p$ are finite by Section \ref{subsec:4-2}. Hence on every
		relatively compact graph patch, by Proposition \ref{prop:4-2} we have local
		Lipschitz and semiconcavity bounds. Use $p=+$ in a tie and the Borel
		minimizer of Proposition \ref{prop:4-2} for the attaining sign, with
		$s=0$ for a tangent direction. Let's define $D=D_p(z)$ and
		$\rho=\min(D_+(z),D_-(z))$. Since
		$kD/2\le t\le K_*\rho$ and $t\ge t_m$, we have
		$D\le (2K_*/k)\rho$ and $\rho\ge t_m/K_*$. By our choice of $t_m$,
		Lemma \ref{lem:4-6} applies. In its estimates we can take the Borel coefficient
		\[
		b_D=\begin{cases}
			\min\{aD,\,1+{\bf1}_{\{D>D_{-p}\}}\}+e_D,&0\le s\le a_0,\\
			\eta_g+e_D,&a_0<s<s_0,\\
			(1-s)/(1+s),&s\ge s_0 .
		\end{cases}
		\]
		In the first case this choice only increases the upper bound.
		Thus $b=(b_D+v)/\xi$ is Borel. The function $\mathcal S$ is also Borel,
		since $H$ is continuous and $z\mapsto y(z)$ is Borel on $s\ge s_0$.
		Let's define $\delta_v^2u(x)=u(x+v)+u(x-v)-2u(x)$.
		For $p$ attaining the minimum at $x$, by Taylor's formula we have
		\[
		\delta_v^2t(x)\le\delta_v^2(h_p\circ D_p)(x)
		\le h_p'(D_p(x))\delta_v^2D_p(x)
		+\|h_p''\|_\infty\operatorname{Lip}(D_p)^2 |v|^2\le C|v|^2 .
		\]
		Thus $v(x)=C|x|^2/2-t(x)$ is convex in each sufficiently small chart.
		Its distributional Hessian is a positive matrix-valued measure, and
		its absolutely continuous density is the Hessian in Alexandrov's
		second-order expansion, almost everywhere
		\cite[pp. 159, 167]{Dudley}. Subtracting this Hessian from $CI\,dx$, we obtain
		$D^2t=B\,dx+\mu^s$ with $\mu^s\le0$, where $B$ is the corresponding
		pointwise Hessian of $t$. At a point of second differentiability, a
		smooth upper support $T$ satisfies $DT=Dt$ and $D^2T-B\ge0$.
		For the induced metric $(g_{ij})$ in this chart, the singular part of the
		distributional Laplacian is $\sqrt{\det g}\,g^{ij}\mu^s_{ij}$.
		This is a nonpositive measure since $(g^{ij})$ is positive definite
		and $\mu^s$ is negative semidefinite. At a point of second differentiability,
		the Christoffel terms for $T$ and $t$ agree since $DT=Dt$.
		Taking the metric trace of the upper support inequality, we therefore obtain
		$\Delta_\Sigma t\le(\mathcal S+b|\nabla t|^2/t)\,dS$.
		
		To test the distributional inequality, we first establish the following pointwise bounds.
		On $\Sigma_g$, we have $|\nabla u|\ge q(c)\sqrt{1-\delta}$. By the reciprocal
		bound of Proposition \ref{prop:4-2}, at a differentiability point of
		$t,D_+,D_-$ and $D=D_p$ with $t=h_p(D_p)$, we have
		\begin{equation}\label{eq:reach-caccioppoli}
			|\nabla t|=h'_p(D)|\nabla D|\le C K_*D^2\le C' t^2,
			\qquad e^{-t}|\nabla t|^2\le (C')^2\sup_{v\ge0}v^4e^{-v}<\infty .
		\end{equation}
		The gradients of $h_p(D_p)$ and $t$ agree since their
		difference has a local minimum at the contact point. For $s<s_0$,
		$0\le e_D=C_\Gamma D^{-\gamma}\le C_\Gamma$, $1\le\xi\le1+\eta'$ and
		$|A|\le C$ on $\Sigma_g$, so
		$|\mathcal S|=(1+\eta_g+e_D)\xi |A|^2t\le Ct$.
		For $s\ge s_0$, by the lower curvature comparison
		$pH\ge-m/(c_\Gamma D)$ and the upper bound from
		Theorem \ref{thm:2-1}, we have $|H|\le C/D$ at $z$ and $y$.
		By Lemma \ref{lem:6-7}, we have $P+|f'|^2\le C_f e^{-t}$ and
		$|P'|=|f'|^2+B_0P/t\le C_f e^{-t}$ since $B_0$ is bounded and $t\ge t_m$.
		
		Let $\chi_j$ be an ambient cutoff, one on $B_j(x_0)$, zero off
		$B_{2j}(x_0)$, with $|\nabla\chi_j|\le C/j$.
		For $\psi=\mu^2w\chi_j$, the nonnegative Lipschitz test $\psi P(t)$
		has support contained in
		$\Sigma\cap\overline B_{2j}(x_0)\cap\{s_X\ge L/2\}$, a compact
		subset of $\Sigma_g$. For $X=\varnothing$ the closed level is regular.
		By mollifying the test function in charts, we can approximate it uniformly with bounded gradients
		converging almost everywhere. By uniform convergence we may pass to the limit in the measure
		integral, and by the coarea formula we have $\nabla t=0$ almost everywhere
		over the exceptional scalar arguments for $f',P'$. Hence
		\[
		\begin{aligned}
			\int\psi P\,d\Delta_\Sigma t
			&=-\int P\nabla\psi\cdot\nabla t-\int\psi P'|\nabla t|^2,\\
			-P'|\nabla t|^2&=|\nabla F|^2+B_0P|\nabla t|^2/t .
		\end{aligned}
		\]
		Applying the upper bound for $\Delta_\Sigma t$, we find that the resulting
		densities are bounded by $C_f w$, by \eqref{eq:reach-caccioppoli},
		boundedness of $b,B_0$, and $t\ge t_m$. Differentiating $\chi_j$
		contributes at most $C_f\mathcal A_R/j$, where
		$\mathcal A_R=\int_{\Sigma_g}w\le CK(R)R^m<\infty$ by
		Section \ref{subsec:4-1}.
		Let $j\to\infty$. Since $F=1$ where $\mu<1$, this proves the first
		inequality. On $I=\{L/2\le s_X\le L\}$, $t\le K_*D_c<t_*$. In
		particular the term involving $\nabla\mu$ satisfies
		\[
		\left|\int 2w\mu P\nabla\mu\cdot\nabla t\right|
		\le C\eta_c (K_*D_c)^2 L^{-1}\int_I w
		\le C_{\rm col}\eta_c N_R
		\]
		by the surface estimate of Lemma \ref{lem:6-2} with $H=L$.
		This term vanishes when $X=\varnothing$.
		
		Finally, let's define $\Psi(t)=\int_t^\infty P(s)\,ds\le C_f F^2$.
		Integrating by parts with the same cutoffs, we obtain
		\[
		\int \mu^2 P\nabla t\cdot\nabla w
		=\int \Psi(\mu^2\Delta_\Sigma w+2\mu\nabla\mu\cdot\nabla w),
		\qquad
		|\Delta_\Sigma w|\le C_mw/R^2+2|H|w/R.
		\]
		Indeed $\Delta_\Sigma w=\operatorname{tr}_{T\Sigma}D^2w-H\partial_\nu w$,
		and the term in which the derivative falls on $\chi_j$ is bounded by $C_f\mathcal A_R/(jR)$.
		Let's define $\mathcal C_0=\{s_X<4L\}$, $w=\chi^2$ and $N_R=N_\chi$.
		On $\mathcal C_0^c$ use $|H|\le Cr$ by Lemma \ref{lem:6-1}.
		For $P_0=T\ge P_*(N,W,\eta)$ and the corresponding small $\delta$,
		by Theorem \ref{thm:3-1}(1) we have $c_Ir\le I_{P_0}=I_T$.
		Since $\operatorname{supp}\nabla\mu\subset\{L/2\le s_X\le L\}
		\subset\mathcal C_0$, the remaining terms use $F\le1$,
		$|\nabla\mu|\le3/L$, $|\nabla w|\le2w/R$, and
		$\int_{\mathcal C_0}w\,dS\le C_LN_R$ by Lemma \ref{lem:6-2}
		with $d\mu_0=dS|_{\Sigma_g}$, $H=4L$ and $N_\chi=N_R$.
		This proves the estimate for the term involving $\nabla w$.
	\end{proof}
	
	\begin{lemma}\label{lem:6-9}
		Let $u$ be a nonplanar bounded entire solution of finite Morse index,
		with $M_s^u(0)\to\infty$ and with the weighted moments and chord
		distances of Section \ref{subsec:4-1}.
		For $m\ge4$, with $\mathcal C_0=\{s_X<4L\}$ there is $c_*>0$, independent of the cutoff parameters $t_*,t_0,t_e,D_0$, such that for each $\epsilon>0$ the functions
		$h_p,f$ of Lemma \ref{lem:6-7} may be chosen to satisfy,
		for all sufficiently large $R$,
		\[
		c_*\left(N_R+\int_{\mathcal C_0^c}wrF^2\right)
		\leq\epsilon A_R+C_f\left(R^{-2}\int wF^2+V_R\right).
		\]
		Here $F=f(\min_p h_p(D_p))$ and $C_f$ may depend on $\epsilon$.
		One may take $c_*=\min(c_0/2,.05c_I)$, with $c_0$ from
		Lemma \ref{lem:6-4} and $c_I$ from Theorem \ref{thm:3-1}.
		The local disk comparison \eqref{eqn:disk-reach-drift} also holds for
		$m=3$ under the same local chord and curvature hypotheses.
	\end{lemma}
	\begin{proof}
		Use the Borel choice of sign and minimizer in Lemma \ref{lem:6-8},
		and write $t_z=t(z)$ and $D=D_p(z)$. Both the upper-support inequality
		and its distributional interpretation were proved there. Wherever $t$ is
		differentiable, its gradient agrees with that of the upper support, so $\nabla t=h_p'(D)\nabla D_*$.
		We estimate the right-hand side of that lemma separately in the two
		angular ranges. The integrals below carry the weight $w$.
		
		\smallskip\noindent\emph{The case $0\le s<s_0$.}
		For $t=t_z<t_0$, by the common linear formula we have
		$P\mathcal S\le .79(1+.0001+.01)a^2F^2<.80a^2 F^2$.
		For $t\ge t_0$ we have $P\mathcal S\le2a^2tP$.
		Choose $a_c>0$ with $2a_c/k<1/4$ and $2a_c^2<.3(kg_\Gamma/2)^2$.
		If $at\le a_c$, then $aD<1/4$, hence $|\nabla t|\ge kg_\Gamma/2$
		by Lemma \ref{lem:4-6}. For $t<D_0$, $\xi=1$, $v=0$ and
		$e_D\le\omega(t/K_*)$. On this branch $b=b_p+e_D$ with
		$b_p\le aD+\eta_g$, so
		$B_0-b=1+\omega(t/K_*)-b_p-e_D\ge1-aD-\eta_g>.74$.
		For $t\ge D_0$ this difference is at
		least two. Thus $2a^2tP$ is absorbed by the negative term
		$(B_0-b)P|\nabla t|^2/t$ in Lemma \ref{lem:6-8}. If $at>a_c$, use
		$P\le.251F^2$ and $t^3F^2\le\epsilon_c$ to obtain
		$2a^2tP\le.502\epsilon_c a^2/t^2\le .502\epsilon_c a^4/a_c^2$.
		
		\smallskip\noindent\emph{Estimates near $z$ and $y$.}
		Suppose $s\ge s_0$. The chord from $z$ to $y$ has length $\ell=D/G_1$. For
		$x=z$ or $y$, let $v$ be the unit vector along the chord pointing from $x$ to the other point. We set
		$N_x=p\nu(x)$, $s_x=N_x\cdot v$ and
		$\vartheta_x=\sqrt{1-s_x^2}$. We have $s_z\ge s_0$ and $s_y=1$:
		varying $y$ in $\Sigma$ at the minimum, we obtain $(z-y)\perp T_y\Sigma$ since
		$\Gamma'=0$. An intermediate level point $z+v(y-z)$ with $0<v<1$
		would have cost $vD<D$ in the same direction. The open segment
		therefore stays in the phase $p(u-c)>0$ that it enters at $z$.
		The reversed chord has the same weighted length, because its incidence
		at $y$ equals one and $\Gamma(1)=\Gamma(s_z)=G_1$. If $y\in\Sigma_g$,
		then $t(y)\le h_p(D_p(y))\le h_p(D)=t_z$. In particular we can
		compare $F(y)$ and $F(z)$ whenever $y$ lies outside the collar.
		If $y$ belongs to $X$, it lies in the collar, where the estimate preceding
		Lemma \ref{lem:6-8} uses only $P(t_z)$. Also
		$\lambda_{\min}\ell/2\le t_z\le\lambda_{\max}\ell$, where
		$\lambda_{\min}=\min_p\lambda_p$ and $\lambda_{\max}=\max_p\lambda_p$.
		
		Since $s_z\ge0$, to bound $s_z pH(z)+pH(y)$ from above we need only
		consider those $x\in\{z,y\}$ for which $pH(x)>0$. At each such point
		the inward tangent ball has radius at least $c_\Gamma D$
		by Proposition \ref{prop:4-2}. On every such chord,
		$D\ge t_z/K_*\ge t_m/K_*$. We chose $t_m$ large enough for
		Lemma \ref{lem:4-7} and for $c_\Gamma t_m/K_*$ to exceed the minimum
		radius required in Theorem \ref{thm:2-1}. Its clearing hypothesis follows
		from Section \ref{subsec:4-1}. With $\gamma=\gamma_{\rm ball}$, we therefore have
		\[
		b_{\rm ball} r(x)\le pH(x)+b_{\rm ball}r(x)\le C_\Gamma D^{-1-\gamma}.
		\]
		If $x$ lies outside $\mathcal C_1$, the disk $D_{2S}(x)$
		lies in $B_{4S}(x)$ and is disjoint from $X$. By Lemma \ref{lem:2-4}, we have
		$r(w')\le e^{4CS}r(x)$ on the disk. There $r(w')<\delta\le1/2$, so
		$|\nabla d(w')|\ge1/\sqrt2$. With $B=D^2d$ the ambient phase Hessian
		in Lemma \ref{lem:2-4}, its bound $|B(w')|\le C\sqrt{r(w')}$ and the level
		formula $|A(w')|\le |D^2d(w')|/|\nabla d(w')|$ therefore imply
		$K_x:=\sup_{D_{2S}(x)}|A|\le C_S\sqrt{r(x)}$ independently of any
		normal depth.
		Let's write $w'=x+\zeta+j(\zeta)N_x\in D_S(x)$, where
		$\zeta\in T_x\Sigma$, $|\zeta|<S$ and $j(0)=0$, $Dj(0)=0$.
		By Lemma \ref{lem:6-6}, $|Dj|\le1/15$. For the graph map
		$Y(\zeta)=x+\zeta+j(\zeta)N_x$ its second fundamental form satisfies
		$|D^2j(v,v)|\le\sqrt{1+|Dj|^2}\,K_x|DY(v)|^2\le 2K_x |v|^2$.
		Integrating along $[0,\zeta]$, we obtain
		$|j(\zeta)|\le S^2K_x$, $|Dj(\zeta)|\le2S K_x$, and hence
		$|\nu(w')-\nu(x)|\le4S K_x$ by the unit normal formula.
		We move $x$ to $w'$ and keep the other point fixed.
		The new chord satisfies $\ell'v'=\ell v-b$, $b=w'-x$. Hence
		\[
		\ell'-\ell\le -v\cdot b+\frac{|b|^2}{2\ell}
		\le S\vartheta_x+C_S(K_x+\ell^{-1}),\qquad
		|v'-v|\le 2|b|/\ell .
		\]
		For large $D$ its incidence $s'=p\nu(w')\cdot v'$ exceeds $1/2$
		and $|s'-s_x|\le C_S(K_x+\ell^{-1})$. By Taylor's formula at
		$s_x$, where $\Gamma=G_1$ and $\Gamma'=0$,
		$0\le\Gamma(s')-G_1\le C_\Gamma|s'-s_x|^2$. Use this competitor
		in $t(w')\le h_p(\ell'\Gamma(s'))$. Since $G_1 h_p'\le\lambda_p$,
		$\ell'\le2\ell$ and $\ell=D/G_1$, we have
		\begin{equation}\label{eqn:disk-reach-drift}
			\begin{aligned}
				(t(w')-t_z)^+
				&\le\lambda_{\max} S\vartheta_x+
				C_{S,\Gamma}(\ell^{-1}+K_x+\ell K_x^2)\\
				&\le\lambda_{\max} S\sqrt{1-s_0^2}+
				C_{S,\Gamma}\big(D^{-1}+D^{-(1+\gamma)/2}+D^{-\gamma}\big)
				\le\log 2 .
			\end{aligned}
		\end{equation}
		The angle was chosen before $t_m$, and the three powers of $D$ tend
		to zero independently of $t_*,t_0,t_e,D_0$. Integrating
		$0\le-2(\log f)'\le1$, we obtain $f(t_z)^2\le2F(w')^2$ on the whole disk.
		
		\smallskip\noindent\emph{Summation and absorption.}
		The enlarged-collar estimate preceding Lemma \ref{lem:6-8} bounds
		the curvature contribution of the bases in $U$ by $C_{\rm col}\eta_cN_R$.
		The $\nabla\mu$ term satisfies the same bound by that lemma. Absorb
		both constants in $C_{\rm col}$. For $z$ outside $U$, we use Theorem
		\ref{thm:3-1} and $G_1h'_p\le\lambda_p$ to obtain, at each $x\in\{z,y\}$ with $pH(x)>0$,
		\[
		G_1h'_p[pH(x)]^+\le .505 I_T(x)+\eta\fint_{D_S(x)}r,\qquad
		I_T(x)\ge.999a(x)^2 .
		\]
		Indeed, Theorem \ref{thm:3-1}(2) bounds $C_{p,T}$ by $(1+\eta)I_T$
		and $a^2$ by $(1+\eta)I_T/(1-\eta)$. Since $\eta<10^{-4}$, the
		two numerical constants in the display follow. For $t_z>cR$, by
		$|H(y)|\le C/D$, $D\ge1$, $G_1h'_p\le \lambda_p$ and
		$P(t_z)\le C_f e^{-t_z}$, the integral of the $y$ term before changing
		variables is at most $C_f e^{-cR}\mathcal A_R$. Since $\mathcal A_R\le C K(R)R^m$,
		this is at most $C_f V_R\sup_{R\ge1}R^4e^{-cR}$.
		For $t_z\le cR$, choosing $0<c\le\lambda_{\min}\log(1.01)/4$, we have
		$w(z)/w(y)\le e^{2|z-y|/R}\le e^{4c/\lambda_{\min}}\le1.01$ since
		$|z-y|=\ell\le2t_z/\lambda_{\min}$.
		On $\{pH(y)>0\}$, Lemma \ref{lem:4-7} bounds the pushforward
		of the base area under $z\mapsto y$ by $1.01\,dS_y$.
		Since $f$ is nonincreasing and $t(y)\le t_z$, we have
		$P(t_z)\le.251 f(t_z)^2\le.251F(x)^2$ for $x=z,y$ outside the collar. Thus
		the coefficients of $wI_TF^2$ are at most $.251(.505)<.128$
		at $z$ and $.251(.505)(1.01)^2<.131$ at $y$.
		For each disk error, by the comparison above we have $f(t_z)^2\le2F(w')^2$.
		For large $R$, $w(x)\le e^{4S/R} w(w')\le1.01 w(w')$.
		These disks miss $\mathcal C_0$. In reversing the disk integral, at each
		$w'\in\Sigma_g$ we obtain from Lemma \ref{lem:6-6}
		\[
		\int_{\{x:\ w'\in D_S(x)\}}\frac{dS_x}{|D_S(x)|}
		\le\frac{|B_{2S}(w')\cap\Sigma|}{\omega_m S^m}
		\le\frac{\sqrt2\,\omega_m(2S)^m}{\omega_m S^m}=\sqrt2\,2^m .
		\]
		The ball area estimate uses the single graph at $w'$ for the fixed
		radius $2S$. Thus the two disk terms
		together, including the area factor at $y$ and $(1+\tau)$, are at most
		\[
		(1+\tau)(.251)\,2(1.01)(1+1.01^2)\sqrt2\,2^m\eta
		\int_{\mathcal C_0^c}wrF^2
		\le .003\int_{\mathcal C_0^c}w I_TF^2 .
		\]
		The inequality follows from the chosen $\eta$ and $I_T\ge c_Ir$.
		
		On $s_X\le10L$ we have $t\le K_*D_c\le t_*$, so $F=1$ there.
		Extending $F$ by one on $X$ preserves local Lipschitz continuity
		since the extension is constant on the collar. Thus $F$ is admissible in
		Lemma \ref{lem:6-4}, whose compact error is at most $C_{u,\delta}V_R$ since $w(0)\le1\le V_R$. Fix $(1+\tau)C_{\rm col}\eta_c<c_0/8$ and take
		$\epsilon_c$ small enough that the contribution from
		$\{s<s_0,\ t\ge t_0\}$ is at most $\epsilon A_R/(1+\tau)$.
		Construct $f,P$ with these tolerances, then take
		$(1+\tau)C_f/R<\min(.005,c_0/4)$. At $z$ the coefficient is at most
		$.80a^2$ on $\{s<s_0,\ t<t_0\}$ and $.128I_T$ on $\{s\ge s_0\}$.
		Since $(1-\tau)S=.49995(a^2+I_T)$ and $I_T\ge.999a^2$,
		the remainder at $z$ after subtracting the curvature term satisfies
		\[
		1.0001\max\{.80a^2,.128I_T\}-.49995a^2
		\le\max\!\left\{\frac{1.0001(.80)-.49995}{.999},
		1.0001(.128)\right\}I_T
		<.301 I_T.
		\]
		After changing variables, the $y$ term uses a further
		$1.0001(.131)I_T$. The disk errors use at most $.003I_T$ and the
		$\nabla w$ error uses at most $.005I_T$, with the common weight $wF^2$.
		The remaining coefficient of $I_T$ is at least
		$.49995-.301-1.0001(.131)-.008>.059$.
		The remaining coefficient of $N_R$ is at least
		$c_0-c_0/8-c_0/4>c_0/2$. Since $I_T\ge c_I r$, this proves the claim
		with $c_*=\min(c_0/2,.05c_I)$.
	\end{proof}
	
	\begin{proof}[Proof of Proposition \ref{prop:4-1}]
		By Section \ref{subsec:4-1}, $M_s^u(0)\to\infty$ implies that $u$ is nonplanar,
		as required by Lemmas \ref{lem:6-4}, \ref{lem:6-6} and \ref{lem:6-9}.
		Estimate \eqref{eq:ext-clearing-core} at $c$ supplies the ball $K_0$ in Lemma \ref{lem:5-7}.
		For $w=\chi^2$ we have $(A_w,Z_w,J_w,N_w)=(A_R,Z_R,J_R,N_R)$,
		$\int w\leq CK(R)R^m$ on the good level, and $|\nabla\log w|\leq2/R$, uniformly in $x_0$.
		The two applications of Theorem \ref{thm:3-1} use different radii.
		Fix $\tau=10^{-4}$ in Lemma \ref{lem:6-4}. Choose $T$ large enough
		for that lemma and for Theorem \ref{thm:3-1}(2) at the fixed
		disk-error tolerance preceding Lemma \ref{lem:6-8}, then choose its
		radius $S_d$. Use $S=S_d$
		in \eqref{eqn:disk-reach-drift}, fix $s_0$ and the chart angle, and
		obtain $D_m$ from Lemma \ref{lem:5-7}. Now take
		$\epsilon_0=1/[4(1+D_m)]$. Part (3) and Lemma \ref{lem:6-6}
		allow an independent radius $S_a$ with $S_a^{-2}$ sufficiently small
		for this $\epsilon_0$. Use $k_p=\lambda_p/G_1$,
		$k=\min_p k_p$. Since the solution is nonplanar, we have $0<r<\delta$ on $\Sigma_g$
		by Lemma \ref{lem:2-4}. By Section \ref{subsec:4-2}, we have $D_p<\infty$
		for both signs, and $\ell\Gamma(s)\geq\ell/s\geq c_1\log(1/\delta)$
		by Lemma \ref{lem:2-4}, hence $\rho\geq c_1\log(1/\delta)$.
		Choose $\delta$ small enough for Lemma \ref{lem:6-4} with $\tau,T$ fixed,
		for both graph radii, and for $t\geq k\rho/2\geq(kc_1/2)\log(1/\delta)\geq t_m$.
		Lemma \ref{lem:5-7} keeps the same $D_m$ under this decrease.
		With this $\delta$, fix $L,c_0$ by Lemma \ref{lem:6-4} and
		$c_*=\min(c_0/2,.05c_I)$ as in Lemma \ref{lem:6-9}.
		
		Let's define $\mathcal B=A_R+Z_R+N_R$, $F=f(t)$ and
		$S_1=\int_{\mathcal C_0^c}wrF^2$.
		Since $r,E\le1$, $a^2\le Cr$ and
		$\mathcal A_R=\int_{\Sigma_g}w<\infty$, we have $A_R+Z_R<\infty$.
		By unit separation, the balls $B_{1/3}(\xi)$ are disjoint.
		Integrating $w(\xi)\le e^{2/(3R)}w$ over these balls and summing, we obtain
		$N_R\le C_m\int_{\R^{m+1}}w<\infty$.
		Since $0\le k_p s-h_p(s)\le d_p$,
		by Lemma \ref{lem:6-7} we have
		\[
		E\le e^{-t}\le F^2\le C_f e^{-t}\le C_f e^{\max_p d_p} E,
		\qquad J_R\le C_L N_R+S_1
		\]
		by Lemma \ref{lem:6-2} applied to $\mathcal C_0=\{s_X<4L\}$
		with $d\mu_0=dS|_{\Sigma_g}$ and $rE\le1$ there.
		Only the upper comparison for $F^2$ depends on $t_*,t_0,t_e,D_0$.
		Let's define $C_a$ as the coefficient of $N_R+V_R$ in Lemma \ref{lem:6-6}
		and $C_K$ as the compact error coefficient in Lemma \ref{lem:5-7}.
		Since $w(0)\le1\le V_R$, by these two lemmas we have
		\[
		\begin{aligned}
			\mathcal B&\le(1+D_m)A_R+D_m S_1+
			[1+D_m(1+C_L)]N_R+C_KV_R\\
			&\le\tfrac14 Z_R+C_2(N_R+S_1+V_R),\\
			C_2&=1+(1+D_m)C_a+D_m(1+C_L)+C_K .
		\end{aligned}
		\]
		All terms in $C_2$ have now been fixed. We apply Lemma \ref{lem:6-9}
		with $\epsilon=c_*/(4C_2)$, then choose the function $f$ and finally
		take $R$ sufficiently large. By this choice of $\epsilon$ and the comparison
		$F^2\le C_f e^{\max_p d_p}E$, we have
		\[
		C_2(N_R+S_1)\le\tfrac14 A_R+C_u V_R+C_u R^{-2}\int wE .
		\]
		Substituting into the estimate for $\mathcal B$ and using
		$A_R+Z_R\le\mathcal B$, we obtain
		\[
		\tfrac34\mathcal B\le C_u V_R+C_u R^{-2}\int wE
		\le C_u V_R+\tfrac14 Z_R+C_u'R^{-4}\mathcal A_R .
		\]
		The last inequality follows from
		$C_u R^{-2}E\le E^2/4+C_u^2 R^{-4}$. Since $Z_R\le\mathcal B$,
		we retain at least $\mathcal B/2$ on the left. By the area bound in
		Section \ref{subsec:4-1}, we have $R^{-4}\mathcal A_R\le C V_R$,
		so $\mathcal B\le C_u V_R$. Lemma \ref{lem:6-6} bounds
		$\int w|\nabla A|^2$ by the same quantity. On $\Sigma_g$,
		$l=|\nabla d|\ge1/\sqrt2$, so by \eqref{eqn:2-6} and
		$|\nabla r|\le Cr$ from Lemma \ref{lem:2-4} we have
		\[
		|H|=\left|q'(c)r/l+\partial_\nu r/(2l^2)\right|\le Cr,
		\qquad\int wH^2\le C Z_R .
		\]
		All restrictions on $R$ above use the fixed parameters and the
		bounds $w(0)\le1$, $|\nabla\log w|\le2/R$ and
		$w(x)/w(y)\le e^{2|x-y|/R}$, which hold uniformly in $x_0$.
	\end{proof}

	\section{Consecutive intersections and a stability inequality for two sheets}\label{sec:7}
	\subsection{Moment bounds and transverse crossings}\label{subsec:7-1}
	Assume $M_R^u(0)\to\infty$ and take $\delta$ as in
	Proposition \ref{prop:4-1}. For $m=N-1\geq4$ and sufficiently large $s$,
	let's define $S=\Sigma_g\cap B_s(x_c)$. Then
	\begin{namedequation}{M}\label{eqn:7-1}
		|S|\le C K(s)s^m,\qquad
		\int_S(r^2+a^4+|\nabla_\Sigma A|^2+H^2)\le C K(s)s^{m-4}.
	\end{namedequation}
	In \eqref{eq:phase-band-area} take $\eta$ equal to one on
	$B_s(x_c)$, supported in $B_{s+1}(x_c)$, with $|\nabla\eta|\leq2$.
	By the covering bound and \eqref{eqn:4-3}, respectively, we have
	\[
	\begin{aligned}
		|S|&\leq C E_u(B_{s+1}(x_c))\leq C K(s)s^m,\\
		e^{-2\sqrt2}\int_S(r^2+a^4+|\nabla_\Sigma A|^2+H^2)
		&\leq A_s+Z_s+\int_{\Sigma_g}w(|\nabla_\Sigma A|^2+H^2)
		\leq C K(s)s^{m-4},
	\end{aligned}
	\]
	since $w\geq e^{-2\sqrt2}$ on $S$. For $m=3$ we use the annular
	estimate of Lemma \ref{lem:12-5}.

	\subsection{Consecutive intersections with an oriented line}
	Let $m=N-1>2$ and $\Sigma=\{u=c\}=\{d=0\}$. Let's define $D(z)=r(z)=1-|\nabla d(z)|^2$.
	On the regular part of $\Sigma$, let's write $\nu$ for a unit normal, $A$
	for the second fundamental form and $a=|A|$. Fix $\delta$ as in
	Lemma \ref{lem:goodfoot}, $0<d_0<\delta/10$, and $0<\mu_{\rm tr}<1$.
	
	For a unit vector $e$ and $x\in e^\perp$, the intersections of
	$x+\R e$ with $\Sigma$ are the points $z=x+re$ for which
	$u(x+re)=c$. Call an intersection \emph{admissible} if it is
	regular and
	\[
	D(z)\le d_0,\qquad \mu(z,e):=|\nu(z)\cdot e|\ge\mu_{\rm tr}.
	\]
	At a singular intersection $D=1$. At an admissible one,
	$|\partial_e u(z)|\ge q(c)\sqrt{1-d_0}\,\mu_{\rm tr}>0$, so its
	height $r$ is a simple root of $u(x+re)-c$. For two admissible intersections $z,z+he$ with $h>0$,
	we have $D(z)>0$. Indeed, if $D(z)=0$, Lemma~\ref{lem:2-4}(1)
	makes $d$ affine of unit slope, so a transverse line crosses
	$\{d=0\}$ only once. We choose $d_0<\delta_*$ as in
	Lemma~\ref{lem:2-4}(3). Since $|\nu(z)\cdot e|\ge\mu_{\rm tr}$,
	the separation estimate in that lemma implies
	\[
	  h\ge c_1\mu_{\rm tr}\log(1/D(z)).
	\]
	Decrease $d_0$ so that $c_1\mu_{\rm tr}\log(1/d_0)>1$.
	Thus every bounded interval contains only finitely many admissible heights.

	For an admissible first pair $(y,e)$, denote the distance to the $j$-th
	admissible successor by $\tau_j(y,e)$, with value $+\infty$ if there
	are fewer than $j$ successors. These functions are Borel even when
	equality holds in either condition for admissibility.
	Indeed, at $z=y+se$ the three
	conditions $u(z)=c$, $D(z)\le d_0$, and
	$|\partial_e d(z)|^2\ge\mu_{\rm tr}^2|\nabla d(z)|^2$ are closed and
	characterize admissibility, since $|\nabla d(z)|^2\ge1-d_0>0$.
	For fixed $H>0$, the condition $\tau_j\le H$ is the projection of
	the set of $0=s_0<s_1<\cdots<s_j\le H$ with $s_i-s_{i-1}\ge1$ and
	$y+s_i e$ admissible for every $i$. The inequalities $s_i-s_{i-1}\ge1$
	already impose strict ordering and lose no admissible tuple by the
	spacing bound. This set is relatively closed in the parameter space
	times $[0,H]^j$, so its projection is relatively closed.
	Consequently, wherever the tuple exists, all its points
	$y+\tau_j(y,e)e$ and its span are Borel functions of $(y,e)$.
	
	For $k\geq2$ take $k$ consecutive admissible heights $r_1<\cdots<r_k$.
	Let's define $y=z_1$ and
	\[
	z_i=x+r_i e=y+t_i e,\qquad t_i=r_i-r_1,\qquad
	0=t_1<\cdots<t_k=t,\qquad \ell=k-1,\qquad g=t/\ell.
	\]
	For the graphs $r_i$ we orient the normals toward $e$.
	In $I_T$ we keep the increasing phase normal $\nabla d/|\nabla d|$.
	
	For $d_i=t_{i+1}-t_i$ and $D_i=D(z_i)$, we deduce from the separation
	estimate that $e^{-\kappa d_i}\le D_i$, where $\kappa=(c_1\mu_{\rm tr})^{-1}$.
	The mean of the $d_i$ is $g$. By Jensen's inequality, we have
	\begin{equation}\label{eqn:7-3}
		e^{-2\kappa g}\le\ell^{-1}\sum_{i=1}^{\ell}e^{-2\kappa d_i}
		\le C\ell^{-1}\sum_{i=1}^{\ell}D_i^2 .
	\end{equation}
	At fixed $e$ and $i$, $z_i$ determines the tuple by its $i-1$ nearest
	admissible predecessors and $k-i$ nearest admissible successors, if they exist.
	On its graph over $e^\perp$ the area formula reads
	\[
	dS_i=\sqrt{1+|\nabla_x r_i|^2}\,dx=\mu(z_i,e)^{-1}dx .
	\]

	\begin{lemma}\label{twosheets}
		Let $u$ be a nonconstant entire finite Morse index solution, $m=N-1>2$.
		At the centered level choose $T$ large, then $\delta$ small, for
		Theorem \ref{thm:3-1}(1) and Lemma \ref{lem:goodfoot}.
		Fix $e$ and take a compactly supported Lipschitz test $v$ on the open
		charts of $k=\ell+1$ consecutive admissible heights. With
		$p_i=\nabla_x r_i$, $B_0(p)=p/\sqrt{1+|p|^2}$, one has
		\begin{equation}\label{eq:physicalform}
			\left|\int \frac{B_0(p_k)-B_0(p_1)}{\ell}\cdot\nabla_x(v^2)\,dx\right|
			\le \frac{C}{\ell}\int |\nabla_x v|^2\,dx .
		\end{equation}
		At each $x$, the integrands are summed over the tuples on $x+\R e$.
	\end{lemma}
	\begin{proof}
		Let $l=|\nabla d|$ and choose $\nu=\nabla d/l$. Since
		$\Delta d=q'(u)r$ and $\partial_\nu r=-2lD^2d(\nu,\nu)$,
		\[
		H=\operatorname{div}\nu=\frac{q'(u)r}{l}
		+\frac{\partial_\nu r}{2l^2},\qquad
		|H(z_i)|\le\left(\frac{\|q'\|_\infty}{\sqrt{1-d_0}}
		+\frac{C}{2(1-d_0)}\right)D_i .
		\]
		Here $l^2=1-D_i$ and $|\partial_\nu r|\le Cr$ by
		Lemma \ref{lem:2-4}.
		For $i=1,k$, the map $(z_1,\ldots,z_k)\mapsto z_i$ is a local
		diffeomorphism onto an open part of $\Sigma_g$, since the heights are
		simple roots. It is injective since the consecutive predecessors and
		successors determine the tuple. Its inverse therefore defines a single
		test $v_i(z_i)=v(x)$ on this open part, even if several tuples project
		to the same $x$. The image of $\operatorname{supp}v$ is a compact
		subset of the open part. Consequently the extension of $v_i$ by zero
		belongs to $\operatorname{Lip}_c(\Sigma_g)$. By orthogonal
		projection, we have $|\nabla_\Sigma v_i|\leq|\nabla_xv|$. By
		Theorem~\ref{thm:3-1}(1), $I_T\geq c_I D$ on $\Sigma_g$.
		Thus $S=(a^2+I_T)/2\geq c_I D/2$ in \eqref{eq:goodfoot}.
		With $\tau=1/20$, Lemma~\ref{lem:goodfoot} bounds
		$\int Dv_i^2$ by $2[c_I(1-\tau)]^{-1}\int|\nabla_\Sigma v_i|^2$.
		Since $dx=\mu_i\,dS_i$ and $\mu_{\rm tr}\leq\mu_i\leq1$, we obtain
		\[
		\int D_i v^2\,dx\leq\int D_i v_i^2\,dS_i
		\leq C\int |\nabla_\Sigma v_i|^2\,dS_i
		\leq C\mu_{\rm tr}^{-1}\int |\nabla_xv|^2\,dx .
		\]
		On each transverse chart the upward normal is
		$N_i=(e-p_i)/\sqrt{1+|p_i|^2}=\operatorname{sgn}(\nu\cdot e)\nu$.
		Extending this unit normal independently of height, we obtain
		$\operatorname{div}_\Sigma N_i=\operatorname{div}N_i
		=-\operatorname{div}_x B_0(p_i)$, since $N_i\cdot D_{N_i}N_i=0$.
		Hence $|\operatorname{div}_x B_0(p_i)|=|H(z_i)|\leq C D_i$.
		We integrate by parts on the first and last graphs and apply the
		preceding estimate to each. We obtain \eqref{eq:physicalform} with
		a constant independent of $k$, since both maps are injective and
		$\mu_i\geq\mu_{\rm tr}$ on both sheets.
	\end{proof}
	
	\section{Cutoff functions for consecutive intersections}\label{sec:8}
	By the implicit function theorem, each transverse intersection persists under small changes of the line.
	To ensure that the intersections in a tuple stay consecutive, we exclude lines where an intersection
	attains equality in an admissibility condition. We estimate the resulting cutoff
	by the fourth moment on the scale of the span $t=|z_k-z_1|$.

	\subsection{Detecting an angle by lifting a horizontal segment}\label{sec:liftmark}
	Throughout this section $m=N-1\ge3$.
	Parametrize the directions by a smooth rotation chart
	$e=E(\eta)=R(\eta)e_{m+1}$ and fix a compact subset of its interior.
	The derivatives of $R$ are bounded on a neighborhood of this subset.
	Let's define $S=\Sigma\cap\{D<\delta\}$. For any $d'<\delta$ and compact
	ambient set $K$, $\Sigma\cap K\cap\{D\le d'\}$ is a compact subset of $S$.
	On $S$, write $l=|\nabla d|=\sqrt{1-D}\ge\sqrt{1-\delta}>0$.
	For tangent vectors $X,Y$, we differentiate the unit normal
	$\nabla d/l$ to obtain $A(X,Y)=D^2d(X,Y)/l$.
	By Lemma~\ref{lem:2-4}(1), we have $|D^2d|\le C\sqrt D$
	and $|\nabla D|\le CD$. Consequently
	\[
	a=|A|,\qquad a^2+|\nabla_S D|\le C D,\qquad
	|\nabla_S a|\le|\nabla_S A|\quad\hbox{almost everywhere},
	\]
	where the last inequality follows from the Lipschitz norm on tensors.
	Let's define $\mu(z,e)=|\nu(z)\cdot e|$.
	Fix \(0<d_0<\delta/10\), a lower bound \(0<\mu_*\le1\) on $\mu$, an angle
	\(0<\omega\le1\), and a spatial ball \(P=B_G(z_P)\), \(G\ge1\).
	There is a locally Lipschitz cutoff $0\le b(z,\eta)\le1$ with
	compact support in the chart, where $z\in2P$, $D(z)\le2d_0$, and
	$\mu(z,e)\ge\mu_*/2$. For $\eta$ in the fixed compact subset, suppose \(z_1,z_2\in P\),
	\(z_2=z_1+h e\), \(0<h\le G\), and, for \(i=1,2\),
	\[
	D(z_i)\le d_0,\qquad \mu(z_i,e)\ge\mu_* .
	\]
	If the acute angle between the two normal lines is at least \(\omega\),
	then $b$ equals one in a neighborhood of $(z_i,\eta)$ for at least
	one $i\in\{1,2\}$. It also equals one near $(z,\eta)$ whenever
	$z\in P$, $D(z)=d_0$, and $\mu(z,e)\ge\mu_*$. For a fixed \(C_*=C_*(m,\mu_*,\omega)\) enlarged if
	necessary for the chart bounds, let's define
	\[
	J=\int_{S\cap B_{C_*G}(z_P)\cap\{D<7d_0\}}
	(a^4+|\nabla_S A|^2+D^2)\,dS.
	\]
	The constants below may depend on the fixed tolerances and chart but
	are independent of \(G\). Uniformly in \(\eta\), with the direction
	derivative interpreted for almost every \(\eta\), the cutoff satisfies
	\[
	\begin{split}
		\int_S b^2\,dS&\le C G^4 J,\\
		\int_S\left(|\nabla_S b|^2+G^{-2}|\partial_\eta b|^2+
		G^{-2}b^2\right)dS&\le C G^2 J .
	\end{split}                                                        \tag{H1}\label{eq:lift-mark}
	\]
	The estimates also hold integrated over the bounded direction patch.
	
	\paragraph{Horizontal vector fields.}
	Use the \(2m\) horizontal unit vectors
	\(v=\pm R(\eta)e_j\), \(1\le j\le m\).
	The lift with horizontal velocity \(v\) has tangent velocity
	\[
	X_0=v-\frac{\nu\cdot v}{\nu\cdot e}\,e.
	\]
	This expression is independent of the local sign of \(\nu\).
	Take smooth cutoffs in $(\nu\cdot e)^2$ and $D$, and multiply $X_0$
	by their product. The product is one for $\mu\geq\mu_*/4$, $D\leq4d_0$,
	and zero for $\mu\leq\mu_*/8$ or $D\geq5d_0$. The extended field $X$
	is smooth and bounded. For its flow $z_s=\Phi_s^\eta(z)$,
	\[
	|z_s-z|\leq |s|\|X\|_\infty,\qquad
	D(z_s)\leq\max\{D(z),5d_0\}.
	\]
	The second bound follows from uniqueness at a point where $X=0$.
	Thus each finite orbit with $D(z)\leq 2d_0$ stays in a compact
	subset of $S$. Orbits with $D(z)\geq5d_0$ are stationary, and
	the same compactness applies for $D(z)<5d_0$. Thus the smooth
	flow exists for every finite time and has inverse $\Phi_{-s}^\eta$.

	Orient $\nu$ toward $e$ where $\mu>0$. Let's define
	$p=-\nu_h/(\nu\cdot e)$ with $\nu_h=\nu-(\nu\cdot e)e$.
	The derivative of $p\mapsto(e-p)/\sqrt{1+|p|^2}$ has norm at most one.
	If the angle between the normal lines at $z_1,z_2$ is at least $\omega$,
	\[
	|p_1-p_2|\geq|\nu_1-\nu_2|\geq2\sin(\omega/2),
	\qquad
	\max_v(p_1-p_2)\cdot v\geq\gamma:=2\sin(\omega/2)/\sqrt m .
	\]
	Let's define $T=4G/\gamma$.

	\paragraph{Detecting a change in slope.}
	On the integral curve $z_s=\Phi_s^\eta(z)$ of $X$, integrate
	$q=a+D$. For $0\le s\le T=4G/\gamma$, let's define
	\[
	S_s=\int_0^s q(z_\tau)\,d\tau,\qquad
	B_v(z,\eta)=\min\{1,(S_T/\varepsilon)^2\}.
	\]
	$S_T$ and $B_v$ are locally Lipschitz. Let's define
	$s_*=\inf\{s\in[0,T]:S_s=\varepsilon\}$, with $s_*=T$ if $S_T<\varepsilon$.
	For $s\leq s_*$, by the chain rule we have
	\[
	|D(z_s)-D(z)|+|\nu(z_s)-\nu(z)|
	\leq C\int_0^s(D+a)(z_\tau)\,d\tau\leq C\varepsilon,
	\]
	using a continuous normal along the path. The slope map has bounded
	derivative on $\mu\geq\mu_*/4$. Thus for sufficiently small $\varepsilon$,
	\[
	D(z)\leq2d_0,\ \mu(z,e)\geq\mu_*/2
	\ \Longrightarrow\
	D(z_s)<3d_0,\quad\mu(z_s,e)>\mu_*/4,\quad
	|p(z_s)-p(z)|<\gamma/4 .
	\]
	In particular $X=X_0$ until $s_*$.

	If $B_v(z_1,\eta)<1$ and $B_v(z_2,\eta)<1$ for this $v$, both
	paths would project onto the same segment $x+sv$ up to time $T$.
	Their vertical separation $d(s)$ would satisfy
	\[
	d(0)\le G,\qquad d'(s)=(p_2(s)-p_1(s))\cdot v\le-\gamma/2,
	\qquad d(T)\le G-\gamma T/2<0 .
	\]
	A first zero would identify two starting points under the same flow.
	This contradicts injectivity. Therefore $\max_{i=1,2}B_v(z_i,\eta)=1$.
	
	\paragraph{Integral estimates for the cutoff.}
	Up to the stopping time, the horizontal projection is exact, so
	$z_s=z+s v+h_s e$ and $|h_s|\le Cs$. Let's define
	$\Pi b=b-e(\nu(z_s)\cdot b)/(\nu(z_s)\cdot e)$ as the projection onto
	$T_{z_s}S$ along $e$. We translate the horizontal coordinates and
	differentiate the formula for $z_s$ on its sheet to obtain
	\[
	\operatorname{Jac}_S\Phi_s^\eta(z)=\frac{\mu(z,e)}{\mu(z_s,e)},\quad
	d_z\Phi_s^\eta=\Pi|_{T_zS},\quad
	\partial_\eta\Phi_s^\eta=\Pi(s\,\partial_\eta v+h_s\partial_\eta e).
	\]
	The strict bounds $D<3d_0$ and $\mu>\mu_*/4$ ensure that
	$X=X_0$ on nearby paths through time $s$. Hence these derivatives have bounds $C,Cs$, and the inverse
	Jacobian is bounded by $C$. At fixed direction let
	$\mathcal G_\eta=2P\cap S\cap\{D\le2d_0,\ \mu\ge\mu_*/2\}$.
	For $z\in\mathcal G_\eta$ and $0\le s\le s_*(z,\eta)$, the image
	$z_s$ lies in $B_{C_*G}(z_P)\cap\{D<7d_0\}$. Consequently,
	for $f\ge0$, by injectivity and the area formula we have
	\[
	\int_{\mathcal G_\eta}\int_0^{s_*} f(z_s)\,ds\,dS_z
	\le CT\int_{S\cap B_{C_*G}(z_P)\cap\{D<7d_0\}} f\,dS .
	\]
	The stopping time is measurable since $S_s$ is continuous and
	nondecreasing. Since $S_{s_*}=\min(S_T,\varepsilon)$, by H\"older's inequality we have
	\[
	B_v^2=\varepsilon^{-4}S_{s_*}^4
	\le C T^3\int_0^{s_*}q^4(z_s)\,ds,
	\qquad q^4\le8(a^4+D^4)
	\le8\bigl(a^4+(3d_0)^2D^2\bigr)\quad\hbox{up to }s_*.
	\]
	The gradient of $B_v$ vanishes almost everywhere on $\{B_v=1\}$.
	Where $B_v<1$, differentiating $S_T$ and using $S_T\le\varepsilon$, we obtain
	\[
	|\nabla_S B_v|^2+T^{-2}|\partial_\eta B_v|^2
	\le C T\int_0^T |\nabla_S q(z_s)|^2\,ds,qquad
	|\nabla_S q|\le |\nabla_S A|+CD .
	\]
	The flow diffeomorphism preserves null sets for each $s$; Fubini and
	the locally Lipschitz chain rule justify differentiation in the integral.
	On $\{B_v<1\}$ the stopping time is $T$, so the same area
	estimate applies to the derivative integrals. On $\{B_v=1\}$
	only the mass estimate is needed. We obtain
	\[
	\int_{\mathcal G_\eta} B_v^2\le CT^4J,\qquad
	\int_{\mathcal G_\eta}\big(|\nabla_S B_v|^2+T^{-2}|\partial_\eta B_v|^2\big)\le CT^2J .
	\]
	
	Choose a fixed smooth $0\le\zeta_0\le1$ on $[0,\infty)$ equal to one
	on $[0,5/4]$ and zero on $[7/4,\infty)$. Let $\zeta_1$ be a fixed smooth
	cutoff equal to zero on $[0,1/4]$ and one on $[9/16,\infty)$, with values
	in $[0,1]$. Take $\zeta_{\rm ang}$ smooth and compactly supported in the
	direction chart, equal to one near the prescribed compact subset. Define
	\[
	\zeta=\zeta_0(|z-z_P|/G)\,\zeta_{\rm ang}(\eta)\,
	\zeta_0(D/d_0)\,\zeta_1(\mu^2/\mu_*^2).
	\]
	The spatial factor has gradient bounded by $C/G$. Since
	$|\nabla_S D|\le CD$, $|\nabla_S\mu^2|\le2a$, and
	$|\partial_\eta\mu^2|\le2\|d_\eta E\|$, the other factors have
	surface gradients bounded by $C(D+a)$ and direction derivatives
	bounded by $C$, independently of $G$. Let's define
	\[
	B=\min\{1,2\max_v B_v+2(D/d_0)^2\},\qquad b=\zeta B .
	\]
	If $S_T\ge\varepsilon$ for some $v$, or $D(z)=d_0$, the expression
	before truncation is at least two. Hence $b=1$ in a neighborhood
	of each such point where $\zeta$ is identically one. The term
	$2(D/d_0)^2$ contributes at most
	$C_{d_0}\int(D^4+D^2|\nabla_S D|^2)\le C_{d_0}J$ in squared mass
	and gradient. The cutoff factors satisfy
	\[
	|\nabla_S\zeta|+G^{-1}|\partial_\eta\zeta|
	\le C(G^{-1}+D+a),\qquad
	2a^2 B^2\le T^2a^4+T^{-2}B^2.
	\]
	Since $T/G$ is fixed and $G\ge1$, the product rule and the preceding
	bounds on $B_v$ prove \eqref{eq:lift-mark}.
	
	\subsection{Projection of the cutoff onto the space of oriented lines}
	
	On $S=\Sigma_g$ use a spatial patch of scale $d_1\geq1$ centered at
	$y_P$ and a rotation chart $e=E(\eta)=R(\eta)e_N$. Suppose
	$0\leq b\leq1$ is locally Lipschitz with compact support in $S$ times
	the chart, where $|z-y_P|\leq C d_1$ and $\mu(z,e)\geq c_*>0$. Let's define
	\[
	F(z,\eta)=(p_\eta(z),\eta),\qquad
	p_\eta(z)=\big(R(\eta)^{-1}(z-y_P)\big)',
	\]
	where the prime denotes the first $m$ coordinates. Let $v_P(p,\eta)$
	be the maximum of zero and the values of $b$ above $(p,\eta)$. Then
	$v_P$ is locally Lipschitz and
	\[
	\begin{split}
		\int v_P^2\,dp\,d\eta&\le \int b^2\,dS\,d\eta,\\
		\int\big(|\nabla_p v_P|^2+d_1^{-2}|\partial_\eta v_P|^2\big)\,dp\,d\eta
		&\le C\int\big(|\nabla_\Sigma b|^2+
		d_1^{-2}|\partial_\eta b|^2\big)\,dS\,d\eta .
	\end{split}                                                     \tag{E1}\label{eq:mark-proj}
	\]
	On a tangent plane with unit normal $\nu$, the Gram matrix
	of orthogonal projection onto $e^\perp$ is
	$\mathrm{Id}-e^T\otimes e^T$, where $e^T=e-(\nu\cdot e)\nu$.
	Its least eigenvalue is $1-|e^T|^2=\mu^2$ and its remaining
	eigenvalues are one. Thus the inverse branches have spatial
	derivative of norm at most $c_*^{-1}$. At fixed $z$ we have
	$|\partial_\eta p_\eta(z)|\le C d_1$.
	The tangential Jacobian of orthogonal projection onto $e^\perp$ is
	$|e\cdot\nu|$ \cite[proof of Proposition 7.7, p.~48]{OpenAIDeGiorgi}.
	Since the derivative of $F$ is block triangular, we have
	\[
	|d_pz|\le c_*^{-1},\quad
	\partial_\eta z=-(d_z p_\eta)^{-1}\partial_\eta p_\eta(z),\quad
	|\partial_\eta z|\le C d_1,\quad J_F=\mu\le1 .
	\]
	For a branch function $g(p,\eta)=b(z(p,\eta),\eta)$, by the chain rule
	we have at each point of differentiability
	\[
	|\nabla_p g|\le c_*^{-1}|\nabla_\Sigma b|,\qquad
	|\partial_\eta g|\le |\partial_\eta b|+Cd_1|\nabla_\Sigma b|.
	\]
	Here $\partial_\eta g$ fixes $p$ and $\partial_\eta b$ fixes $z$.
	Since $F$ is a local diffeomorphism near $\operatorname{supp} b$, the
	fiber in this compact support is finite. Choose pairwise disjoint open
	inverse charts, one about each of its points. As in
	\cite[proof of Lemma 8.3, p.~52]{OpenAIDeGiorgi}, the compact remainder of
	the support has image disjoint from $(p,\eta)$. Shrink the common target
	neighborhood to avoid that image. Each contributing preimage is then
	counted exactly once, and locally we have
	$v_P=\max(0,g_1,\ldots,g_s)$. Each branch function and their finite
	maximum are locally Lipschitz, so by Rademacher's theorem their
	common differentiability points have full measure. At those points,
	\[
	v_P^2\leq\sum_i g_i^2,\qquad
	|\nabla_p v_P|^2+d_1^{-2}|\partial_\eta v_P|^2
	\leq\sum_i \bigl(|\nabla_p g_i|^2+d_1^{-2}|\partial_\eta g_i|^2\bigr).
	\]
	The derivative of the maximum equals the derivative of any active
	branch, since $v_P-g_i$ has a minimum there. Applying the branch estimates
	and the area formula with $J_F=\mu\leq1$, we obtain \eqref{eq:mark-proj}.
	If $b=1$ on a neighborhood, $v_P=1$ on its open projection.

	\subsection{Excluding equality in the admissibility conditions}
	
	Choose the cap radii for the normal at $z_1$ and the angle
	$\omega$ so that, with $\mu_{\rm cap}=(1+r_0^2)^{-1/2}$,
	\[
	\begin{gathered}
		\arctan r_0<\beta<\alpha_c=\arccos\mu_{\rm tr},\qquad
		0<\omega<\alpha_c-\beta,\\
		r_0\tan\omega<1/2,\qquad 2\tan\omega<\mu_{\rm cap}^2 r_0/8 .
	\end{gathered}
	\]
	For instance, take $\arctan r_0=\alpha_c/4$, $\beta=\alpha_c/2$,
	then $0<\omega<\min(1,\alpha_c/2)$ so small that
	$\tan\omega<\min((2r_0)^{-1},\mu_{\rm cap}^2r_0/16)$.
	We measure the angle between two normal lines by their acute angle. We use the product partition
	$\lambda_P$ in $(t,y,e)$ made of normalized smooth bumps on
	$\tfrac12d_1<t<2d_1$ ($d_1=2^i\ge1$), on $d_1$-lattice balls, and
	on a fixed finite rotation-chart cover. Take the scale bumps equal to
	one on $2^{-1/2}\le t/d_1\le2^{1/2}$, the spatial bumps equal to one
	within distance $\sqrt{m+1}\,d_1/2$ of their lattice center, and
	the direction bumps equal to one on smaller sets that still cover the
	sphere. For the nearest dyadic scale and lattice center, the
	denominator is positive at every $t\ge1$, including $t=1$. The normalized
	weights sum to one. For fixed $t$, the interval $(t/2,2t)$ contains at most
	three dyadic scales. At each scale the centers are in
	$d_1\mathbb Z^{m+1}$. A ball of radius $C d_1$ contains at most
	$(2\lceil C\rceil+1)^{m+1}$ such centers. This bounds the overlap.
	Enlarge each spatial ball
	by a fixed factor so the whole segment $[y,y+te]$ lies in its interior
	and $t$ is less than its radius. Use a direction cutoff equal to one
	on a neighborhood of the support of the chart weight.
	
	On each patch take the cutoff $b$ of \eqref{eq:lift-mark}
	with $G\asymp d_1$ and $\mu_*=\mu_{\rm tr}$. Its spatial support is contained
	in the compact subset $\Sigma\cap\overline{2P}\cap\{D\le2d_0\}$ of $S$,
	since $2d_0<\delta$. Its direction support is compact in the chart, and
	$\mu\ge\mu_{\rm tr}/2$ there on $\operatorname{supp} b$.
	We may therefore project $b$ by \eqref{eq:mark-proj}. Let's define $J_P$ as the fourth moment on the enlarged patch.
	Integrate \eqref{eq:lift-mark} in $\eta$ and use $G\asymp d_1$ in
	\eqref{eq:mark-proj} to obtain
	\[
	\int v_P^2\le C d_1^4J_P,\qquad
	\int(|\nabla_p v_P|^2+d_1^{-2}|\partial_\eta v_P|^2)
	\le C d_1^2J_P .                                      \tag{E2}\label{eq:mark-line}
	\]
	We set $\alpha(z)=\arccos\mu(z,e)$. If the first admissible
	intersection $z_1$ satisfies $\alpha(z_1)\leq\beta$, then for each
	admissible point $z$ on the segment we have
	\[
	\begin{aligned}
	D(z)=d_0
		&\ \Longrightarrow\ b=1\text{ near }z,\\
	\mu(z,e)=\mu_{\rm tr}
		&\ \Longrightarrow\ \angle(\nu(z),\nu(z_1))
		  \geq|\alpha(z)-\alpha(z_1)|\geq\alpha_c-\beta>\omega .
	\end{aligned}
	\]
	To see the angle bound for unoriented lines, choose $n_1$ at $z_1$
	toward $e$ and $n$ at $z$ toward $n_1$. By the spherical triangle
	inequality, $\alpha(z)\le\angle(e,n)\le\alpha(z_1)+\angle(n_1,n)$.
	Interchanging the two lines proves the bound with the absolute value.
	Any pair at angle at
	least $\omega$ makes $b=1$ near one of the two points by the
	lift estimate. In each case $v_P=1$ near the line.
	In particular if $v_P<1$ and $|\nu(z_1)\cdot e|\ge\mu_{\rm cap}$,
	the normal lines at $z_1$ and $z_k$ make an angle less than $\omega$.
	Choose $\nu$ at $z_1$ toward $e$, then choose $N$ at $z_k$ with
	$N\cdot\nu>0$. Since $r_0\tan\omega<1$,
	\[
	N\cdot e\ge\cos(\arctan r_0+\omega)>0,\qquad
	N\cdot\nu>\cos\omega .
	\]
	Thus $N$ also points toward $e$. Projection of $T_{z_k}\Sigma$ onto
	$T_{z_1}\Sigma=\nu^\perp$ has Jacobian $N\cdot\nu>0$, so the last sheet
	is locally a graph $z_1+X+f(X)\nu$ over this plane. By the formula for its unit normal, we have
	\[
	\nabla f=-\frac{N-(N\cdot\nu)\nu}{N\cdot\nu},\qquad
	|\nabla f|=\tan(\arccos(N\cdot\nu))<\tan\omega
	\]
	at $z_k$. Since the inequality is strict and $\nabla f$
	is continuous, it holds after shrinking the graph around that point.
	
	\subsection{The cutoff on ordered tuples}
	
	Using the partition of unity $\sum_P\lambda_P=1$, let's define
	\[
	1-b_f=\sum_P\lambda_P\,v_P(p_\eta(y),\eta).
	\]
	We first define $b_f$ on local graphs of $k$ ordered transverse intersections
	with span $t>1$. This open range contains every consecutive admissible tuple
	by the separation estimate of Section~\ref{sec:7}. We restrict $b_f$ to those tuples.
	Thus the formula also applies at a limit where an additional
	intersection first satisfies both inequalities. On $t\asymp d_1$,
	let $D_*$ denote either the tangential derivative at $y=z_1$ with
	$e$ fixed or $t^{-1}$ times the direction derivative with $y$ fixed. Then
	\[
	|D_*\lambda_P|\le C/d_1,\qquad
	|D_*[v_P(p_\eta(y),\eta)]|
	\le C(|\nabla_pv_P|+d_1^{-1}|\partial_\eta v_P|).
	\]
	Indeed, the last intersection $y+te$ lies on $\Sigma$.
	Differentiating this relation, we obtain
	\[
	dt=-\frac{N\cdot dy+tN\cdot de}{N\cdot e},\qquad
	|d_y^e t|\leq\mu_{\rm tr}^{-1},\qquad
	|d_\eta^y t|\leq t\mu_{\rm tr}^{-1}\|d_\eta E\| .
	\]
	Write each unnormalized product as
	$q_P=\alpha_0(t/d_1)\alpha_1((y-y_P)/d_1)\gamma_j(e)$ using fixed smooth
	compactly supported unit-scale bumps $\alpha_0,\alpha_1$ and the finitely many
	direction bumps $\gamma_j$. Their first derivatives are bounded independently
	of $P$. The estimates for $dt$ imply $|D_*(t/d_1)|\le C/d_1$.
	At fixed $e$ the spatial argument has derivative of norm at most $1/d_1$,
	and at fixed $y$ the scaled direction derivative of $\gamma_j$ is at most
	$C/t\le C/d_1$ on the patch. Thus $|D_*q_P|\le C/d_1$ by the product rule.
	The sum $Q=\sum_Pq_P$ is at least one because of the plateaus.
	Overlapping scales are comparable and their multiplicity is bounded, so
	$|D_*Q|\le C/d_1$ on the patch. The quotient rule now applies to $\lambda_P=q_P/Q$.
	On an active patch,
	$|\partial_\eta p_\eta(y)|\leq\|D R^{-1}\||y-y_P|\leq C d_1$.

	Fix a patch $P$ and an oriented line in its direction chart.
	Let $\mathcal J_P$ be the starting indices of tuples with
	$d_1/2\leq t\leq2d_1$ that meet the support of $q_P$. This includes
	the terms involving derivatives of $\lambda_P=q_P/Q$.
	Write the line as $x+re$ with $x\in e^\perp$. At a starting point
	$y=x+r_je$ in this patch, $|y-y_P|\leq C d_1$, so
	$|r_j-e\cdot y_P|\leq C d_1$. The interval
	$I_j=(r_j,r_{j+\ell})$ has length $t\leq2d_1$. Hence
	\[
	\bigcup_{j\in\mathcal J_P} I_j
	\subset [e\cdot y_P-Cd_1,\ e\cdot y_P+(C+2)d_1].
	\]
	If $I_j$ covers the interval $(r_i,r_{i+1})$ between two consecutive admissible intersections,
	then $i-\ell+1\leq j\leq i$.
	The same assertion holds if the ordered list of admissible intersections
	is infinite, because it is locally finite and only the intersections
	in the displayed bounded interval enter the count. Thus
	$\sum_{j\in\mathcal J_P}\mathbf1_{I_j}\leq\ell$ almost everywhere. Integrating over
	the interval above, we obtain
	\[
	\frac{d_1}{2}\#\mathcal J_P
	\leq\sum_{j\in\mathcal J_P}|I_j|\leq(2C+2)d_1\ell .
	\]

	In the next display $\int_{s,d_1}$ denotes integration in
	$dS_y\,d\sigma(e)$ over tuples with $s\le |y-x_c|<2s$ and
	$d_1/2\le t\le2d_1$. Each contributing ball in \eqref{eq:lift-mark}
	lies within $C d_1$ of this ambient shell, since its center is
	within $C d_1$ of $y$ and its enlarged radius is at most $C d_1$.
	Let $M_s$ be an upper bound for the integral of $a^4+|\nabla_\Sigma A|^2+D^2$ over the part of
	$\Sigma_g=\Sigma\cap\{r<\delta\}$ in this neighborhood.
	Each patch moment $J_P$ is integrated where $D=r<7d_0<\delta$.
	For each branch of first points, we have $dx=\mu(z_1,e)\,dS_y\geq\mu_{\rm tr}\,dS_y$ by
	orthogonal projection and $d\sigma(E(\eta))\leq C\,d\eta$ in the direction chart.
	Since there are $O(\ell)$ first points per line for each patch, by the derivative bounds and the
	product rule we have
	\[
	\begin{aligned}
	\int_{s,d_1}(1-b_f)^2
		&\leq C\ell\sum_P\int v_P^2\,dp\,d\eta,\\
	\int_{s,d_1}|D_*b_f|^2
		&\leq C\ell\sum_P\int\bigl(|\nabla_p v_P|^2+
			d_1^{-2}|\partial_\eta v_P|^2+d_1^{-2}v_P^2\bigr)\,dp\,d\eta .
	\end{aligned}
	\]
	The mass estimate also applies to tuples at equality in the
	admissibility conditions. Their first points form a Borel subset
	of the transverse level, on which the projection area formula
	counts exactly the starting indices above. For the derivative
	estimate one may restrict to the open charts where the tuple
	continues; this is where the final test function varies.
	The first estimate uses $(\sum_P\lambda_Pv_P)^2\leq
	\sum_P\lambda_Pv_P^2$, and the second uses bounded overlap.
	For clarity, if the scale of an active patch is $d_P$ and the integration
	band is $d_1/2\le t\le2d_1$, then $d_1/4\le d_P\le4d_1$. There are at most
	five such dyadic scales. At each scale the enlarged lattice balls have
	bounded overlap, and there are only finitely many direction charts.
	The preceding line count applies with $d_P$ for each of these patches.
	Enlarging the constant in the shell neighborhood by a factor of four,
	we therefore have $\sum_P J_P\le C M_s$. The enlargement is independent of $k$.
	By \eqref{eq:mark-line}, we have
	\[
	\int_{s,d_1}(1-b_f)^2\leq C_k d_1^4 M_s,\qquad
	\int_{s,d_1}|D_*b_f|^2\leq C_k d_1^2 M_s.                       \tag{E3}\label{eq:mark-band}
	\]

	Suppose the first normal line satisfies $\alpha(z_1)\le\beta$. If equality
	occurs in an admissibility condition at any admissible intersection on the segment,
	or if the normal lines of two admissible points on it make an angle at
	least $\omega$, then $v_P=1$ near
	the line for every patch whose weight contains the tuple in its support.
	Since the family is locally finite and $\sum_P\lambda_P=1$, we have $b_f=0$ near the tuple.

	We also need these conclusions at limits of tuples. At $z=y+ve$, let's define
	\[
	P(y,e,v)=|u(z)-c|+(D(z)-d_0)_+
	+\big(\mu_{\rm tr}^2|\nabla d(z)|^2-|\partial_e d(z)|^2\big)_+ .
	\]
	Then $P=0$ characterizes admissibility. Indeed, if $D\leq d_0$, then $|\nabla d|^2\geq1-d_0>0$. At a limit of tuples in the support of $b_f$
	with the first normal line in the closed cap of radius $\arctan r_0$,
	the $k$ heights stay distinct by uniform separation. We include all
	zeros of $P$ between the first and last heights. This finite list has the same
	$(y,e,t)$, so all patch weights and projected cutoffs are unchanged.
	Since $\arctan r_0<\beta$, the equality tests apply at each zero. Thus
	\[
	D<d_0,\qquad |\nu\cdot e|>\mu_{\rm tr},\qquad
	|\partial_eu|\geq q(c)\sqrt{1-d_0}\,\mu_{\rm tr}>0 .
	\]
	An equality would make $b_f=0$ on a neighborhood. Any additional
	zero would persist by the implicit function theorem and violate
	consecutiveness before taking the limit. Hence there are exactly $k$ zeros.

	We choose disjoint open intervals $I_i$ around the heights of
	these simple roots, with $0\in I_1$ and $t\in I_k$. On the
	complement of these intervals in $[0,t]$, if nonempty, $P$ has
	a positive minimum. This minimum stays positive under small
	changes of $(y,e)$. By the implicit function theorem, each $I_i$
	contains exactly one continuation of the corresponding root.
	The first and last heights stay in $I_1$ and $I_k$, respectively,
	so any part of the segment extending beyond $[0,t]$ lies in
	one of these two intervals. Thus the tuple varies in an open chart.
	For a sequence with bounded positions and spans, compactness in the
	ambient space and on the sphere permits passage to a limit of all $k$
	points and the direction. The uniform lower bound on the gaps prevents
	collisions. Consequently the portion of the closed support in the cap
	subject to closed bounds on positions and spans is compact in these charts.

	Let's define $d_y=|y-x_c|$ and $\rho=(R^2+d_y^2)^{1/2}$, and fix $L\ge2$, $B_{\rm out}\ge2R$ and
	a sufficiently small $b>0$.
	Let $\beta_b$ be one on $[0,b/2]$, zero on $[b,\infty)$, with
	$|\beta_b'|\le C/b$, and let $\beta_2$ be the same cutoff with $b=2$.
	Both are smooth with values in $[0,1]$. Let's define
	\[
	\psi=\beta_b((L+t)/d_y),\quad \psi|_{d_y=0}=0,\qquad
	n=\Xi\!\left(b_f\psi\,\beta_2(ta)\,\beta_2(\rho/B_{\rm out})\right),
	\]
	where $\Xi$ is smooth nondecreasing, zero below $1/4$ and one above $3/4$.
	Since each $v_P$ is locally the maximum of finitely many Lipschitz branches, $b_f$ is a locally
	finite sum of locally Lipschitz functions on each smooth tuple chart. Also $a=|A|$ is locally Lipschitz and
	$\psi=0$ on $d_y<L/b$. Thus the displayed product and $n$ are locally Lipschitz.
	On $\{n>0\}$ we have $ta\le2$ and $t/\rho\le t/d_y\le b$.
	For any angular cutoff $\chi(\mu)$ supported in $\mu\ge\mu_{\rm cap}$,
	on $\operatorname{supp}(\chi n)$ we have
	\[
	\rho\le2B_{\rm out},\qquad t\le b d_y\le2b B_{\rm out}.
	\]
	Also $b_f\ge1/4$ there, so the preceding compactness argument
	places this support inside the open tuple charts.
	On the first cap, extend $\chi n$ by zero to those admissible tuples
	that lack an open continuation. Indeed, a tuple all of whose
	admissible intersections are strict has an open continuation by
	the interval argument above. At any remaining tuple an equality
	forces $b_f=0$ on a neighborhood. This extension thus agrees with
	the formula on every tuple in the cap, including those used in
	the lower counting estimate. When all three spatial factors are one,
	$n<1$ implies $1-b_f>1/4$.
	
	\section{Averaging the stability inequality over directions}\label{sec:9}
	For each ordered $k$-tuple in Section~\ref{sec:7}, let $y=z_1$ and
	$z=z_k$ be the first and last intersections. The stability inequality
	\eqref{eq:physicalform} involves only the graphs through $y$ and $z$.
	To average over directions $e=(z-y)/|z-y|$, we vary $y$ while keeping
	$z$ fixed. The resulting integral contains the term $-h|A|^2$.
	A radial weight then bounds the measure of pairs $(y,e)$ for which
	$|z-y|$ is small.
	\subsection{The height of the last intersection as the direction varies}\label{subsec:9-2}
	As in Section
	\ref{sec:8}, let's work on an open set of $(y,e)$ on which the same $k$ consecutive
	intersections vary smoothly. On this set
	$z=y+te$ varies on the local graph through the last intersection.
	Orient the unit normal $\nu$ at $y$ toward $e$.
	Throughout this argument we take $m=N-1=\dim T_y\Sigma\ge3$. For $\ell\ge1$ gaps use the
	following coordinates on one cap:
	\[
	e=\mu(\nu+w),\quad w=r\omega\in T_y\Sigma,\quad
	\mu=\mu_r=(1+r^2)^{-1/2},\quad 0\le r<r_0,\qquad
	h=\mu t,\quad g=t/\ell\ge1 .
	\]
	Let's define $a=|d\nu|$, $\mu_{\rm cap}=\mu_{r_0}$ and $B=\chi^2$, where $\chi\ge0$ is smooth,
	vanishes for $\mu\le\mu_{\rm cap}$, and satisfies $B'>0$ on $(\mu_{\rm cap},1]$. One may take
	$\chi(\mu)=\exp[-1/(\mu-\mu_{\rm cap})]$ for $\mu>\mu_{\rm cap}$,
	extended by zero elsewhere. Indeed, for $x=\mu-\mu_{\rm cap}>0$, each
	derivative is $e^{-1/x}$ times a polynomial in $1/x$ and tends to zero as $x\downarrow0$.

	\begin{lemma}\label{lem:9-3}
		On the above $m$-dimensional sheets, $m\ge3$, take a positive $C^1$
		gap weight $\varpi$ with $-C_0\le \varpi'/\varpi\le0$ on
		$[1,\infty)$. For $\mu\le\mu_{\rm cap}$, let's define $J_\ell=0$. For
		$\mu>\mu_{\rm cap}$ we have $h/(\ell v)\ge h/(\ell\mu)=g\ge1$
		throughout the following integral. Let's define
		\begin{equation}\label{eq:cosine-primitive}
			J_\ell(h,\mu)=\ell^{-1}\!\int_{\mu_{\rm cap}}^\mu
			v^m B'(v) \varpi(h/(\ell v))\,dv .
		\end{equation}
		\begin{enumerate}
			\item On the inner cap $r\le r_0/2$ one has
			$hJ_\ell(h,\mu)\ge c\varpi(g)$.
			\item Let $0\le n\le1$ be locally Lipschitz on each branch.
			On almost every radial slice, we assume that $n\to0$ wherever
			the branch ends in the interior of the slice and that
			\begin{equation}\label{eqn:9-7}
				\partial_r t\ge0\qquad\text{where }n>0,\quad r_0/4\le r<r_0 .
			\end{equation}
			Then for $\phi(y)\ge0$, with $\varpi=\varpi(g)$ in the integrands,
			\begin{equation}\label{eqn:9-8}
				\int\phi\varpi n^2|\nabla_\Sigma^e\chi(\mu)|^2
				\le C\int\phi n^2hJ_\ell a^2
				+C\int_{r_0/4\le r<r_0}\phi\varpi a^2|\partial_r n|^2 .
			\end{equation}
			When we differentiate in $y$ we keep $e$ fixed, and we integrate with respect to
		$dS_y\,d\sigma(e)$.
			The inequality sums over branches with these traces and finite integrals.
		\end{enumerate}
		The constants depend only on $m$, the cap, $\chi$ and $C_0$.
	\end{lemma}
	\begin{proof}
	To prove (1), let's define $\kappa=\mu_{r_0/2}/\mu_{3r_0/4}-1>0$. By the change of variables $v=h/(\ell s)$, we have
		\[
		hJ_\ell=\int_g^{h/(\ell\mu_{\rm cap})}
		\left(\frac{h}{\ell s}\right)^{m+2}
		B'\!\left(\frac{h}{\ell s}\right)\varpi(s)\,ds .
		\]
		If $r\leq r_0/2$, then for $g\leq s\leq g+\kappa$,
		$h/(\ell s)=\mu g/s\geq\mu/(1+\kappa)\geq\mu_{3r_0/4}>\mu_{\rm cap}$.
		On this interval $v^{m+2}B'(v)\geq c>0$ and
		$\varpi(s)\geq e^{-C_0\kappa}\varpi(g)$, so
		$hJ_\ell\geq c\kappa e^{-C_0\kappa}\varpi(g)$.

		To prove (2), fix $y,\omega$. Let's define $\alpha=r_0/4$, $I_-=(\alpha,2\alpha)$,
		$I_+=(2\alpha,4\alpha)$ and $I=(\alpha,4\alpha)$.
		Let's define $\zeta=\min\{1,(r-\alpha)_+/\alpha\}$ and $W_r=\varpi(g(r))$.
		If $n>0$ in $I$, then by \eqref{eqn:9-7} we have $W_r'\leq0$.
		Where $n=0$, also $n'=0$ almost everywhere. Therefore
		\[
		\begin{aligned}
		(\zeta n\sqrt{W_r})'
			&\leq\alpha^{-1}\mathbf1_{I_-}n\sqrt{W_r}
				+\sqrt{W_r}\,|n'|,\\
		\sup_{I_+}(n\sqrt{W_r})^2
			&\leq 2\alpha^{-1}\int_{I_-}W_r n^2+
				6\alpha\int_I W_r|n'|^2 .
		\end{aligned}
		\]
		For the second inequality, we integrate from a point on the
		branch in $I$ and let this point decrease to the infimum of
		the part of $I$ on the branch. Since $0<W_r\leq\varpi(1)$,
		the initial product tends to zero, either because $\zeta(\alpha)=0$
		or because $n$ tends to zero there. We apply Cauchy--Schwarz
		and extend the integrands by zero off the branch. Hence
		\[
		\int_{I_+} W_r n^2\leq 4\int_{I_-} W_r n^2
			+12\alpha^2\int_I W_r |n'|^2 .
		\]
		In the tangent coordinates,
		$D_we=\mu(I-e\otimes e)|_{T_y\Sigma}$, so its Gram determinant is
		$\mu^{2m}(1-\mu^2r^2)=\mu^{2m+2}$. At fixed $e$ and for $X\in T_y\Sigma$,
		$d_y\mu[X]=e\cdot D_X\nu=e^T\cdot AX$, where $e^T=e-\mu\nu$ has norm at most one.
		By the area formula and the chain rule, respectively, we obtain
		\[
		d\sigma=c_m\mu^{m+1}r^{m-1}\,dr\,d\omega,\qquad
		|\nabla_\Sigma^e\chi|\leq\|\chi'\|_\infty a .
		\]
		On $I$ the density in $r,\omega$ is bounded above and below.
		Multiply the slice estimate by $\phi a^2$ and integrate.
		On $r\leq r_0/2$ use (1) to bound $W_r$ by $C hJ_\ell$.
		Hence we have \eqref{eqn:9-8}.
	\end{proof}
	
\begin{figure}[tbp]
		\centering
		\begin{tikzpicture}[x=1cm,y=1cm,>=stealth,font=\small,line join=round,line cap=round]
			\def\intercept{2.10}
			\def\graphslope{.16}
			\def\tilt{.55}
			\def\newtilt{.83}
			\def\baseoffset{.70}
			\pgfmathsetmacro{\rayheight}{\intercept/(1-\graphslope*\tilt)}
			\pgfmathsetmacro{\rotatedheight}{\intercept/(1-\graphslope*\newtilt)}
			\foreach \panelshift in {0,6.15}{
				\begin{scope}[xshift=\panelshift cm]
					\draw[black!60] (-.78,0) -- (2.65,0);
					\draw[semithick] (-.78,{\intercept-.78*\graphslope})
					-- (2.65,{\intercept+2.65*\graphslope});
					\draw[semithick] (0,0) -- ({\tilt*\rayheight},\rayheight);
					\draw[->,semithick] (0,0) -- ({.66*\tilt*\rayheight},{.66*\rayheight});
					\node[anchor=east] at (.48,1.12) {$e$};
					\fill (0,0) circle[radius=1.5pt] node[below left] {$y$};
					\fill ({\tilt*\rayheight},\rayheight) circle[radius=1.5pt];
				\end{scope}
			}
			\draw[->,black!75] (0,.06) -- (0,2.83) node[above] {$\nu$};
			\draw[densely dotted] (0,\rayheight) node[left] {$h$}
			-- ({\tilt*\rayheight},\rayheight) -- ({\tilt*\rayheight},0);
			\node[above left=1pt] at ({\tilt*\rayheight},\rayheight) {$y+te$};
			\draw[dashed,black!70] (0,0) -- ({\newtilt*\rotatedheight},\rotatedheight);
			\draw[fill=white] ({\newtilt*\rotatedheight},\rotatedheight) circle[radius=1.6pt];
			\draw[<->,black!65] (0,-.30) -- ({\tilt*\rayheight},-.30)
			node[midway,below=1pt] {$h|w|$};
			\node at (.88,-.99) {Fixed first point $y$};
			\begin{scope}[xshift=6.15cm]
				\draw[dashed,black!70] (\baseoffset,0)
				-- ({\tilt*\rayheight},\rayheight);
				\draw[->,black!70] (\baseoffset,0)
				-- ({.55*\baseoffset+.45*\tilt*\rayheight},{.45*\rayheight});
				\draw[fill=white] (\baseoffset,0) circle[radius=1.6pt];
				\node[above left=1pt] at ({\tilt*\rayheight},\rayheight) {$z$};
				\node at (.88,-.99) {Fixed last point $z$};
			\end{scope}
		\end{tikzpicture}
		\caption{The two variations of the segment between sheets in a plane
			section. At fixed $y$ the dashed ray changes direction. In the first
			tangent frame the solid ray meets the last sheet at $(hw,h)$, where $h=\mu t$ and $hw$ is the projection of $z-y$ onto $T_y\Sigma$.
			On the right $y$ moves on the first graph and $z$ stays fixed on the last graph.}
		\label{fig:9-1}
	\end{figure}
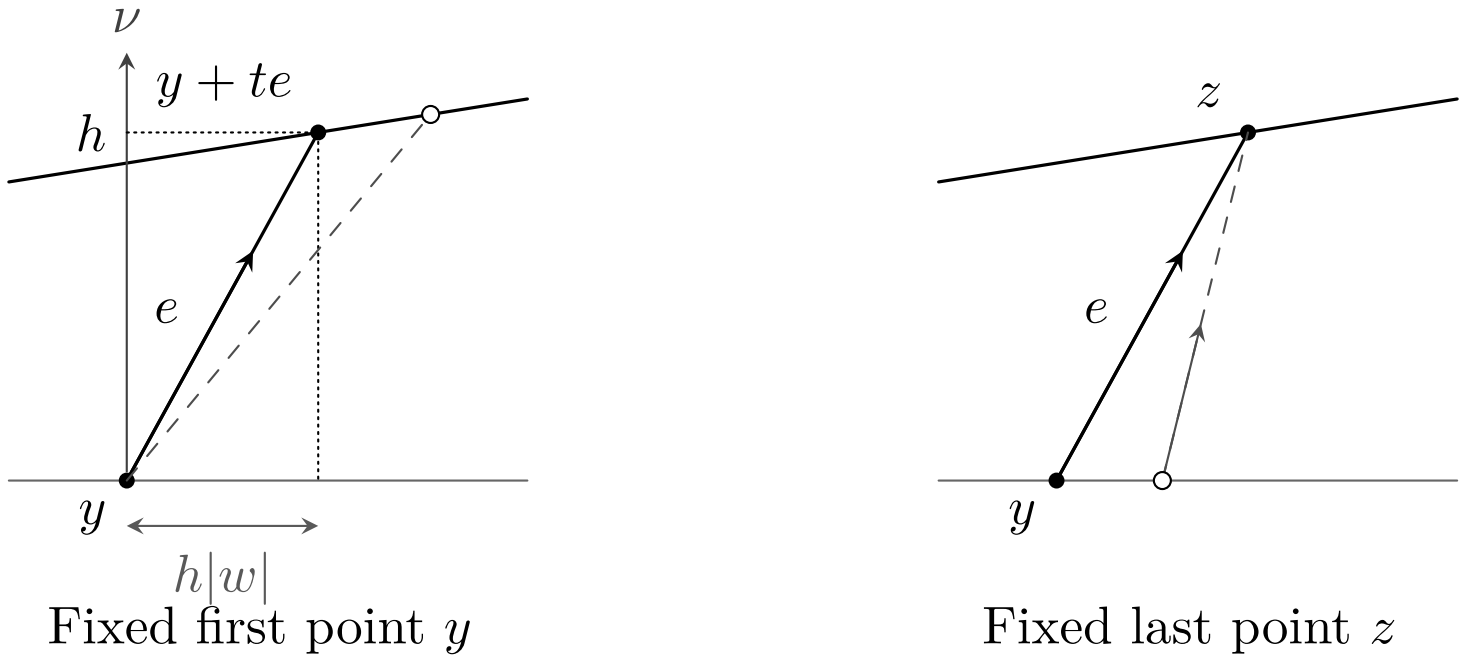

	Figure~\ref{fig:9-1} illustrates the two variations. We keep $y$ fixed
	on the left and $z$ fixed on the right.
	
	\paragraph{Coordinates on the first and last sheets.}
	We consider the local graphs through $y=z_1$ and $z=z_k=y+te$
	for a tuple of $k$ consecutive intersections. Here $m=\dim T_y\Sigma=N-1\ge3$.
	Each of the $\ell=k-1$ distances between successive intersections
	is at least one, so $g=t/\ell\ge1$. We orient the unit normals
	$\nu,N$ at $y,z$ toward $e$. We assume that $\mu=\nu\cdot e$, $N\cdot e$ and
	$N\cdot\nu$ are bounded below by a fixed $c_*>0$.
	Over $e^\perp$ their heights are $r_1,r_k$, their slopes are
	$p_i=\nabla_x r_i$ for $i=1,k$, and $t=r_k-r_1$. As before,
	$B_0(p)=p/\sqrt{1+|p|^2}$.
	In the first tangent plane, let's define
	\[
	w=e/\mu-\nu,\quad h=\mu t,\quad A=d\nu,\quad a=|A|,\qquad
	\mathbf v=\nabla_\Sigma^e t .
	\]
	The superscript $e$ fixes the ambient direction. The derivative
	$\nabla_w$ fixes $y$ and varies $w$ in its tangent plane.
	For $R>0$ and $x_c\in\R^N$, take $\rho=(R^2+|y-x_c|^2)^{1/2}\ge R$ and $\phi(y)>0$ smooth with
	$|\nabla_\Sigma\log\phi|\le C/\rho$. Let's define $B=\chi^2$. Use $J=J_\ell(h,\mu)$
	from \eqref{eq:cosine-primitive} with the positive $C^1$ nonincreasing weight $\varpi$ on
	$[1,\infty)$. For the integral, take a locally Lipschitz $0\le n\le1$ such that $\chi n$ has compact support
	in the smooth branch domain. Let's define
	\[
	\mathcal W(t)=\ell^{-1}\varpi(t/\ell),\qquad \widehat J=\mu^{-m-1}J,
	\qquad
	\mathcal T_{\rm ang}=\int\phi\mathcal W(t)n^2
	[B_0(p_k)-B_0(p_1)]\cdot\nabla_x B(\mu)\,dx\,d\sigma .
	\]
	
	\begin{lemma}\label{lem:9-4}
		In these coordinates let $\chi\ge0$ be smooth, nondecreasing and supported
		in a closed cap strictly inside the cone of the charts, with
		$\chi=0$ for $\mu\le\mu_{\rm cap}$. Let $0\le n\le1$ be locally
		Lipschitz with $\chi n$ compactly supported in the open set of
		parameters $(y,e)$ where the same consecutive intersections vary
		smoothly. Overlapping charts for the same tuple count only once.
		\begin{enumerate} \item \emph{Integration over the first and last sheets.} For fixed $y$, by the change of
			variables $z\mapsto e=(z-y)/t$ on a branch, we have
			\[
			d\sigma(e)=c_m (N\cdot e)t^{-m}\,dS_z,\qquad
			dx=\mu\,dS_y\quad\text{at fixed }e ,
			\]
			where $d\sigma$ is normalized spherical area.
			\item \emph{Curvature estimate.} For every $\epsilon>0$, with
			$dS_y\,d\sigma$ on the following integrals,
			
			\begin{equation}\label{eqn:9-9}
				\begin{aligned}
					\mathcal T_{\rm ang}+\int\phi n^2 h\widehat J a^2
					&\le \epsilon\int\phi\mathcal W B n^2 |\mathbf v|^2/t\\
					&\quad+C_\epsilon\int\phi\mathcal W n^2t^3
					(|\nabla_\Sigma A|^2+a^4+a^2/\rho^2)\\
					&\quad+C_\epsilon\int\phi\mathcal W B a^2
					(t|\nabla_w n|^2+t^3|\nabla_\Sigma^e n|^2).
				\end{aligned}
			\end{equation}
		\end{enumerate}
	\end{lemma}
	
	\begin{proof}
		Let's define $\gamma=N\cdot e$ and $s=1-N\cdot\nu$, and let $P_e$ be
		orthogonal projection onto $e^\perp$. Its Jacobian on the plane
		of unit normal $N$ is $|N\cdot e|$
		\cite[proof of Proposition 7.7, p.~48]{OpenAIDeGiorgi}. Since
		$D_z e=t^{-1}P_e$ at fixed $y$ and $D_y x=P_e$ at fixed $e$,
		the two identities in (1) follow. The map $(y,e)\mapsto(y,z)$ is a
		local diffeomorphism since $N\cdot e>0$. It is also one-to-one:
		$y,z$ determine $e=(z-y)/|z-y|$, and the ordered successors on this
		ray determine all the intermediate points. Its image is thus open in
		the product of the two regular level sheets, and the change of variables
		counts each pair once.

		The graph normals are $(e-p_i)/\sqrt{1+|p_i|^2}$. Thus their
		horizontal flux difference is $P_e(\nu-N)$, whose unique tangent
		lift at $y$ is
		\[
		V=\nu-N-s\,e/\mu=-N^T-sw ,
		\qquad N^T=N-(N\cdot\nu)\nu .
		\]
		With $e$ fixed, we vary $y$ in the direction $X\in T_y\Sigma$.
		Since $z=y+te$ stays on the last sheet, we have
		$N\cdot(X+e\,D_y^e t[X])=0$. When we fix $y$ and vary $w$ in
		the direction $X$, we obtain $N\cdot(hX+(\nu+w)D_wh[X])=0$. Thus
		\[
		\nabla_w\log h=\mu\mathbf v=-\mu N^T/\gamma,\qquad
		s=|N^T|^2/(1+N\cdot\nu)\le C|\mathbf v|^2,\qquad |V|\le C|\mathbf v|.
		\]
		Also $\nabla_\Sigma^e\mu=\mu Aw$. The horizontal flux applied
		to $B$ is therefore $V\cdot\nabla_\Sigma^e B=\mu B' V\cdot Aw$.
		
		With $z$ fixed, we denote by $D$ the gradient on the first sheet. Since
		$h=(z-y)\cdot\nu$ and $t=|z-y|$,
		\[
		Dt=-\mu w,\qquad Dh=hAw,\qquad D\mu=\mu Aw+\mu^2w/t .
		\]
		Let's define $K=((z-y)\cdot N)h^{-m}$. In this variation $N$ is constant.
		For a tangent vector $X$, $D_Xs=-N^T\cdot AX$ and
		$D_Xh=h\,w\cdot AX$. In the tangential derivative of
		$V=\nu-N-s(z-y)/h$ the coefficient of $w$ is therefore
		$(N^T+sw)\cdot AX=-V\cdot AX$. For the second identity below,
		we differentiate $\log K=\log((z-y)\cdot N)-m\log h$.
		\[
		D_X V=AX+sX/h-\langle V,AX\rangle w,\qquad
		D\log K=\mu\mathbf v/h-mAw .
		\]
		In particular the curvature square has the exact coefficient
		\begin{equation}\label{eq:angular-fixed-receiver}
			-h A:DV=-h|A|^2-s\operatorname{tr}A+h\langle Aw,AV\rangle .
		\end{equation}
		For the cutoff, $D_ye[X]=-P_e X/t$ at fixed $z$, while
		$D_we[X]=\mu P_e X$ at fixed $y$. By the chain rule, we have $Dn=\nabla_\Sigma^e n-h^{-1}\nabla_w n$.
		
		Let's define $d\Pi=c_m\,dS_y\,dS_z$ and $d\Lambda=dS_y\,d\sigma$.
		By part (1), we have $K\,d\Pi=t\mu^{-m}\,d\Lambda$.
		At fixed $h$ we have $J_\mu=\mu^m B'(\mu)\mathcal W(t)$. By the formulas
		for $Dh,D\mu$, the difference $DJ-(\mu J_\mu+hJ_h)Aw$ equals
		$\mu^2 J_\mu w/t$. Multiplication by $K\,d\Pi=t\mu^{-m}\,d\Lambda$
		then produces the factor $\mu^2 B'(\mu)\mathcal W(t)$ in the flux,
		one factor of $\mu$ coming from $dx=\mu\,dS_y$ and the other from
		$\nabla_\Sigma^e\mu=\mu Aw$. Thus we have
		\[
		\mathcal T_{\rm ang}=\int\phi n^2 K\,AV\cdot
		\big[DJ-(\mu J_\mu+hJ_h)Aw\big]\,d\Pi .
		\]
		Integrate $DJ$ by parts in $y$ with $z$ fixed. Since $J=0$ where
		$\chi=0$, the support of $n^2J$ is contained in the compact image
		of $\operatorname{supp}(\chi n)$ in that open product domain.
		Each fixed-$z$ slice of this compact set is compact in the open first-sheet
		fiber. We may therefore integrate there without a boundary term.
		On overlapping coordinate charts the derivatives of a partition
		of unity sum to zero. Write $H=\operatorname{tr}A$ and
		$L=(m+1)J-\mu J_\mu-hJ_h$. In the divergence of $AV$,
		the two terms are $(\operatorname{div}A)\cdot V$ and $A:DV$.
		After \eqref{eq:angular-fixed-receiver}, the coefficient of
		$\langle Aw,AV\rangle$ is $hJ$ from $DV$, $mhJ$ from
		$D\log K$, and $-h(\mu J_\mu+hJ_h)$ from the subtracted
		term in the flux. Using $K\,d\Pi=h\mu^{-m-1}d\Lambda$, we obtain
		\[
		\begin{aligned}
			\mathcal T_{\rm ang}+\int\phi n^2h\widehat J a^2\,d\Lambda
			=\int\phi\mu^{-m-1}\Big\{&
			n^2\big[hL\langle Aw,AV\rangle-J(sH+\mu\langle AV,\mathbf v\rangle)\big]\\
			&-hJ\big[n^2 V\cdot\operatorname{div}A+n^2AV\cdot D\log\phi
			+2nAV\cdot Dn\big]\Big\}\,d\Lambda .
		\end{aligned}
		\]
		In the integral defining $J$, we use the change of variables $v=\mu b$. Differentiation along
		$(h,\mu)\mapsto(\lambda h,\lambda\mu)$ fixes $h/(\mu b)$, so
		\[
		L=-\int_{\mu_{\rm cap}}^\mu v^{m+1}B''(v)\mathcal W(h/v)\,dv,
		\qquad 0\le J\le B(\mu)\mathcal W(t),\quad
		|L|\le C\chi(\mu)\mathcal W(t).
		\]
		Indeed, in the variable $b$ the integrand is
		$\mu^{m+1}b^mB'(\mu b)\mathcal W(h/(\mu b))$.
		The term from differentiating its lower limit vanishes since
		$B'(\mu_{\rm cap})=0$. Also $\mathcal W(h/v)\le\mathcal W(t)$, and
		$\int_{\mu_{\rm cap}}^\mu |B''|\le2\int[(\chi')^2+\chi|\chi''|]
		\le C\chi(\mu)$ since $\chi$ is nondecreasing.
		Apart from the term $J(sH+\mu\langle AV,\mathbf v\rangle)$, the right side
		has absolute value at most
		\[
		C\int\phi\mathcal W\,t|\mathbf v|\big[
		n^2(B|\nabla_\Sigma A|+\chi a^2+Ba/\rho)
		+nBa(|\nabla_\Sigma^e n|+h^{-1}|\nabla_w n|)\big]\,d\Lambda .
		\]
		Factor $n\chi |\mathbf v|/\sqrt t$ from this integrand and apply
		$xy\le\epsilon x^2/2+C_\epsilon y^2$. Since $\chi$ is bounded, we can square the remaining factors to obtain the $t^3$ and $t$ error
		bounds in \eqref{eqn:9-9}.
		For the remaining term, by $s\le C|\mathbf v|^2$ and $|V|\le C|\mathbf v|$, we have
		$|sH+\mu\langle AV,\mathbf v\rangle|\le Ca|\mathbf v|^2$.
		Since $|\mathbf v|\le C$, we can split at $ta=\delta$ to obtain
		$(ta)|\mathbf v|^2\le\delta |\mathbf v|^2+C\delta^{-3}(ta)^4$.
		Multiply by $\phi n^2\widehat J/t$ and choose $\delta$ small.
		We have therefore proved the remaining bounds in \eqref{eqn:9-9}.
	\end{proof}
	
	\subsection{A radial test and the mean gap}\label{sec:radialphysical}
	Let $m=N-1\ge3$, $R\ge1$, and let $g=t/\ell\ge1$ denote the
	mean of the $\ell=k-1$ gaps between consecutive intersections. Let's define
	\[
	Y=y-x_c,\quad \rho=(R^2+|Y|^2)^{1/2},\quad \tau=\log\rho,
	\quad \delta_w=1/8,\quad d=m-2-\delta_w,\quad
	\Phi=R^{-\delta_w}\rho^{-d}.
	\]
	Fix $0<\theta<1$ and $q=3\kappa$, with $\kappa$ from
	\eqref{eqn:7-3}. For $v\ge1$, $L\ge2$, take
	\[
	w(v)=\frac{v^{-\theta}}{1+e^{q(v-L)}},\qquad
	F(v)=\int_v^\infty w(b)\,db .
	\]
	Since $-w'/w=\theta/v+q/(1+e^{-q(v-L)})$,
	\begin{equation}\label{eq:rw}
		\frac{w^2}{-w'}\le\frac{vw}{\theta},\qquad
		\frac{(w')^2}{w}\le(\theta+q)(-w'),\qquad w\le C F .
	\end{equation}
	The last bound follows by integrating
	$w(v+s)\ge e^{-(\theta+q)s}w(v)$ for $0\le s\le1$.
	On $[1,2L]$, $w(v)\le v^{-\theta}$, so
	\[
	\int_1^{2L} w(v)\,dv\le\frac{(2L)^{1-\theta}-1}{1-\theta},
	\qquad v^jw(v)\le(2L)^{j-\theta}\quad(j\ge1).
	\]
	On $[L/2,L]$ we have $w\ge L^{-\theta}/2$, and on $[2L,\infty)$
	we have $w(v)\le e^{-qv/2}$. Thus
	\[
	F(v)\le C L^{1-\theta},\qquad F(v)\ge c L^{1-\theta}\quad(v\le L/2),
	\qquad \sup_{v\ge1}v^j w(v)\le C_j L^{j-\theta}\quad(j\ge1).
	\]
	
	On the first sheet $S$ use the radial hypersurface Laplacian with
	$\Delta_S y=-H\nu$ \cite[proof of Lemma 6.4, p.~31]{OpenAIDeGiorgi}.
	Let $s=Y\cdot\nu$. For a local orthonormal tangent frame $E_1,\ldots,E_m$,
	the projection $Y^T=Y-s\nu$ satisfies
	$\langle D_{E_i}Y^T,E_i\rangle=1-s\langle D_{E_i}\nu,E_i\rangle$.
	Summing and using $H=\operatorname{div}_S\nu$, we obtain
	$\operatorname{div}_S Y^T=m-Hs$. Since $\nabla_S\tau=Y^T/\rho^2$, we have
	\[
	\operatorname{div}_S(\Phi\nabla_S\tau)=\frac{\Phi}{\rho^2}Q,\quad
	Q=m-Hs-(m-\delta_w)|Y^T|^2/\rho^2 .
	\]
	By $\rho^2-|Y^T|^2=R^2+s^2$, we can complete the square as follows
	\[
	Q=\delta_w+(m-\delta_w)\frac{R^2}{\rho^2}
	+\left(\frac{\sqrt{m-\delta_w}\,s}{\rho}
	-\frac{\rho H}{2\sqrt{m-\delta_w}}\right)^2
	-\frac{\rho^2 H^2}{4(m-\delta_w)} .
	\]
	For $0\le M\in\operatorname{Lip}_c(S)$ and $g$ locally Lipschitz
	on its support, integrate $\nabla F(g)=-w(g)\nabla g$ by parts:
	\begin{equation}\label{eq:ridentity}
		\int_S\Phi M w\,\nabla\tau\cdot\nabla g
		=\int_S\frac{\Phi F M}{\rho^2}Q+
		\int_S\Phi F\,\nabla\tau\cdot\nabla M .
	\end{equation}
	In particular $Q\ge\delta_w-C\rho^2H^2$. For $y\in B_R(x_c)$,
	$\rho\le\sqrt2 R$ and hence $\Phi F/\rho^2\ge c R^{-m}L^{1-\theta}$
	for $g\le L/2$.
	
	\subsection{An integral estimate for the mean spacing}\label{sec:physicalflux}
	Let $u$ be a nonconstant entire solution of finite Morse index with $m=N-1>2$.
	At the centered level we choose $T$ large and then $\delta$ small,
	as required by Theorem~\ref{thm:3-1}(1) and Lemma~\ref{lem:goodfoot}
	in the proof of Lemma~\ref{twosheets}. We fix $d_0$ and $\mu_{\rm tr}$
	as in Section~\ref{sec:7} and consider all tuples of $k=\ell+1$
	consecutive admissible intersections.
	On the open charts of Section~\ref{sec:8}, we orient the unit normals
	$\nu,N$ at $z_1,z_k$ toward $e$. We set $\mu=e\cdot\nu$ and
	$b=\chi(\mu)$, and let $n$ be the cutoff
	of Section \ref{sec:8}. In the cap coordinates $e=\mu(\nu+\xi)$, let's define $\nabla=\nabla_\Sigma^e$ and
	$D_*n=|\nabla n|+t^{-1}|\nabla_\xi n|$. To use \eqref{eq:mark-band} in these coordinates,
	fix $y$ and write $e=E(\eta)$ in an active rotation chart. For
	$X\in T_y\Sigma$,
	\[
	d_\xi e[X]=\mu P_e X,\qquad
	d_\xi\eta[X]=(d_\eta E)^{-1}(\mu P_e X),\qquad
	|\nabla_\xi n|\le C|\partial_\eta n| .
	\]
	Here $P_e=I-e\otimes e$, and the derivative of the inverse chart is bounded on the compact
	support of the direction weight. At fixed $e$ both
	descriptions use the same first-sheet derivative. Thus the mass and
	derivative bounds in \eqref{eq:mark-band} apply with the same powers
	of $t$. Denote integration on the first sheet at fixed $e$ by
	$\int$, its normalized angular average by $\langle\cdot\rangle$, and
	the combined integral by $\iint$. At each $y$ the condition
	$|\nu(y)\cdot e|\ge\mu_{\rm cap}>0$ consists of two disjoint caps.
	On each one we choose the sign of the first normal toward $e$ and
	add the resulting angular integrals. Thus each oriented pair is
	counted once. For fixed $(y,e)$ there is at most one
	tuple beginning at $y$. Terms from which a factor $n$ is discarded
	are integrated only on $\operatorname{supp} n$ in these caps.
	The derivatives of $n$ vanish off that support. Let's define
	\[
	\begin{aligned}
		U&=\int\rho^{-2}\Phi F b^2 n^2,&
		V&=\int\Phi(-w')b^2 n^2|\nabla g|^2,&
		D_b&=\int\Phi w n^2|\nabla b|^2,\\
		Z_e&=\int\Phi(F+gw)|D_*n|^2,& Z&=\langle Z_e\rangle .
	\end{aligned}
	\]
	Here $F,w,w'$ are evaluated at $g$. The factor $F$ in $Z$ allows
	both appearances of a first derivative of $n$ to be estimated against $U$.
	
	\paragraph{Fixed direction.}
	In coordinates $x\in e^\perp$, let's define
	$J=(B_0(p_k)-B_0(p_1))/\ell$, $v=\sqrt{\Phi w}\,bn$ and $I=-\int J\cdot\nabla_x(v^2)\,dx$.
	For fixed $e$, intersect the compact support of $bn$ with its closed
	$e$-slice. The resulting compact set is covered by finitely many
	open graph charts. There $g=(r_k-r_1)/\ell$ is smooth, $bn$ is
	Lipschitz, and $\mu$, $\Phi$ and $w(g)>0$ are smooth. Thus
	$v$ is a compactly supported Lipschitz test function in the projected graph
	coordinates, while $M=(\mu bn)^2$ is such a test on the first sheet
	and $g$ is locally Lipschitz on its support. Both test functions extend by
	zero across the boundaries of the open tuple domain.
	Let's define $\gamma=N\cdot e$, $s=1-N\cdot\nu$ and $\xi=e/\mu-\nu$.
	Let $P_e$ be projection onto $e^\perp$. For
	$V_e=\nu-N-se/\mu$ we have
	\[
	V_e\cdot\nu=1-N\cdot\nu-s=0,\qquad
	P_eV_e=P_e(\nu-N)=B_0(p_k)-B_0(p_1).
	\]
	Thus $V_e$ is the tangent lift of the horizontal flux difference.
	As $dx=\mu\,dS$, we get $I=-\int T\cdot\nabla(v^2)\,dS$, where
	\[
	T=\mu V_e/\ell=(\mu/\ell)(-N^T-s\xi)
	=\mu\gamma\nabla g-(\mu s/\ell)\xi,
	\qquad s=\frac{\gamma^2\ell^2|\nabla g|^2}{1+N\cdot\nu}.
	\]
	Here $-N^T=\gamma\nabla t$ by Lemma \ref{lem:9-4}.
	Since $p_k-p_1=\nu/\mu-N/\gamma=\ell\nabla_x g$ and
	$B_0(p_k)-B_0(p_1)=P_e(\nu-N)$,
	\[
	T\cdot\nabla g=\mu J\cdot\nabla_x g
	=\frac{(1+\mu/\gamma)s}{\ell^2}
	=\frac{\gamma(\gamma+\mu)}{1+N\cdot\nu}|\nabla g|^2\ge c|\nabla g|^2 .
	\]
	Also $|\gamma-\mu|\le|N-\nu|=\sqrt{2s}\le C\ell|\nabla g|$.
	By the flux formula and $s\le\min(2,C\ell^2|\nabla g|^2)$, we have $|T|\le C|\nabla g|$ and
	$|T-\mu^2\nabla g|\le C\ell|\nabla g|^2$.
	Let's define
	\[
	X_1=\int\Phi w n^2 T\cdot\nabla(b^2),\qquad
	X_2=-d\int\Phi F n^2\nabla\tau\cdot\nabla(\mu^2 b^2).
	\]
	Expand the derivative of $v^2$, with $\nabla\Phi=-d\Phi\nabla\tau$:
	\[
	I+X_1=\int\Phi b^2 n^2
	\{(-w')T\cdot\nabla g+d w T\cdot\nabla\tau\}
	-2\int\Phi w b^2 n T\cdot\nabla n .
	\]
	For the radial term, by $|\nabla\tau|\le \rho^{-1}$ and $-w'(g)\ge\theta w(g)/g$ we have
	\[
	d w(g)|(T-\mu^2\nabla g)\cdot\nabla\tau|
	\le C\frac{\ell w(g)}{\rho}|\nabla g|^2
	\le \frac{Ct}{\theta\rho}(-w'(g))|\nabla g|^2 .
	\]
	Integrating against $\Phi b^2 n^2$ bounds the error by
	$C\sup(t/\rho)V/\theta$. Use
	\eqref{eq:ridentity} with $M=\mu^2b^2n^2$; its bulk is at least
	$cU-C\int\Phi F H^2$. When the derivative falls on $\mu^2b^2$, its contribution is $-X_2$. For the two terms in which the derivative falls on $n$, by Young's inequality we have
	\[
	\begin{aligned}
		2\Phi w b^2 n|T|\,|\nabla n|
		&\le\eta\Phi(-w')b^2n^2|\nabla g|^2+C_\eta\Phi g w|\nabla n|^2,\\
		2d\Phi F\mu^2 b^2 n|\nabla\tau|\,|\nabla n|
		&\le\eta\rho^{-2}\Phi F b^2n^2+C_\eta\Phi F|\nabla n|^2 .
	\end{aligned}
	\]
	Choose $\eta$ so that the first terms on the right are at most a
	quarter of the corresponding positive bulk terms. Then choose the
	span fraction $\sup(t/\rho)$ so that its error is at most a quarter
	of the coefficient of $V$. Both choices are independent of $\ell$,
	since the error bound involves $t/\rho$ and the transversality
	constants are fixed. We obtain
	\begin{equation}\label{eq:fixedflux}
		c_1(U+V)\le I+X_1+X_2+C\left(Z_e+\int\Phi F H^2\right).
	\end{equation}
	For the opposite bound, we use Lemma~\ref{twosheets} to obtain
	$|I|\le(C/\ell)\int |\nabla_x v|^2\,dx$. On the first graph
	the induced metric is $G=\mathrm{Id}+p_1\otimes p_1$, with largest eigenvalue
	$1+|p_1|^2=\mu^{-2}$. Hence
	\[
	|\nabla_\Sigma^e v|^2=\nabla_xv\cdot G^{-1}\nabla_xv
	\ge\mu^2|\nabla_xv|^2,\qquad dx=\mu\,dS .
	\]
	Since $\mu\ge\mu_{\rm tr}$, the four terms from
	$v=\sqrt\Phi\sqrt w\,bn$ have squared sum bounded by a constant times
	\[
	\Phi\left[\rho^{-2}wb^2n^2+\frac{(w')^2}{w}b^2n^2|\nabla g|^2
	+wn^2|\nabla b|^2+wb^2|\nabla n|^2\right].
	\]
	Since $g\ge1$, by \eqref{eq:rw} we have
	\begin{equation}\label{eq:upperflux}
		|I|\le(C/\ell)(U+V+D_b+Z_e).
	\end{equation}
	
	\paragraph{Angular average.}
	In Lemmas \ref{lem:9-3} and \ref{lem:9-4} take $\phi=\Phi$ and
	$\varpi(g)=w(g)$. Then $|\nabla\log\Phi|\le d/\rho$ and
	$-q-\theta\le w'/w\le0$. At fixed $y$ and angular direction $\omega$,
	use the maximal open radial intervals on which the consecutive tuple
	continues, joining all overlapping local charts. For each $(y,e)$
	the first point and the order of the successors determine the tuple
	uniquely. If $\chi n$ failed to tend to zero at a boundary point
	$r_*<r_0$ of such an interval inside the slice, a sequence of tuples
	with $\chi n$ bounded below by a positive constant would
	have a subsequence converging in its compact support inside the open
	tuple domain. The chart at that limit continues the same tuple past
	$r_*$, contrary to maximality. Thus $\chi n\to0$ and, since
	$\chi(\mu_{r_*})>0$, also $n\to0$.
	Where $n>0$, we have $b_f>0$. Thus
	$\sum_P\lambda_Pv_P=1-b_f<1$, and some patch with $\lambda_P>0$ has
	$v_P<1$. Its last-graph slope estimate applies at this tuple. Let's define $\mathcal C=\iint\Phi n^2 h\mu^{-m-1}J_\ell a^2$.
	With $B=\chi^2$ and $\mathcal W(t)=w(g)/\ell$, by the projection formula $dx=\mu\,dS_y$ and the
	definition of the tangential lift $T$, we have
	\[
	\langle X_1\rangle
	=\int\Phi n^2\mathcal W(t)
	[B_0(p_k)-B_0(p_1)]\cdot\nabla_x B(\mu)\,dx\,d\sigma
	=\mathcal T_{\rm ang}.
	\]
	In coordinates $\xi=r\omega$, by $\nabla_\xi\log h=\mu\nabla t$ and $g=h/(\ell\mu)$ we have
	\[
	\partial_r\log g=\mu^2r+\mu\nabla t\cdot\omega\ge0
	\quad(r\ge r_0/4),\qquad
	\nabla_\omega g=r\mu t\,\operatorname{proj}_{\omega^\perp}\nabla g .
	\]
	Indeed, over $T_yS$ we write the last graph as a height $f$ with $h=f(h\xi)$, and we define
	$p=\nabla f(h\xi)$. At fixed $y$,
	$(1-p\cdot\xi)\,d_\xi h=h\,p\cdot d\xi$. Hence
	$\nabla_\xi\log h=p/(1-p\cdot\xi)=\mu\nabla t$, the last equality
	following from $\nabla t=-N^T/(N\cdot e)$.
	Write $\omega_0$ for the angle tolerance of Section~\ref{sec:8}.
	Then $|p|\le\tan\omega_0$, $r_0\tan\omega_0<1/2$ and
	$2\tan\omega_0<\mu_{\rm cap}^2r_0/8$. In particular
	\[
	\partial_r\log g=\mu^2r+\frac{p\cdot\omega}{1-p\cdot\xi}
	\ge \mu_{\rm cap}^2 r_0/4-2\tan\omega_0>0
	\quad (r_0/4\le r<r_0,\ n>0).
	\] Since $\mathcal W(t)=w(g)/\ell$, the gradient term in
	\eqref{eqn:9-9} satisfies $\mathcal W |\nabla t|^2/t=w|\nabla g|^2/g$.
	The remaining factors obey
	\[
	\frac{w|\nabla g|^2}{g}\le\theta^{-1}(-w')|\nabla g|^2,\qquad
	a^2t^3/\ell=(ta)^2g,\qquad a^2t/\ell=(ta)^2g/t^2.
	\]
	If $n>0$, then by the definition of the curvature cutoff we have $ta\le2$. Since
	$|\partial_r n|\le|\nabla_\xi n|\le t D_*n$ and $g\ge1$, we have
	$a^2|\partial_r n|^2\le4g|D_*n|^2$ there. On $\{n=0\}$ the derivatives
	of the Lipschitz function $n$ vanish almost everywhere.
	Equations \eqref{eqn:9-9} and \eqref{eqn:9-8} now read
	\[
	\begin{aligned}
		\langle X_1\rangle+c_2\mathcal C
		&\le\eta\langle V\rangle+C_\eta(Z+E_3),\qquad
		\langle D_b\rangle\le C_2\mathcal C+C Z,\\
		E_3&=\ell^2\iint\Phi g^3w
		(|\nabla_\Sigma A|^2+a^4+a^2/\rho^2).
	\end{aligned}
	\]
	The constants $c_2,C_2$ are independent of $\ell$: the same factor
	$1/\ell$ occurs in both primitives, and $\mu^{-m-1}$ is bounded above
	and below on the cap.
	
	To integrate $X_2$, hold $y,r$ fixed. Since $\nabla\mu=\mu r A\omega$,
	$Y_1=\nabla\tau\cdot\nabla(\mu^2 b^2)$ is linear in $\omega$, with
	$-\Delta_\omega Y_1=(m-1)Y_1$. Indeed
	\[
	Y_1=(\mu^2\chi^2)'\mu r\,\nabla\tau\cdot A\omega,\qquad
	|(\mu^2\chi^2)'|=|2\mu\chi^2+2\mu^2\chi\chi'|\le Cb .
	\]
	Thus $|\nabla_\omega Y_1|\le Cba/\rho$.
	The spherical density is constant on the latitude. By integration by parts, we have
	\[
	(m-1)\int n^2F Y_1\,d\omega
	=\int\nabla_\omega Y_1\cdot(2nF\nabla_\omega n-n^2w\nabla_\omega g)\,d\omega .
	\]
	Extension by zero across the chart boundaries is justified by the cutoff of
	Section \ref{sec:8}. Use $a|\nabla_\omega n|\le C|D_*n|$ and
	$|\nabla_\omega g|\le Ct|\nabla g|$. After multiplying by $\Phi$, we can bound the absolute values of the integrands by a constant
	times the following products:
	\[
	\frac{\sqrt{\Phi F}\,bn}{\rho}\sqrt{\Phi F}|D_*n|,
	\qquad
	\sqrt{\Phi(-w')}bn|\nabla g|\,
	\frac{\sqrt\Phi\,n a t w}{\rho\sqrt{-w'}} .
	\]
	The integrated squares of the respective factors are bounded by
	$\langle U\rangle,Z$ and $\langle V\rangle,E_3/\theta$. For the last
	bound use $n^2\le1$ and
	$t^2 w^2/(-w')\le t^2 g w/\theta=\ell^2g^3w/\theta$ in the term involving
	$\Phi a^2/\rho^2$.
	Consequently $|\langle X_2\rangle|\le
	\eta\langle U+V\rangle+C_\eta(Z+E_3)$.
	
	Average \eqref{eq:fixedflux} and insert \eqref{eq:upperflux}. Take
	$\eta<c_1/8$ and then $\ell$ large with $C/\ell<c_1/4$ and
	$CC_2/\ell<c_2/2$. Collecting these terms, we obtain
	\begin{equation}\label{eq:finalcross}
		\langle U+V\rangle+\mathcal C\le
		C\left(Z+E_3+\iint\Phi F H^2\right).
	\end{equation}
	
	\section{Counting intersections and the energy bound in higher dimensions}\label{sec:10}
	\subsection{Counting transverse crossings}\label{subsec:10-1}
	Let $m=N-1\ge1$ and let $u$ be a nonconstant solution of finite
	Morse index. Allow a fixed closed ball $K_0$, possibly empty, and assume
	\[
	\Sigma_*=\Sigma\cup K_0\ne\varnothing,\qquad
	e_u(X)\le C_u e^{-c_u\operatorname{dist}(X,\Sigma_*)} .
	\]
	Fix $B=B_R(x_c)$ with $R>4$ and $0<d_0<\delta/10$. Let's define $D=r=1-|\nabla d|^2$ and $S_0=\Sigma\cap\{D<d_0\}$, and let $|S_0\cap B|$ denote
	the area of this part of the level in $B$. For the counting
	estimate we assume $m\ge3$. We choose $\mu_{\rm tr}$ and $\mu_{\rm cap}$
	as in Sections~\ref{sec:7} and~\ref{sec:8} and fix
	$\mu_1\in(\mu_{\rm cap},1)$, $H>0$ and an integer $k\ge2$.
	Let $\mathcal N_{R,H}$ be the $dS_y\,d\sigma(e)$ measure of pairs
	$(y,e)\in(\Sigma_g\cap B)\times\mathbb S^m$ satisfying
	\[
	\begin{gathered}
		D(y)\le d_0,\qquad |\nu(y)\cdot e|\ge\mu_1,\\
		\#\{s\in(0,H]:y+se\in B,\ y+se\text{ is admissible}\}
		\ \ge k-1 .
	\end{gathered}
	\]
	The first point is admissible since $\mu_1>\mu_{\rm tr}$.
	Write $\tau_\ell(y,e)$ for the distance to its $\ell$-th admissible
	successor, as in Section~\ref{sec:7}, with $\ell=k-1$. For $y\in B$,
	convexity of $B$ shows that the counting condition is equivalent to
	$\tau_\ell\leq H$ and $y+\tau_\ell e\in B$. On $\{\tau_\ell\le H\}$
	the map $(y,e)\mapsto y+\tau_\ell e$ is Borel by Section~\ref{sec:7}. Thus the count is
	measurable, including at equality in an admissibility condition.

	\begin{lemma}\label{lem:10-2}
		Uniformly in the center $x_c$, the following estimates hold.
		\begin{enumerate}
			\item $E_u(B_R(x_c))\le C_u\big(R^m+|S_0\cap B_R(x_c)|\big)$.
			\item For $m\ge3$ and the above choices of $d_0$ and $\mu_{\rm tr}$,
			\[
			\mathcal N_{R,H}\ge c_u E_u(B_R(x_c))-C_{u,k}R^m(1+R/H).
			\]
		\end{enumerate}
		The constants may depend on the fixed parameters for admissibility and on $K_0$.
	\end{lemma}
	\begin{proof}
	Take the exterior stability ball of Lemma \ref{lem:1-1}. Let's define
	$\Lambda_2=1+\|D^2u\|_\infty<\infty$, where finiteness follows from
	\eqref{eq:translate-compactness}.
		Let $K$ be a fixed closed ball containing the unit neighborhoods of $K_0$ and of the
		$M_{d_0/2}$-neighborhood of the stability ball, with $M_{d_0/2}$ from
		Lemma \ref{lem:2-6}. In particular $|K\cap B_R(x_c)|\le|K|<\infty$
		uniformly in $x_c$. Let's define
		\[
		d\lambda=\mathbf1_K\,dX+J_u\,dX+dS|_{S_0}.
		\]
		The Euclidean norm is $1$-Lipschitz, so
		$|\nabla|\nabla u||\le|D^2u|$ almost everywhere.
		Hence $J_u=|D^2u|^2-|\nabla|\nabla u||^2\ge0$, and each term
		in $\lambda$ is a nonnegative measure.
		There is a $c_*>0$ with $\lambda(B_1(z))\ge c_*$ for every
		$z\in\Sigma_*$. For $z\in K_0$ use the volume term. For $z\in\Sigma$
		within distance $M_{d_0/2}$ of the unstable ball, the same term applies.
		Every other $z\in\Sigma$ with $D(z)\ge d_0/2$ satisfies $\int_{B_1(z)}J_u\ge a_{d_0/2}$ by
		Lemma \ref{lem:2-6}. At the remaining points of $\Sigma$,
		$|\nabla u(z)|\ge l_*=q(c)\sqrt{1-d_0/2}>0$ since
		$q(c)=\sqrt{2W(c)}>0$. Choose $a<1$ with $a\Lambda_2\le l_*/4$ and
		$e^{Ca}<2$, where $|\nabla D|\le CD$ by Lemma \ref{lem:2-4}.
		For every unit vector $v$ and $0\le t\le a$,
		$(e^{-Ct}D(z+tv))'\le0$, so $D(z+tv)\le e^{Ct}D(z)$,
		including when $D(z)=0$.
		In tangent coordinates at $z$ take $e_N=\nabla u(z)/|\nabla u(z)|$.
		For $|x'|\le a/2$, by Taylor's formula we have
		\[
		|u(z+x')-c|\le \Lambda_2 a^2/8,qquad
		\partial_Nu\ge3l_*/4\quad\text{throughout }B_a(z).
		\]
		The values at $(x',\pm a/2)$ lie on opposite sides of $c$. The unique level graph between them
		lies in $B_a(z)$ and satisfies $D\le e^{Ca}D(z)<d_0$.
		Since its area is at least $\omega_m(a/2)^m$, we obtain the required lower bound for the surface
		term.
		
		For $X\in B_R(x_c)$ let $z$ be a nearest point in $\Sigma_*$ and
		$b(X)=(R-1-|X-x_c|)_+$. If $z\in B_{R-1}(x_c)$, integrate over
		$B_1(z)\subset B_R(x_c)$ using $|X-y|\le|X-z|+1$.
		Otherwise $|X-z|\ge b(X)$. In both cases, by the clearing estimate we have
		\[
		e_u(X)\le C_u\!\int_{B_R(x_c)}e^{-c_u|X-y|}\,d\lambda(y)
		+C_u e^{-c_u b(X)} .
		\]
		Indeed, in the first case the kernel integral is at least
		$c_* e^{-c_u(|X-z|+1)}$. In the second case
		$e^{-c_u|X-z|}\le e^{-c_u b(X)}$. The first kernel has integral at most $\|e^{-c_u|\cdot|}\|_{L^1(\R^N)}$
		in $X$. Polar integration bounds the second by
		$N\omega_N R^m(1+1/c_u)$. Hence, by Tonelli's theorem and \eqref{eqn:11-2}, we have
		\[
		E_u(B_R(x_c))\le C_u(R^m+\lambda(B_R(x_c)))
		\le C_u'(R^m+|S_0\cap B_R(x_c)|).
		\]
		
		For (2) use normalized spherical area, $\sigma(\mathbb S^m)=1$.
		Each $y\in S_0\cap B_R(x_c)$ admits directions of measure
		$c_{\mu_1,m}>0$ with $|\nu(y)\cdot e|\ge\mu_1$.
		Fix $e$. Let $\tau_1<\cdots<\tau_n$ be the heights of the admissible
		intersections in $B$ on a line parallel to $e$. Their number is finite
		by the compactness and simplicity argument above. At most $\ell=k-1$ indices have fewer than
		$\ell$ successors in $B$. If $n>\ell$, then
		\begin{equation}\label{eqn:10-1}
			\sum_{i=1}^{n-\ell}(\tau_{i+\ell}-\tau_i)
			=\sum_{i=1}^\ell(\tau_{n-\ell+i}-\tau_i)\le2\ell R .
		\end{equation}
		The identity follows by canceling the two sums of heights (also
		when $n<2\ell$). Each summand on the left is positive, so at most
		$2\ell R/H$ indices satisfy $\tau_{i+\ell}-\tau_i>H$.
		Convexity of the ball preserves consecutiveness on the whole line.
		Since $dS_y\le\mu_{\rm tr}^{-1}dx$ on the transverse charts over $e^\perp$, by integrating over
		the projected ball and the directions we have
		\[
		\mathcal N_{R,H}\ge c_{\mu_1,m}|S_0\cap B_R(x_c)|
		-\mu_{\rm tr}^{-1}\omega_mR^m\ell(1+2R/H).
		\]
		Insert (1).
	\end{proof}
	
	\subsection{A crossing estimate on annuli}\label{sec:shellupper}
	The argument below uses only estimates on balls for area and on annuli
	for curvature. This lets us use it with the exterior estimates in dimension four.
	For a ball centered at $x_c$, let's define $d_y=|y-x_c|$ and
	$\mathcal U_s=\Sigma_g\cap\{s/2<d_y<3s\}$. Let's define $\mathcal P=D^2+a^4+|\nabla_\Sigma A|^2+H^2$, where $D$ denotes the phase defect.
	
	\begin{proposition}\label{prop:annular-crossing}
		Let $u$ be a nonplanar finite Morse index solution as in
		Lemma \ref{lem:10-2}. At the centered level $c$, let
		$d=g_0^{-1}(u)-g_0^{-1}(c)$ for the increasing heteroclinic $g_0$ and
		$D=1-|\nabla d|^2$. We assume the clearing estimate of that lemma
		and the estimates in Sections~\ref{sec:7}--\ref{sec:9} for the first
		and last intersections of each ordered tuple and for the cutoff
		functions. Here $m=N-1\ge3$ and the parameters for admissibility are fixed.
		Fix the constant $C_*$ in the bounds below. For every $\varepsilon>0$
		there exist $\gamma\in(0,1)$, $R_\varepsilon$ and $C_\varepsilon$ such
		that the following implication holds for every center and $R\ge R_\varepsilon$.
		Let $K\ge1$, $L=\gamma R$, $K_s=K\max(1,s/R)$. If for every $s\ge L$
		\begin{equation}\label{eq:annular-crossing-input}
			|\Sigma_g\cap B_{3s}(x_c)|\le C_* K_s s^m,\qquad
			\int_{\mathcal U_s}\mathcal P\le C_* K_s s^{m-4},
		\end{equation}
		then $M_R^u(x_c)\le C_\varepsilon+\varepsilon K$.
	\end{proposition}
	
	\begin{proof}
		In the cutoff $\psi=\beta_b((L+t)/d_y)$ of Section \ref{sec:8},
		take $b<1/2$ small enough for \eqref{eq:fixedflux} and
		$4C_{\rm enl} b\leq1/4$, where $C_{\rm enl}d_1$ is the shell
		enlargement in \eqref{eq:mark-band}. This enlargement is
		independent of $k$. The patch radius $G=(C+3)d_1$ contains every
		span $t\le2d_1$ starting within $Cd_1$ of its center, and the
		flow of Section~\ref{sec:liftmark} moves a point by at most
		$(1+8/\mu_{\rm tr})4G/\gamma_\omega$, with
		$\gamma_\omega=2\sin(\omega/2)/\sqrt m$. With $b$ fixed take $\ell=k-1$ large enough
		for \eqref{eq:finalcross}. We estimate the two sides
		for $L=\gamma R\ge2$ and choose $\gamma$ at the end.
		The product $\chi n$ has compact support in the open charts of
		strictly admissible consecutive tuples. There $b_f\ge1/4$ and
		$\sum_P\lambda_Pv_P=1-b_f\le3/4$, so some active $v_P<1$.
		On the first cap the unit normals at the first and last intersections satisfy
		$N\cdot\nu>\cos\omega$ and $N\cdot e\ge\cos(\arctan r_0+\omega)>0$.
		By the definitions of the cutoff factors, we have $ta\le2$ and $t/\rho\le b$ on this support.
		Thus the charts, the normals and $t$ satisfy the hypotheses of \eqref{eq:finalcross}.
		Two families of tuples occur below.
		For the upper estimates, if $n>0$, then we have $L+t\le b d_y$. This closed
		inequality holds throughout $\operatorname{supp} n$ by continuity,
		and $D_* n=0$ almost everywhere on $\{n=0\}$. In the lower count, for
		$t\le L/2$ and $d_y\ge3L/b$ we have $(L+t)/d_y\le b/2$
		regardless of the value of $n$. Thus for either family
		\[
		s\le d_y<2s,\quad d_1/2\le t\le2d_1
		\quad\Longrightarrow\quad s\ge L,\qquad d_1\le2t\le4bs .
		\]
		The entire $C_{\rm enl}d_1$-neighborhood of the shell therefore lies
		in $\{3s/4\le |z-x_c|\le9s/4\}$, whose intersection with $\Sigma_g$
		lies in $\mathcal U_s$.
		In particular the shell moment required in \eqref{eq:mark-band} is at most
		\[
		\int_{\mathcal U_s}(a^4+|\nabla_\Sigma A|^2+D^2)\,dS
		\le\int_{\mathcal U_s}\mathcal P\,dS,\qquad
		|\mathcal U_s|\le|\Sigma_g\cap B_{3s}(x_c)|.
		\]
		
		\emph{Tuples with $t\le L/2$.} By Lemma \ref{lem:10-2}(2), we have
		\[
		M_R^u(x_c)\le C R^{-m}\mathcal N_{R,L/2}+C_k(1+R/L).
		\]
		For these pairs $(y,e)$ we have $\psi=1$ whenever $d_y\ge3L/b$.
		Take $\gamma$ small enough that the fixed multiples of $L$ used below
		are at most $R$ (their factors depend only on $k,b$).
		Pairs with $d_y<3L/b$ have measure at most $C_bKL^m$ by
		\eqref{eq:annular-crossing-input}, since $(y,e)$ determines the tuple.
		Use the annuli $s\le d_y<2s$ with $s=2^jR$, $j\in\mathbb Z$.
		On the remaining pairs $\psi=1$ and $\beta_2(\rho/B_{\rm out})=1$
		since $y\in B_R(x_c)$ and $B_{\rm out}\ge2R$. If $\beta_2(ta)<1$,
		then $a(y)>1/t\ge2/L$. Otherwise $n=\Xi(b_f)$, and $n<1$ implies
		$1-b_f>1/4$. Consequently
		\[
		\mathbf1_{\{n<1\}}\le (L/2)^4 a(y)^4+16(1-b_f)^2 .
		\]
		For fixed $(y,e)$ there is at most one tuple. We integrate the first
		term over $y$ and $e$. For the second term we sum
		\eqref{eq:mark-band} over dyadic ranges $t\asymp d_1$ with $d_1\le C_k L$.
		Since $\sum d_1^4\le C_k L^4$, the combined loss on the shell is at most
		$C_k L^4\int_{\mathcal U_s}\mathcal P$. The two losses, divided by $KR^m$,
		are therefore at most
		\[
		C_b(L/R)^m+\frac{C_kL^4}{R^m}\sum_{L\le s\le R}s^{m-4}
		\le C_{k,b}\big[(L/R)^m+(L/R)^3\big],
		\]
		where $s^{m-4}\le R^{m-3}/s$ and $\sum_{L\le s\le R}s^{-1}\le2/L$.
		For $B_{\rm out}\ge2R$, all remaining pairs satisfy $n=1$,
		$\chi\ge\chi(\mu_1)>0$, $g\le L/2$ and $\rho\le\sqrt2 R$.
		By Section \ref{sec:radialphysical} the integrand of $U$ is at least
		$c L^{1-\theta}R^{-m}$. After including the measure of the excluded pairs, we have
		\begin{equation}\label{eq:physicalcount}
			M_R^u(x_c)\le C_k(1+R/L)+C_{k,b}K(L/R)^3
			+C\langle U\rangle/L^{1-\theta}.
		\end{equation}
		Let's define $\mathscr A=K L^{1-\theta}$.
		\emph{Upper bound.} On $s\le d_y<2s$, let's define $P=\max(s,R)$. Then we have $\rho\asymp P$.
		To apply \eqref{eq:finalcross}, let's define
		\[
		M_s=\int_{\mathcal U_s}(\mathcal P+P^{-2}a^2)
		\le C K_s s^{m-4}.
		\]
		Indeed $\int a^2\le(|\mathcal U_s|\int a^4)^{1/2}\le CK_s s^{m-2}$
		and $P\ge s$. On $t\asymp d_1$ the squared derivatives of $b_f$ integrate
		to at most $C_kd_1^2 M_s$ by \eqref{eq:mark-band}. The same holds
		for the cutoff in $ta$: on its transition $a\asymp d_1^{-1}$,
		$|D_*(ta)|\le C(d_1|\nabla A|+a)$ and $a^2\le C d_1^2 a^4$.
		By the gap estimates in Section \ref{sec:radialphysical}, we have
		\[
		\sum_{d_1}d_1^2\sup_{t\asymp d_1}(F+gw)+\sup_{g\ge1}g^3 w
		\le C_k L^{3-\theta}.
		\]
		Indeed $gw\le C L^{1-\theta}$ and $F\le C L^{1-\theta}$ by
		Section \ref{sec:radialphysical}. For $d_1\le C_kL$, we can therefore
		sum $d_1^2L^{1-\theta}$ geometrically. For $d_1>C_kL$, take
		$C_k\ge4\ell$ so $g=t/\ell\ge2L$ and
		$F+gw\le C_k e^{-c_kd_1}$. For fixed $(y,e)$
		there is at most one tuple starting at $y$. Thus at fixed $y$
		the total angular measure of its directions is at most
		$\int_{\mathbb S^m}d\sigma=1$. Let's define $\Phi_s=\sup_{s\le d_y<2s}\Phi$. By the angular measure bound at each first point,
		we have
		\[
		E_3\big|_{s\le d_y<2s}
		\le C\ell^2\Phi_s\sup_{v\ge1}(v^3w(v))\,M_s .
		\]
		On the support of a derivative of the composed cutoff $n$,
		all four factors in its argument lie in $[0,1]$, and their
		product is at least $1/4$. By the product rule and boundedness of
		$\Xi'$, the square of $D_*n$ is bounded by a constant times the
		sum of the squared derivatives of the four factors. For the two
		factors $b_f$ and $\beta_2(ta)$ the preceding band estimates bound
		the contribution to $Z$ by $C_k\Phi_s L^{3-\theta}M_s$.
		The $H^2$ term is at most $C\Phi_sL^{1-\theta}M_s$, since each
		$(y,e)$ determines at most one tuple. Thus, dividing the sum of
		these three contributions and $E_3$ by $\mathscr A$, we obtain at most
		\begin{equation}\label{eq:region-cost}
			C_k(1+L^2)\,\Phi_s M_s/K .
		\end{equation}
		Both ranges can now be summed explicitly:
		\[
		\frac{\Phi_s M_s}{K}\le
		\begin{cases}
			C R^{2-m}s^{m-4}\le C/(Rs), & L\le s\le R,\\
			C R^{-2}2^{-j(1-\delta_w)}, & s=2^jR,\quad j\ge0 .
		\end{cases}
		\]
		The second line uses $\Phi_s\le C2^{j\delta_w}s^{2-m}$ and $K_s=2^jK$.
		In the first range the dyadic sum of $1/s$ is at most $2/L$.
		In the second the ratio is $2^{-(1-\delta_w)}<1$. Since
		$L\le R$, the total in \eqref{eq:region-cost} is bounded by
		$C_k(1+L^2)/(RL)$.

		It remains to differentiate the spatial factors. On $b d_y/2\le L+t\le b d_y$, by the bounds $|\nabla_y^e t|\le C$ and $|\partial_\xi t|\le Ct$
		from Section \ref{sec:8}, we have $|D_*\psi|\le C_b/d_y$.
		If $d_y\le C_{k,b}L$, use $\Phi\le C R^{2-m}$,
		$F+gw\le C L^{1-\theta}$ and the area bound at $C_{k,b}L$. Since
		$d_y\ge L/b$, the normalized cost is at most
		\[
		C_{k,b}\frac{R^{2-m} L^{1-\theta} K L^m}{L^2\mathscr A}
		= C_{k,b}(L/R)^{m-2}.
		\]
		For $d_y>C_{k,b}L$, choose the constant so that on this transition
		$g=t/\ell\ge b d_y/(4\ell)\ge2L$. Here $F+gw\le C e^{-c_{k,b}d_y}$.
		By the area bound in \eqref{eq:annular-crossing-input}, the normalized cost is at most
		$C\sum_{s\ge c_{k,b}L}(1+s)^{m+1}e^{-c'_{k,b}s}\le C'e^{-c''L}$, uniformly in $R,K$.
		Finally take $B_{\rm out}\to\infty$ at fixed $R,L$. For this last cutoff
		$F+gw\le C_L e^{-2\kappa g}$, since the tail rate is $3\kappa$.
		On a shell $s\le d_y<2s$, use \eqref{eqn:7-3} and project onto
		$e^\perp$. On the cutoff support $|z_i-y|\le t\le b d_y$ with $b<1/2$,
		so
		\[
		s/2<(1-b)d_y\le |z_i-x_c|\le(1+b)d_y<3s.
		\]
		Since $D(z_i)\le d_0<\delta$, each $z_i$ belongs to $\mathcal U_s$.
		Each intersection occurs at most once at each index, and
		$dS_y\le\mu_{\rm tr}^{-1}dx$ while $dx\le dS_{z_i}$. Thus, on the
		support of the cutoff,
		\[
		\iint_{s\le d_y<2s}\Phi e^{-2\kappa g}\,dS_y\,d\sigma(e)
		\le C_k\Phi_s\int_{\mathcal U_s}D^2
		\le C_k R^{-\delta_w}s^{2-m+\delta_w}K(s/R)s^{m-4}
		\qquad(s\ge R).
		\]
		The last expression is $C_{R,k}K s^{-1+\delta_w}$. With $y$ fixed, we have $\partial_\xi\beta_2(\rho/B_{\rm out})=0$. On the sheet, since
		$|\nabla_\Sigma\rho|\le1$, we have
		$|\nabla_\Sigma\beta_2(\rho/B_{\rm out})|
		\le\|\beta_2'\|_\infty/B_{\rm out}$.
		Only a bounded number of shells with $s\asymp B_{\rm out}$ meet
		this derivative. Its squared contribution to $Z$ is therefore at most
		$C_{R,k,L}K B_{\rm out}^{-3+\delta_w}$, which tends to zero.
		All the other upper estimates are uniform in $B_{\rm out}$,
		and the lower estimate \eqref{eq:physicalcount} holds for
		every $B_{\rm out}\ge2R$. Thus it suffices to use a limit superior
		of the integrals. Monotonicity of the cutoff is unnecessary.
		In \eqref{eq:cosine-primitive} the integrand is nonnegative because
		$B'\ge0$ and $w(g)>0$. Thus $J_\ell\ge0$ and $\mathcal C\ge0$.
		After dropping $\mathcal C$ and $\langle V\rangle\ge0$ from \eqref{eq:finalcross}, we have
		\begin{equation}\label{eqn:10-4}
			\limsup_{B_{\rm out}\to\infty}\frac{\langle U\rangle}{\mathscr A}
			\le C_{k,b}\left(\frac{1+L^2}{RL}+(L/R)^{m-2}+e^{-cL}\right).
		\end{equation}
		Since $L=\gamma R\geq2$, $0<\gamma<1$ and $m\geq3$, we have
		\[
		\frac{1+L^2}{RL}
		=\gamma(1+L^{-2})\leq\tfrac54\gamma,\qquad
		(L/R)^{m-2}=\gamma^{m-2}\leq\gamma .
		\]
		Hence, by \eqref{eq:physicalcount}, we have
		\[
		M_R^u(x_c)\le C_k(1+\gamma^{-1})+
		C_{k,b} K(\gamma+e^{-c\gamma R}).
		\]
		Here $C_{k,b}$ may depend on $u$, the fixed parameters for admissibility and $C_*$,
		and is uniform in $\gamma,R,K$. Choose $C_{k,b}\gamma\le\varepsilon/2$, then
		$C_{k,b}e^{-c\gamma R_\varepsilon}\le\varepsilon/2$.
	\end{proof}
	\subsection{Energy growth in dimensions five and higher}\label{subsec:11-5}
	\begin{lemma}\label{lem:11-6}
		For every finite Morse index solution in dimension $N\ge5$,
		$\sup_{s\ge1,\,y\in\mathbb R^N}M_s^u(y)<\infty$.
	\end{lemma}
	\begin{proof}
		Suppose $\sup_{x,R}M_R^u(x)=\infty$. By \eqref{eqn:1-8},
		$M_R^u(0)\uparrow\infty$. The reduction in Section \ref{subsec:4-1}
		excludes constant solutions and one-dimensional layers. By
		Lemma \ref{lem:1-1} the solution is stable outside a fixed ball $K_0$.
		At the centered level, by \eqref{eq:ext-clearing-core} the clearing hypothesis of Proposition
		\ref{prop:annular-crossing} holds.
		By \eqref{eqn:4-1} and the covering bound in Section \ref{subsec:4-1},
		\[
		K(R)=1+\sup_x M_R^u(x)<\infty,\qquad
		K(3s)\leq C K_s,\qquad K_s=K(R)\max(1,s/R).
		\]
		Indeed, for $3s\le R$ use monotonicity of $K$. For $3s>R$ the
		cover by at most $C_m(3s/R)^{m+1}$ balls of radius $R$ costs
		only $C_m(3s/R)$ after division by $(3s)^m/R^m$. Thus the
		constant is uniform in both the center and the ratio $s/R$.
		Fix $\tau=1/20$ in Lemma \ref{lem:goodfoot} and $\eta=1/8$ in
		Theorem \ref{thm:3-1}. Choose $T$ large enough for both, then $\delta$
		small enough for both and for Proposition \ref{prop:4-1}.
		Since $\mathcal U_s\subset\Sigma_g\cap B_{3s}(x_c)$, we may use
		\eqref{eqn:7-1}, obtained in Section \ref{subsec:7-1} from
		Proposition \ref{prop:4-1} and the area estimate \eqref{eq:phase-band-area}.
		Specifically, apply it at radius $3s$ and use $K(3s)\le C K_s$.
		We choose $s_*$ so that \eqref{eqn:7-1} holds for all radii at least $s_*$.
		For $3s\ge s_*$, we obtain the following bounds uniformly in $x_c$:
		\[
		|\Sigma_g\cap B_{3s}(x_c)|\le C K_s s^m,\qquad
		\int_{\mathcal U_s}(r^2+a^4+|\nabla_\Sigma A|^2+H^2)
		\le C K_s s^{m-4}.
		\]
		Thus \eqref{eq:annular-crossing-input} holds since $D=r$.
		Choose the admissibility and chart parameters of
		Sections \ref{sec:7}--\ref{sec:8} for this $\delta$.
		With these choices, the constant in \eqref{eq:physicalform} is
		independent of $k$. We can therefore apply \eqref{eq:finalcross}
		from Section~\ref{sec:9} with the choices of $b$ and $\ell$ made in
		the proof of Proposition~\ref{prop:annular-crossing}.
		Fix $C_*$ to dominate the two displayed ball bounds and take
		$\varepsilon=1/2$ in Proposition \ref{prop:annular-crossing}, which now
		fixes $\gamma>0$. We choose
		$R\ge\max(R_{1/2},s_*/(3\gamma))$. Then we have $3s\ge s_*$ for every $s\ge\gamma R$. By the crossing criterion, we have
		\[
		K(R)=1+\sup_x M_R^u(x)\le1+C_{1/2}+K(R)/2 .
		\]
		Thus $K(R)\le2(1+C_{1/2})$ for all sufficiently large $R$.
		This contradicts our assumption that $M_R^u(0)\to\infty$, since
		$K(R)\ge1+M_R^u(0)$.
	\end{proof}

	\section{Energy bounds in low dimensions and one-dimensional symmetry}\label{sec:12}
	\subsection{Stable limits and the exterior inequality}\label{subsec:12-1}
	
	We first use the high-dimensional energy bound to classify the stable solutions that can occur
	as limits of translates at infinity. We will use both directions of the following equivalence.
	
	\begin{lemma}\label{lem:12-1}
		Let $v(x)$ solve
		\eqref{eqn:1-2} in $\R^n$. Its extension is defined by $U(x,y)=v(x)$ on $\R^n\times\R^k$, where
		$k\ge1$.
		Then $U$ is stable if and only if $v$ is stable.
	\end{lemma}
	\begin{proof}
		For $\phi\in C_c^\infty(\R^n\times\R^k)$ let $\phi_y(x)=\phi(x,y)$.
		Since $|\nabla\phi|^2=|\nabla_x\phi|^2+|\nabla_y\phi|^2$ and
		$W''(U(x,y))=W''(v(x))$, we obtain by Fubini's theorem
		\[
		  Q_U(\phi)=\int_{\R^k}Q_v(\phi_y)\,dy
		             +\int_{\R^{n+k}}|\nabla_y\phi|^2\,dx\,dy .
		\]
		Each slice belongs to $C_c^\infty(\R^n)$, so stability of $v$
		makes both terms nonnegative for every $k\ge1$.
		Conversely, take $\psi\in C_c^\infty(\R^n)$ and
		$\phi(x,y)=\psi(x)\eta(y/L)$, where $0\ne\eta\in C_c^\infty(\R^k)$.
		If $U$ is stable, then
		\[
		0\le \frac{Q_U(\phi)}{L^k\|\eta\|_2^2}
		=Q_v(\psi)+\frac{\|\nabla\eta\|_2^2}{L^2\|\eta\|_2^2}\|\psi\|_2^2
		\longrightarrow Q_v(\psi) .
		\]
	\end{proof}
	
	\begin{proof}[Proof of Corollary \ref{cor:1-1}]
		Let $v$ be stable in $\R^n$, $1\leq n\leq7$. By Lemma \ref{lem:12-1},
		$U(x,y)=v(x)$ is stable in $\R^7$ (take $U=v$ if $n=7$).
		If $U$ is constant, then by (W1), (W2) and \eqref{eqn:1-7} we have $U=\pm1$.
		Otherwise, by Lemmas \ref{lem:1-2} and \ref{lem:11-6} we have
		\[
		-1<U<1,\qquad E_U(B_R)=R^6M_R^U(0)\leq C_U R^6\quad(R\geq1).
		\]
		For $0<R\le1$, Modica's bound also implies
        $E_U(B_R)\le 2\|W\|_\infty\omega_7R^7\le 2\|W\|_\infty\omega_7R^6$.
        The extension in Lemma \ref{lem:1-2} satisfies \cite[(1.1)]{LiuEtAl},
        and the displayed bound is their energy condition (1.4).
        Their stability tests may be taken in $C_c^1$. For such a test
        $\zeta$, compactly supported smooth mollifications converge in
        $H^1$, so $Q_U(\zeta)=\lim_{\epsilon\downarrow0}Q_U(\zeta_\epsilon)\ge0$
        since $W''(U)$ is bounded and $Q_U$ is continuous on $H^1$.
		The heteroclinic $g_0$ constructed in Section~\ref{sec:2}
		has the normalization used in \cite[Theorem~1.2]{LiuEtAl}.
		By that theorem, we have
		\[
		U(x,y)=g_0(a\cdot x+b\cdot y-s),\qquad |a|^2+|b|^2=1 .
		\]
		If $n<7$, then since $0=\nabla_y U=b g_0'$ and $g_0'>0$, we have $b=0$.
		In every case $|a|=1$.
	\end{proof}
	
	\begin{lemma}\label{lem:12-2}
		Let $2\leq N\leq4$ and let $u$ be a nonconstant solution of
		\eqref{eqn:1-2} with finite Morse index. Along $\Sigma$ at infinity,
		$r$ tends uniformly to zero. For every $0<\tau<1/10$ there is
		$T_*(u,\tau)$ such that for every fixed $T\geq T_*(u,\tau)$ one can choose
		$L=L(u,\tau,T)$ such that $\Sigma\setminus\overline B_L$ is regular and
		\begin{equation}\label{eqn:12-1}
			\frac{1-\tau}{2}\int_\Sigma (|A_\Sigma|^2+I_T)F^2
			\leq \int_\Sigma |\nabla_\Sigma F|^2
			\qquad\bigl(F\in\operatorname{Lip}_c(\Sigma\setminus\overline B_L)\bigr).
		\end{equation}
		There also exists a constant $c_0>0$ such that, on the same exterior region,
		\begin{equation}\label{eqn:12-2}
			\int_\Sigma (|A_\Sigma|^2/3+c_0r)F^2\leq\int_\Sigma |\nabla_\Sigma F|^2
			\qquad(F\in\operatorname{Lip}_c(\Sigma\setminus\overline B_L)).
		\end{equation}
	\end{lemma}
	\begin{proof}
		For any $z_j\in\Sigma$ with $|z_j|\to\infty$,
		we deduce from \eqref{eq:translate-compactness} and Lemma~\ref{lem:1-1}
		that a subsequence of $u(z_j+\cdot)$ converges in $C^2_{\rm loc}$
		to a stable solution $v$.
		Since $v(0)=c\in(-1,1)$, Corollary~\ref{cor:1-1} makes $v$ a layer.
        Thus $|\nabla v(0)|=q(c)$ and
		\[
		r(z_j)=1-|\nabla u(z_j)|^2/q(c)^2\longrightarrow0 .
		\]
		Every sequence escaping to infinity has such a subsequence, so convergence
		is uniform. Since $\Sigma=\{u=g(0)\}$ for the heteroclinic with $\int_\R t(g'(t))^2\,dt=0$,
        the centering hypothesis of Theorem \ref{thm:3-1} holds.
        Choose $T$ large for Lemma \ref{lem:goodfoot} with tolerance $\tau$
		and Theorem \ref{thm:3-1}(1) with tolerance $1/8$. Next choose $\delta$ small
		for both estimates and then $L$ large so that $\Sigma\setminus\overline B_L
		\subset\Sigma_g$ and lies outside the unstable ball. This level is regular since
		$|\nabla u|^2=q(c)^2(1-r)>0$. Extend $F$ by zero to $\Sigma_g$.
        Since this extension has compact support in $\Sigma\setminus\overline B_L$,
        we can apply \eqref{eq:goodfoot} to it and obtain \eqref{eqn:12-1}.
        By Theorem \ref{thm:3-1}(1), we have $I_T\geq c_Ir$ and consequently,
		\[
		\tfrac{1-\tau}{2}(|A|^2+I_T)\ge |A|^2/3+
		\tfrac{1-\tau}{2}c_Ir,
		\]
		which establishes \eqref{eqn:12-2}.
	\end{proof}
	
	\subsection{Length and area in dimensions two and three}\label{subsec:12-2}
	\begin{lemma}\label{lem:12-3}
		If $u$ has finite Morse index and $N\in\{2,3\}$, then
		\[
		\sup_{R\ge1}R^{1-N}E_u(B_R(0))<\infty .
		\]
	\end{lemma}
	\begin{proof}
		For $N=2$ with $\lambda_-=\lambda_+=\lambda$, this follows
		from \cite[(2.1) and Theorem~2.1]{WangWeiEnds}.
		Indeed, we set $\alpha=2/\lambda^2$,
		$\widetilde W=\alpha W$ and $\widetilde u(x)=u(\sqrt\alpha\,x)$.
		Then $\widetilde W''(\pm1)=2$,
		$M_R^{\widetilde u}(0)=\sqrt\alpha\,M_{\sqrt\alpha R}^u(0)$, and
		$Q_{\widetilde u}(\psi(\sqrt\alpha\,\cdot))=
		\alpha^{1-N/2}Q_u(\psi)$. The cited estimate for $\widetilde u$
		therefore bounds $M_s^u(0)$ for $s\ge\sqrt{\alpha}$.
		If $\alpha>1$ and $1\le s<\sqrt{\alpha}$, then
		$M_s^u(0)=E_u(B_s)/s\le E_u(B_{\sqrt{\alpha}})<\infty$
		since the energy density is continuous and nonnegative.
		For $N=3$ and $W(s)=(1-s^2)^2/4$,
		apply \cite[Proposition~2.5]{LiuThree}. We treat the remaining
		potentials below. The constant wells have zero energy, and
		\eqref{eqn:1-7} excludes the constant solution $0$.
		For a plane layer $u=g(e\cdot x-b)$, we integrate on slices perpendicular to $e$ and obtain 
        \[
        E_u(B_R)\le \omega_{N-1}R^{N-1}\int_\R (g'(s-b))^2\,ds
        =\omega_{N-1}\sigma R^{N-1}.
        \]
		If $\Sigma=\varnothing$, then $S_0=\varnothing$ in
		Lemma~\ref{lem:10-2}(1), so the result follows directly from
		that lemma and \eqref{eq:ext-clearing-core}. Otherwise, for a nonlayer
		solution we have $r>0$ by Lemma~\ref{lem:2-4}. We enlarge $L$ in Lemma~\ref{lem:12-2}
		so that $r\le1/2$ on $\Sigma\setminus B_L$.
		To smoothly extend the exterior level set, take
		$\chi\in C_c^\infty(\R^N)$ which is positive throughout $B_{L+1}$ and zero on its complement.
		By Sard's theorem, take a regular value $t$ of the smooth function
		$(u-c)/\chi:B_{L+1}\to\R$.
		Then the level set $M=\{u-c-t\chi=0\}$ is regular. Indeed, at its points in $B_{L+1}$,
		\[
		\nabla(u-c-t\chi)=\chi\nabla[(u-c)/\chi]\ne0.
		\]
		Outside $B_{L+1}$, we have $\chi=|\nabla\chi|=0$ and the level set is regular by
		Lemma \ref{lem:12-2}. 
        Thus each component $S$ of $M$ is a closed,
		properly embedded, complete manifold, oriented by the defining gradient.
		
		Let $A$ denote its second fundamental form. 
        Choose a smooth function
		$\theta:\R^N\to[0,\pi/2]$ which is equal to zero on $B_{L+2}$ and to $\pi/2$
		off $B_{L+3}$. 
        For $F\in\operatorname{Lip}_c(S)$, extend $F\sin\theta$ by zero to the
		other components to serve as a test function in \eqref{eqn:12-2}. 
        Using
		\[
    |\nabla(F\sin\theta)|^2+|\nabla(F\cos\theta)|^2
		=|\nabla F|^2+F^2|\nabla\theta|^2,
        \] 
        we get
		\begin{equation}\label{eqn:12-4}
			\int_S V F^2\le\int_S(|\nabla F|^2+wF^2),\qquad
			V=|A|^2/3+c_0r\sin^2\theta,\quad
			w=|\nabla\theta|^2+|A|^2\cos^2\theta/3 .
		\end{equation}
		Here $r$ is the ambient function $1-|\nabla d|^2$, restricted to the completed component.
        Where $\sin\theta\ne0$, the completion agrees with $\Sigma$. Also $w\ge0$
        has compact support since the inclusion of $S$ is proper. We claim $\int_S V\le\int_S w$.
		On a compact $S$ take $F=1$. If the component is noncompact, fix $x_S\in S$ and let $B^S_b$ denote its intrinsic ball of
		radius $b$.
		On a complete noncompact arclength curve $|B^S_b|=2b$. For a surface, by the Gauss identity $|A|^2=H^2-2K_S$ and \eqref{eqn:12-4} we have
		\[
		\int_S (|\nabla F|^2+(\tfrac23 K_S+w)F^2)
		\ge\int_S (H^2/3+c_0r\sin^2\theta)F^2\ge0 .
		\]
		Since $2/3>1/4$ and $w\in L^1(S)$, by the intrinsic area bound of B\'erard--Castillon
		\cite[Theorem 1.1(i),(A)]{BerardCastillon} we have $|B^S_b|\le C_S b^2$ for $b\ge1$. This bound
		also holds for a curve.
		Apply the volume criterion of Grigor'yan
		\cite[\S2, Corollary 2 and \S1, Proposition 3]{Grigoryan1987}.
		Here the cutoff energy can be seen explicitly. Write
		$\rho=d_S(x_S,\cdot)$ and $V_S(b)=|B_b^S|$.
		For $j\ge2$ take $F_j=1$ on $\rho\le j$, $F_j=0$ on $\rho\ge j^2$,
		and $F_j=\log(j^2/\rho)/\log j$ between them. By completeness it has
		compact support. Since $|\nabla\rho|\le1$ almost everywhere,
		we integrate by parts and use $V_S(b)\le C_S b^2$ to obtain
		\[
		\int_S|\nabla F_j|^2\le
		\frac{1}{(\log j)^2}\int_j^{j^2}\frac{dV_S(b)}{b^2}
		\le\frac{C_S+2C_S\log j}{(\log j)^2}\longrightarrow0 .
		\]
		Substituting into \eqref{eqn:12-4}, we obtain
		$\int_{B_j^S}V\le o(1)+\int_S w$. Letting $j\to\infty$ proves the claim.
		If $S$ misses $\overline B_{L+3}$, then we have $0\ge c_0\int_S r>0$, a contradiction.
		A finite cover of $M\cap\overline B_{L+3}$ by connected coordinate
		neighborhoods in $M$ therefore meets every component.
		
		On each noncompact surface, $\int_S|A|^2\le3\int_S V<\infty$.
		Since $S$ is complete, properly embedded and oriented, the extrinsic
		we can apply the extrinsic area identity of Chen--Yang \cite[Theorem~1.1]{ChenYang} to obtain
		\[
		  \lim_{R\to\infty}\frac{|S\cap B_R(x_S)|}{\pi R^2}
		    =\chi(S)-\frac1{2\pi}\int_S K_S <\infty .
		\]
		From the inclusion $B_R(0)\subset B_{R+|x_S|}(x_S)$ we then deduce
		$|S\cap B_R(0)|\le C_S(1+R)^2$.
		On each noncompact arclength curve $\gamma:\R\to S$, use
		$l=|\nabla d|\ge1/\sqrt2$ and $|\nabla r|\le Cr$ on the exterior.
		Indeed $\Delta d=q'(c)r$, $2l\,d_{\nu\nu}=-\partial_\nu r$, and hence
		\[
		|\gamma''|=|H|=|(\Delta d-d_{\nu\nu})/l|
		=|q'(c)r/l+\partial_\nu r/(2l^2)|\le Cr .
		\]
		Thus $\int_\R|\gamma''|<\infty$ by the claim and compact regularity.
		Choose $T$ with $\int_{|s|>T}|\gamma''|\le1/2$.
		On each tail $I_\pm=\{\pm s\ge T\}$, let's define $e_\pm=\gamma'(\pm T)$.
		Then $|\gamma'(s)-e_\pm|\le1/2$, so $p_\pm(s)=\gamma(s)\cdot e_\pm$
		satisfies $p_\pm'\ge1/2$. By changing variables on each tail, we have
		\[
		|S\cap B_R|\le 2T+2\sum_\pm
		\int_{I_\pm}\mathbf1_{(-R,R)}(p_\pm(s))p_\pm'(s)\,ds\le 2T+8R .
		\]
		Each compact component has finite area. Since $M=\Sigma$ outside $B_{L+1}$, by summing over the components we have
		$|\Sigma\cap B_R\setminus B_{L+3}|\le C_u(1+R)^{N-1}$.
		By the local estimate \eqref{eq:phase-band-area}, we also have $|\Sigma_g\cap B_{L+3}|<\infty$
		for $N=2,3$. Since $S_0=\Sigma\cap\{r<d_0\}\subset\Sigma_g$ for $0<d_0<\delta/10$, by the two area bounds we
		have $|S_0\cap B_R|\le C_u(1+R)^{N-1}$.
		Lemma \ref{lem:1-1} supplies an exterior stability ball $K_0$, so
		\eqref{eq:ext-clearing-core} applies to $\Sigma\cup K_0$ at level $c$.
		By Lemma \ref{lem:10-2}(1), we now have $E_u(B_R)\le C_uR^{N-1}$ for $R>4$. Boundedness of $e_u$ covers $1\le R\le4$.
	\end{proof}
	
	\subsection{The weighted fourth moment in dimension four}\label{subsec:12-3}
	In dimension four put $m=3$ and suppose $M_s^u(0)$ is unbounded.
	By monotonicity, $M_s^u(0)\uparrow\infty$. By the reduction in
	Section~\ref{subsec:4-1}, $u$ is nonplanar, $\Sigma\ne\varnothing$,
	and the exterior clearing estimate \eqref{eq:ext-clearing-core}
	holds for $\Sigma\cup K_0$. Indeed, for a fixed $z_0\in\Sigma$,
	$\operatorname{dist}(x,\Sigma)\le\operatorname{dist}(x,K_0)+
	\sup_{y\in K_0}|y-z_0|$. Thus on $p(u-c)>0$ we have
	$1-pu(x)\le C_u e^{-a\operatorname{dist}(x,\Sigma)}$,
	as required in Section~\ref{subsec:4-2}. Define
	\[
	\mathcal K(s)=1+M_s^u(0),\qquad
	\widehat K(s)=s\sup_{v\geq s} \mathcal K(v)/v\qquad(s\geq1).
	\]
	By the change of variables $v=bs$, we have
	\begin{equation}\label{eq:critical-envelope}
		\widehat K(s)=\sup_{b\ge1}\mathcal K(bs)/b,\qquad
		\mathcal K(v)\le\widehat K(v)\le\max(1,v/s)\widehat K(s)\quad(s,v\ge1).
	\end{equation}
	We notice that the supremum in the first formula is nondecreasing in $s$, and $\widehat K(s)/s$ is nonincreasing by definition. 
    This envelope is finite, since
	\[
	\mathcal K(v)/v=v^{-1}+v^{-4}E_u(B_v(0))
	\le1+2\omega_4\|W\|_\infty\qquad(v\ge1),
	\]
	where we apply Modica's bound $e_u\le2W(u)$ from Section \ref{subsec:1-5}.
	Our target is a moment bound of order $\widehat K(s)/s$. To use
	\eqref{eq:weighted-trace}, the weight must also suppress its compact error $C_uw(0)$.
	Let $b_*\geq1$ be a fixed number chosen below. For $s\geq b_*$, let's define
	\begin{equation}\label{eqn:12-5}
		h(z)=(b_*^2+|z|^2)^{1/2},\quad j(z)=s^{-1}+h(z)^{-1},\quad
		w(z)=(h(z)/s)^4\exp[-2(1+|z|^2/s^2)^{1/2}].
	\end{equation}
	Since $hj=1+h/s$, we multiply the expressions in \eqref{eqn:12-5} to obtain
    \begin{equation}\label{eq:critical-weight-product}
    wj^4=s^{-4}(hj)^4e^{-2\sqrt{1+|z|^2/s^2}}
    =s^{-4}(1+h/s)^4e^{-2\sqrt{1+|z|^2/s^2}} .
    \end{equation}
	By Lemma~\ref{lem:2-4} the nonplanar solution has $r>0$.
	By Lemma~\ref{lem:12-2} and the chord bound of Lemma~\ref{lem:2-4},
	as $|z|\to\infty$ along $\Sigma$,
	\[
	r(z)\longrightarrow0,\qquad \rho(z)\ge c\log(1/r(z))\longrightarrow\infty .
	\]
	Let's define $k_p=\lambda_p/G_1$, $k=\min_p k_p$ and $K_*=\max_p k_p$, and use these constants
		to define
	\begin{equation}\label{eq:critical-exp}
		t=\min_{p=\pm1} k_p D_p,\qquad E=\max_p e^{-k_pD_p}=e^{-t}.
	\end{equation}
	On the regular exterior both $D_+$ and $D_-$ are finite by
	Section \ref{subsec:4-2}, since the centered level has clearing and the
	solution is nonplanar. Choose $p$ attaining $\min_q k_qD_q$ and $q$
	attaining $\rho=\min_qD_q$, taking the positive sign in a tie. Then
	\[
	k\rho\le k_pD_p=t\le k_qD_q=k_q\rho\le K_*\rho,
	\qquad D_p\le(K_*/k)\rho .
	\]
	This checks the distance hypothesis of Lemma \ref{lem:4-6} even when $D_p>D_{-p}$.
	
	Choose the angular cutoff of Lemmas \ref{lem:4-6} and \ref{lem:4-7}
	with $C_*=K_*/k=\max_p\lambda_p/\min_p\lambda_p$ and $s_0^{-1}<1.005$.
	This ratio is fixed before the cutoff is chosen, since the factor $G_1^{-1}$
	cancels. Fix the trace parameters
	of Lemma \ref{lem:5-7} for this cutoff, and denote its constant by
	$D_{\rm tr}$. Let's define $C_0=D_{\rm tr}/c_I$, where $c_I$ is the depth-independent constant in Theorem
	\ref{thm:3-1}(1).
	Fix $0<\kappa\leq 1/(40C_0)$ and choose $d_{\rm in}>0$ with
	$d_{\rm in}/k\leq 1/4$ and $16d_{\rm in}^2\leq(kg_\Gamma)^2$.
	For the disk average let
	\[
	C_{\rm av}=\tfrac12(16\sqrt2)^{1/2},\qquad
	C_W'=\tfrac13(1+1.01^2)C_{\rm av}.
	\]
	Write $\|f\|_w^2=\int_{\Sigma_g}w f^2$ and $Z_s=\|E\|_w^2+\|r\|_w^2$.
For $m=3$ and $e^{2S\Lambda}\le2$, by Cauchy--Schwarz and \eqref{eq:disk-l2}, we have
    \begin{equation}\label{eq:critical-disk-average}
    \int_{\mathcal G_S}wE T_Sr
    \le \|E\|_w\left(\int_{\mathcal G_S}w|T_Sr|^2\right)^{1/2}
    \le (16\sqrt2)^{1/2}\|E\|_w\|r\|_w
    \le C_{\rm av}Z_s ,
    \end{equation}
    since $2\|E\|_w\|r\|_w\le Z_s$. 
	Finiteness of these weighted norms follows from $r,E\le1$ and the
	unit-cube sum below. In particular $C_{\rm av}$ is independent of $S$.
	With $\theta_3=2/5$ from Lemma \ref{lem:6-5}, we choose
	$\varepsilon_0,\eta,\tau>0$ such that
	\[
	\tau+\eta\leq\min(.01,\theta_3/32),\qquad
	(1+D_{\rm tr})\varepsilon_0+10C_0 C_W'\eta\leq\tfrac14 .
	\] 
    We choose $T$ large enough to apply Theorem~\ref{thm:3-1} with $\eta$,
    Lemma~\ref{lem:goodfoot} and Lemma~\ref{lem:12-2} with $\tau$.
    This determines $I_T$ in \eqref{eqn:12-1} and the averaging radius $S=S(T,\eta)$. 
    We fix the curvature disk radius $S_1$ large enough for the desired $\varepsilon_0$ in \eqref{eq:weighted-curvature}. 
	Choose $0<\eta_1\le\theta_3/100$ so that
	$2\eta_1/(1+\eta_1)\le\theta_3/50$. For each of the fixed radii
	$b\in\{S,S_1\}$, let $T_{\rm loc}(b)$ be the depth required by
	Lemma~\ref{lem:6-6}. We choose $T_1$ larger than both $T_{\rm loc}(S)$
	and $T_{\rm loc}(S_1)$ and large enough to apply Theorem~\ref{thm:3-1}
	and Lemma~\ref{lem:goodfoot} with $\eta_1$.
	The estimate for $\nabla H$ in Lemma~\ref{lem:6-6} uses
	Theorem~\ref{thm:3-1}(3) at the fixed depth $P_*(4,W,1/8)$.
	We then choose $\delta$ small enough for all these estimates,
	for Lemma~\ref{lem:5-7} and for the graphs over both disks.
	Thus \eqref{eq:disk-l2} holds at both radii with the original $T$ in $I_T$.
	The disk and trace estimates require a bound on the ambient logarithmic derivative. 
    By \eqref{eqn:12-5}, for $s\ge b_*$, we have
	\begin{equation}\label{eq:weight-log-gradient}
		\nabla\log w=\frac{4z}{h^2}-\frac{2z}{s\sqrt{s^2+|z|^2}},
		\qquad |\nabla\log w|\le\frac4h+\frac2s\le\min(4j,6/b_*) .
	\end{equation}
	For fixed \(s\ge b_*\), we also have \(w(z)\le C_s(1+|z|)^4e^{-2|z|/s}\). Covering \(B_{n+1}\setminus B_n\) by at most \(C(n+2)^4\) unit cubes and using the uniform area bound per cube from Section \ref{subsec:4-1}, we obtain
\[
\int_{\Sigma_g} w\le C_s\sum_{n\ge0}(n+2)^8e^{-2n/s}<\infty.
\]
We can therefore take $b_*$ large enough for the trace estimate
and for $e^{2\max(S,S_1)\sup|\nabla\log w|}\le2$ to hold for all $s\ge b_*$.

By Lemma \ref{lem:12-2}, there exists \(L_X<\infty\) such that \(X=\Sigma\cap\{r\geq\delta\}\subset B_{L_X}\). Take a smooth function \(0\leq\xi\leq1\) that vanishes on \(B_{L_\xi}\) and equals one outside \(B_{2L_\xi}\), with
\[
L_\xi>\max\{L(u,\tau,T),\,L_X+3S_1\}.
\]
Thus, test functions supported in \(\{\xi>0\}\) lie within the region of \eqref{eqn:12-1} and satisfy \(s_X\geq3S_1\). Fix the remaining lower bounds on \(t\) prior to choosing \(b_*\). In the proof below, \(e_D=C D^{-\gamma}\) and \(D\geq t/K_*\). Choose \(t_{\rm in}\geq48\) such that
\[
C(t_{\rm in}/K_*)^{-\gamma}\leq\tfrac12,\qquad
d_{\rm in}^{-2}t_{\rm in}^3e^{-t_{\rm in}}\leq\kappa .
\]
Both left-hand sides are strictly decreasing for \(t_{\rm in}\geq48\).
	Let $R_{\rm ball}$ be the lower bound on the tangent ball radius
	in Theorem \ref{thm:2-1}, let $\rho_{\rm ch}$ be the lower bound on
  $\rho$ in Lemma~\ref{lem:4-6}, and $D_{\rm area}$ the lower bound
  on the selected distance in Lemma~\ref{lem:4-7}. Suppose the
  chord from $z$ to $y$ realizes $D=D_p(z)$. By Proposition~\ref{prop:4-2},
  for each $x\in\{z,y\}$ there is a ball of radius $b=c_\Gamma D$
  on side $p$ tangent to the surface at $x$. If $D\ge1$ and $b\ge R_{\rm ball}$, then
  $pH(x)\ge-3/b$ for $x\in\{z,y\}$ by \eqref{eq:inward-ball-lower}.
  Applying Theorem~\ref{thm:2-1} at each such $x$, we obtain
  \begin{equation}\label{contactD}
   b_{\rm ball}D r(x)\le C_uD^{-\gamma_{\rm ball}}+3/c_\Gamma,
   \qquad D r(x)\le C'_u:=(C_u+3/c_\Gamma)/b_{\rm ball}.
  \end{equation}
  Increase $t_{\rm in}$ so that
	\[
		\begin{aligned}
		t_{\rm in}/K_* &>\max\{1,\rho_{\rm ch},D_{\rm area},R_{\rm ball}/c_\Gamma\},\\
		t_{\rm in}/K_* &> e^{2CS} C'_u/\delta ,
		\end{aligned}
	\]
  where $C$ bounds $|\nabla\log r|$. Both $C$ and $C'_u$ are independent
  of $s$, $b_*$, and the outer cutoff. Since $t\ge k\rho\to\infty$
	on the exterior level, increase $L_\xi$ so that $t\geq t_{\rm in}$
	throughout $\{\xi>0\}$. 
    Now fix \(b_*\) to be sufficiently large. The implied constants in \(O(s^{-4})\) may depend on \(L_\xi\) and \(b_*\).
\begin{lemma}\label{lem:12-4}
Suppose \(N=4\), \(u\) has finite Morse index, and \(M_s^u(0)\to\infty\). Fix \(\varepsilon_0>0\), the curvature disk, \(\delta\), and the compact cutoff in the order specified above. For all sufficiently large \(b_*\) and all \(s\geq b_*\), define \(I_w=\int wj^4\). Then
\[
\begin{aligned}
I_w&\leq C\widehat K(s)/s,\qquad N_s\leq C_{u,b_*}s^{-4},\\
Z_s&\leq D_{\rm tr}(A_s+J_s+N_s)+C_{u,b_*}s^{-4},\\
A_s+\int_{\Sigma_g}w|\nabla A|^2&\leq\varepsilon_0 Z_s+C_{u,b_*}s^{-4}+C_{\varepsilon_0}I_w .
\end{aligned}
\]
\end{lemma}
\begin{proof}
	Since $X\subset B_{L_X}$, its unit-separated net is finite by packing
	the disjoint balls $B_{1/2}(x)$ into $B_{L_X+1/2}$. On this fixed ball
	$w=O_{u,b_*}(s^{-4})$ and by \eqref{eq:weight-log-gradient} we have
	$\Lambda\le6/b_*$.

		Hence $N_s=\sum_{x\in\mathcal X}w(x)=O_{u,b_*}(s^{-4})$. The clearing bound \eqref{eq:ext-clearing-core}
		holds with the fixed exterior stability ball. Take $b_*$ so that
		$6/b_*\leq\Lambda_0$ of Lemma \ref{lem:5-7}. Its compact error
		is $C_{K_0}w(0)=C_{K_0}e^{-2}b_*^4s^{-4}$. Since $b_*\le s$, we have
        $h/s\le1+|z|/s$. By \eqref{eq:critical-weight-product} and
        $\sup_{v\ge0}(2+v)^4e^{-v}<\infty$, we have $wj^4\le C s^{-4}e^{-|z|/s}$.
		For $n\ge0$ and $v=(n+1)s+1\le(n+2)s$, by the area bound following \eqref{eq:phase-band-area}
		and the envelope estimate \eqref{eq:critical-envelope} we have
		\[
		|\Sigma_g\cap B_{(n+1)s}|\le C E_u(B_v)
		=C v^3 M_v^u(0)\le C(n+2)^4s^3\widehat K(s).
		\]
		By summing these bounds over the annuli, we have
		$I_w\le C s^{-1}\widehat K(s)\sum_{n\ge0}e^{-n}(n+2)^4<\infty$.
		Since $j\geq s^{-1}$, $\int_{\Sigma_g}w\leq s^4 I_w<\infty$.
		The choice of $\delta$ includes $\delta\le\delta_0$ of Lemma \ref{lem:5-7}.
        Since $\Lambda\le\Lambda_0$ and $w$ is integrable on $\Sigma_g$, by this lemma we have
	the asserted bound for $Z_s$. Take $v=\xi\sqrt w$, so that
	$|v|\le\sqrt w$ and $s_X\ge3S_1$ on its support. The locally Lipschitz
	version of Lemma~\ref{lem:6-6} applies at $S_1$. Indeed,
		by \eqref{eq:regular-curvature-derivative} and $r<\delta\le1/2$,
		$a+|\nabla_\Sigma A|\le C\sqrt r$ on $\Sigma_g$. Since
    $|\nabla v|\le(\|\nabla\xi\|_\infty+3/b_*)\sqrt w$, it follows that
    $\int wa^2<\infty$ and $L':=\int a^2|\nabla v|^2<\infty$.
	We omit the nonnegative term involving $|\nabla a|^2$ to obtain
\[
\int v^2(a^4+|\nabla A|^2)\le
C\left[(S_1^{-2}e^{2S_1\Lambda}+\sqrt\delta)Z_s+L'\right] .
\]

		For $v=\xi\sqrt w$, by \eqref{eq:weight-log-gradient} we have
		\[
		|\nabla v|^2\le2w|\nabla\xi|^2+
		\tfrac12\xi^2w|\nabla\log w|^2
		\le 2w|\nabla\xi|^2+8wj^2 .
		\]
		Thus $|\nabla v|\le C_{u,b_*}\sqrt w$ and $\int w<\infty$.
		The fixed compact support of $\nabla\xi$ has finite $\Sigma_g$-area
		by \eqref{eq:phase-band-area}; there $a$ is bounded and $w=O(s^{-4})$.
		On the fixed support of $1-\xi$, the weight is $O_{u,b_*}(s^{-4})$
		and $a^4+|\nabla A|^2$ is bounded on $\Sigma_g$. Therefore
		\[
		\begin{aligned}
			\int_{\Sigma_g}(w-v^2)(a^4+|\nabla A|^2)&=O_{u,b_*}(s^{-4}),\\
			\int a^2|\nabla v|^2&\le O_{u,b_*}(s^{-4})+C\int wj^2a^2
			\le O_{u,b_*}(s^{-4})+b A_s+C_b I_w .
		\end{aligned}
		\]
		In \eqref{eq:weighted-curvature} absorb $CbA_s$ by taking $Cb\le1/4$.
		Choose $S_1$ large, then $\delta$ small, then $b_*$ large:
		$e^{2S_1\Lambda}\le2$ and $2C(2S_1^{-2}+\sqrt\delta)\le\varepsilon_0$.
	\end{proof}
	
	\begin{lemma}\label{lem:12-5}
		Let $u$ have finite Morse index in dimension four and suppose
		$M_s^u(0)\to\infty$. For a sufficiently
		large fixed $b_*$, the quantities $A_s,Z_s,N_s$ defined in
		Section \ref{subsec:4-1} with the weight \eqref{eqn:12-5}
		satisfy, for all sufficiently large $s$,
		\begin{equation}\label{eqn:12-6}
			A_s+Z_s+N_s+\int_{\Sigma_g}w(|\nabla_\Sigma A|^2+H^2)
			\leq C_u\widehat K(s)/s .
		\end{equation}
		In particular, for $0<\epsilon<C$, the corresponding unweighted integrals on
		$\Sigma_g\cap\{\epsilon s\leq |z|\leq Cs\}$ obey the same bound with
		a constant depending additionally on $\epsilon,C$.
	\end{lemma}
	\begin{proof}
	Let's define $A_s=\int wa^4$, $Z_s=\int w(r^2+E^2)$ and
	$\mathcal B=A_s+Z_s+N_s$, where all integrals are taken over $\Sigma_g$.
		For fixed $s$, by Lemma \ref{lem:12-4} we have $N_s+I_w<\infty$.
		Since $j\ge s^{-1}$, $\int_{\Sigma_g}w\le s^4 I_w<\infty$.
		By Theorem \ref{thm:3-1}(1),(2),
		$0\le c_Ir\le I_T\le C_Tr$ and
		$(1-\eta)a^2\le(1+\eta)I_T$ on this level. Hence
		$A_s+Z_s\le C_T\int w<\infty$, since $0\le r,E\le1$.
		Let's define $Q=\int wEI_T$ and $\lambda_0=\min_p\lambda_p$. For $\chi_M$ equal to one on $B_M$ and zero off $B_{2M}$, with $|\nabla\chi_M|\le C/M$, let's
		define $\zeta=\xi\sqrt w\,\chi_M$. The fixed region where $\xi<1$
		contributes $O(s^{-4})$ to $Q$, since $E\le1$, $|I_T|\le C_T r$ and
		$\Sigma_g$ has finite area in that region.
		\smallskip\noindent\emph{The exponential test.} For a compact exterior cutoff $\zeta$, let's
		define $D_\zeta=\int E|\nabla\zeta|^2$, $J_\zeta=\int \zeta^2E|\nabla t|^2$ and
		$I_\zeta=\int\zeta^2E\,d\Delta_\Sigma t$.
	At a point where $t=k_pD_p$, its second difference satisfies
	$\delta_h^2t\le k_p\delta_h^2D_p\le C|h|^2$ locally in a chart
	by Proposition~\ref{prop:4-2}. Thus $C|x|^2/2-t(x)$ is locally convex.
	By Alexandrov's second differentiability theorem and the identification of
	the absolutely continuous Hessian of a convex function
	\cite[pp.~159, 167]{Dudley}, $D^2t=B\,dx+\mu^s$, with
	$\mu^s\le0$ and $B$ the Hessian in the second-order expansion almost everywhere.
	An upper support $k_pD_*$ touching at such a point has the same gradient
	as $t$ and Hessian at least $B$. The Christoffel terms therefore agree,
	and we take the trace with respect to the metric to obtain
	\[
	(\Delta_\Sigma t)_{\rm sing}\le0,\qquad
	\nabla_\Sigma t=k_p\nabla_\Sigma D_*,\qquad
	(\Delta_\Sigma t)_{\rm ac}\le k_p\Delta_\Sigma D_* .
	\]
	Here $D_p\le(K_*/k)\rho$ by \eqref{eq:critical-exp} and the inequalities
	following it. By uniform and $H^1$ approximation, we may test the
	measure identity with the compactly supported Lipschitz function
	$\zeta^2E$. Using $\nabla E=-E\nabla t$, we obtain
	\[
	I_\zeta=-\int\nabla(\zeta^2E)\cdot\nabla t
	   =J_\zeta-2\int E\zeta\,\nabla\zeta\cdot\nabla t .
	\]
        By completing the square, we have
		\begin{equation}\label{eq:critical-id}
			\begin{aligned}
				\int|\nabla(\zeta\sqrt E)|^2-\tfrac13 I_\zeta
				&=D_\zeta-\tfrac13\int E\zeta\nabla t\cdot\nabla\zeta
				-\tfrac1{12}J_\zeta\\
				&=\tfrac73D_\zeta-\tfrac1{16}J_\zeta
				-\tfrac1{48}\int E|\zeta\nabla t+8\nabla\zeta|^2 .
			\end{aligned}
		\end{equation}
		For this choice of $\zeta$, by \eqref{eq:weight-log-gradient} we have
		$|\nabla\sqrt w|=\tfrac12\sqrt w|\nabla\log w|\le2j\sqrt w$.
		By the product rule, we have
		\[
		D_\zeta\le C\int wj^2E+O(s^{-4})
		+ CM^{-2}\int_{B_{2M}\setminus B_M}w .
		\]
		For fixed $s$ this last term tends to zero since $\int_{\Sigma_g}w<\infty$.
		For $D=D_p(z)$ we have $D=t/k_p\ge t/K_*$. By the choice of the
		inner cutoff, $t\geq48$ and $e_D\leq1/2$ on $\{\xi>0\}$.
		For a limiting tangent direction or a chord with incidence below $s_0$,
		we use Lemma~\ref{lem:4-6}(1), $b_p\le2$ and $\eta_g<10^{-4}$ to obtain
		\[
		\tfrac13(\Delta_\Sigma t)_{\rm ac}\le
		\tfrac{1+\eta_g+e_D}{3}a^2t+
		\tfrac{b_p+e_D}{3t}|\nabla t|^2
		\le \tfrac23a^2t+t^{-1}|\nabla t|^2 .
		\]
		Thus $1/t-1/16\le-1/24$ in \eqref{eq:critical-id}.
		Recall that $d_{\rm in}/k\le1/4$, $16d_{\rm in}^2\le(kg_\Gamma)^2$,
		$t\ge48$ and $D=t/k_p\le t/k$. If $at\le d_{\rm in}$, then
		$aD\le1/4$, so by Lemma~\ref{lem:4-6}(1) we have
		$|\nabla t|=k_p|\nabla D_*|\ge k g_\Gamma$. Consequently
		\[
		2a^2t/3\le 2d_{\rm in}^2/(3t)\le |\nabla t|^2/24 .
		\]
		If $at>d_{\rm in}$, then $Ea^2t\le d_{\rm in}^{-2}t^3e^{-t}a^4$.
		In the second case $d_{\rm in}^{-2}t^3e^{-t}\leq\kappa$ by the choice
		of $L_\xi$. Since $\zeta^2\leq w$, integration bounds the contribution
		by $\kappa A_s$, uniformly in $M$. The singular part of
		$\Delta_\Sigma t$ is nonpositive.
		\smallskip\noindent\emph{Chords with incidence at least $s_0$.}
		Take a minimizing chord from $z$ to $y$ for $D_p(z)$ as in
		Lemma \ref{lem:4-7}. Let's define $\ell=|y-z|$. By Lemma \ref{lem:4-6}(2),
		$D_p(z)=G_1\ell$ and $p\nu(y)=(z-y)/\ell$.
		Since the reverse chord has incidence $1$, we have
		\[
		k_pD_p(y)\le k_p\ell\Gamma(1)=\lambda_p\ell=t_z,\qquad
		E(y)\ge e^{-k_pD_p(y)}\ge E(z).
		\]
		We check that $z,y\in\mathcal G_S$ for large $D$. For $x\in\{z,y\}$,
		we have $r(x)\le C'_u/D<\delta$ by \eqref{contactD}, since
		$D\ge t_{\rm in}/K_*$ and we chose $t_{\rm in}$ sufficiently large.
		After fixing $S=S(T,\eta)$ for $I_T$, we chose $T_1\ge T_{\rm loc}(S)$
		and then $\delta$ small enough to apply Lemma~\ref{lem:6-6} with
		$(u,3,W,T_1,S)$. The estimates for the graph and the average over
		the disk are independent of $I_{T_1}$, so we keep $T$ fixed in the
		curvature estimate.
        At either center the graph disk $D_S(x)$ of that lemma has slope at most one:
        writing its points as $x+v+j(v)\nu(x)$, we have $|j(v)|\le |v|$ since $j(0)=0$.
        Thus $D_S(x)\subset B_{\sqrt2 S}(x)\subset B_{2S}(x)$. By integrating $|\nabla\log r|\le C$ from Lemma \ref{lem:2-4} along straight segments, we obtain
		$\sup_{D_S(x)}r\leq e^{2CS}C'_u/D<\delta$ by the choice of $t_{\rm in}$.
        Thus $z$ and $y$ belong to $\mathcal G_S=\{x\in\Sigma_g:D_S(x)\subset\Sigma_g\}$,
        where $T_Sr(x)=|D_S(x)|^{-1}\int_{D_S(x)}r\,dS$.
		
		We set $P_p(x)=\lambda_p[pH(x)]^+$. For $x\in\{z,y\}$,
		Theorem~\ref{thm:3-1} implies
		\[
		P_p(x)\le \tfrac{1+\eta}{2}I_T(x)+\eta T_Sr(x).
		\]
		Let $\sigma$ denote the chord incidence. Since $k_pG_1=\lambda_p$, $t=k_pD$ and $0\le(1-\sigma)/(1+\sigma)\le1$, by Lemma
		\ref{lem:4-6}(2) we have at the contact point
		\[
		\tfrac13(\Delta_\Sigma t)_{\rm ac}
		\le \tfrac13\big(P_p(z)+P_p(y)\big)
		+\tfrac1{3t}|\nabla t|^2 .
		\]
		The last term is absorbed by $-|\nabla t|^2/16$ in
		\eqref{eq:critical-id}, since $t\ge48$.
		By the choice of $b_*$, we have $e^{2S\Lambda}\leq2$. Hence \eqref{eq:critical-disk-average}
        applies to the averages at $z$ and $y$ and $\int_{\mathcal G_S}wE T_Sr\le C_{\rm av}Z_s$.
		
		For the term at $y$ it suffices to consider $P_p(y)>0$. If $t_z j(z)>d_1$,
		then $E(z)\le d_1^{-4}(\sup_{v>0}v^4e^{-v})j(z)^4$ and
		$P_p(y)\le C$ on $\Sigma_g$, so this term is at most $C_{d_1}I_w$.
		Otherwise $j(z)|z-y|\leq d_1/\lambda_0$ since $t_z=\lambda_p|z-y|$.
		In particular $|z-y|\leq d_1 h(z)/\lambda_0$. If $d_1\leq\lambda_0/2$,
		then $h\geq h(z)/2$ on the segment because $|\nabla h|\leq1$.
		Thus we have $j\leq2j(z)$ there. By \eqref{eq:weight-log-gradient}, we have
		\[
		|\log(w(z)/w(y))|\leq 8j(z)|z-y|\leq8d_1/\lambda_0 .
		\]
		Choose $d_1\leq\lambda_0\log(1.01)/8$. On the support of the inner cutoff, the selected
        distance satisfies $D=t_z/k_p\ge t_{\rm in}/K_*>D_{\rm area}$.
        Thus the area bound $1.01$ in Lemma~\ref{lem:4-7} applies to the
        change of variables $z\mapsto y$. By this bound, $w(z)\le1.01w(y)$
        and $E(z)\le E(y)$, we have the following estimate. Here $\mathcal P_{s_0}$ consists
		of those $z\in\{\zeta>0\}$ for which the Borel choice of minimizer
		for $D_{p(z)}(z)$ is a chord with incidence at least $s_0$.
		Explicitly $p(z)=+1$ on $\{k_+D_+\le k_-D_-\}$ and $p(z)=-1$
		on its complement. Both sets are Borel since $D_\pm$ are continuous
		on the regular exterior.
		\[
		\int_{\mathcal P_{s_0}}\zeta^2 E(z)\big(P_p(z)+P_p(y)\big)\,dS_z
		\leq (1+1.01^2)\left(\tfrac{1+\eta}{2}Q+C_{\rm av}\eta Z_s\right)
		+C_{d_1}I_w .
		\]
		For the term at $z$ use $\zeta^2\le w$. 
        To perform the change of variables, we split the source into the two Borel sets on which $p(z)=1$ and $p(z)=-1$ respectively. 
        If the same $y$ occurs for both signs, then
        \[
        [H(y)]^+[-H(y)]^+=0.
        \] 
        Therefore, at most one sign contributes at $y$.
        For this sign, by Lemma \ref{lem:4-7}, the multiplicity is
		one.
		
		\smallskip\noindent\emph{Absorption.}
		We test \eqref{eqn:12-1} with $\zeta\sqrt E$ and use \eqref{eq:critical-id}.
		For incidence below $s_0$, we use the preceding estimate, including
		the tangent limit. For incidence at least $s_0$, we use one third of
		the preceding integral involving $P_p(z)+P_p(y)$, as required by
		Lemma~\ref{lem:4-6}(2).
		Send $M\to\infty$ at fixed $s$. The potential term satisfies
		\[
        0\le(a^2+I_T)\zeta^2E\le C_T w,
        \] 
        and the derivative of $\chi_M$ contributes at most $CM^{-2}\int_{B_{2M}\setminus B_M}w\to0$ in
		the bound for $D_\zeta$. Since $\tau,\eta\leq .01$,
		\[
		\frac{1-\tau}{2}-\frac{(1+1.01^2)(1+\eta)}6>\frac1{10}
		.
		\]
		We obtain
		\begin{equation}\label{eq:critical-control}
			Q/10\le \kappa A_s+C_W'\eta Z_s+
			C\!\left(I_w+\int wj^2 E\right)+O(s^{-4}).
		\end{equation}
		For the last integral, by Cauchy--Schwarz we have $\int wj^2E\le \sqrt{I_w Z_s}$.
		Also $J_s=\int wrE\le Q/c_I$.
		By adding the three estimates of Lemma \ref{lem:12-4}, we have
		\[
		\mathcal B\le (1+D_{\rm tr})\varepsilon_0\mathcal B+
		C_0 Q+C_{\varepsilon_0}I_w+O(s^{-4}),\qquad
		C_0=D_{\rm tr}/c_I .
		\]
		Since we chose $\varepsilon_0,\eta$ before $T,S$, we have
		$(1+D_{\rm tr})\varepsilon_0+10C_0 C_W'\eta\leq1/4$.
		By the choice of $\kappa$, we also have $10C_0\kappa\leq1/4$.
		Substitute \eqref{eq:critical-control} into the bound for $\mathcal B$
		and use $C\sqrt{I_w Z_s}\leq \mathcal B/4+C^2 I_w$. We obtain
		\[
		\begin{aligned}
		\mathcal B
		&\leq \big[(1+D_{\rm tr})\varepsilon_0+10C_0 C_W'\eta
			+10C_0\kappa+\tfrac14\big]\mathcal B+C I_w+O(s^{-4})\\
		&\leq\tfrac34\mathcal B+C I_w+O(s^{-4}).
		\end{aligned}
		\]
		Subtracting $3\mathcal B/4$, we obtain $\mathcal B\leq C I_w+O(s^{-4})$.
		By Lemma \ref{lem:12-4}, the same bound holds for $\int w|\nabla A|^2$. 
        By the phase identity \eqref{eqn:2-6}, since $|\nabla r|\le Cr$ and $|\nabla d|\ge1/\sqrt2$ on $\Sigma_g$, we have $\int wH^2\le C\int wr^2\le C Z_s$. 
        Now, owing to $I_w\le C\widehat K(s)/s$ and $\widehat K(s)\ge1$, on $\epsilon s\le|z|\le Cs$, the weight is at least $\epsilon^4 e^{-2\sqrt{1+C^2}}$. 
        Hence the unweighted estimate follows.
	\end{proof}
	
	\subsection{Counting intersections outside the unstable ball}\label{subsec:12-4}
	\begin{lemma}\label{lem:12-10}
		If $u$ has finite Morse index and $N=4$, then 
        \[
        \sup_{R\ge1} M_R^u(0)<\infty.
        \]
	\end{lemma}
	\begin{proof}
		Suppose $M_R^u(0)$ is unbounded, so that
        $\mathcal K(R)=1+M_R^u(0)\uparrow\infty$. The solution is nonplanar
        by the slicing estimate in Section~\ref{subsec:4-1}, since for a single layer we would have
        $M_R^u(0)\le\omega_3\int_\R G^2=\omega_3\sigma$ for every $R$.
        In Lemma~\ref{lem:12-5}, we choose $T$ large enough also for
        Theorem~\ref{thm:3-1}(1) and Lemma~\ref{lem:goodfoot}, as required
        in the proof of Lemma~\ref{twosheets}.
        Let $\delta_{\rm mom}$ and $\delta_{\rm end}$ be the upper bounds
        on $\delta$ in Lemmas~\ref{lem:12-5} and~\ref{twosheets}, respectively.
        We set $\delta=\min(\delta_{\rm mom},\delta_{\rm end})$.
		The integrands $r^2,a^4,|\nabla_\Sigma A|^2,H^2$ are nonnegative
		and independent of $\delta$. Thus the unweighted moment bound
		on $\{r<\delta_{\rm mom}\}$ also holds on $\{r<\delta\}$.
		We choose $0<\mu_{\rm tr}<1$
		and $0<d_0<\delta/10$ as in
		\eqref{eqn:7-3}, with the first cap and angle as in Section \ref{sec:8}.
		For each large $R$, let's define $K=\widehat K(R)$ and $K_s=K\max(1,s/R)$.
		By \eqref{eq:critical-envelope}, $\widehat K(s)\leq K_s$.
		Apply the unweighted assertion of Lemma \ref{lem:12-5} with
		$\epsilon=1/2$, $C=3$. For $\mathcal U_s=\Sigma_g\cap\{s/2<|z|<3s\}$ and $\mathcal P=r^2+a^4+|\nabla_\Sigma A|^2+H^2$,
		we thus have
		\[
		\int_{\mathcal U_s}\mathcal P\le C_u\widehat K(s)/s\le C_u K_s/s,
		\qquad |\Sigma_g\cap B_{3s}|\le C E_u(B_{3s+1})\le C_u K_s s^3
		\]
		where the area estimate uses \eqref{eq:phase-band-area},
		$E_u(B_v)=v^3 M_v^u(0)$ and $\mathcal K(3s+1)\le4K_s$.
		These are \eqref{eq:annular-crossing-input} with $m=3$.
		By Lemma \ref{lem:1-1}, the solution is stable outside a ball $K_0$. By
		\eqref{eq:ext-clearing-core} applied at $c'=g(0)$, we therefore have the clearing estimate for
		$\Sigma\cup K_0$. We choose $b<1/2$ small enough for
		\eqref{eq:finalcross} and for $4C_{\rm enl}b\le1/4$.
		We then fix $\ell=k-1\ge\ell_0$ as in that estimate. For
		$s\le d_y=|y|<2s$, on $\operatorname{supp}n$
		we have $t\le b d_y$. The same bound holds in the short-span count
		when $t\le L/2$ and $d_y\ge3L/b$. Hence, by $d_1/2\le t$, we have
		\[
		C_{\rm enl}d_1\le 2C_{\rm enl}t\le4C_{\rm enl}bs\le s/4 .
		\]
		The patches used in \eqref{eq:mark-band} lie in
		$\{3s/4\le |z|\le9s/4\}\subset\{s/2<|z|<3s\}$.
		The product $\chi n$ has compact support in the smooth strictly
		admissible tuple charts of Section \ref{sec:8}. 
        With the gap weight of \eqref{eq:rw}, for each fixed direction, the function $v=\sqrt{\Phi w(g)}\,\chi n$ is a compactly supported Lipschitz test in \eqref{eq:physicalform}.
		Fix $C_*$ to dominate the two shell bounds, and let $\gamma$ be the
		value from Proposition \ref{prop:annular-crossing} for $\varepsilon=1/2$.
		Take $R$ large enough such that $\gamma R$ is above the scale in
		Lemma \ref{lem:12-5} and $\gamma R/2$ is above the exterior radius of Lemma \ref{lem:12-2} for both $r<\delta$ and \eqref{eqn:12-1}.
		All preceding estimates now apply for every $s\ge\gamma R$. By the proposition, we have $\mathcal K(R)\le1+C_{1/2}+\widehat K(R)/2$ for \emph{every}
		sufficiently large $R$. Apply this at $bR$ and divide by $b\ge1$:
		\[
		\frac{\mathcal K(bR)}b\le\frac{1+C_{1/2}}b+
		\frac{\widehat K(bR)}{2b}
		\le 1+C_{1/2}+\tfrac12\widehat K(R).
		\]
		The supremum on the left is $\widehat K(R)$. 
        Hence, we get $\mathcal K(R)\le\widehat K(R)\le2(1+C_{1/2})$, which is a contradiction.
	\end{proof}
	
	\begin{proof}[Proof of Theorem \ref{thm:1-1}]
		It suffices by \eqref{eqn:1-8} to bound $M_s^u(0)$ for $s\ge1$.
		The wells have zero energy and \eqref{eqn:1-7} excludes $u\equiv0$.
		For $N\ge5$, $N=4$, and $N=2,3$ the bound follows from
		Lemma \ref{lem:11-6}, Lemma \ref{lem:12-10}, and
		Lemma \ref{lem:12-3}, respectively.
		
		For $N=1$ let $u$ be nonconstant. Its first integral
		$J=\tfrac12(u')^2-W(u)$ is constant since $J'=u'(u''-W'(u))=0$.
		Use the smooth extension of $W$ in Lemma \ref{lem:1-2}. By \eqref{eq:translate-compactness}
        with $K=1$ and Lemma \ref{lem:1-1}, a subsequence of $u(j+\cdot)$ converges in $C^2_{\rm loc}$ to a
		stable $v$. By Corollary \ref{cor:1-1}, which we proved using only the seven-dimensional bound, the limit is
		a well or $v(x)=g_0(ax-b)$ with $a=\pm1$ and $g_0'=\sqrt{2W(g_0)}$.
        Therefore
		\[
		J=\tfrac12v'(0)^2-W(v(0))=0 .
		\]
		Since $|u|<1$ by Lemma \ref{lem:1-2}, $|u'|=q(u)>0$.
		Thus $(\Phi\circ u)'=\operatorname{sgn}(u')$ is identically $1$ or $-1$,
		so $u(\R)=(-1,1)$. By changing variables, we have
		\[
		E_u(\R)=\int_{\R}q(u)|u'|\,dx=\int_{-1}^{1}q(s)\,ds=\sigma .
		\]
	\end{proof}
	
	\subsection{Monotone solutions}\label{sec:13}
	
	\begin{proof}[Proof of Corollary~\ref{cor:1-2}]
		In part (2), we have $|u|\le1$ by Lemma~\ref{lem:1-2}, so both
		parts reduce to the same equation. We rotate $e$ to $e_N$ and set
		$w=\partial_Nu>0$. Differentiating the equation, we obtain
        $(-\Delta+W''(u))w=0$. Since $|u|\le1$,
        $Q_u(\phi)\ge-\|W''\|_{L^\infty([-1,1])}\|\phi\|_2^2$.
        The positive-solution criterion \cite[Lemma~1.1]{DevyverIndex}
        implies stability. For $N\le7$, Corollary~\ref{cor:1-1}
        implies that $u=g_0(a\cdot x-b)$, and
		$\partial_e u=(a\cdot e)g_0'>0$ forces $a\cdot e>0$.

		For $N=8$, the pointwise limits exist by monotonicity. We set
		$v_\pm(x')=\lim_{s\to\pm\infty}u(x',s)$. Every subsequential
		$C^2_{\rm loc}$ limit of $u(x',s+t)$ must equal $v_\pm(x')$
		at each $(x',t)$. Compactness \eqref{eq:translate-compactness}
		therefore implies convergence in $C^2_{\rm loc}$. By Lemmas
		\ref{lem:1-1} and \ref{lem:12-1}, $v_\pm$ are stable solutions in
		$\R^7$. Corollary~\ref{cor:1-1} makes each a constant or a layer.
		Choose a two-plane $V\subset\R^7$ containing every layer direction
		that occurs. Then $v_\pm(x')=v_\pm(\operatorname{proj}_V x')$.

		To apply the symmetry theorem of Farina and Valdinoci, set
		$F_p(h)=W(p(1-h))$ for $p=\pm1$. We have
		$F_p(0)=F_p'(0)=0$ and $F_p''(h)=W''(p(1-h))$.
		Thus for some $0<c_1<C_1$ and $0<h_*<1$, both signs satisfy
		$c_1\le F_p''(h)\le C_1$ on $[0,h_*]$. Integrating twice, we obtain
		\[
		  c_1h\le -pW'(p(1-h))\le C_1h,\qquad
		  c_1 h^2/2\le W(p(1-h))\le C_1 h^2/2 .
		\]
		On $[h_*,1]$ the continuous function $F_p(h)/h^2$ has a positive
		minimum and a finite maximum. These bounds, the strict positivity
		of $W''$ near the wells, and the smooth extension of
		Lemma~\ref{lem:1-2} verify the potential assumptions in
		\cite[Theorem~1.1]{FarinaValdinoci2011} with exponent two.
		By that theorem, $u(x)=h(a\cdot x)$ with $|a|=1$.
        Here $h(t)=u(ta)$ is smooth, and
        $\Delta u(ta)=|a|^2 h''(t)=W'(h(t))$. In coordinates with first
        axis $a$, $u$ is the trivial extension of this one-dimensional
        solution. Hence Lemma~\ref{lem:12-1} makes $h$ stable, and
		Corollary~\ref{cor:1-1} identifies the nonconstant $h$ as a
		translate of $g_0$ up to reversal. With the corresponding choice
		of orientation for $a$, we have $a\cdot e>0$ as above.
    \end{proof}

    \appendix
    
    \section{Preliminaries} \label{sec:preliminaries}
    
    In this section, we collect some preliminary results. 

    \begin{lemma}\label{lem:1-1}
        Let $u$ be an entire solution of \eqref{eqn:1-2} with finite Morse index.
        \begin{enumerate}
            \item There exists $A_0>0$ such that
            \begin{equation}\label{eqn:1-4}
                Q_u(\phi)\geq0\qquad
                \bigl(\phi\in C_c^\infty(\R^N\setminus\overline B_{A_0}(0))\bigr).
            \end{equation}
            \item Every $C^2_{\rm loc}$ limit of translates $u(x_j+\cdot)$ with
            $|x_j|\to\infty$ is a globally stable solution of \eqref{eqn:1-2}.
        \end{enumerate}
    \end{lemma}
    \begin{proof}
        Since $W''(u)$ is bounded, $-\Delta+W''(u)$ is semibounded and
        $C_c^\infty$ is a form core. The variational principle identifies its
        negative spectral dimension with $\operatorname{ind}(u)$. Exterior
        stability \eqref{eqn:1-4} follows from
        \cite[Theorem~1.1 and Lemma~1.1]{DevyverIndex}.

        Suppose $u_j=u(x_j+\cdot)\to v$ in $C^2_{\rm loc}$. Passing to the limit
        in the equation, we obtain $\Delta v=W'(v)$ and $|v|\le1$. For
        $\phi\in C_c^\infty(B_b(0))$, the translate $\phi(\cdot-x_j)$ is supported
        outside $\overline B_{A_0}(0)$ as soon as $|x_j|>A_0+b$. Hence
        $Q_{u_j}(\phi)=Q_u(\phi(\cdot-x_j))\ge0$. Since $W''(u_j)$
        converges uniformly to $W''(v)$ on $\operatorname{supp}\phi$, we have
        $Q_v(\phi)=\lim_j Q_{u_j}(\phi)\ge0$.
    \end{proof}

    \subsection{The wells and the range of a solution}\label{subsec:1-4}

    The constant solutions $u\equiv\pm1$ have zero energy density. For the
    constant solution $u\equiv0$, fix $0\ne\zeta\in C_c^\infty(\R^N)$ and
    set $\zeta_R(x)=\zeta(x/R)$. Then
    \begin{equation}\label{eqn:1-7}
        \frac{Q_0(\zeta_R)}{\|\zeta_R\|_2^2}
        =W''(0)+R^{-2}\frac{\|\nabla\zeta\|_2^2}{\|\zeta\|_2^2}<0
    \end{equation}
    for all sufficiently large $R$. For any such $R$, translates of $\zeta_R$
    with disjoint supports span negative subspaces of arbitrarily large dimension.
    Thus $\operatorname{ind}(0)=\infty$. The same test excludes $0$ as a local
    $C^2$ limit of solutions $v_j$ that are eventually stable on a fixed ball
    containing $\operatorname{supp}\zeta_R$, since then
    $0\le Q_{v_j}(\zeta_R)\to Q_0(\zeta_R)<0$.

    \begin{lemma}\label{lem:1-2}
        Under assumptions (W1) and (W2), the following hold.
        \begin{enumerate}
            \item $W$ has a smooth nonnegative extension to $\R$ with zero set
            $\{-1,1\}$ and critical set $\{-1,0,1\}$. The extension satisfies
            $sW'(s)>0$ for $|s|>1$ and $\inf_{|s|\ge1}W''(s)>0$.
            \item For any smooth extension satisfying $sW'(s)>0$ for $|s|>1$,
            every bounded entire solution of $\Delta v=W'(v)$ takes values
            in $[-1,1]$. Every nonconstant solution of \eqref{eqn:1-2} takes
            values in $(-1,1)$.
        \end{enumerate}
    \end{lemma}
    \begin{proof}
        For $p\in\{-1,1\}$, let $\widetilde W_p$ be a smooth local extension of
        $W$ across $p$, obtained by Seeley's extension theorem \cite{Seeley}.
        Since $W''(p)=\lambda_p^2>0$, choose $h_p>0$ so that
        $\widetilde W_p''(p(1+h))\ge\lambda_p^2/2$ for $0\le h\le 2h_p$.
        A smooth cutoff taking values in $[0,1]$ allows us to interpolate between
        this second derivative on $[0,h_p]$ and the constant $\lambda_p^2$ on
        $[2h_p,\infty)$. Denote the resulting smooth function by $a_p$, so that
        $a_p\ge\lambda_p^2/2$. For $h\ge0$, set
        \[
            W(p(1+h))=\int_0^h(h-t)a_p(t)\,dt.
        \]
        Since $W(p)=W'(p)=0$, this formula agrees with $\widetilde W_p$ near
        $p$ on the exterior side. For $h>0$ we have $W(p(1+h))>0$ and
        $pW'(p(1+h))=\int_0^h a_p(t)\,dt>0$. The second derivative equals
        $a_p(h)$ on each exterior ray, proving the first assertion.

        For the second assertion, first consider translates $v_j=v(x_j+\cdot)$
        of a bounded entire solution for a smooth extension, and set
        $K=\|v\|_\infty$. Fix $q>\max\{N,1\}$ and $0<\alpha<1-N/q$.
        For each $R\ge1$, we apply interior $W^{2,q}$ estimates, Morrey's inequality
        and interior Schauder estimates \cite[Chapters 6, 7 and 9]{GilbargTrudinger} to obtain
        \begin{equation}\label{eq:translate-compactness}
            \begin{aligned}
                \|v_j\|_{W^{2,q}(B_{2R})}
                &\le C_{R,q}\big(\|v_j\|_{L^q(B_{3R})}
                    +\|W'(v_j)\|_{L^q(B_{3R})}\big)
                  \le C_{R,q,K,W},\\
                \|v_j\|_{C^{2,\alpha}(B_R)}
                &\le C_{R,\alpha}\big(K+\|W'(v_j)\|_{C^{0,\alpha}(B_{2R})}\big)
                  \le C_{R,q,\alpha,K,W}.
            \end{aligned}
        \end{equation}
        In the second line, $W'$ is Lipschitz on $[-K,K]$ and the first line
        bounds the H\"older norm of $v_j$ on $B_{2R}$. In particular, with
        $R=1$ we obtain a uniform bound for $D^2v$ on $\R^N$. The same local
        estimates apply to solutions with a common bound $K$ on domains
        exhausting $\R^N$. By the Arzel\`a--Ascoli theorem and a diagonal argument,
        a subsequence converges in $C^2_{\rm loc}$ to a solution $v_\infty$
        of the same equation.

        Now assume $sW'(s)>0$ for $|s|>1$. Choose $x_j$ so that
        $v(x_j)\to M=\sup_{\R^N}v$. A translated limit attains its maximum
        $M$ at the origin. Hence $W'(M)=\Delta v_\infty(0)\le0$, which implies
        $M\le1$. Applying the same argument along a sequence approaching
        $m=\inf_{\R^N}v$, we obtain $W'(m)\ge0$ and $m\ge-1$.

        Finally, for a solution of \eqref{eqn:1-2} and $p=\pm1$, the
        nonnegative function $v_p=1-pu$ satisfies
        \[
            \Delta v_p=c_p v_p,\qquad
            c_p(x)=\int_0^1 W''\big(p+t(u(x)-p)\big)\,dt .
        \]
        The coefficient is bounded. If $v_p$ vanishes at $x_0$, Harnack's
        inequality on balls centered at $x_0$ \cite[Theorem 8.20]{GilbargTrudinger}
        implies $v_p\equiv0$. Thus a solution that attains either well is
        constant.
    \end{proof}

    Write $\omega_j=|B_1^j|$, with $\omega_0=1$. Unless an intrinsic ball on a
    sheet is specified, $B_R(x)$ denotes the open Euclidean ball. We use
    $\fint_U f=|U|^{-1}\int_U f$ for averages with respect to volume or
    surface area.

\subsection{Energy density on balls}\label{subsec:1-5}
Let $m=N-1$ and set $M_R^u(x)=R^{-m}E_u(B_R(x))$.
By \eqref{eq:translate-compactness}, $u$ is locally $C^{2,\alpha}$.
By the smooth extension of $W$ in Lemma~\ref{lem:1-2}, we have
$W'(u)\in C^{1,\alpha}_{\rm loc}$. Interior Schauder regularity for
$\Delta u=W'(u)$ then implies $u\in C^{3,\alpha}_{\rm loc}$
\cite[Chapter~6]{GilbargTrudinger}. Since $u$ is bounded and the
extension is nonnegative, we can apply Modica's gradient estimate to obtain
$|\nabla u|^2/2\le W(u)$ \cite[Theorem~II]{Modica1985}. For every $R>0$,
\[
\frac{d}{dR}M_R^u(x)
=R^{-N}\int_{B_R(x)}\left(W(u)-\tfrac12|\nabla u|^2\right)dy
 +R^{1-N}\int_{\partial B_R(x)}|\partial_n u|^2\,dS
\ge0,
\]
where $n$ is the outward unit normal
\cite{ModicaMonotonicity,HutchinsonTonegawa}.
For $N=1$ the boundary integral is the sum of the values at $x-R$ and $x+R$.
We set $J=\tfrac12(u')^2-W(u)$. By the equation,
$J'=u'(u''-W'(u))=0$, so the bulk term is
$-2J$ and the right-hand side equals
$\sum_{y=x\pm R}((u'(y))^2-J)=\sum_{y=x\pm R}e_u(y)=\frac d{dR}E_u(B_R(x))$.

For $R>r>0$, we use monotonicity and the inclusion
$B_R(x)\subset B_{R+|x|}(0)$ to obtain
\[
M_r^u(x)\le M_R^u(x)\le (1+|x|/R)^m M_{R+|x|}^u(0).
\]
Letting $R\to\infty$ for fixed $x$ and $r$, and then taking the
supremum, we obtain
\begin{equation}\label{eqn:1-8}
\sup_{x\in\R^N,\,r>0} M_r^u(x)=\lim_{R\to\infty} M_R^u(0)
\end{equation}
in $[0,\infty]$. The reverse inequality follows by taking $x=0$.

\subsection{Convergence theory of Hutchinson and Tonegawa}

The rescaled Allen--Cahn energies \cite{AllenCahn} converge, in the sense of
$\Gamma$-convergence, to the perimeter functional multiplied by the energy of one transition
\cite{ModicaMortola,Modica1987,SternbergLimit}. For minimizers,
Caffarelli and C\'ordoba studied uniform convergence of transition
layers and regularity of graphical layers
\cite{CaffarelliCordoba,CaffarelliCordobaRegularity}.
Here we use the convergence theory for critical points.

Assume $N\ge2$ and let $u$ have finite Morse index. For $R>0$ set
$\varepsilon=R^{-1}$ and $v_R(X)=u(RX)$. Then $|v_R|\le1$ and
\[
-\varepsilon\Delta v_R+\varepsilon^{-1}W'(v_R)=0.
\]
Let $\sigma=\int_{-1}^1\sqrt{2W(s)}\,ds$ and define the energy measure
\[
d\mu_\varepsilon
=\left(\frac{\varepsilon}{2}|\nabla v_R|^2
       +\frac{W(v_R)}{\varepsilon}\right)dX.
\]
By change of variables and \eqref{eqn:1-5}, for every ball $B_b(X_0)$,
\[
\mu_\varepsilon(B_b(X_0))
=R^{1-N}E_u(B_{bR}(RX_0))\le C_u b^{N-1}.
\]
In particular, $\mu_\varepsilon(B_1(0))=M_R^u(0)$.

Associate to $v_R$ the diffuse varifold $V_\varepsilon$ defined by
\[
V_\varepsilon(\phi)
=\frac{1}{\sigma}\int_{\{|\nabla v_R|>0\}}
  \phi\bigl(X,(\nabla v_R(X))^\perp\bigr)
  \varepsilon|\nabla v_R|^2\,dX,\qquad
  \phi\in C_c(\R^N\times G(N,N-1)).
\]
Here $G(N,N-1)$ is the Grassmannian of unoriented hyperplanes.
Our $\sigma$ is twice the constant in
\cite[formula~$(\star)$]{TonegawaWickramasekera}, so this definition
agrees with theirs. Its weight satisfies
$\|V_\varepsilon\|\le 2\mu_\varepsilon/\sigma$.

For any sequence $R_j\to\infty$, we set $\varepsilon_j=1/R_j$.
By the local mass bound and a diagonal argument, we can choose a subsequence along which
$V_{\varepsilon_j}$ converges to a varifold $V$ on $\R^N$.
On each ball the functions $v_{R_j}$ belong to $H^1$, are uniformly
bounded, and have uniformly bounded rescaled energy. The extension
of $W$ in Lemma~\ref{lem:1-2} has precisely the two minima $\pm1$
and the intervening maximum $0$. It is uniformly convex for
$|s|\ge\alpha$ for some $\alpha<1$, by continuity near the wells and
uniform convexity outside $[-1,1]$. The compactness theorem of
Hutchinson and Tonegawa \cite[Theorem~1 and Proposition~4.3]{HutchinsonTonegawa},
in the normalization of
\cite[Theorem~2.2(1)--(2)]{TonegawaWickramasekera}, therefore applies
with zero forcing. Hence $V$ is a stationary integral $(N-1)$-varifold
and for every bounded ball $B$ we have
\[
\bigl\|\mu_{\varepsilon_j}
 -\sigma\|V_{\varepsilon_j}\|\bigr\|_{\mathrm{TV}(B)}
=\int_B\left|
 \frac{W(v_{R_j})}{\varepsilon_j}
 -\frac{\varepsilon_j}{2}|\nabla v_{R_j}|^2\right|\,dX
\longrightarrow0.
\]
Thus $\mu_{\varepsilon_j}\rightharpoonup\sigma\|V\|$ locally as
Radon measures. We call $V$ a blow-down limit of $u$. By the
monotonicity formula in Section~\ref{subsec:1-5} and
Theorem~\ref{thm:1-1}, for $0<s<r$ we have
\[
  0\le M_s^u(0)\le M_r^u(0)\le C_u .
\]
Consequently $\ell:=\lim_{r\to\infty}M_r^u(0)=\sup_{r>0}M_r^u(0)<\infty$.
At every $b>0$ with
$\|V\|(\partial B_b)=0$ we deduce from the scaling identity that
\[
 \sigma\|V\|(B_b)=\lim_{j\to\infty} b^{N-1}M_{bR_j}^u(0)
 =b^{N-1}\ell .
\]
There are at most countably many exceptional radii. By approximation
from below, the identity holds for every $b>0$. Equality in the stationary
varifold monotonicity formula then makes the integral varifold $V$
a cone centered at the origin \cite{AllardVarifold}.

We now use the stability of the rescaled solutions to study the
regularity of $\operatorname{spt}\|V\|$
\cite{TonegawaSmallScale,TonegawaStable,TonegawaWickramasekera}.
Let $U\subset\R^N$ be open. Suppose that on every bounded open set
$\Omega\Subset U$, the rescaled solutions are stable for all
sufficiently large $j$. For $\phi\in C_c^1(\Omega)$ put
$\psi_R(y)=\phi(y/R)$. Substituting $y=RX$, we obtain
\[
  \int_{\Omega}\!\left(R^{-1}|\nabla\phi|^2+
         R W''(v_R)\phi^2\right)dX=R^{1-N}Q_u(\psi_R).
\]
For $\Omega\Subset\R^N\setminus\{0\}$, the support of $\psi_R$
lies outside $B_{A_0}$ once $R\,\operatorname{dist}(0,\Omega)>A_0$.
The required nonnegativity follows from Lemma~\ref{lem:1-1} and
density in $H^1$. For global stability one may take $U=\R^N$.
By \cite[Theorem~2.1]{TonegawaWickramasekera}, the regular part of
$\operatorname{spt}\|V\|$ in $U$ is a smooth embedded stable minimal
hypersurface. For each compactly supported normal variation on the regular part, choose a
bounded open $\Omega\Subset U$ containing its support. The theorem applies
on the components of $\Omega$ for all sufficiently large $j$, and the area
second variation is additive over the components meeting the support.
The singular set is relatively closed in $U$. It is empty for $2\le N\le7$ and discrete for $N=8$. For
$N\ge9$ it satisfies
\[
\mathcal H^{N-8+\gamma}(\operatorname{sing}V\cap U)=0
\qquad\text{for every }\gamma>0.
\]
Indeed, cover $U$ by countably many balls $B_i\Subset U$. For
$s=N-8+\gamma$, we obtain from the local theorem that
$\mathcal H^s(\operatorname{sing}V\cap B_i)=0$ for each $i$.
The equality on $U$ follows by countable subadditivity.

		\section*{Acknowledgments} 
	 C. Gui and M. Zhao were supported by the National Natural Science Foundation of China (Grant No. 12531010). C. Gui was also supported by University of Macau research grants CPG2024-00016-FST, CPG202500032-FST, CPSRG20263-0002711-FST, MYRG-GRG2023- 00139-FST-UMDF, UMDF Professorial Fellowship of Mathematics, Macao SAR FDCT0003/2023/RIA1 and Macao SAR FDCT0024/2023/RIB1. Yong Liu was supported by the National Key R\&D Program of China under grant 2022YFA1005400 and by the National Natural Science Foundation of China under grant 12471204. Kelei Wang was supported by the National Key R\&D Program of China under grant 2022YFA1005602 and by NSFC grants 12425108 and 12221001. The research of J.~Wei is partially supported by GRF of RGC of Hong Kong entitled ``On critical and supercritical Fujita equation''. M. Zhao was also supported by the Sichuan Province Science and Technology Program (Grant No. 2025ZYD0157).
	
	\begin{samepage}
	\noindent\textbf{Declaration of AI usage}
      The authors used ChatGPT 6.2 Astra to help explore the proof. The authors independently verified theorem statements and proofs and take full responsibility
for the contents of the paper.

The first version was posted on researchgate (
https://www.researchgate.net/profile/Mingfeng-Zhao-5? ev=hdr\_xprf )
on November 27.
	\par
	\end{samepage}

\end{document}